\documentclass[12pt,oneside]{amsart}
\usepackage[T1]{fontenc}
\usepackage[utf8]{inputenc}
\usepackage{lmodern,amsmath,amssymb,amsthm,mathtools,mathrsfs,graphicx}
\usepackage{tikz-cd}
\usetikzlibrary{arrows.meta,positioning,calc}

\usepackage{microtype}
\usepackage[unicode,hidelinks]{hyperref}
\numberwithin{equation}{section}

\newtheorem{thm}{Theorem}[section]
\newtheorem{prop}[thm]{Proposition}
\newtheorem{lem}[thm]{Lemma}

\theoremstyle{definition}
\newtheorem{defn}[thm]{Definition}
\newtheorem{const}[thm]{Construction}

\theoremstyle{remark}
\newtheorem{rem}[thm]{Remark}
\newtheorem{eg}[thm]{Example}

\newcommand{\dR}{\mathrm{dR}}
\newcommand{\cris}{\mathrm{cris}}
\newcommand{\CRIS}{\mathrm{CRIS}}

\newcommand{\proet}{\mathrm{pro\acute{e}t}}
\newcommand{\conv}{\mathrm{conv}}
\newcommand{\red}{\mathrm{red}}
\newcommand{\ur}{\mathrm{ur}}
\newcommand{\sep}{\mathrm{sep}}

\newcommand{\an}{\mathrm{an}}

\newcommand{\calA}{\mathcal{A}}
\newcommand{\calC}{\mathcal{C}}
\newcommand{\calE}{\mathcal{E}}
\newcommand{\calF}{\mathcal{F}}
\newcommand{\calG}{\mathcal{G}}
\newcommand{\calH}{\mathcal{H}}
\newcommand{\calI}{\mathcal{I}}
\newcommand{\calM}{\mathcal{M}}
\newcommand{\calN}{\mathcal{N}}
\newcommand{\calO}{\mathcal{O}}

\newcommand{\calR}{\mathcal{R}}

\newcommand{\calT}{\mathcal{T}}
\newcommand{\calU}{\mathcal{U}}
\newcommand{\calW}{\mathcal{W}}

\newcommand{\Qp}{\mathbb Q_p}
\newcommand{\Zp}{\mathbb Z_p}
\newcommand{\FF}{\mathbb F}
\newcommand{\NN}{\mathbb N}
\newcommand{\ZZ}{\mathbb Z}
\newcommand{\QQ}{\mathbb Q}
\newcommand{\RR}{\mathbb R}
\newcommand{\Aff}{\mathbb A}
\newcommand{\D}{\mathbb D}
\newcommand{\GG}{\mathbb G}

\newcommand{\Acris}{A_{\cris}}
\newcommand{\Bcris}{B_{\cris}}
\newcommand{\BdR}{B_{\dR}}
\newcommand{\BBcris}{\mathbb B_{\cris}}
\newcommand{\OBdR}{\calO\mathbb B_{\dR}}
\newcommand{\tub}[1]{]#1[}

\newcommand{\id}{\mathrm{id}}
\newcommand{\dd}{\mathrm d}

\DeclareMathOperator{\Spa}{Spa}
\DeclareMathOperator{\Spf}{Spf}
\DeclareMathOperator{\Spec}{Spec}

\DeclareMathOperator{\Mat}{Mat}
\DeclareMathOperator{\Gal}{Gal}
\DeclareMathOperator{\Hom}{Hom}
\DeclareMathOperator{\Aut}{Aut}
\DeclareMathOperator{\rank}{rank}
\DeclareMathOperator{\GL}{GL}
\DeclareMathOperator{\Fil}{Fil}
\DeclareMathOperator{\Res}{Res}
\DeclareMathOperator{\res}{res}
\DeclareMathOperator{\Isoc}{Isoc}

\DeclareMathOperator{\Sym}{Sym}
\DeclareMathOperator{\Frac}{Frac}

\DeclareMathOperator{\Stab}{Stab}
\DeclareMathOperator{\ratrank}{ratrank}
\DeclareMathOperator{\trdft}{trdft}
\DeclareMathOperator{\trdeg}{trdeg}
\DeclareMathOperator{\ord}{ord}

\title[semistable reduction theorem and monodromy]
{$p$-adic Hodge theory of de Rham local systems, II: semistable reduction theorem and monodromy}
\author{Heng Du}
\address{Yau Mathematical Sciences Center, Tsinghua University, Beijing 100084, China}
\email{hengdu@mail.tsinghua.edu.cn}
\date{}

\begin{document}
\begin{abstract}
Let $\overline X$ be a smooth variety over an algebraically closed field $k$ of characteristic $p$, and let $Z \subset \overline X$ be an effective Cartier divisor. Locally on a smooth formal $W(k)$-lift $\mathfrak P$ of $\overline X$ where $f \in \calO(\mathfrak P)$ lifts an equation of $Z$, we prove that any differential module with Frobenius structure on $\{\xi_0 < |f| < 1\}^{\circ} \subset \mathfrak P_\eta$ extends, after an alteration with reduced simple normal crossings boundary $D$, to a locally free convergent log $F$-isocrystal on $D$. We call this the semistable reduction theorem for \emph{boundary modules}. From this, we deduce the local relative $p$-adic monodromy theorem for de Rham $\Qp$-local systems on smooth rigid analytic spaces over complete discretely valued fields of mixed characteristic $(0, p)$ with perfect residue field. Our method is to reduce to the unit torus $\mathbb T_{K_0}^d$ over $K_0 = W(k)[1/p]$, and apply the semistable reduction theorem along $V(u)$ to the differential module on $\mathbb T_{K_0}^d \times \{\xi_0 < |u| < 1\}^{\circ}$ associated with a de Rham local system $\mathbb L$. We then construct a quasi-compact \'etale covering by generic fibers of strictly semistable formal models on which $\mathbb L$ becomes log-crystalline and associated with the pulled-back convergent log $F$-isocrystals obtained by the semistable reduction theorem.
\end{abstract}

\maketitle
\tableofcontents

\section{Introduction}

Let $K$ be a complete discretely valued field of mixed characteristic $(0, p)$ with perfect residue field $k$, and let $X$ be a smooth rigid analytic space over $K$. Following Scholze \cite{ScholzeDRehm}, a $\Qp$-local system $\mathbb L$ on $X$ is \emph{de Rham} if it is associated via the period sheaf $\OBdR$ with a filtered vector bundle with integrable connection $(D_{\dR}(\mathbb L), \nabla, \Fil^\bullet)$ on $X$. On the other hand, the notion of a (log-)crystalline local system on $X$, originating with Faltings \cite{Faltings-CryscohandGalrep} and developed in \cite{Tan-Tong, du-liu-moon-shimizu-completed-prismatic-F-crystal-loc-system, GuoReinecke-Ccris, du-liu-moon-shimizu-purity-F-crystal}, is formulated with respect to a suitable formal model of $X$. Suppose $X = \mathfrak X_\eta$ is the adic generic fiber of a semistable $p$-adic formal scheme $\mathfrak X$ over $\calO_K$ with canonical log structure $M_{\mathfrak X}$, and write $(\mathfrak X_s, M_{\mathfrak X_s})$ for its reduced special fiber equipped with the pullback log structure. For a $\Zp$-local system $\mathbb T$ on $X$ with $\mathbb L = \mathbb T[1/p]$, we say that $\mathbb T$ (or $\mathbb L$) is $(\mathfrak X, M_{\mathfrak X})$-crystalline if it is associated with a finite locally free $F$-isocrystal on the absolute log-crystalline site of $(\mathfrak X_s, M_{\mathfrak X_s})$ \cite[Defn.~3.39 and Rem.~3.40(1)]{du-liu-moon-shimizu-purity-F-crystal}. 

When $X = \Spa(K, \calO_K)$ is a point, Berger's $p$-adic monodromy theorem \cite{BergerODE} states that every de Rham representation of $G_K$ becomes semistable over a finite extension of $K$. In the relative setting, one expects a local relative $p$-adic monodromy theorem on $X$ (cf.\ \cite[Rem.~1.4]{liu-zhu-rigidity}, \cite[\S3.2]{KedFamilies}): every point $x \in X$ should admit an open neighborhood $U \subset X$ and a finite \'etale surjection $Y \to U$ such that $\mathbb L|_Y$ is semistable at every classical point of $Y$. We can combine this expectation with the existence of local $p$-adic alterations of rigid analytic spaces and the pointwise criterion of Guo and Yang \cite[Thm.~1.1]{GuoYangpointwise}. Locally around $x$, up to shrinking $U$ (so can assume $\mathbb L|_U$ admits a $\Zp$-lattice), and to a finite extension $L / K$, there is a finite \'etale covering $\mathfrak Z_\eta \to U$ from the generic fibers of strictly semistable formal $\calO_L$-schemes $\mathfrak Z$, such that $\mathbb L|_{\mathfrak Z_\eta}$ is $(\mathfrak Z, M_{\mathfrak Z})$-crystalline. This leads to a natural question: how can one construct directly from a de Rham local system $\mathbb L$ the finite \'etale covering $\mathfrak Z_\eta \to U$ and log $F$-isocrystals on the reduced special fibers of the $\mathfrak Z$ associated with $\mathbb L|_{\mathfrak Z_\eta}$?

In \cite[\S3.2]{KedFamilies}, Kedlaya proposed an approach to the local relative $p$-adic monodromy conjecture via differential equations in families attached to $\mathbb L$. Following this idea in part, we answer the above question when $X = \mathbb T_{K_0}^d$ is the unit torus over $K_0 = W(k)[1/p]$ with $k$ algebraically closed. Put $R = W(k)\langle T_1^{\pm 1}, \ldots, T_d^{\pm 1}\rangle$, so that $\mathbb T_{K_0}^d = (\Spf R)_\eta$. From the overconvergent $(\varphi, \Gamma)$-module of Andreatta and Brinon \cite{AB08} in this setup, we construct a differential module $\mathscr N(\mathbb L)$ attached to $\mathbb L$ with Frobenius structure on $\mathbb T_{K_0}^d \times \{\xi_0 < |u| < 1\}^{\circ} \subset (\Spf W(k)\langle u, H_1^{\pm 1}, \ldots, H_d^{\pm 1}\rangle)_\eta$ for some $0 < \xi_0 < 1$, where $H_1, \ldots, H_d$ are coordinates on $\mathbb T_{K_0}^d$ and $u$ is the variable arising in the theory of $(\varphi, \Gamma)$-modules.

Recall the semistable reduction theorem (conjectured by Shiho) for overconvergent $F$-isocrystals \cite[Thm.~2.4.4]{KedIV} (developed in \cite{KedI, KedII, KedIII, KedIV}, see also \cite{ShihoLog}). For a smooth $k$-variety $\overline X$ with an effective Cartier divisor $Z \subset \overline X$ and any $F$-isocrystal on $\overline X \setminus Z$ overconvergent along $Z$, there exists an alteration $g : T \to \overline X$ with $T$ smooth and $D = (g^{-1} Z)_{\red}$ a simple normal crossings divisor such that the pulled-back $F$-isocrystal extends to a convergent log $F$-isocrystal with nilpotent residues on $(T, M_{T, D})$, where $M_{T, D}$ is the divisorial log structure associated with $D$. Its restriction to the logarithmic boundary $D^{\log} = (D, M_{T, D}|_D)$ would give a natural candidate for our question about finding the $F$-isocrystals associated with the pullback of the de Rham local system $\mathbb L$. However, for a local lift $f$ of a defining equation of $Z$ (such as $u$ for $V(u)$), the differential module corresponding to an overconvergent $F$-isocrystal on $\overline X \setminus Z$ is defined on $\{|f| \ge \lambda\}$ for some $\lambda < 1$, and in particular on $\{|f| = 1\}$. Our construction gives $\mathscr N(\mathbb L)$ only on $\mathbb T_{K_0}^d \times \{\xi_0 < |u| < 1\}^{\circ}$, so Kedlaya's theorem does not apply directly.

In this paper, we prove a semistable reduction theorem for such \emph{boundary modules} given locally on $\{\xi_0 < |f| < 1\}^{\circ}$ (Theorem~\ref{thm: boundary extension introduction}): after a generically separable alteration $g : T \to \overline X$, the pulled-back boundary module extends to a convergent log $F$-isocrystal on the logarithmic boundary $D^{\log}$. This gives a formulation and proof of the semistable reduction statement suggested in \cite[Rem.~2.4.5]{KedIV}. Moreover, after a finite extension $L / K_0$, we construct a quasi-compact \'etale covering of $\mathbb T_{K_0}^d$ by generic fibers of strictly semistable formal $\calO_L$-schemes whose reduced special fibers (with pullback log structures) admit log morphisms to (a Frobenius twist of) $D^{\log}$. On each component of this covering, the pulled-back convergent log $F$-isocrystal obtained from the semistable reduction theorem is associated with the pullback of $\mathbb L$ (Theorem~\ref{thm: torus association}). In particular, the pullback of $\mathbb L$ is log-crystalline, which proves the local relative $p$-adic monodromy theorem around every adic point of $\mathbb T_{K_0}^d$. Finally, we adapt an argument of \cite{Achinger} to reduce the problem on general smooth rigid analytic spaces to the case $X = \mathbb T_{K_0}^d$ (Theorem~\ref{thm: reduction to the torus}), proving the local relative $p$-adic monodromy theorem in general (Theorem~\ref{thm: local potential semistability}).

\subsection{Semistable reduction}

Let $k$ be an algebraically closed field of characteristic $p$, put $K_0 = W(k)[1/p]$, and write $\sigma_0$ for the Frobenius automorphism on $W(k)$ and $K_0$. Let $\overline X$ be a smooth separated scheme of finite type over $k$, and let $Z \subset \overline X$ be an effective Cartier divisor. On an affine open $U \subset \overline X$ where $Z \cap U$ has local equation $\bar f = 0$, choose a smooth affine formal $W(k)$-scheme $\mathfrak P$ with $\mathfrak P_k \simeq U$, and lift $\bar f$ to $f \in \Gamma(\mathfrak P, \calO_{\mathfrak P})$. For $0 < \xi_0 < 1$, consider the analytic open subspace
\[
C_{\xi_0}(f) = \{x \in \mathfrak P_\eta : \xi_0 < |f(x)| < 1\}^{\circ}.
\]
A $(\varphi, \nabla)$-module on $C_{\xi_0}(f)$ consists of a finite locally free $\calO_{C_{\xi_0}(f)}$-module $M$ with an integrable connection $\nabla$ and a Frobenius structure (with respect to a Frobenius lift on $\mathfrak P$) defined over $C_{\xi_0'}(f)$ for some $\xi_0' \in [\xi_0, 1)$ satisfying $(\xi_0')^p > \max\{\xi_0, |p|\}$. The filtered colimit of these categories under restriction as $\xi_0 \to 1^-$ is the category of \emph{boundary modules} on $(U, Z \cap U)$. Up to canonical equivalence, this category is independent of these local choices and satisfies Zariski descent, so it glues to define the category of boundary modules on $(\overline X, Z)$ (Definition~\ref{def: boundary module} and Proposition~\ref{prop: pullback of boundary modules}).

Our first main result shows that every boundary module admits a logarithmic extension to the reduced normal crossings boundary after an alteration.\footnote{Following \cite{KedIV}, we refer to this as the semistable reduction theorem for boundary modules.}

\begin{thm}[Theorem~\ref{thm: semistable reduction}]\label{thm: boundary extension introduction}
Let $M$ be a boundary module on $(\overline X, Z)$ as above. There exists a generically separable alteration $g : T \to \overline X$ with the following properties:
\begin{enumerate}
\item The scheme $T$ is smooth over $k$, and $D = (g^{-1} Z)_{\red}$ is a simple normal crossings divisor on $T$.
\item Let $i : D \hookrightarrow T$ be the closed immersion, give $D$ the pullback log structure $i^* M_{T, D}$ of the divisorial log structure $M_{T, D}$ on $T$, and write $D^{\log} = (D, i^* M_{T, D})$. There exists a locally free convergent log $F$-isocrystal
\[
\calE \in F\text{-}\Isoc_{\conv}(D^{\log} / W(k))
\]
with nilpotent residues that is a logarithmic extension of $g^* M$ in the sense of Definition~\ref{def: logarithmic boundary extension}. 
\end{enumerate}
\end{thm}

\subsection{The local relative \texorpdfstring{$p$}{p}-adic monodromy theorem}

Consider the unit torus $X = \mathbb T_{K_0}^d$ over $K_0 = W(k)[1/p]$ with $k$ algebraically closed. 

\begin{thm}\label{thm: torus association}
Let $k$ be an algebraically closed field of characteristic $p$, put $K_0 = W(k)[1/p]$, and let $\mathbb T$ be a de Rham $\Zp$-local system on $X = \mathbb T_{K_0}^d$. There exist a finite extension $L / K_0$ and finitely many quasi-compact strictly semistable formal $\calO_L$-schemes $\mathfrak Z_j$ with the following properties:
\begin{enumerate}
\item Their adic generic fibers form a quasi-compact \'etale surjection
\[
\coprod_j (\mathfrak Z_j)_\eta \longrightarrow X.
\]
\item On each reduced log special fiber $Z_{j, s}^{\log}$ (with the pullback of the canonical log structure), there exists a locally free convergent log $F$-isocrystal $\calF_j$. Let $\calF_j^{\cris}$ be the corresponding crystalline $F$-isocrystal on $Z_{j, s}^{\log}$ under Remark~\ref{rem: convergent and crystalline Frobenius isocrystals} and \cite[Rems.~3.40(1) and~B.20]{du-liu-moon-shimizu-purity-F-crystal}. Then $\mathbb T|_{(\mathfrak Z_j)_\eta}$ is associated with $\calF_j^{\cris}$ in the sense of \cite[Defn.~3.39]{du-liu-moon-shimizu-purity-F-crystal}.
\end{enumerate}
\end{thm}

\begin{rem}
Liu and Zhu \cite[Rem.~1.4]{liu-zhu-rigidity} ask whether any de Rham $\Zp$-local system becomes pointwise semistable after a \emph{finite \'etale} covering. For a de Rham $\Qp$-local system on a connected smooth rigid analytic space, we also conjectured that there exists a \emph{de Jong} covering on which the local system becomes pointwise semistable (cf.\ \cite[Conj.~1.9]{DuNewtonMonodromy}). Here we can only construct a \emph{quasi-compact \'etale} covering. If ramification is allowed, there exists a \emph{finite} covering $f : Y \to \mathbb T_{K_0}^d$ such that $f^* \mathbb L$ is pointwise semistable. This follows from Theorem~\ref{thm: local potential semistability} by the argument in the proof of \cite[Thm.~9.2]{arXiv:2609.11106}, followed by the fiber product construction of \cite[\S10]{arXiv:2609.11106}.
\end{rem}

To specify $\calF_j$, we apply Theorem~\ref{thm: boundary extension introduction} to the boundary module $\mathscr N(\mathbb L)$ of $\mathbb L$ along $V(u) \subset \Aff_k^1 \times \GG_{m, k}^d$ constructed in \S\ref{sec: de Rham differential module}, and write $(D_T^{\log}, \calE_T)$ for the resulting logarithmic boundary and convergent log $F$-isocrystal on it. Construction~\ref{const: semistable models and log isocrystals} gives the strictly semistable models $\mathfrak Z_j$, which are small affine semistable, together with morphisms of log schemes $h_j : Z_{j, s}^{\log} \to (D_T^{\log})^{(\bar\tau)}$ to a Frobenius twist of $D_T^{\log}$, and we set $\calF_j = h_j^* \calE_T^{(\tau)}$. In \S\ref{sec: crystalline comparison}, we prove that $\calF_j$ is associated with $\mathbb T|_{(\mathfrak Z_j)_\eta}$ on each $\mathfrak Z_j$.

Theorem~\ref{thm: torus association} and Theorem~\ref{thm: reduction to the torus} imply the local relative $p$-adic monodromy theorem.

\begin{thm}\label{thm: local potential semistability}
Let $K$ be a complete discretely valued field of mixed characteristic $(0, p)$ with perfect residue field. Let $X$ be a smooth rigid analytic space over $K$, and let $\mathbb L$ be a de Rham $\Qp$-local system on $X$. For every point $x \in X$, there exist an open neighborhood $U \subset X$ of $x$ and a finite \'etale surjection $Y \to U$ such that for every classical point $y \in Y$, the fiber $\mathbb L_y$ is semistable as a representation of $G_{K(y)}$.
\end{thm}

\begin{rem}
Even when $X = \Spa(K_0, \calO_{K_0})$ is a point, our proof of Theorem~\ref{thm: torus association} (with $d = 0$) gives, at least conceptually, a different perspective on Berger's theorem \cite{BergerODE}. In \cite{BergerODE}, after applying the $p$-adic local monodromy theorem, one takes certain horizontal sections to construct $D_{\mathrm{st}}$. Instead, we interpret semistable reduction as extending $\mathscr N(\mathbb L)$, after an alteration of $\Aff_k^1$, to the boundary $D^{\log}$ lying over $\bar u = 0$, and then recover $D_{\mathrm{st}}$ from the resulting log $F$-isocrystal via $(\varphi, N)$-modules.
\end{rem}

\begin{rem}
When $x \in X$ is a classical point, Theorem~\ref{thm: local potential semistability} is a consequence of \cite[Thm.~9.2]{Shimizu-monodromy}. For a smooth \emph{rigid analytic curve} $X$, Theorem~\ref{thm: local potential semistability} was proved recently by Diao, Moon, and Yao \cite[Thm.~5.1]{arXiv:2609.11106}, who treat adic points of types~I--V on $X$ separately. We do not divide into cases according to the types of points on $X$: instead, after reducing to the unit torus, our induction steps in \S\ref{sec: minimal valuations} work with valuations on the function field of $\Aff_k^1 \times \GG_{m, k}^d$ over $k$, following \cite{KedIV}.
\end{rem}

\subsection{Outline of the proof}\label{subsec: intro outline}
Using \cite[Prop.~6.10]{Achinger}, we reduce Theorem~\ref{thm: local potential semistability} to the case where $k$ is algebraically closed, $K = K_0 = W(k)[1/p]$, $X = \mathbb T_{K_0}^d = \Spa(R[1/p], R)$ with $R = W(k)\langle T_1^{\pm 1}, \ldots, T_d^{\pm 1}\rangle$, and $\mathbb L$ admits a $\Zp$-lattice $\mathbb T$ (see \S\ref{sec: reduction steps}).

\medskip\noindent
\textbf{1. The differential module on the torus.}
Write $V$ for the representation of $\calG_R = \Aut(\overline R / R)$ attached to $\mathbb L$. Over the cyclotomic--Kummer tower of $X$ with Galois group $\Gamma_R = \calG_R / H_R$, choose a compatible system $\epsilon = (1, \zeta_p, \zeta_{p^2}, \ldots)$ of primitive $p$-power roots of unity and compatible $p$-power roots $T_i^\flat$ of $T_i$, and put
\[
u = [\epsilon] - 1, \qquad H_i = [T_i^\flat], \qquad t = \log(1 + u).
\]
For closed intervals $I \subset (0, 1)$ with endpoints in $p^{\QQ}$ sufficiently close to $1$, Lemma~\ref{lem: Kedlaya annular completion} identifies certain completions of $\mathbf B_R^{(0, r]}$ with the rings of analytic functions on $Y_I = \mathbb T_{K_0}^d \times \{|u| \in I\}$ in the coordinates $(H_1, \ldots, H_d, u)$, and embeds Andreatta--Brinon's overconvergent period ring $\mathbf B_R^\dagger$ into the relative Robba ring
\[
\calR = \varinjlim_{\rho \to 1^-} \Gamma(Y_\rho, \calO), \qquad Y_\rho = \mathbb T_{K_0}^d \times \{\rho \le |u| < 1\}^{\circ}.
\]
Base change of the overconvergent $(\varphi, \Gamma_R)$-module of \cite[Thm.~4.35]{AB08} along $\mathbf B_R^\dagger \hookrightarrow \calR$ gives a finite projective $\calR$-module $D_{\calR}(V)$ with commuting actions of $\varphi$ and $\Gamma_R$, and the $\Gamma_R$-action induces commuting differential operators $\partial_0, \partial_1, \ldots, \partial_d$ on $D_{\calR}(V)[1/t]$.

When $\mathbb L$ is de Rham, Proposition~\ref{prop: removal of singularities} gives a general formalism of removing singularities along $t = 0$. For an integer $h \ge 0$ sufficiently large relative to the Hodge--Tate weights of $\mathbb L$, Theorem~\ref{thm: de Rham differential module} shows that
\[
\mathscr N(\mathbb L) = \sum_{j=0}^{2h} \calR \, \partial_0^j\bigl(t^h D_{\calR}(V)\bigr)
\]
is the unique finite projective $\calR$-submodule of $D_{\calR}(V)[1/t]$ satisfying $\mathscr N(\mathbb L)[1/t] = D_{\calR}(V)[1/t]$ and $\partial_0(\mathscr N(\mathbb L)) \subset \mathscr N(\mathbb L)$. Since $[\partial_0, \partial_i] = 0$, uniqueness implies $\partial_i(\mathscr N(\mathbb L)) \subset \mathscr N(\mathbb L)$ for $1 \le i \le d$. Uniqueness also gives $\varphi^* \mathscr N(\mathbb L) \xrightarrow{\sim} \mathscr N(\mathbb L)$ and a compatible $\Gamma_R$-action (Proposition~\ref{prop: Frobenius and tower action}). In particular, $\mathscr N(\mathbb L)$ defines a boundary module along $V(u) \subset \Aff_k^1 \times \GG_{m, k}^d$. We also define the notion of associatedness of a local system and a differential module using the relative extended Robba sheaves $\widetilde{\mathbb B}_X^J[1/t]$ on $X_{\proet}$, cf.\ Remark~\ref{rem: perfect period comparison} and Definition~\ref{def: association over the extended Robba sheaf}.

\begin{rem}
When $X = \Spa(K_0, \calO_{K_0})$ is a point ($d = 0$), $\mathscr N(\mathbb L)$ recovers Berger's differential module $\mathbf N_{\dR}(V) \subset D_{\mathrm{rig}}^\dagger(V)[1/t]$ \cite[Thm.~5.20]{BergerODE} attached to the overconvergent $(\varphi, \Gamma)$-module of \cite{CherbonnierColmez}. 

Recently, Diao, Moon, and Yao construct a relative $N_{\dR}$ with differential operators for a strongly decompleting datum, including the imperfect period rings of Andreatta and Brinon \cite[Thm.~2, \S10.5, and \S11.5]{DiaoMoonYao}. 
\end{rem}

\medskip\noindent
\textbf{2. Logarithmic extension after alteration.}
In proving Theorem~\ref{thm: boundary extension introduction}, we may assume $\overline X$ is integral and work locally at valuations $v$ centered on $Z$ \cite{KedII}. Theorem~\ref{thm: reduction at minimal valuations} treats minimal valuations ($\rank(v) = 1$, $\kappa_v = k$) by induction on the transcendence defect $\trdft(v) = \dim \overline X - \ratrank(v)$, following \cite[\S5]{KedIV}. For $\trdft(v) = 0$ we use \cite[Thm.~5.1.8]{KedIII}. For $\trdft(v) > 0$ we pass to a relative curve and apply induction at a Gauss valuation of defect $\trdft(v) - 1$. In both cases we need a criterion for logarithmic extension as in Theorem~\ref{thm: logarithmic model on a cone}. 

For a general rank-one valuation $v$, we pass to a geometric generic fiber on which a prolongation of $v$ is minimal, apply Theorem~\ref{thm: reduction at minimal valuations} there, and spread out the resulting alteration (Proposition~\ref{prop: reduction at height one valuations}). Here we use Shiho's generization result for relative unipotence on a polyannulus \cite[Prop.~2.4(2)]{ShihoLog}.

For higher-rank valuations we induct on $\dim\overline X$ (Theorem~\ref{thm: local semistable reduction}). Let $v'$ be the rank-one coarsening of $v$, and let $Y$ be the reduced closure of its center. For the induction step, we construct a boundary module on a smooth affine open $\overline S$ in a generically separable alteration of $Y$. If $Y\not\subset Z$, we take the pullback of $M$ to $\overline S$. If $Y\subset Z$, we use the logarithmic extension at $v'$ given by the rank-one case. Since $\dim\overline S=\dim Y<\dim\overline X$, we may apply the induction hypothesis on $\overline S$. We then use Frobenius to extend the comparison with the pullback of $M$ (Lemma~\ref{lem: Frobenius propagation of a comparison}).

For each valuation centered on $Z$, we have now found a local alteration on which the pullback of $M$ admits a logarithmic extension. The valuations centered on a given affine local model $U\to\overline X$ form an open set in the patch topology. By compactness \cite[Thm.~2.3.3]{KedII}, the open sets corresponding to finitely many models $U_i\to\overline X$ cover all valuations above $Z$. Choose a generically separable alteration $g:T\to\overline X$ dominating their projective compactifications $\overline U_i$, and write $p_i:T\to\overline U_i$ for the induced maps. For each $y\in D=(g^{-1}Z)_{\red}$, choose a valuation of $k(T)$ centered at $y$. Its center on $\overline U_i$ is $p_i(y)$, which lies in $U_i$ for some $i$ by the construction. Thus $D\cap p_i^{-1}(U_i)$ cover $D$. On this cover, the pullbacks of the local logarithmic extensions glue by Lemma~\ref{lem: logarithmic full faithfulness} to give the $F$-isocrystal in Theorem~\ref{thm: boundary extension introduction}.

\begin{rem}
For minimal valuations of positive transcendence defect, one of the main differences between our proof and Kedlaya's lies in the descent of unipotence on the relative curve (Theorem~\ref{thm: reduction at minimal valuations}). Put $K_{\mathrm c} = K_0(\zeta_p)$. In Step~3 we construct a finite \'etale $H$-torsor $\widetilde U_1 \to U_1$ on which the pullback of $M_{K_{\mathrm c}}$ is unipotent. Our aim is to show that $M_{K_{\mathrm c}}$ is already unipotent on $U_1$.

In the proof of \cite[Prop.~5.6.4]{KedIV}, Kedlaya argues by descending induction on the number of trivial Jordan--H\"older constituents. We use the following maximality argument. Let $\calW$ be the direct sum of symmetric powers of exterior powers of $M_{K_{\mathrm c}}$ specified in Step~2. For each relative curve considered there and all sufficiently large $j$, let $h_{\rho_j}$ be the dimension of the space of $\partial_x$-horizontal sections of the pullback of $\calW$ to the closed unit disc over $F_{\rho_j}$, where $\rho_j = \exp(-p^{-j})$. By the Frobenius structure and the injectivity of evaluation at $x = 0$ on horizontal sections,
\[
h_{\rho_j} \le h_{\rho_{j+1}} \le \rank \calW.
\]
Hence $h_{\rho_j}$ stabilizes as $j$ increases. We choose the relative curve, the prolongation of $v$, and the relative coordinate $x$ to maximize $\lim_{j \to \infty} h_{\rho_j}$.

Suppose that $M_{K_{\mathrm c}}$ is not unipotent on $U_1$. Lemma~\ref{lem: finite tame detection} gives a horizontal line subbundle of $\calW|_{U_1}$ corresponding to a nontrivial character of $H$ of order $p$ or of order prime to $p$. We rule out the prime-to-$p$ case by comparing Laurent coefficients on an annulus over $F_{\rho_j}$ ($j \gg 0$).\footnote{This avoids the tame alteration in the proof of \cite[Lem.~5.6.2]{KedIV}, as suggested in \cite[Rem.~4.6.7]{KedCurves2015}.}

If the character has order $p$, we extend the pullback of this line from the annulus to the open unit disc. After a change of base and of the relative coordinate, we construct a single relative Artin--Schreier cover that trivializes the pullback of the extended line on the new closed unit disc. In Step~5 we show that a horizontal generator of this pullback gives an additional linearly independent horizontal section. Thus the corresponding dimensions on the new curve satisfy
\[
h'_{\rho_j} \ge h_{\rho_j} + 1
\]
for all sufficiently large $j$, contradicting maximality.
\end{rem}

\medskip\noindent
\textbf{3. The \'etale covering and the crystalline comparison.}
Theorem~\ref{thm: boundary extension introduction} applied to $\mathscr N(\mathbb L)$ gives a generically separable alteration $g : T \to \Aff_k^1 \times \GG_{m, k}^d$ with $T$ smooth over $k$ and a convergent log $F$-isocrystal $\calE_T$ on $D_T^{\log}$, where $D_T = (g^{-1} V(u))_{\red}$. Cover $D_T$ by finitely many affine opens $U_\alpha \subset T$ admitting formal lifts $\mathfrak U_\alpha \to \mathfrak P = \Spf W(k)\langle u, H_1^{\pm 1}, \ldots, H_d^{\pm 1}\rangle$ of $g|_{U_\alpha}$. On $\tub{D_T \cap U_\alpha}_{\mathfrak U_\alpha}$, let $L_\alpha$ denote the log-$\nabla$-module corresponding to $\calE_T$. At level $n$ of the cyclotomic--Kummer tower $X_n \to X$, put $\tau = \sigma_0^{-n}$ on $W(k)$ (with reduction $\bar\tau$ on $k$), map $X_n$ to $(\mathfrak P^{(\tau)})_\eta$ via $u \mapsto \zeta_{p^n} - 1$ and $H_i \mapsto T_{i, n}$, and define $D_{\alpha, n} = (\mathfrak U_\alpha^{(\tau)})_\eta \times_{(\mathfrak P^{(\tau)})_\eta} W_n$ over a rational subdomain $W_n \subset X_n$ on which each projection $D_{\alpha, n} \to W_n$ is \'etale for $n \gg 0$ (Construction~\ref{constr: covering of the torus}). 

We show for $n\gg 0$, the above construction gives a quasi-compact \'etale \emph{surjection}
\[
\coprod_\alpha D_{\alpha, n} \longrightarrow X,
\]
and each projection $D_{\alpha, n} \to (\mathfrak U_\alpha^{(\tau)})_\eta$ factors through the region where $L_\alpha^{(\tau)}$ is isomorphic to the pullback of $\mathscr N(\mathbb L)^{(\tau)}$ (Proposition~\ref{prop: etale covering}). Moreover, in Proposition~\ref{prop: Gamma-m action} we show that after further increase $n$, we may assume that on the relative annulus defined by $|\zeta_{p^n} - 1|^{p^2} \le |u| \le |\zeta_{p^n} - 1|$, the action of $\Gal(X_\infty / X_n)$ on $\mathscr N(\mathbb L)$ agrees with the locally analytic action defined using the connection of $\mathscr N(\mathbb L)$. In the terminology of Definition~\ref{def: association over the extended Robba sheaf}, $\mathscr N(\mathbb L)$ is associated with $\mathbb L|_{X_n}$ over $\widetilde{\mathbb B}^{J_n}[1/t]$ on $X_n$ for $J_n = p^{-n}[1, p^2]$ (Remark~\ref{rem: further increase n}). 

Put $K_n = K_0(\zeta_{p^n})$. Applying Zavyalov's altered local uniformization theorem \cite[Thm.~7.1]{ZavyalovUniformization} to $\coprod_\alpha \Spf \calO(D_{\alpha, n})^\circ$ gives a finite extension $L / K_n$ and small semistable formal $\calO_L$-schemes $\mathfrak Z_j$ whose generic fibers give the above quasi-compact \'etale covering. For each $j$, the formal morphism $\mathfrak Z_j \to \mathfrak U_{\alpha_j}^{(\tau)}$ restricts on $Z_{j, s}^{\log}$ to a log morphism into $(D_T \cap U_{\alpha_j})^{(\bar\tau)}$ with its induced log structure, and composing with the open immersion into $(D_T^{\log})^{(\bar\tau)}$ defines $h_j$. We will show this data are the ones needed in Theorem~\ref{thm: torus association}. More explicitly, Theorem~\ref{thm: crystalline comparison} establishes a Frobenius-equivariant isomorphism $\calF_j(\BBcris) \xrightarrow{\sim} \mathbb T|_{(\mathfrak Z_j)_\eta} \otimes_{\Zp} \BBcris$ on $(\mathfrak Z_j)_{\eta, \proet}$ for each $j$. The proof uses the associatedness mentioned above, and a full faithfulness result on the relative adic Fargues--Fontaine curve (\cite[Prop.~6.1 and Cor.~6.3]{zbMATH08102771} and \cite[Prop.~2.1.3]{Pappas-Rapoport-padicsht}).

\medskip\noindent
\textbf{Organization of the paper.}
In \S\ref{sec: reduction steps}, we reduce Theorem~\ref{thm: local potential semistability} to the unit torus over $K_0 = W(k)[1/p]$ with $k$ algebraically closed. In \S\ref{sec: de Rham differential module}, we construct the differential module $\mathscr N(\mathbb L)$ together with its Frobenius structure and $\calG_R$-action from the overconvergent $(\varphi, \Gamma_R)$-module of a de Rham local system, and formulate association over relative extended Robba sheaves. In \S\ref{sec: connections and logarithmic extensions}, we review basic facts on convergent and log-convergent $F$-isocrystals, the corresponding stratified modules on the tubes of charted standard small frames, and Dwork's trick. In \S\ref{sec: semistable reduction}, we establish the semistable reduction theorem for boundary modules (Theorem~\ref{thm: semistable reduction}), with Appendix~\ref{app: valuation proof diagrams} summarizing the valuation-theoretic inductions in two diagrams. In \S\ref{sec: alteration gives a covering}, we construct a quasi-compact \'etale covering of the torus from the formal charts of the alteration, refine it by generic fibers of strictly semistable formal models $\mathfrak Z_j$, and construct the convergent log $F$-isocrystals $\calF_j$ on their reduced log special fibers. In \S\ref{sec: crystalline comparison}, we prove the crystalline comparison on each $\mathfrak Z_j$ (Theorem~\ref{thm: crystalline comparison}), and deduce Theorems~\ref{thm: torus association} and~\ref{thm: local potential semistability}.

\subsection{Notation and conventions}

Throughout this paper, unless stated otherwise, $K$ denotes a complete discretely valued field of mixed characteristic $(0, p)$ with valuation ring $\calO_K$, uniformizer $\varpi$, and perfect residue field $k$. Put $K_0 = W(k)[1/p] \subset K$ and $\breve K = \widehat{K^{\ur}}$, so $K / K_0$ is finite and totally ramified. We normalize the absolute value on $K$ by $|p| = p^{-1}$. By a \emph{rigid analytic space} over $K$, we mean an adic space locally topologically of finite type over $\Spa(K, \calO_K)$. For a complete extension $L / K$ and a rigid analytic space $Y$ over $K$, write $Y_L = Y \times_{\Spa(K, \calO_K)} \Spa(L, \calO_L)$. For each integer $n \ge 0$, write
\begin{align*}
\mathbb B_K^n &= \Spa\bigl(K\langle z_1, \ldots, z_n\rangle, \calO_K\langle z_1, \ldots, z_n\rangle\bigr),\\
\mathbb T_K^n &= \Spa\bigl(K\langle h_1^{\pm 1}, \ldots, h_n^{\pm 1}\rangle, \calO_K\langle h_1^{\pm 1}, \ldots, h_n^{\pm 1}\rangle\bigr)
\end{align*}
for the closed unit polydisc and unit torus of dimension $n$. For $q \ge 1$ and $0 \le a < b$, set
\[
\begin{aligned}
\Aff_K^q[a, b] &= \{z \in (\Aff_K^q)^{\an} : a \le |z_i| \le b \text{ for every } i\},\\
\Aff_K^q[a, b) &= \{z \in (\Aff_K^q)^{\an} : a \le |z_i| < b \text{ for every } i\}^{\circ},
\end{aligned}
\]
where $E^{\circ}$ denotes the topological interior in the ambient adic space, and all nonzero closed endpoints of intervals defining polyannuli are assumed to lie in $|\varpi|^{\QQ}$. We use analogous notation for open or half-open intervals, writing $\Aff_K(I)^q$ when all coordinate intervals equal $I$, and $\Aff_K^q(J) = \prod_{i=1}^q \Aff_K(I_i)$ for a box $J = \prod_{i=1}^q I_i$. In particular, $\D_K^q(b) = \Aff_K^q[0, b)$ is the open polydisc of radius $b$, and $\mathbb B_K^q = \Aff_K^q[0, 1]$. For a multi-index $J = (J_1, \ldots, J_q) \in \NN^q$ (with $0 \in \NN$) and a tuple $V = (V_1, \ldots, V_q)$, put $J! = \prod_{i=1}^q J_i!$ and $V^J = \prod_{i=1}^q V_i^{J_i}$.

For a smooth rigid analytic space $X$ over $K$, let $\Omega^1_{X/K}$ be the locally free sheaf of continuous differentials. A \emph{connection} on a vector bundle $E$ over $X$ is a $K$-linear sheaf morphism $\nabla : E \to E \otimes_{\calO_X} \Omega^1_{X/K}$, continuous on sections over affinoid opens, satisfying $\nabla(ae) = a \nabla(e) + e \otimes da$ for local sections $a$ of $\calO_X$ and $e$ of $E$. Extend $\nabla$ to $E \otimes_{\calO_X} \Omega^\bullet_{X/K}$ by $\nabla(e \otimes \omega) = \nabla(e) \wedge \omega + e \otimes d\omega$. We say that $\nabla$ is \emph{integrable} if $\nabla^2 = 0$. A vector bundle with an integrable connection is called a \emph{differential module} (or \emph{$\nabla$-module}), and morphisms of differential modules are horizontal $\calO_X$-linear maps.

For a $p$-adic formal scheme $\mathfrak X$ locally topologically of finite type over $\calO_K$, write $\mathfrak X_k$ and $\mathfrak X_\eta$ for its special fiber and adic generic fiber. When $\mathfrak X = \Spf B_0$, we have
\[
\mathfrak X_k = \Spec(B_0 / \varpi B_0), \qquad \mathfrak X_\eta = \Spa(B_0[1/\varpi], B_0^+),
\]
where $B_0^+$ is the integral closure of the image of $B_0$ in $B_0[1/\varpi]$. Given a morphism $f : \mathfrak X \to \mathfrak Y$ of such formal schemes over $\calO_K$ (or over an automorphism of $\calO_K$), write $f_k : \mathfrak X_k \to \mathfrak Y_k$ and $f_\eta : \mathfrak X_\eta \to \mathfrak Y_\eta$ for the induced maps on special and generic fibers. Let $\operatorname{sp}_{\mathfrak X} : |\mathfrak X_\eta| \to |\mathfrak X_k|$ denote the specialization map. Every point $x$ of the analytic adic space $\mathfrak X_\eta$ admits a unique rank-one maximal generalization $x_{\max}$, and we put $\operatorname{sp}_{\max, \mathfrak X}(x) = \operatorname{sp}_{\mathfrak X}(x_{\max})$ as in \cite[Defn.~A.6]{DuNewtonMonodromy}. For a rank-one analytic point $x \in \Spa(A, A^+)$, let $\calH(x)$ denote the completion of $\Frac(A / \ker |\cdot|_x)$ with respect to $|\cdot|_x$. At a classical point $y$, this coincides with the finite extension $K(y)$ of $K$. For $f \in B_0$ and $a \in |\varpi|^{\QQ}$, one has
\[
\{|f| < a\}^{\circ} = \bigcup_{\substack{b \in |\varpi|^{\QQ} \\ 0 < b < a}} \{|f| \le b\}, \qquad
\{|f| > a\}^{\circ} = \bigcup_{\substack{b \in |\varpi|^{\QQ} \\ b > a}} \{|f| \ge b\}.
\]

For a smooth affine formal $W(k)$-scheme $\mathfrak Q = \Spf A_0$ with $A_0 / p A_0$ integral, put $A = A_0[1/p]$ and $S = \mathfrak Q_\eta = \Spa(A, A_0)$. 

By a \emph{$k$-variety}, we mean a reduced separated scheme of finite type over $k$. For $X$ integral and $v$ a valuation of $k(X)$, write $\mathfrak o_v$ for its valuation ring, $\mathfrak o_v^{\mathrm h}$ for its henselization, and $\rank(v) = \dim \mathfrak o_v$. We call $x \in X$ the center of $v$ if $\mathfrak o_v$ dominates $\calO_{X,x}$. If $v$ is centered on $X$, a \emph{local alteration around $v$} is a dominant, generically finite, quasi-projective morphism $U \to X$ with $U$ integral such that $v$ admits a prolongation to $k(U)$ centered on $U$ \cite[Defn.~2.3.3]{KedIV}.

On the pro-\'etale site, we put $\Zp = \varprojlim_m \underline{\ZZ/p^m\ZZ}$ and $\Qp = \Zp[1/p]$. For a $\Qp$-local system $\mathbb L$ and a classical point $y$, we write $\mathbb L_y$ for the induced continuous representation of $G_{K(y)}$ on a geometric fiber over $y$. For a nonarchimedean Banach algebra $A$, write $A^\circ$ for its subring of power-bounded elements. If $S$ is a perfectoid algebra over a perfectoid field of mixed characteristic $(0, p)$, write $S^\flat$ for its tilt. Under $(S^\flat)^\circ \simeq \varprojlim_{x \mapsto x^p} S^\circ$, an element $b = (b_0, b_1, \ldots)$ satisfies $b^\sharp = b_0$. For $b$ in a perfect ring $B$ of characteristic $p$, write $[b] \in W(B)$ for its Teichm\"uller lift, so Fontaine's map $\theta : W((S^\flat)^\circ) \to S^\circ$ satisfies $\theta([b]) = b^\sharp$.

Finally, a subset $\calC \subset \RR^n$ is called a \emph{cone} if $\lambda \calC = \calC$ for all $\lambda > 0$. For $\rho = (\rho_1, \ldots, \rho_n) \in \RR_{>0}^n$, the multiplicative Gauss norm on $K_0[z_1^{\pm 1}, \ldots, z_n^{\pm 1}]$ given by
\[
\left\|\sum_{\nu \in \ZZ^n} a_\nu z^\nu\right\|_\rho = \max_\nu |a_\nu| \rho^\nu, \qquad \rho^\nu = \prod_{i=1}^n \rho_i^{\nu_i},
\]
extends uniquely to $K_0(z_1, \ldots, z_n)$, and we denote the resulting completion by $K_\rho$.

\medskip\noindent
\textbf{Acknowledgments.}
This paper grew out of the author's attempt to understand \S3.2 (and part of \S3.1) of \cite{KedFamilies} in the torus case, together with Kedlaya's suggestion in \cite[Rem.~2.4.5]{KedIV}. He learned Achinger's trick \cite[Prop.~6.10]{Achinger} from Bhatt's lecture notes \emph{Aspects of $p$-adic Hodge theory}. A rough idea of reductions of potential semistability along a finite \'etale morphism had taken shape when he led a project at ANTSS~2023. The author is grateful to Kedlaya and Bhatt for the inspirations drawn from their work. He also thanks Hansheng Diao, Yong Suk Moon, and Zijian Yao for many discussions since 2023, mainly concerning \cite{KedFamilies} and \cite{KLImperfect}.

Astra~6 and earlier versions of ChatGPT helped the author work through Kedlaya's proofs of semistable reduction \cite{KedI, KedII, KedIII, KedIV} and the corrections in \cite{KedCurves2015, KedShihoCorr2017} discussed in \S\ref{subsec: intro outline}. These discussions helped the author organize the material in \S\ref{sec: semistable reduction} (also part of \S\ref{sec: connections and logarithmic extensions}). ChatGPT suggested many of the ideas for adapting Kedlaya's induction arguments to our case of boundary modules. In particular, the arguments in Lemma~\ref{lem: finite tame detection} and Lemma~\ref{lem: type IV Robba condition} grew out of ChatGPT's suggestions.

The author was partially supported by the National Key R\&D Program of China No.~2023YFA1009703, the National Natural Science Foundation of China No.~12275066, and the Beijing Natural Science Foundation under Grant No.~1254044.

\medskip\noindent
\textbf{Use of artificial intelligence.}
The author used ChatGPT and Codex (OpenAI) to test proof ideas, locate references, examine mathematical arguments for gaps, generate the diagrams in Appendix~\ref{app: valuation proof diagrams}, and polish the final manuscript. The author takes responsibility for the mathematical arguments and the final text.

\section{Reduction steps}\label{sec: reduction steps}

In this section, we reduce the local relative $p$-adic monodromy theorem (Theorem~\ref{thm: local potential semistability}) on a general smooth rigid analytic space over $K$ to the case of the unit torus $\mathbb T_{K_0}^d$ over $K_0 = W(k)[1/p]$ with algebraically closed residue field $k$.

\begin{thm}\label{thm: reduction to the torus}
The following four statements are equivalent:
\begin{enumerate}\renewcommand{\theenumi}{\textup{(\roman{enumi})}}\renewcommand{\labelenumi}{\theenumi}
\item\label{item: finite etale neighborhoods}
For every complete discretely valued field $K$ of mixed characteristic $(0, p)$ with perfect residue field, every smooth rigid analytic space $X$ over $K$, every de Rham $\Qp$-local system $\mathbb L$ on $X$, and every point $x \in X$, there exist an open neighborhood $U \subset X$ of $x$ and a finite \'etale surjection $Y \to U$ such that $\mathbb L|_U$ admits a $\Zp$-lattice and $\mathbb L_y$ is semistable as a representation of $G_{K(y)}$ for every classical point $y \in Y$.
\item\label{item: etale neighborhoods}
For every $K$, $X$, $\mathbb L$, and $x$ as in~\ref{item: finite etale neighborhoods}, there exist an open neighborhood $U \subset X$ of $x$ and an \'etale surjection $Y \to U$ such that $\mathbb L|_U$ admits a $\Zp$-lattice and $\mathbb L_y$ is semistable as a representation of $G_{K(y)}$ for every classical point $y \in Y$.
\item\label{item: unit tori}
For every integer $d \ge 0$, assertion~\ref{item: etale neighborhoods} holds when $K = K_0$ and $X = \mathbb T_{K_0}^d$.
\item\label{item: algebraically closed residue field}
For every integer $d \ge 0$, assertion~\ref{item: unit tori} holds when the residue field $k$ of $K = K_0 = W(k)[1/p]$ is algebraically closed.
\end{enumerate}
\end{thm}

To pass from a general smooth rigid analytic space to the unit torus, we use Achinger's finite projection lemma.

\begin{lem}[{\cite[Prop.~6.10]{Achinger}}]\label{lem: finite projection to a torus}
Fix an integer $d \ge 0$, and let $X$ be an affinoid rigid analytic space over $K$ admitting an \'etale morphism to the closed unit polydisc $\mathbb B_K^d$. Then $X$ admits a finite \'etale morphism to $\mathbb B_K^d$. Consequently, every point $x \in X$ admits a rational open neighborhood $U \subset X$ with a finite \'etale surjection $U \to \mathbb T_K^d$.
\end{lem}
\begin{proof}
By \cite[Prop.~6.10]{Achinger}, there exists a finite \'etale morphism $f : X \to \mathbb B_K^d$. Fix $x \in X$. The degree of $f$ is positive at $f(x)$ and constant on the connected target, so $f$ is surjective. Put $s = f(x)$, and write $z_1, \ldots, z_d$ for the coordinates on $\mathbb B_K^d$. For each $1 \le i \le d$, at least one of $z_i(s)$ or $z_i(s) - 1$ has absolute value $1$, so we can choose $a_i \in \{0, 1\}$ with $|z_i(s) - a_i| = 1$. Then the rational subdomain
\[
V = \bigl\{t \in \mathbb B_K^d : |z_i(t) - a_i| = 1 \text{ for } 1 \le i \le d\bigr\}
\]
contains $s$ and is isomorphic to $\mathbb T_K^d$. In the affinoid space $X$, the preimage $U = f^{-1}(V)$ is the rational open subset $\{|f^* z_i - a_i| = 1 \ (1 \le i \le d)\}$ containing $x$. Base change of $f$ along $V \hookrightarrow \mathbb B_K^d$ gives a finite \'etale surjection $f|_U : U \to V \simeq \mathbb T_K^d$.
\end{proof}

\begin{proof}[Proof of Theorem~\ref{thm: reduction to the torus}]
The implications \ref{item: finite etale neighborhoods}${}\Rightarrow{}$\ref{item: etale neighborhoods}${}\Rightarrow{}$\ref{item: unit tori}${}\Rightarrow{}$\ref{item: algebraically closed residue field} are immediate. We prove the converse implications.

\smallskip\noindent
\ref{item: etale neighborhoods}${}\Rightarrow{}$\ref{item: finite etale neighborhoods}.
Fix $K$, $X$, $\mathbb L$, and $x \in X$. Let $h : V \to X$ be an \'etale morphism whose image contains $x$ such that $h^*\mathbb L$ is pointwise semistable at all classical points of $V$. Since $h$ is open, $h(V)$ is an open neighborhood of $x$. By \cite[Prop.~3.7.2]{ALYArcs} applied to the \'etale surjection $V \to h(V)$ around $x$, there exist an open neighborhood $U \subset h(V)$ of $x$, a finite \'etale surjection $p : W \to U$, and a finite open cover $W = \bigcup_j W_j$ such that each composite $W_j \hookrightarrow W \xrightarrow{p} U \hookrightarrow X$ factors through $h : V \to X$. After shrinking $U$ around $x$ (and pulling $W$ and $\{W_j\}$ back to $U$), we may also assume by \cite[Cor.~8.4.7]{KLFoundations} that $\mathbb L|_U$ admits a $\Zp$-lattice.

Let $w \in W$ be a classical point. Choose $j$ with $w \in W_j$, and let $v \in V$ be the image of $w$ under the chosen factorization $W_j \to V$. Then $v$ is classical, $K(w) / K(v)$ is a finite extension, and
\[
\bigl(p^*(\mathbb L|_U)\bigr)_w \simeq (h^*\mathbb L)_v|_{G_{K(w)}}.
\]
Hence $(p^*(\mathbb L|_U))_w$ is semistable as a representation of $G_{K(w)}$.

\smallskip\noindent
\ref{item: unit tori}${}\Rightarrow{}$\ref{item: etale neighborhoods}.
Fix $K$, $X$, $\mathbb L$, and $x \in X$. Since $X$ is smooth over $K$, there is an affinoid rational neighborhood $U \subset X$ of $x$ admitting an \'etale morphism $U \to \mathbb B_K^d$ such that $\mathbb L|_U$ contains a $\Zp$-lattice $\mathbb T$ as before. By Lemma~\ref{lem: finite projection to a torus}, after shrinking $U$ further, we obtain a finite \'etale surjection $U \to \mathbb T_K^d$. Since $K / K_0$ is finite \'etale, composing with the projection $\mathbb T_K^d \to \mathbb T_{K_0}^d$ gives a finite \'etale surjection $f : U \to T \coloneqq \mathbb T_{K_0}^d$.

By \cite[Thm.~8.8(ii)]{ScholzeDRehm} (with $i = 0$), the direct image $f_*\mathbb L = (f_*\mathbb T)[1/p]$ is de Rham on $T = \mathbb T_{K_0}^d$ with $\Zp$-lattice $f_*\mathbb T$. By~\ref{item: unit tori} applied to $f_*\mathbb L$ at $s = f(x) \in T$, there is an \'etale morphism $h : V \to T$ whose image contains $s$ such that $h^* f_*\mathbb L$ is semistable at every classical point of $V$. In the Cartesian diagram
\[
\begin{tikzcd}
W \arrow[r, "b"] \arrow[d, "a"'] & V \arrow[d, "h"] \\
U \arrow[r, "f"'] & T,
\end{tikzcd}
\]
the morphism $a : W \to U$ is \'etale and its image contains $x$. Since $f$ is finite \'etale, the adjunction map $f^* f_*(\mathbb L|_U) \to \mathbb L|_U$ is surjective on geometric fibers, and base change along the diagram induces a surjection $b^* h^* f_*(\mathbb L|_U) \twoheadrightarrow a^*(\mathbb L|_U)$. At any classical point $w \in W$, its image $v = b(w) \in V$ is classical with $K(w) / K(v)$ finite, and on geometric fibers we obtain a $G_{K(w)}$-equivariant surjection
\[
(h^* f_*\mathbb L)_v|_{G_{K(w)}} \twoheadrightarrow \bigl(a^*(\mathbb L|_U)\bigr)_w.
\]
Since $(h^* f_*\mathbb L)_v$ is semistable as a representation of $G_{K(v)}$, its restriction to $G_{K(w)}$ is also semistable. Semistability is preserved by subquotients, so $(a^*(\mathbb L|_U))_w$ is semistable. 

\smallskip\noindent
\ref{item: algebraically closed residue field}${}\Rightarrow{}$\ref{item: unit tori}.
Take $K = K_0$, $X = \mathbb T_{K_0}^d$, and fix $x \in X$. Recall that $\breve K = \widehat{K^{\ur}} = W(\bar k)[1/p]$ has algebraically closed residue field $\bar k$, and choose a point $x' \in X_{\breve K}$ lying above $x$. By~\ref{item: algebraically closed residue field} combined with \ref{item: etale neighborhoods}${}\Rightarrow{}$\ref{item: finite etale neighborhoods} over $\breve K$, there exist a rational open neighborhood $U' \subset X_{\breve K}$ of $x'$ and a finite \'etale surjection $W' \to U'$ such that $(\mathbb L|_{W'})_{w'}$ is semistable as a representation of $G_{\breve K(w')}$ for every classical point $w' \in W'$.

By \cite[Lems.~2.6.2, 2.6.5, and Prop.~2.6.8]{KLFoundations}, there exist a finite unramified extension $F / K$, an open subset $U_F \subset X_F$ with base change $U'$ over $\breve K$, and a finite \'etale morphism $W_F \to U_F$ whose base change to $\breve K$ is $W' \to U'$. The composite
\[
q : W_F \longrightarrow U_F \lhook\joinrel\longrightarrow X_F \longrightarrow X
\]
is \'etale over $K$ and its open image $q(W_F)$ contains $x$. For any classical point $y \in W_F$, every point $y' \in W'$ lying above $y$ is classical on $W'$ with $\breve K(y') = \widehat{K(y)^{\ur}}$. Since a representation of $G_{K(y)}$ is semistable if and only if its restriction to $G_{\breve K(y')} \simeq I_{K(y)}$ is semistable, $(q^*\mathbb L)_y$ is semistable as a representation of $G_{K(y)}$ for every classical point $y \in W_F$. Choose an open neighborhood $U \subset q(W_F)$ of $x$ in $X$ on which $\mathbb L|_U$ admits a $\Zp$-lattice \cite[Cor.~8.4.7]{KLFoundations}. Then $q^{-1}(U) \to U$ is an \'etale surjection satisfying~\ref{item: unit tori}.
\end{proof}

\section{Differential module associated with a de Rham local system}
\label{sec: de Rham differential module}

In this section, $k$ is an algebraically closed field of characteristic $p$, and $K_0 = W(k)[1/p]$. Fix an integer $d \ge 0$, and set
\[
R = W(k)\langle T_1^{\pm 1}, \ldots, T_d^{\pm 1}\rangle, \qquad A = R[1/p], \qquad X = \mathbb T_{K_0}^d = \Spa(A, R).
\]
Let $\mathbb L$ be a de Rham $\Qp$-local system on $X$ admitting a $\Zp$-lattice, and fix a lattice $\mathbb T \subset \mathbb L$. This suffices for Theorem~\ref{thm: reduction to the torus}: the direct image $f_*\mathbb T$ in the proof of \ref{item: unit tori}${}\Rightarrow{}$\ref{item: etale neighborhoods} is a lattice on the entire torus and remains a lattice after unramified scalar extension. For $\rho \in p^{\QQ}$ with $p^{-1/(p-1)} < \rho < 1$, put
\[
Y_\rho \coloneqq \mathbb T_{K_0}^d \times \{\rho \le |u| < 1\}^\circ \subseteq \mathbb T_{K_0}^d \times \mathbb B_{K_0}^1,
\]
where $\mathbb B_{K_0}^1$ is the closed unit disc over $K_0$ with coordinate $u$, and $H_1, \ldots, H_d$ are the coordinates on $\mathbb T_{K_0}^d$. Let $\varphi : Y_{\rho^{1/p}} \to Y_\rho$ be the morphism induced by the Frobenius lift on $W(k)\langle u, H_1^{\pm 1}, \ldots, H_d^{\pm 1}\rangle$ sending $1 + u \mapsto (1 + u)^p$ and $H_i \mapsto H_i^p$ for $1 \le i \le d$. Our goal in this section is to construct, for $\rho < 1$ sufficiently close to $1$, a differential module $\mathscr N(\mathbb L)$ attached to $\mathbb L$ on $Y_\rho$ with a horizontal Frobenius isomorphism over $Y_{\rho^{1/p}}$ and an action of $\calG_R$ satisfying Definition~\ref{def: Frobenius differential and tower module}.

We prove the product description suggested after \cite[Defn.~3.2.5]{KedFamilies}: on the chosen cyclotomic--Kummer tower, the completions of $\mathbf B_R^{(0, r]}$ in Lemma~\ref{lem: Kedlaya annular completion} are rings of analytic functions in $u, H_1, \ldots, H_d$.\footnote{Even in the field case, the imperfect period rings in \cite{KLImperfect} and \cite{CherbonnierColmez} can differ: when the base field is ramified, the ring in \cite{CherbonnierColmez} corresponds to a connected component of that in \cite{KLImperfect}.} We then construct $\mathscr N(\mathbb L)$ from a canonical $\varphi$-stable $\calR$-lattice in $D_{\calR}(V)[1/t]$.

\subsection{Period rings}\label{sec: toric period rings}

Fix an algebraic closure $\overline{\Frac A}$ of $\Frac A$, and let $\overline R$ be the union of all finite normal $R$-subalgebras of $\overline{\Frac A}$ that become finite \'etale over $A$ after inverting $p$. Put $\calG_R = \Aut(\overline R / R)$, which is equal to the \'etale fundamental group of $X = \Spa(A, R)$ at the geometric point $\bar x$ determined by $\overline{\Frac A}$, cf.\ \cite[\S1]{AB08}. Its action on the geometric fiber $T = \mathbb T_{\bar x}$ defines a continuous representation $\calG_R \to \GL_{\Zp}(T)$, and we put $V = T[1/p]$.

Inside $\overline R$, choose a compatible system of $p$-power roots of unity $(1, \zeta_p, \zeta_{p^2}, \ldots)$ with $\zeta_p \neq 1$ and $\zeta_{p^{m+1}}^p = \zeta_{p^m}$, together with compatible $p$-power roots $\{T_{i, m}\}_{m \ge 0}$ of $T_{i, 0} = T_i$ satisfying $T_{i, m+1}^p = T_{i, m}$ for $1 \le i \le d$. We set
\[
\begin{aligned}
K_m &= K_0(\mu_{p^m}), \qquad & R_m &= R[\zeta_{p^m}, T_{1, m}, \ldots, T_{d, m}] = \calO_{K_m}\langle T_{1, m}^{\pm 1}, \ldots, T_{d, m}^{\pm 1}\rangle \subset \overline R,\\
K_\infty &= \bigcup_{m \ge 0} K_m, \qquad & R_\infty &= \bigcup_{m \ge 0} R_m.
\end{aligned}
\]
Let $H_R \subset \calG_R$ be the closed normal subgroup fixing $R_\infty$, and put $\Gamma_R = \calG_R / H_R$. For each $g \in \Gamma_R$, the chosen roots determine $\chi(g) \in \Zp^\times$ and $c_i(g) \in \Zp$ via
\[
g(\zeta_{p^m}) = \zeta_{p^m}^{\chi(g)}, \qquad g(T_{i, m}) = \zeta_{p^m}^{c_i(g)} T_{i, m} \qquad (m \ge 1),
\]
where $\chi$ is the cyclotomic character. We thus obtain a semidirect product decomposition
\[
\Gamma_R \simeq \Zp^d \rtimes \Gal(K_\infty / K_0), \qquad \Gal(K_\infty / K_0) \xrightarrow[\sim]{\chi} \Zp^\times,
\]
where $\Gal(K_\infty / K_0)$ fixes every $T_{i, m}$ and acts on $\Zp^d$ by conjugation through multiplication by $\chi$.

Here $R$ is the base ring denoted by $R^0$ in \cite{AB08}. Following \cite[\S4.1]{AB08}, put
\[
\widetilde{\mathbf E}^+ = \varprojlim_{a \mapsto a^p} \overline R / p \overline R.
\]
The reductions modulo $p$ of $(1, \zeta_p, \zeta_{p^2}, \ldots)$ and $(T_i, T_{i, 1}, T_{i, 2}, \ldots)$ define elements $\epsilon$ and $T_i^\flat$ in $\widetilde{\mathbf E}^+$. Put
\[
\bar u = \epsilon - 1, \qquad \widetilde{\mathbf E} = \widetilde{\mathbf E}^+[1/\bar u], \qquad \widetilde{\mathbf A} = W(\widetilde{\mathbf E}), \qquad \widetilde{\mathbf B} = \widetilde{\mathbf A}[1/p],
\]
and define inside $W(\widetilde{\mathbf E}^+)$ the elements
\[
u = [\epsilon] - 1, \qquad H_i = [T_i^\flat] \qquad (1 \le i \le d)\footnote{They are denoted by $\pi$ and $[x_i]$ in \cite{AB08}.}.
\]
Since $\widetilde{\mathbf E}^+$ is perfect, $\bar u^a \in \widetilde{\mathbf E}$ is well-defined for all $a \in \ZZ[1/p]$. On $\widetilde{\mathbf E}$, set
\[
v_{\mathbf E}(x) = \frac{p}{p - 1} \sup\bigl\{a \in \ZZ[1/p] : x \in \bar u^a \widetilde{\mathbf E}^+\bigr\}, \qquad v_{\mathbf E}(0) = +\infty,
\]
so that $v_{\mathbf E}(\bar u) = p / (p - 1)$ as in the proof of \cite[Prop.~4.2(d)]{AB08}. For rational $r > 0$ and $0 < s \le r$, set
\[
\widetilde{\mathbf A}^{(0, r]} = \left\{\sum_{j \ge 0} p^j [x_j] \in \widetilde{\mathbf A} : j + r v_{\mathbf E}(x_j) \to +\infty \text{ as } j \to \infty\right\},
\]
and put $w_s\left(\sum_{j \ge j_0} p^j [x_j]\right) = \inf_{j \ge j_0} \{j + s v_{\mathbf E}(x_j)\}$. Set $\widetilde{\mathbf B}^{(0, r]} = \widetilde{\mathbf A}^{(0, r]}[1/p]$. We give $W(\widetilde{\mathbf E}) = \varprojlim_m W_m(\widetilde{\mathbf E})$ the weak topology, defined as the inverse limit topology for the product $v_{\mathbf E}$-topology on the components of each $W_m(\widetilde{\mathbf E})$.

By \cite[Prop.~4.42]{AB08}, taking the closure in $W(\widetilde{\mathbf E}^+)$ for the weak topology gives the imperfect period rings attached to $R$:
\[
\begin{aligned}
\mathbf A_R^+ &= \overline{W(k)[u, H_1^{\pm 1}, \ldots, H_d^{\pm 1}]} \subset W(\widetilde{\mathbf E}^+),\\
\mathbf A_R &= \varprojlim_{m \ge 1} \bigl((\mathbf A_R^+ / p^m \mathbf A_R^+)[1/u]\bigr), \qquad \mathbf B_R = \mathbf A_R[1/p].
\end{aligned}
\]
For every finite normal $R$-subalgebra $R' \subset \overline R$ with $R'[1/p]$ finite \'etale over $A$, let $\mathbf A_{R'} \subset \widetilde{\mathbf A}$ be the finite \'etale $\mathbf A_R$-algebra of \cite[\S4.3, p.~74]{AB08}. We take the $p$-adic completion of their union inside $\widetilde{\mathbf A}$ and put
\[
\mathbf A = \widehat{\bigcup_{R'} \mathbf A_{R'}} \subset \widetilde{\mathbf A}, \qquad \mathbf B = \mathbf A[1/p].
\]
Then $\mathbf A_R = \mathbf A^{H_R}$ and $\mathbf B_R = \mathbf B^{H_R}$. For rational $r > 0$, define the overconvergent subrings (cf.\ \cite[\S4.7]{AB08})
\[
\begin{aligned}
\mathbf A_R^{(0, r]} &= \mathbf A_R \cap \widetilde{\mathbf A}^{(0, r]}, \qquad \mathbf B^{(0, r]} = \mathbf B \cap \widetilde{\mathbf B}^{(0, r]},\\
\mathbf B_R^{(0, r]} &= (\mathbf B^{(0, r]})^{H_R} = \mathbf B_R \cap \widetilde{\mathbf B}^{(0, r]} = \mathbf A_R^{(0, r]}[1/p],\\
\mathbf B^\dagger &= \bigcup_{r > 0} \mathbf B^{(0, r]}, \qquad \mathbf B_R^\dagger = (\mathbf B^\dagger)^{H_R} = \bigcup_{r > 0} \mathbf B_R^{(0, r]}.
\end{aligned}
\]

\subsection{Comparison with relative annuli}

We next identify certain completions of $\mathbf B_R^{(0, r]}$ with rings of analytic functions on a product of $\mathbb T_{K_0}^d$ with an annulus. We use the norms of \cite[Defn.~5.2.1]{KLImperfect}.

For a closed interval $I = [a, b] \subset (0, 1)$ with $a < b$ and $a, b \in p^{\QQ}$, set
\[
Y_I \coloneqq \mathbb T_{K_0}^d \times \{a \le |u| \le b\} \subseteq \mathbb T_{K_0}^d \times \mathbb B_{K_0}^1, \qquad B^I \coloneqq \Gamma(Y_I, \calO),
\]
in the coordinates $H_1, \ldots, H_d$ on $\mathbb T_{K_0}^d$ and $u$ on $\mathbb B_{K_0}^1$. Explicitly, $B^I$ is the affinoid $K_0$-algebra
\[
B^I = \left\{\sum_{m \in \ZZ, \, \nu \in \ZZ^d} c_{m, \nu} u^m H^\nu : c_{m, \nu} \in K_0, \ |c_{m, \nu}| \max\{a^m, b^m\} \to 0 \text{ as } |m| + |\nu| \to \infty\right\},
\]
and we write $\Spa B^I$ for $Y_I = \Spa(B^I, (B^I)^\circ)$. For $\rho \in p^{\QQ} \cap (0, 1)$, we have
\[
Y_\rho = \bigcup_{b \in p^{\QQ} \cap (\rho, 1)} Y_{[\rho, b]}.
\]
Thus $Y_\rho$ is quasi-Stein \cite[Defn.~2.6.2]{KLImperfect} with $\Gamma(Y_\rho, \calO) = \varprojlim_{b \to 1^-, \, b \in p^{\QQ}} B^{[\rho, b]}$. We define the relative Robba ring by
\[
\calR = \varinjlim_{\rho \to 1^-} \Gamma(Y_\rho, \calO).
\]

For rational $0 < s < r$, define the norm $|\cdot|_{[s, r]}$ on $\widetilde{\mathbf B}^{(0, r]}$ (and by restriction on $\mathbf B_R^{(0, r]}$) by
\[
|x|_{[s, r]} = \max\{p^{-w_s(x)}, p^{-w_r(x)}\} = \sup_{v \in [s, r]} p^{-w_v(x)},
\]
and form the Banach and Fr\'echet completions
\[
\begin{aligned}
\mathbf C_R^{[s, r]} &= \widehat{\mathbf B_R^{(0, r]}}^{\,|\cdot|_{[s, r]}}, &
\widetilde{\mathbf C}^{[s, r]} &= \widehat{\widetilde{\mathbf B}^{(0, r]}}^{\,|\cdot|_{[s, r]}},\\
\mathbf C_R^r &= \widehat{\mathbf B_R^{(0, r]}}^{\,\{p^{-w_v} : 0 < v \le r\}}, &
\widetilde{\mathbf C}^r &= \widehat{\widetilde{\mathbf B}^{(0, r]}}^{\,\{p^{-w_v} : 0 < v \le r\}},\\
\mathbf C_R &= \varinjlim_{r \to 0^+} \mathbf C_R^r, &
\widetilde{\mathbf C} &= \varinjlim_{r \to 0^+} \widetilde{\mathbf C}^r.
\end{aligned}
\]
Since the inclusion $\mathbf B_R^{(0, r]} \hookrightarrow \widetilde{\mathbf B}^{(0, r]}$ preserves each seminorm $p^{-w_v}$, it induces isometric embeddings $\mathbf C_R^{[s, r]} \hookrightarrow \widetilde{\mathbf C}^{[s, r]}$ and $\mathbf C_R^r \hookrightarrow \widetilde{\mathbf C}^r$.

Put $\rho_0 = p^{-p/(p-1)}$ and, for $s > 0$, set $\rho(s) = \rho_0^s$.

\begin{lem}\label{lem: Kedlaya annular completion}
There exists $r_0 > 0$ such that for all rational $0 < s < r < r_0$, sending $u \mapsto [\epsilon] - 1$ and $H_i \mapsto [T_i^\flat]$ induces an isometric isomorphism
\[
B^{[\rho(r), \rho(s)]} \xrightarrow{\sim} \mathbf C_R^{[s, r]},
\]
and hence topological ring isomorphisms
\[
\Gamma(Y_{\rho(r)}, \calO) \xrightarrow{\sim} \mathbf C_R^r, \qquad \calR \xrightarrow{\sim} \mathbf C_R
\]
compatible with restriction of intervals. In particular, the natural maps $\mathbf B_R^{(0, r]} \to \mathbf C_R^r \simeq \Gamma(Y_{\rho(r)}, \calO)$ induce an embedding $\mathbf B_R^\dagger \hookrightarrow \calR$.
\end{lem}
\begin{proof}
Let $r'_R$ be the constant of \cite[Lem.~4.13(b)]{AB08}, and put $r_0 = \min\{r'_R, (p - 1)/p\}$, $L_0 = W(k)[u^{\pm 1}, H_1^{\pm 1}, \ldots, H_d^{\pm 1}]$, and $L = L_0[1/p]$. For $0 < r < r_0$, the subring $L_0$ is $w_r$-dense in $\mathbf A_R^{(0, r]}$ by \cite[Props.~4.2(a) and~4.28(d)]{AB08}, and hence $|\cdot|_{[s, r]}$-dense by \cite[Lem.~4.5]{AB08}. After inverting $p$, we see that $L$ is dense in $\mathbf C_R^{[s, r]}$. By the series description of $B^I$ ($I = [\rho(r), \rho(s)]$), $L$ is also dense in $B^I$ for the Gauss norm $\|F\|_I = \max_{m, \nu} |c_{m, \nu}| \max\{\rho(r)^m, \rho(s)^m\}$.

Next we verify that $|\cdot|_{[s, r]}$ and $\|\cdot\|_I$ agree on $L$. Write $0 \neq F \in L$ as $F = \sum_m F_m(H) u^m$ with $F_m(H) = \sum_\nu c_{m, \nu} H^\nu$, and put $h_m = \min_\nu v_p(c_{m, \nu})$ whenever $F_m \neq 0$. Choose a prime $\mathfrak q \subset \overline R$ above $p R$. The composition $\widetilde{\mathbf E}^+ \to \overline R / p \overline R \to \kappa(\mathfrak q)$, where the first map is projection onto the zeroth component, sends $\bar u^a$ to $0$ for every $a \in \ZZ[1/p]_{>0}$, while $\overline{p^{-h_m} F_m(H)} \in \widetilde{\mathbf E}^+$ maps to a nonzero Laurent polynomial over $k$ in $\bar T_1, \ldots, \bar T_d$ inside $\kappa(\mathfrak q)$. Thus $v_{\mathbf E}(\overline{p^{-h_m} F_m(H)}) = 0$ and $w_v(F_m(H)) = h_m$ for all $v > 0$ \cite[Lem.~4.1(d)]{AB08}. By the proof of \cite[Prop.~4.2(d)]{AB08}, the difference $u - [\bar u] \in p W(\widetilde{\mathbf E}^+)$ satisfies $w_v(u - [\bar u]) \ge 1 > \frac{p}{p-1} v = w_v([\bar u])$ for $0 < v < r_0$, so $w_v(u) = \frac{p}{p-1} v$ and $w_v(F_m(H) u^m) = h_m + \frac{p}{p - 1} v m$. For distinct $m$, these affine functions of $v$ have distinct slopes, so away from finitely many values of $v \in (0, r_0)$ the minimum is attained at a unique index $m$. By continuity on $(0, r_0)$, we obtain $p^{-w_v(F)} = \max_{m, \nu} |c_{m, \nu}| \rho(v)^m$ and $|F|_{[s, r]} = \|F\|_I$. We pass to the inverse limit as $s \to 0^+$ and then the colimit as $r \to 0^+$ to obtain the remaining isomorphisms.
\end{proof}

By Lemma~\ref{lem: Kedlaya annular completion}, $t = \log(1 + u) = \sum_{m \ge 1} (-1)^{m+1} u^m / m$ converges in $B^{[a, b]}$ for every $b < 1$ and defines $t \in \calR$. For $n \ge 1$, put $Q_n(u) = ((1 + u)^{p^n} - 1)/((1 + u)^{p^{n-1}} - 1)$. The Frobenius $\varphi$ on $\widetilde{\mathbf A}$ satisfies $w_{s/p}(\varphi(x)) = w_s(x)$ \cite[Prop.~4.2(b)]{AB08}, acts on $\calR$ via
\[
\varphi(u) = (1 + u)^p - 1, \qquad \varphi(H_i) = H_i^p, \qquad \varphi|_{K_0} = \sigma_0, \qquad \varphi(t) = p t,
\]
and induces a bounded homomorphism $\varphi : B^{[a, b]} \to B^{[a^{1/p}, b^{1/p}]}$ whenever $p^{-1/(p-1)} < a < b < 1$ in $p^{\QQ}$. For rational $0 < s < r < r_0$ and $I = [\rho(r), \rho(s)]$, the $\calG_R$-action on $\widetilde{\mathbf C}^{[s, r]}$ preserves $B^I$ and factors through $\Gamma_R$.

\subsection{Overconvergence and de Rham comparison}

We now recall Andreatta--Brinon's overconvergence and de Rham comparison theorems.

\begin{thm}[{\cite[Thm.~4.35]{AB08}}]\label{thm: Andreatta Brinon overconvergence}
For every continuous finite-dimensional $\Qp$-representation $V$ of $\calG_R$, the module $D^\dagger(V) = (\mathbf B^\dagger \otimes_{\Qp} V)^{H_R}$ is finite projective over $\mathbf B_R^\dagger$ of rank $\dim_{\Qp} V$, with commuting semilinear actions of $\varphi$ and $\Gamma_R$ such that the $\Gamma_R$-action is continuous. Moreover, the linearized Frobenius $\varphi^* D^\dagger(V) \to D^\dagger(V)$ is an isomorphism, and the multiplication map is a $\varphi$- and $\calG_R$-equivariant isomorphism
\[
\mathbf B^\dagger \otimes_{\mathbf B_R^\dagger} D^\dagger(V) \xrightarrow{\sim} \mathbf B^\dagger \otimes_{\Qp} V, \qquad b \otimes v \longmapsto b v.
\]
\end{thm}

Put $D_{\calR}(V) = \calR \otimes_{\mathbf B_R^\dagger} D^\dagger(V)$. By \cite[Thm.~4.35]{AB08}, there exists a rational $0 < r < r_0$ such that $D^{(0, r]}(V) = (\mathbf B^{(0, r]} \otimes_{\Qp} V)^{H_R}$ is finite projective over $\mathbf B_R^{(0, r]}$, satisfies $\mathbf B_R^{(0, r']} \otimes_{\mathbf B_R^{(0, r]}} D^{(0, r]}(V) \xrightarrow{\sim} D^{(0, r']}(V)$ for $0 < r' \le r$, and admits a $\calG_R$-equivariant isomorphism
\[
\alpha_r : \mathbf B^{(0, r]} \otimes_{\mathbf B_R^{(0, r]}} D^{(0, r]}(V) \xrightarrow{\sim} \mathbf B^{(0, r]} \otimes_{\Qp} V.
\]
For rational $0 < s_1 < s_2 \le r$, put $I = [\rho(s_2), \rho(s_1)]$ and set $D_I(V) = B^I \otimes_{\mathbf B_R^{(0, r]}} D^{(0, r]}(V)$ via $\mathbf B_R^{(0, r]} \to \mathbf B_R^{(0, s_2]} \to \mathbf C_R^{[s_1, s_2]} \xleftarrow{\sim} B^I$.

From now on, assume $\mathbb L$ is a de Rham local system on $X$. Let $\BdR^+(R)$ be the relative de Rham period ring \cite[Defn.~5.1.4]{brinon-relative} (see also \cite[Defn.~2.8]{AB10}), which agrees with the sections of $\OBdR^+$ over the affinoid perfectoid pro-\'etale cover of $X$ defined by $\overline R$, cf.\ \cite[Prop.~6.10]{ScholzeDRehm}. Put $t_{\dR} = \log[\epsilon] \in \BdR^+(R)$, $\BdR(R) = \BdR^+(R)[1/t_{\dR}]$, and $D_{\dR}(V) = (\BdR(R) \otimes_{\Qp} V)^{\calG_R}$. The pro-\'etale de Rham comparison for $\mathbb L$ gives $\BdR(R) \otimes_A \Gamma(X, D_{\dR}(\mathbb L)) \simeq \BdR(R) \otimes_{\Qp} V$, so $V$ is de Rham in the sense of \cite[Defn.~2.10]{AB10}. Since $\BdR(R)^{\calG_R} = A$ by \cite[Prop.~2.9(2)]{AB10}, taking $\calG_R$-invariants identifies $D_{\dR}(V)$ with $\Gamma(X, D_{\dR}(\mathbb L))$. Following \cite[\S2.7]{AB10}, set
\[
\ell_{\dR}^+ = R_\infty[1/p][[t_{\dR}, u_1, \ldots, u_d]] \subset \BdR^+(R), \qquad \ell_{\dR} = \ell_{\dR}^+[1/t_{\dR}] \subset \BdR(R),
\]
where $u_i = T_i - [T_i^\flat]$ for $1 \le i \le d$.

For each $n \ge 1$, put $r_n = ((p - 1) p^{n-1})^{-1}$, so $|\zeta_{p^n} - 1| = \rho(p^{-n}) \in (\rho(r_n), 1)$. As in \cite[Lem.~7.2]{AB10}, applying $\varphi^{-n}$ defines an embedding
\[
\iota_n : \mathbf B_R^{(0, r_n]} \longrightarrow \BdR^{\nabla +}(R) \subset \BdR^+(R), \qquad \sum_j p^j [c_j] \longmapsto \sum_j p^j [c_j^{p^{-n}}],
\]
where $\BdR^{\nabla +}(R) = (\BdR^+(R))^{\nabla = 0}$ by \cite[Prop.~5.3.3]{brinon-relative}. By restriction, $\iota_n$ is also defined on $\mathbf B_R^{(0, r]} \subset \mathbf B_R^{(0, r_n]}$ whenever $r_n \le r$. For each $q \ge 1$, the composite of $\iota_n|_{\mathbf A_R^{(0, r_n]}}$ with $\BdR^+(R) \twoheadrightarrow \BdR^+(R) / \Fil^q \BdR^+(R)$ is continuous for the $w_{r_n}$-topology on $\mathbf A_R^{(0, r_n]}$ and the natural Banach topology on $\BdR^+(R) / \Fil^q \BdR^+(R)$.\footnote{For $x = \sum_{j \ge 0} p^j [c_j]$, write $\iota_n(x) = \sum_{j \ge 0} b^j [y_j]$ as in the proof of \cite[Lem.~7.2]{AB10}. Then $b^j \to 0$ and $v_{\mathbf E}(y_j) \ge \frac{p-1}{p} w_{r_n}(x)$. By \cite[Lem.~8.1]{AB10}, the $[y_j]$ tend to zero uniformly in $j$ as $x \to 0$.} For the comparison with annular coordinates, take $n$ and $r$ with $r_n \le r < r_0$, where $r_0$ is as in Lemma~\ref{lem: Kedlaya annular completion}. Let $I = [\rho(s_2), \rho(s_1)]$ contain $|\zeta_{p^n} - 1|$, with $0 < s_1 < s_2 \le r$ rational. Let $\iota'_n : \widehat{B^I}^{\,(Q_n)} \to R_n[1/p][[t_{\dR}, u_1, \ldots, u_d]] \subset \ell_{\dR}^+$ be the homomorphism given by
\begin{equation}\label{eq: iota-n substitutions}
\begin{aligned}
\iota'_n(c) &= \sigma_0^{-n}(c) \qquad (c \in K_0),\\
\iota'_n(1 + u) &= \zeta_{p^n} \exp(t_{\dR} / p^n),\\
\iota'_n(H_i) &= T_{i, n} (1 - u_i / T_i)^{1/p^n} \qquad (1 \le i \le d),
\end{aligned}
\end{equation}
which sends $t = \log(1 + u)$ to $\iota'_n(t) = p^{-n} t_{\dR}$. The map $\iota'_n$ agrees with $\iota_n$ on $L_0 = W(k)[u^{\pm 1}, H_1^{\pm 1}, \ldots, H_d^{\pm 1}]$, cf.\ the proof of \cite[Lem.~8.4]{AB10}. The two maps therefore agree on $L_0[1/p]$. For $y \in \mathbf A_R^{(0, r]}$, choose $y_l \in L_0$ converging to $y$ for $w_r$, as in the proof of Lemma~\ref{lem: Kedlaya annular completion}. By \cite[Lem.~4.5]{AB08}, the same sequence converges for $w_{r_n}$ and for both endpoint norms of $I$. Continuity modulo each $\Fil^q \BdR^+(R)$ gives $\iota_n(y) = \iota'_n(y)$, and inverting $p$ gives equality on $\mathbf B_R^{(0, r]}$. We denote both maps by $\iota_n$. For $n$ large enough that $r_n < r_0$, taking $r = r_n$ gives $\iota_n(\mathbf B_R^{(0, r_n]}) \subset R_n[1/p][[t_{\dR}, u_1, \ldots, u_d]] \subset \ell_{\dR}^+$.

\begin{thm}[{\cite[Props.~5.14, 7.1, and~7.3]{AB10}}]\label{thm: Andreatta Brinon de Rham comparison}
Assume that $V$ is de Rham. For all sufficiently large $n$, the comparison $\alpha_{r_n}$ defined after Theorem~\ref{thm: Andreatta Brinon overconvergence} and the de Rham comparison induce a canonical $\Gamma_R$-equivariant isomorphism
\[
\ell_{\dR} \otimes_{\mathbf B_R^{(0, r_n]}, \, \iota_n} D^{(0, r_n]}(V) \xrightarrow{\sim} \ell_{\dR} \otimes_A D_{\dR}(V).
\]
\end{thm}

\subsection{Differential operators}

On each closed interval $I = [\rho(s_2), \rho(s_1)]$, the module $D_I(V)$ is a direct summand of a finite free $B^I$-module and carries a natural Banach topology for which the $\Gamma_R$-action is continuous. Under $\Gamma_R \simeq \Zp^d \rtimes \Gal(K_\infty / K_0)$, let $\gamma_1, \ldots, \gamma_d$ be the standard basis of $\Zp^d$, satisfying $\gamma_i(u) = u$ and $\gamma_i(H_j) = (1 + u)^{\delta_{ij}} H_j$, and choose $\gamma_0 \in \Gal(K_\infty / K_0)$ such that $\chi(\gamma_0)$ topologically generates $1 + p\Zp$ when $p > 2$, and $1 + 4\Zp$ when $p = 2$.

\begin{lem}\label{lem: operator norm convergence}
Let $I = [a, b] \subset (0, 1)$ be a closed interval with $a < b$ and $a, b \in p^{\QQ}$, and let $M$ be a finite projective $B^I$-module with a continuous semilinear $\Gamma_R$-action. Then $\|g - 1\| \to 0$ as $g \to 1$ in $\Gamma_R$ for the operator norm on $M$. In particular, for $M = D_I(V)$ and $m \gg 0$, the logarithms $\log(\gamma_j^{p^m})$ ($0 \le j \le d$) converge in operator norm.
\end{lem}
\begin{proof}
Since $\|u\|_I = b < 1$ and $\|u^{-1}\|_I = a^{-1}$, we have $\|(1 + u)^{p^m} - 1\|_I \to 0$ as $m \to \infty$. From $g(1 + u) = (1 + u)^{\chi(g)}$ and $g(H_i) = (1 + u)^{c_i(g)} H_i$, we see that $z_{g, 0} \coloneqq (g(u) - u)/u$ and $z_{g, i} \coloneqq g(H_i)/H_i - 1$ ($1 \le i \le d$) converge to $0$ in $B^I$ as $g \to 1$. Whenever $\varepsilon(g) \coloneqq \max_{0 \le j \le d} \|z_{g, j}\|_I < 1$, we have $\|(1 + z_{g, 0})^m - 1\|_I \le \varepsilon(g)$ and $\|(1 + z_{g, i})^{\nu_i} - 1\|_I \le \varepsilon(g)$ for all $(m, \nu) \in \ZZ \times \ZZ^d$. Since $g(u^m H^\nu) = (1 + z_{g, 0})^m \prod_{i=1}^d (1 + z_{g, i})^{\nu_i} u^m H^\nu$, this implies $\|(g - 1)(u^m H^\nu)\|_I \le \varepsilon(g) \|u^m H^\nu\|_I$ for all $(m, \nu) \in \ZZ \times \ZZ^d$, and hence $\|g - 1\|_{B^I} \le \varepsilon(g) \to 0$ as $g \to 1$. Write $M$ as a direct summand of a finite free $B^I$-module. By semilinearity and continuity on a finite generating set, $\|g - 1\|_M \to 0$ as $g \to 1$. 

In particular, $\|\gamma_j^{p^m} - 1\|_M < p^{-1/(p-1)}$ for $m \gg 0$, so $\log(\gamma_j^{p^m})$ converges in operator norm.
\end{proof}

On each $D_I(V)$, choose $m$ as in Lemma~\ref{lem: operator norm convergence} and put
\[
L_0 = \frac{\log(\gamma_0^{p^m})}{p^m \log \chi(\gamma_0)}, \qquad L_i = p^{-m} \log(\gamma_i^{p^m}) \quad (1 \le i \le d).
\]
These operators are independent of $m$, commute with restriction of intervals, and glue to $K_0$-linear operators $L_0, \ldots, L_d$ on $D_{\calR}(V)$. 

On the other hand, put $\delta_0 = (1 + u)\partial_u$ and $\delta_i = H_i \partial_{H_i}$ ($1 \le i \le d$). From $\log g = \lim_{b \to \infty} p^{-b}(g^{p^b} - 1)$ near $g = 1$, one checks that $L_j = t \delta_j$ on $B^I$ and $L_j(a m) = t \delta_j(a) m + a L_j(m)$ for $a \in B^I$ and $m \in D_I(V)$. From $\gamma_0^a \gamma_i^b \gamma_0^{-a} = \gamma_i^{\chi(\gamma_0)^a b}$ ($a, b \in \Zp$), differentiation gives $[L_0, L_i] = L_i$ and $[L_i, L_j] = 0$ for $1 \le i, j \le d$.

Put $\partial_j = t^{-1} L_j$ ($0 \le j \le d$) on $D_{\calR}(V)[1/t]$. Since $\delta_0(t) = 1$ and $\delta_i(t) = 0$ for $i > 0$, we have $[\partial_0, \partial_i] = [\partial_i, \partial_j] = 0$, so $D_{\calR}(V)[1/t]$ is a differential module over $(\calR[1/t], \{\delta_j\}_{j=0}^d)$\footnote{Here $(\calR[1/t], \{\delta_j\}_{j=0}^d)$ is a differential ring in the sense of \cite[Defn.~1.5.1]{KedlayaXiao}, since the derivations $\delta_0, \ldots, \delta_d$ commute pairwise.}. As $\varphi$ commutes with $\Gamma_R$ and $\varphi(t) = p t$, we have $\partial_j \varphi = p \varphi \partial_j$. Moreover, since $c_i(gh) = c_i(g) + \chi(g) c_i(h)$ and $g(t) = \chi(g) t$, for every $g \in \Gamma_R$ we have
\[
g^{-1} \partial_0 g = \chi(g) \partial_0 + \sum_{i=1}^d c_i(g) \partial_i, \qquad g^{-1} \partial_i g = \partial_i \quad (1 \le i \le d).
\]

\subsection{On removal of singularities}

The following proposition recovers a differential lattice from its completion along the divisor defined by $f$.

\begin{prop}\label{prop: removal of singularities}
Let $(B, \{\delta_i\}_{i=0}^d)$ be a Noetherian $\Qp$-algebra with commuting derivations $\delta_0, \ldots, \delta_d$, let $f \in B$ be a non-zero-divisor such that $\delta_0(f)$ is invertible modulo $f$, and let $D$ be a finite projective $B$-module. Assume that $D[1/f]$ carries commuting connections $\partial_0, \ldots, \partial_d$ over $\delta_0, \ldots, \delta_d$. Write $\widehat B$ for the $f$-adic completion of $B$, and let $\widehat B \to C$ be a faithfully flat homomorphism into an $f$-adically complete ring $C$ to which $\delta_0$ extends, inducing $\partial_0(c \otimes v) = \delta_0(c) \otimes v + c \otimes \partial_0(v)$ on $C \otimes_B D[1/f]$.

Suppose that $C \otimes_B D[1/f]$ contains a finite projective $C$-submodule $U$ with $U[1/f] = C \otimes_B D[1/f]$, $\partial_0(U) \subset U$, and
\[
f^h (C \otimes_B D) \subset U \subset f^{-h} (C \otimes_B D)
\]
for an integer $h \ge 0$. Then
\[
N \coloneqq \sum_{j=0}^{2h} B \, \partial_0^j(f^h D)
\]
is the unique finite projective $B$-submodule of $D[1/f]$ satisfying $N[1/f] = D[1/f]$ and $\partial_0(N) \subset N$. Moreover, $C \otimes_B N = U$, $f^h D \subset N \subset f^{-h} D$,
\begin{equation}\label{eq: lattice intersection}
N = \{v \in D[1/f] : 1 \otimes v \in U\},
\end{equation}
and $\partial_i(N) \subset N$ for every $0 \le i \le d$.
\end{prop}
\begin{proof}
By the Leibniz rule, $N$ is finitely generated over the Noetherian ring $B$. Flatness of $B \to \widehat B \to C$ embeds $N_C \coloneqq C \otimes_B N$ into $U$. For any $v \in U$, we have $f^{2h} v \in f^h(C \otimes_B D)$, so $\partial_0^{2h}(f^{2h} v) \in N_C$ and $\partial_0^{2h}(f^{2h} v) \equiv (2h)! \, \delta_0(f)^{2h} v \pmod{f U}$. Since $\Qp \subset B$ and $\delta_0(f)$ is invertible modulo $f$, this gives $U = N_C + f U$, and iterating with $f^{2h} U \subset N_C$ shows that $N_C = U$.

The inclusions $f^h D \subset N \subset D[1/f]$ give $N[1/f] = D[1/f]$. Since $B / f B \simeq \widehat B / f \widehat B$ and $\widehat B \to C$ is faithfully flat, the map $B \to B[1/f] \times C$ is faithfully flat. Faithfully flat descent from $D[1/f] \times U$ therefore shows that $N$ is finite projective over $B$, satisfies \eqref{eq: lattice intersection} and $f^h D \subset N \subset f^{-h} D$, and is $\partial_0$-stable by \eqref{eq: lattice intersection} since $\partial_0(U) \subset U$.

Finally, let $L, P \subset D[1/f]$ be finitely generated $\partial_0$-stable $B$-submodules with $L[1/f] = D[1/f]$, and let $k \ge 0$ be minimal such that $f^k P \subset L$. If $k > 0$, then every $v \in P$ satisfies $k \delta_0(f) f^k v = f \partial_0(f^k v) - f^{k+1} \partial_0(v) \in f L$. Since $f$ is a non-zero-divisor on $D[1/f]$ and $k \delta_0(f)$ is invertible modulo $f$, combining $k \delta_0(f) f^{k-1} P \subset L$ with $f^k P \subset L$ gives $f^{k-1} P \subset L$, contradicting the minimality of $k$. Thus $k = 0$ and $P \subset L$. For $L = N$ and $P = N + B \partial_i(N)$ (which is $\partial_0$-stable since $[\partial_0, \partial_i] = 0$), this gives $\partial_i(N) \subset N$ for $1 \le i \le d$, and applying $P \subset L$ in both directions proves uniqueness.
\end{proof}

\subsection{Construction of the \texorpdfstring{$(\varphi, \partial, \calG_R)$}{(phi, partial, G-R)}-module}

We now apply Proposition~\ref{prop: removal of singularities} with $f = t$ on closed intervals $I \subset [\rho, 1)$ to construct $\mathscr N(\mathbb L) = \calN_{\dR}(V)$.

\begin{thm}\label{thm: de Rham differential module}
For every de Rham representation $V$ of $\calG_R$, there exists a unique finite projective $\calR$-submodule $\calN_{\dR}(V) \subset D_{\calR}(V)[1/t]$ satisfying
\[
\calN_{\dR}(V)[1/t] = D_{\calR}(V)[1/t] \qquad \text{and} \qquad \partial_0\bigl(\calN_{\dR}(V)\bigr) \subset \calN_{\dR}(V).
\]
Moreover, $\partial_i(\calN_{\dR}(V)) \subset \calN_{\dR}(V)$ for all $0 \le i \le d$, so $\calN_{\dR}(V)$ is a differential module over $(\calR, \{\delta_i\}_{i=0}^d)$, functorially in $V$.

More precisely, there exist $\rho \in p^{\QQ} \cap (0, 1)$ and an integer $h \ge 0$ such that $\calN_{\dR}(V)$ comes from a vector bundle on $Y_\rho$ whose sections over $\Spa B^I$, for every closed interval $I = [a, b] \subset [\rho, 1)$ with $a < b$ and $a, b \in p^{\QQ}$, form the finite projective $B^I$-module
\[
\calN_{\dR}^I(V) = \sum_{j=0}^{2h} B^I \, \partial_0^j\bigl(t^h D_I(V)\bigr), \qquad t^h D_I(V) \subset \calN_{\dR}^I(V) \subset t^{-h} D_I(V),
\]
compatibly with restriction of intervals. In the limit over $I$, we obtain
\[
\calN_{\dR}(V) = \sum_{j=0}^{2h} \calR \, \partial_0^j\bigl(t^h D_{\calR}(V)\bigr), \qquad t^h D_{\calR}(V) \subset \calN_{\dR}(V) \subset t^{-h} D_{\calR}(V).
\]
\end{thm}
\begin{proof}
By \cite[Prop.~8.3.4(a)]{brinon-relative}, choose $h \ge 0$ such that $\Fil^{-h} D_{\dR}(V) = D_{\dR}(V)$ and $\Fil^{h+1} D_{\dR}(V) = 0$. Fix a rational number $0 < r < r_0$ as in the paragraph following Theorem~\ref{thm: Andreatta Brinon overconvergence}. Choose $\rho \in p^{\QQ} \cap [\rho_0^r, 1)$ so that whenever $n \ge 1$ and $|\zeta_{p^n} - 1| \ge \rho$, we have $r_n \le r$ and Theorem~\ref{thm: Andreatta Brinon de Rham comparison} holds at level $n$.

Fix $I = [a, b] \subset [\rho, 1)$ with $a < b$ and $a, b \in p^{\QQ}$, set $S_I = \{n \ge 1 : |\zeta_{p^n} - 1| \in I\}$, and put $C = \prod_{n \in S_I} R_\infty[1/p][[t_{\dR}]]$ (with $C = 0$ when $S_I = \varnothing$, in which case $t \in (B^I)^\times$ and Proposition~\ref{prop: removal of singularities} gives $\calN_{\dR}^I(V) = D_I(V)$ directly). Assume $S_I \neq \varnothing$. In $B^I$, $t = u \prod_{n \ge 1} (Q_n(u)/p)$ differs by a unit from $\prod_{n \in S_I} Q_n(u)$, so $t$ is a non-zero-divisor with $\delta_0(t) = 1$ and $\widehat{B^I}^{\,(t)} \simeq \prod_{n \in S_I} \widehat{B^I}^{\,(Q_n)}$. Reducing \eqref{eq: iota-n substitutions} modulo $(u_1, \ldots, u_d)$ sends $Q_n(u)$ to a unit multiple of $t_{\dR}$ and induces
\[
\bar\iota_n : \widehat{B^I}^{\,(Q_n)} \xrightarrow{\sim} R_n[1/p][[t_{\dR}]] \lhook\joinrel\longrightarrow R_\infty[1/p][[t_{\dR}]],
\]
extending $\delta_0$ to $p^n \frac{\dd}{\dd t_{\dR}}$. The map $R_n[1/p][[t_{\dR}]] \to R_\infty[1/p][[t_{\dR}]]$ is flat by \cite[Tag~0912]{StacksEtale} applied to the truncations modulo $t_{\dR}^m$. It is faithfully flat since $t_{\dR}$ lies in the Jacobson radical of the source and $R_n[1/p]\to R_\infty[1/p]$ is faithfully flat. Consequently, $\widehat{B^I}^{\,(t)} \to C$ is faithfully flat.

Under $u_1 = \cdots = u_d = 0$, Theorem~\ref{thm: Andreatta Brinon de Rham comparison} gives
\[
C \otimes_{B^I} D_I(V)[1/t] \xrightarrow{\sim} \prod_{n \in S_I} \bigl(R_\infty[1/p]((t_{\dR})) \otimes_A D_{\dR}(V)\bigr),
\]
and we let $U \subset C \otimes_{B^I} D_I(V)[1/t]$ be the inverse image of $\prod_{n \in S_I} \bigl(R_\infty[1/p][[t_{\dR}]] \otimes_A D_{\dR}(V)\bigr)$. By \cite[Prop.~4.5 and Thm.~7.5]{AB10} and $\Gal(K_\infty / K_0)$-equivariance, $L_0 = t \partial_0$ acts on the $n$-th factor via $t_{\dR} \frac{\dd}{\dd t_{\dR}} \otimes \id_{D_{\dR}(V)}$. After dividing by $\bar\iota_n(t) = p^{-n} t_{\dR}$, we see that $\partial_0$ acts on the $n$-th factor as $p^n \frac{\dd}{\dd t_{\dR}} \otimes \id_{D_{\dR}(V)}$, so $\partial_0(U) \subset U$.

Next, let $q : \BdR(R) \twoheadrightarrow \BdR(R) / (u_1, \ldots, u_d) \simeq \BdR^{\nabla +}(R)[1/t_{\dR}]$ be the quotient of \cite[Prop.~5.2.2]{brinon-relative}, which satisfies $q(\Fil^j \BdR(R)) = t_{\dR}^j \BdR^{\nabla +}(R)$. Base change of $\alpha_r$ along $\iota_n : \mathbf B^{(0, r]} \to \BdR^{\nabla +}(R)$ \cite[Lem.~7.2]{AB10}, together with \cite[Prop.~8.4.3]{brinon-relative}, identifies $\BdR^{\nabla +}(R) \otimes_{B^I, \bar\iota_n} D_I(V) \xrightarrow{\sim} \BdR^{\nabla +}(R) \otimes_{\Qp} V$ via $q$ with $\sum_{j=-h}^h t_{\dR}^{-j} \BdR^{\nabla +}(R) \otimes_A \Fil^j D_{\dR}(V)$, which lies between $t_{\dR}^h$ and $t_{\dR}^{-h}$ times $\BdR^{\nabla +}(R) \otimes_A D_{\dR}(V)$. By \cite[Lem.~5.10]{AB10} and \cite[Prop.~5.2.2]{brinon-relative}, reducing modulo $(u_1, \ldots, u_d)$ induces a faithfully flat map $R_\infty[1/p][[t_{\dR}]] / (t_{\dR}^m) \to \BdR^{\nabla +}(R) / (t_{\dR}^m)$ for every $m \ge 1$. Since $\bar\iota_n(t) = p^{-n} t_{\dR}$, faithful flatness on these truncations implies $t^h(C \otimes_{B^I} D_I(V)) \subset U \subset t^{-h}(C \otimes_{B^I} D_I(V))$, and Proposition~\ref{prop: removal of singularities} constructs $\calN_{\dR}^I(V)$.

For $I' \subset I$, flatness of $B^I \to B^{I'}$ induces an isomorphism $B^{I'} \otimes_{B^I} \calN_{\dR}^I(V) \xrightarrow{\sim} \calN_{\dR}^{I'}(V)$, so the modules $\calN_{\dR}^I(V)$ glue to a vector bundle on the quasi-Stein space $Y_\rho$. If $d_1, \ldots, d_a$ generate the pullback of $D^{(0, r]}(V)$ to $\calO(Y_\rho)$, then $\{\partial_0^j(t^h d_i)\}_{0 \le j \le 2h, \, 1 \le i \le a}$ generate every $\calN_{\dR}^I(V)$, and hence generate the finite projective $\calO(Y_\rho)$-module of global sections by \cite[Cors.~2.6.7 and~2.6.8]{KLImperfect}. Scalar extension to $\calR$ defines $\calN_{\dR}(V)$, and the displayed formula is functorial in $V$. For uniqueness over $\calR$, let $L, P$ be two such lattices. Finite generation gives $t^k P \subset L$ for some $k \ge 0$. Since $\delta_0(t) = 1$, the last paragraph of the proof of Proposition~\ref{prop: removal of singularities} shows $P \subset L$, and interchanging $L$ and $P$ gives $L = P$.
\end{proof}

\begin{defn}\label{def: Frobenius differential and tower module}
A \emph{$(\varphi, \partial, \calG_R)$-module} over $\calR$ is a finite projective $\calR$-module $M$ equipped with the following data:
\begin{enumerate}
\item Commuting $K_0$-linear operators $\partial_0, \ldots, \partial_d$ over $\delta_0, \ldots, \delta_d$ satisfying the Leibniz rule.
\item A $\varphi$-semilinear map $\varphi : M \to M$ whose linearization $\varphi^* M \to M$ is an isomorphism and which satisfies $\partial_i \varphi = p \varphi \partial_i$ for $0 \le i \le d$.
\item\label{item: phi-partial-3} A semilinear $\calG_R$-action factoring through $\Gamma_R$ and commuting with $\varphi$, such that $M$ comes from a vector bundle on $Y_\rho$ for some $\rho \in p^{\QQ} \cap (0, 1)$ whose sections $M_I$ over $\Spa B^I$, for every closed interval $I = [a, b] \subset [\rho, 1)$ with $a < b$ and $a, b \in p^{\QQ}$, carry a continuous $\Gamma_R$-action compatible with restriction of intervals and satisfying, for all sufficiently large $m$,
\[
\frac{\log(\gamma_0^{p^m})}{p^m \log \chi(\gamma_0)} = t \partial_0, \qquad p^{-m} \log(\gamma_i^{p^m}) = t \partial_i \quad (1 \le i \le d).
\]
\end{enumerate}
Morphisms are $\calR$-linear maps commuting with $\partial_0, \ldots, \partial_d$, $\varphi$, and $\calG_R$.
\end{defn}

\begin{prop}\label{prop: Frobenius and tower action}
The Frobenius and $\calG_R$-actions on $D_{\calR}(V)[1/t]$ preserve $\calN_{\dR}(V)$ and make $\calN_{\dR}(V)$ a $(\varphi, \partial, \calG_R)$-module over $\calR$. On every closed interval $I$ as in Theorem~\ref{thm: de Rham differential module}, the $\Gamma_R$-action on $\calN_{\dR}^I(V)$ is locally analytic and satisfies the logarithm formulas of Definition~\ref{def: Frobenius differential and tower module}\textup{(\ref{item: phi-partial-3})}.
\end{prop}
\begin{proof}
Since $\calN_{\dR}(V)$ is finite projective and $t$-torsion-free, the linearized map $\varphi^* \calN_{\dR}(V) \to D_{\calR}(V)[1/t]$ is injective and becomes an isomorphism after inverting $t$. Its image is $\partial_0$-stable by $\partial_0 \varphi = p \varphi \partial_0$, so $\varphi^* \calN_{\dR}(V) \xrightarrow{\sim} \calN_{\dR}(V)$ by uniqueness in Theorem~\ref{thm: de Rham differential module}. Similarly, the relation $g^{-1} \partial_0 g = \chi(g) \partial_0 + \sum_{i=1}^d c_i(g) \partial_i$ shows that every $g \in \Gamma_R$ preserves $\calN_{\dR}(V)$ and $\calN_{\dR}^I(V)$.

On each closed interval $I$, multiplication by $t^h$ embeds $\calN_{\dR}^I(V)$ as a closed submodule of $D_I(V)$ \cite[Lem.~2.5.2]{KLFoundations} with $t^h g(v) = \chi(g)^{-h} g(t^h v)$, so $\|g - 1\|_{\calN_{\dR}^I(V)} \to 0$ as $g \to 1$. From $L_0(t^h v) = h t^h v + t^h(t \partial_0 v)$ and $L_i(t^h v) = t^h(t \partial_i v)$ ($1 \le i \le d$), differentiating $\gamma_j^{p^m}$ on $t^h v$ gives the logarithm formulas of Definition~\ref{def: Frobenius differential and tower module}\textup{(\ref{item: phi-partial-3})}. For $m \gg 0$, it follows that $\gamma_0^{p^m a} = \exp(p^m a \log \chi(\gamma_0) \, t \partial_0)$ and $\gamma_i^{p^m a} = \exp(p^m a \, t \partial_i)$ for all $a \in \Zp$.
\end{proof}

For $\mathbb L$ and $V = \mathbb L_{\bar x}$ as at the beginning of this section, write $\mathscr N(\mathbb L) \coloneqq \calN_{\dR}(V)$ for the $(\varphi, \partial, \calG_R)$-module over $\calR$ constructed above. We also write $N_I = N_I(\mathbb L) \coloneqq \calN_{\dR}^I(V)$ whenever it is defined.

The next two remarks describe the tower action on $N_I$ and the period comparison on $X_{\proet}$.

\begin{rem}\label{rem: analytic tower action}
In the basis $\frac{du}{1+u}, d\log H_1, \ldots, d\log H_d$ of differentials, the integrable connection associated with $(\partial_0, \ldots, \partial_d)$ is
\[
\nabla(e) = \partial_0(e) \frac{du}{1+u} + \sum_{i=1}^d \partial_i(e) \, d\log H_i.
\]
Fix $I = [a, b]$ as in Theorem~\ref{thm: de Rham differential module}, put $Y_I = \Spa(B^I, (B^I)^\circ)$, and let $p_1, p_2 : Y_I \times_{K_0} Y_I \to Y_I$ be the two projections. The connection on $N_I$ defines the formal stratification
\[
\varepsilon^{\mathrm{for}} : \widehat{p_2^* N_I} \xrightarrow{\sim} \widehat{p_1^* N_I}
\]
on the formal completion of $Y_I \times_{K_0} Y_I$ along the diagonal via \eqref{eq: formal Taylor formula}. For $g \in \Gamma_R$ sufficiently close to $1$, we verify that this series converges along $(\id, g)$ and satisfies $\epsilon_{\id, g}(1 \otimes v) = g(v)$ for all $v \in N_I$.

To see this, put $q_0 = 1 + u$ and $q_i = H_i$ for $1 \le i \le d$, and write $q_i$ for $p_1^* q_i$ and $q'_i$ for $p_2^* q_i$ on the product. In \eqref{eq: formal Taylor formula}, $V_i=q'_i-q_i$. Since $q_i$ is a unit, we may pass to the formal coordinate
\[
W_i = \log(q'_i / q_i) = \log(1 + V_i / q_i),
\]
so that $q'_i = q_i \exp(W_i)$ and $V_i = q_i(\exp(W_i) - 1)$.

Put $D_i = \nabla_{\partial / \partial q_i}$, so $q_i D_i = \partial_i$. For $v \in N_I$, the series \eqref{eq: formal Taylor formula} in the coordinates $V_i$ reads
\[
F_v(V) \coloneqq \varepsilon^{\mathrm{for}}(p_2^* v)
= \sum_{J \in \NN^{d+1}} \frac{V^J}{J!} \, D_0^{J_0} \cdots D_d^{J_d} v.
\]
Term-by-term differentiation shows that $\partial F_v / \partial V_i = F_{D_i v}$. Since $dV_i / dW_i = q'_i$ and $V_j$ is independent of $W_i$ for $j \neq i$, the chain rule and the identity $F_{f w} = (p_2^* f) F_w$ for $f = q_i$ imply
\[
\frac{\partial F_v}{\partial W_i}
= q'_i F_{D_i v}
= F_{q_i D_i v}
= F_{\partial_i v}.
\]
As $F_v(0) = v$, repeated differentiation at $W = 0$ gives
\[
F_v(W) = \sum_{J \in \NN^{d+1}} \frac{W^J}{J!} \,
\partial_0^{J_0} \cdots \partial_d^{J_d} v.
\]

Under pullback along $(\id, g)$, the coordinate $W_i$ maps to $\log(g(q_i) / q_i)$, where
\[
\log\frac{g(q_0)}{q_0} = (\chi(g) - 1) t, \qquad
\log\frac{g(q_i)}{q_i} = c_i(g) t \quad (1 \le i \le d).
\]
The operators $\partial_i$ are bounded on the finite projective $B^I$-module $N_I$. In a Banach module norm for which scalar multiplication is bounded by the Gauss norm on $B^I$, the series in $W$ converges in operator norm whenever $\max_i \|W_i\|_I \max\{1, \|\partial_0\|, \ldots, \|\partial_d\|\} < |p|^{1/(p-1)}$. For $g$ sufficiently close to $1$, the specializations above satisfy this bound as well as $\max_i \|g(q_i) / q_i - 1\|_I < |p|^{1/(p-1)}$, so $\exp(W_i) = g(q_i) / q_i$ and
\begin{equation}\label{eq: analytic tower action}
\epsilon_{\id, g}(1 \otimes v)
= \sum_{k \ge 0, \, \nu \in \NN^d}
\frac{\bigl((\chi(g) - 1) t\bigr)^k \prod_{i=1}^d (c_i(g) t)^{\nu_i}}
{k! \prod_{i=1}^d \nu_i!} \,
\partial_0^k \partial_1^{\nu_1} \cdots \partial_d^{\nu_d}(v).
\end{equation}

By the cocycle identity for the stratification, these operators satisfy the group law on a sufficiently small open subgroup of $\Gamma_R$. Comparison with the exponential formulas in the proof of Proposition~\ref{prop: Frobenius and tower action} on powers of the topological generators inside this open subgroup gives an open subgroup $G_I \subset \Gamma_R$ such that $\epsilon_{\id, g}(1 \otimes v) = g(v)$ for all $g \in G_I$ and $v \in N_I$.
\end{rem}

\begin{rem}\label{rem: perfect period comparison}
We record the sheaf on $X_{\proet}$ attached to $\mathscr N(\mathbb L)$ after extending scalars to the perfect period rings and inverting $t$. For a compact interval $J = [s_1, s_2] \subset (0, \infty)$, write $\widetilde{\mathbb B}_X^J$ for the sheaf denoted by $\widetilde{\mathbf C}_X^J$ in \cite[Defn.~9.3.3]{KLFoundations}. On an affinoid perfectoid object $U = \Spa(S, S^+)$, its value is the relative extended Robba ring $\widetilde B_{S^\flat}^J$ of \cite[Defn.~5.1.1]{KLFoundations}, with norm $\max\{\|\cdot\|_{s_1}, \|\cdot\|_{s_2}\}$, where
\[
\left\|\sum_j p^j [c_j]\right\|_s = \sup_j p^{-j} \|c_j\|^s.
\]
Put $X_\infty = \Spa(\widehat{R_\infty}[1/p], \widehat{R_\infty})$, and write $\widetilde{\mathbb B}_\infty^J$ for the restriction of $\widetilde{\mathbb B}_X^J$ to $X_{\proet} / X_\infty$. On $X_\infty$, the chosen roots of unity define $t = \log[\epsilon]$. Since $\gamma(t) = \chi(\gamma) t$ for $\gamma \in \Gamma_R$, this defines descent data over $X_\infty \times_X X_\infty$ for $\widetilde{\mathbb B}_\infty^J[1/t]$, descending it to a sheaf $\widetilde{\mathbb B}_X^J[1/t]$ on $X_{\proet}$.

Fix the radius $r$ used to define $\alpha_r$ after Theorem~\ref{thm: Andreatta Brinon overconvergence}. Choose $\xi_0 \in p^{\QQ} \cap (p^{-1/(p-1)}, 1)$ sufficiently close to $1$ that $\mathscr N(\mathbb L)$ is defined on $Y_{\xi_0}$, and choose $0 < s_0 \le r$ with $\rho(s_0) > \xi_0$. For $J = [s_1, s_2] \subset (0, s_0]$, take a closed interval $I = [a, b] \subset (\xi_0, 1)$ containing $[\rho(s_2), \rho(s_1)]$. Sending $u \mapsto [\epsilon] - 1$ and $H_i \mapsto [T_i^\flat]$ defines a bounded homomorphism $B^I \to \widetilde{\mathbb B}_\infty^J$.

Let $\mathbb N_X^J$ be the sheaf of $\widetilde{\mathbb B}_X^J[1/t]$-modules obtained by descending $\widetilde{\mathbb B}_\infty^J[1/t] \otimes_{B^I} N_I$ along $X_\infty \to X$ via the $\Gamma_R$-action. Since $N_I[1/t] = D_I(V)[1/t]$ by Theorem~\ref{thm: de Rham differential module}, descent after inverting $t$ gives an isomorphism
\begin{equation}\label{eq: perfect period comparison}
f^J : \mathbb N_X^J \xrightarrow{\sim} \mathbb L \otimes_{\Qp} \widetilde{\mathbb B}_X^J[1/t]
\end{equation}
compatible with restriction in $J$.

For an affinoid perfectoid object $U = \Spa(S, S^+)$ over $X$, any morphism $\beta : U \to X_\infty$ identifies $\mathbb N_X^J(U)$ with $\widetilde B_{S^\flat}^J[1/t] \otimes_{B^I, \beta} N_I$. Under this identification, write
\[
f_\beta \coloneqq f^J_\beta : \widetilde B_{S^\flat}^J[1/t] \otimes_{B^I, \beta} N_I \xrightarrow{\sim} \bigl(\mathbb L \otimes_{\Qp} \widetilde{\mathbb B}_X^J[1/t]\bigr)(U).
\]
By descent and Remark~\ref{rem: analytic tower action}, for every $\gamma \in G_I$ we have
\[
f_{\gamma \circ \beta} = f_\beta \circ \beta^* \epsilon_{\id, \gamma}.
\]
The Frobenius isomorphism $\varphi^* N_I \xrightarrow{\sim} N_{[a^{1/p}, b^{1/p}]}$ induces $\Phi_{\mathscr N(\mathbb L)} : \varphi^* \mathbb N_X^J \xrightarrow{\sim} \mathbb N_X^{J/p}$, compatibly with \eqref{eq: perfect period comparison}.
\end{rem}

\begin{defn}\label{def: association over the extended Robba sheaf}
Keep the torus $X$ and the tower $X_\infty \to X$ of Remark~\ref{rem: perfect period comparison}. Fix a compact interval $J_0 = [s_1, s_2] \subset (0, s_0]$ with rational endpoints and $s_2 > p s_1$, and put $I_0 = [\rho(s_2), \rho(s_1)]$. Let $M$ be a differential module with horizontal Frobenius (with respect to $\varphi$) on an annulus containing $Y_{I_0}$, and write $M_{I_0}$ for its sections on $Y_{I_0}$. Suppose there is an open subgroup $H\subset\Gamma_R$ such that, for each $\gamma\in H$, the stratification of $M$ converges along $(\id,\gamma):Y_{I_0}\to Y_{I_0}\times_{K_0}Y_{I_0}$. By \eqref{eq: evaluated stratification}, its pullback is an isomorphism
\[
\epsilon^M_{\id,\gamma}=(\id,\gamma)^*\varepsilon^M:\gamma^*M_{I_0}\xrightarrow{\sim}M_{I_0}.
\]
We require that the maps $v\mapsto\epsilon^M_{\id,\gamma}(1\otimes v)$ define a continuous semilinear action of $H$ on $M_{I_0}$ and that, on $Y_{[\rho(s_2)^{1/p},\rho(s_1)]}$,
\[
\epsilon^M_{\id,\gamma}\circ\gamma^*\Phi_M
=\Phi_M\circ\varphi^*\epsilon^M_{\id,\gamma}
\qquad(\gamma\in H).
\]
Put $X_H = X_\infty / H$. For each closed subinterval $J \subset J_0$, write $\mathbb M_{X_H}^J$ for the sheaf on $(X_H)_{\proet}$ obtained from
\[
\widetilde{\mathbb B}_\infty^J[1/t] \otimes_{B^{I_0}} M_{I_0}
\]
by descent along $X_\infty \to X_H$ via $\epsilon^M_{\id, \gamma}$ for $\gamma \in H$. For $J \subset J_0 \cap p^{-1} J_0 = [s_1, s_2 / p]$, the Frobenius of $M$ descends to an isomorphism $\Phi_M : \varphi^* \mathbb M_{X_H}^{p J} \xrightarrow{\sim} \mathbb M_{X_H}^J$.

We say that $M$ and a de Rham $\Qp$-local system $\mathbb L$ on $X$ are \emph{associated over $\widetilde{\mathbb B}^{J_0}[1/t]$ on $X_H$} if there are isomorphisms on $(X_H)_{\proet}$,
\[
f^J : \mathbb M_{X_H}^J \xrightarrow{\sim} \mathbb L|_{X_H} \otimes_{\Qp} \widetilde{\mathbb B}_{X_H}^J[1/t],
\]
compatible with restriction in $J \subset J_0$ and satisfying $f^J \circ \Phi_M = \Phi_{\mathbb L} \circ \varphi^* f^{p J}$ whenever $J \subset J_0 \cap p^{-1} J_0$, where $\Phi_{\mathbb L}$ is induced by Frobenius on the period sheaf. For an affinoid perfectoid object $U = \Spa(S, S^+)$ over $X_H$, any lift $\beta : U \to X_\infty$ identifies $\mathbb M_{X_H}^J(U)$ with $\widetilde B_{S^\flat}^J[1/t] \otimes_{B^{I_0}, \beta} M_{I_0}$. Under this identification, write $f^J_\beta$ for $f^J(U)$. By descent, $f^J_{\gamma \circ \beta} = f^J_\beta \circ \beta^* \epsilon^M_{\id, \gamma}$ for all $\gamma \in H$. For any \'etale morphism $Y \to X_H$, restricting to $Y_{\proet}$ pulls back the descent datum along $Y \times_{X_H} X_\infty \to Y$ and defines the pulled-back association over $J_0$. Likewise, an association restricts to every closed subinterval $J'_0 = [s'_1, s'_2] \subset J_0$ with rational endpoints and $s'_2 > p s'_1$, and to $X_{H'}$ for every open subgroup $H' \subset H$.
\end{defn}

\section{Logarithmic connections and convergent log \texorpdfstring{$F$}{F}-isocrystals}\label{sec: connections and logarithmic extensions}

In this section, $k$ is an algebraically closed field of characteristic $p$, and $K_0 = W(k)[1/p]$. We recall basic properties of convergent and log-convergent $F$-isocrystals and their description in terms of stratified vector bundles on tubes. By Dwork's trick, we prove convergence of the logarithmic stratification in Proposition~\ref{prop: Dwork trick}, and then verify functoriality of evaluated stratifications on the domains $C_\xi(f)$.

\subsection{Small frames and tubes}\label{sec: frames and analytic domains}

For frames and tubes, we follow \cite[\S2.2 and Defn.~4.2.1]{KedI}, see also \cite[Defns.~3.2--3.3]{ShihoLog}.

\begin{defn}\label{def: charted standard small frame}
A \emph{small frame} $(X, \overline X, \mathfrak P, i, j)$ consists of a smooth affine $k$-scheme $\overline X$, an affine $p$-adic formal scheme $\mathfrak P = \Spf R_0$ topologically of finite type and formally smooth over $W(k)$ with a formally \'etale chart (included in the datum in our convention)
\[
W(k)\langle x_1, \ldots, x_n\rangle \longrightarrow R_0,
\]
a closed immersion $i : \overline X \hookrightarrow \mathfrak P$ identifying $\overline X$ with $\mathfrak P_k$, and a principal open immersion $j : X \hookrightarrow \overline X$. We say that the small frame is \emph{standard} if $Z = \overline X \setminus X$ is a simple normal crossings divisor with distinct irreducible components $Z_1, \ldots, Z_r$ admitting lifts $t_1, \ldots, t_r \in R_0$ with the following properties. Each $Q_i = V(t_i) \subset \mathfrak P$ is irreducible, $Q = \bigcup_{i=1}^r Q_i$ is a relative simple normal crossings divisor over $W(k)$, and $Z_i = Q_i \times_{\mathfrak P} \overline X = V(\bar t_i)$ for $1 \le i \le r$. A standard small frame together with lifts $t_1, \ldots, t_r$ completed to a formally \'etale chart
\[
W(k)\langle t_1, \ldots, t_r, w_1, \ldots, w_s\rangle \longrightarrow R_0 \qquad (s = n - r)
\]
is called a \emph{charted standard small frame}. In the terminology of \cite[Defn.~3.3]{ShihoLog}, we have omitted empty components and chosen a single formally \'etale chart containing all the $t_i$. 
\end{defn}

By formal smoothness, any $k$-morphism $g : Y \to \overline X$ between the special fibers of smooth affine formal $W(k)$-schemes $\mathfrak P_Y, \mathfrak P_X$ lifts to a $W(k)$-morphism $\widetilde g : \mathfrak P_Y \to \mathfrak P_X$, which we call a \emph{formal lift of $g$}.

Fix a charted standard small frame $(X, \overline X, \mathfrak P, i, j)$ as above. For every nonempty subset $I \subset \{1, \ldots, r\}$, put $Q_I = \bigcap_{i \in I} Q_i$ and $Z_I = \bigcap_{i \in I} Z_i = (Q_I)_k$. Whenever $Q_I \neq \varnothing$, base change of the chart shows that $Q_I$ is formally smooth over $W(k)$ of codimension $|I|$ in $\mathfrak P$. Let $M_{\overline X}$ and $M_{\mathfrak P}$ be the divisorial log structures on $\overline X$ and $\mathfrak P$ associated with $Z$ and $Q$, put $f = t_1 \cdots t_r$, and let $\iota : Z \hookrightarrow \overline X$ be the closed immersion. In the chain of strict closed immersions
\[
(Z, \iota^* M_{\overline X}) \xhookrightarrow{\iota} (\overline X, M_{\overline X}) \xhookrightarrow{i} (\mathfrak P, M_{\mathfrak P}),
\]
each log structure is associated with the prelog structure sending the standard basis $e_1, \ldots, e_r$ of $\NN^r$ to the images of $t_1, \ldots, t_r$ in $R_0 / (p, f)$, $R_0 / p R_0$, and $R_0$, respectively. In particular, $(\mathfrak P, M_{\mathfrak P})$ is formally log smooth over $(\Spf W(k), \calO_{\Spf W(k)}^\times)$\footnote{The induced log scheme $(Z,\iota^*M_{\overline X})$ need not be log smooth over $k$ with its trivial log structure.}.

A \emph{Frobenius lift} on $\mathfrak P$ (or on $R_0$) is a ring endomorphism $\sigma : R_0 \to R_0$ inducing $a \mapsto a^p$ on $R_0 / p R_0$. Then $\sigma|_{W(k)} = \sigma_0$. The Frobenius lift on $W(k)\langle t_1, \ldots, t_r, w_1, \ldots, w_s\rangle$ sending $t_i \mapsto t_i^p$ ($1 \le i \le r$) and $w_j \mapsto w_j^p$ ($1 \le j \le s$) extends uniquely across the formally \'etale chart to a Frobenius lift $\sigma$ on $R_0$.

For any closed subscheme $Z' = V(\bar f_1, \ldots, \bar f_q) \subset \mathfrak P_k$ with lifts $f_1, \ldots, f_q \in R_0$, its open tube in $\mathfrak P_\eta$ is
\[
\tub{Z'}_{\mathfrak P} \coloneqq \bigl(\operatorname{sp}_{\mathfrak P}^{-1}(|Z'|)\bigr)^{\circ} = \{x \in \mathfrak P_\eta : |f_a(x)| < 1 \text{ for all } a\}^{\circ} = \operatorname{sp}_{\max, \mathfrak P}^{-1}(|Z'|).
\]

\begin{eg}\label{eg: tube of Z_I}
Fix a nonempty subset $I \subset \{1, \ldots, r\}$ with $Z_I \neq \varnothing$, put $A_{I, 0} = R_0 / (t_i)_{i \in I}$ and $\mathfrak Q_I = Q_I = \Spf A_{I, 0}$, and set $J = (t_i)_{i \in I} \subset R_0$. Formal \'etaleness of $A_{I, 0}$ over $W(k)\langle t_j \ (j \notin I), w_1, \ldots, w_s\rangle$ gives a unique section of $\varprojlim_m R_0/(p,J)^m \to A_{I,0}$ fixing $t_j$ for $j\notin I$ and all $w_j$. With this section, $T_i\mapsto t_i$ induces an isomorphism $A_{I,0}[[T_i\mid i\in I]]\xrightarrow{\sim}\varprojlim_m R_0/(p,J)^m$. By \cite[Prop.~2.14]{ALYSpecialization}, the generic fiber of the formal spectrum of this completed ring is $\tub{Z_I}_{\mathfrak P}$, so we obtain the product decomposition given before \cite[Prop.~3.6]{ShihoLog}:
\[
\tub{Z_I}_{\mathfrak P} \xrightarrow{\sim} (\mathfrak Q_I)_\eta \times \D_{K_0}^{|I|}(1) \qquad (t_i \leftrightarrow T_i, \ i \in I).
\]
Similarly, for a closed point $q \in \mathfrak P_k(k)$, setting $x'_i = x_i - [\bar x_i(q)]$ maps $q$ to $0 \in \Aff_k^n$. Since removing the finitely many other points of the fiber over $0$ leaves $\tub{q}_{\mathfrak P}$ unchanged, formal \'etaleness identifies the completion at $q$ with the completion at the origin and induces an isomorphism
\[
(x'_1, \ldots, x'_n) : \tub{q}_{\mathfrak P} \xrightarrow{\sim} \D_{K_0}^n(1) = \{|x'_i| < 1 \text{ for } 1 \le i \le n\}^{\circ}.
\]
\end{eg}

Let $U \subset \RR^q$ be nonempty, open, and convex. For $s = (s_1, \ldots, s_q) \in U$, write $e^{-s} = (e^{-s_1}, \ldots, e^{-s_q})$ and put $e^{-U} = \{e^{-s} : s \in U\}$. Following \cite[Notation~4.1.3]{KedIII}, we set
\[
\calA_{K_0}(U) = \bigcup_{J \subset e^{-U}} \Aff_{K_0}^q(J),
\]
where $J$ runs over the closed boxes in $e^{-U}$ with endpoints in $|p|^{\QQ}$. For an affinoid space $S = \Spa(A, A^+)$ over $K_0$, every analytic function on $S \times_{K_0} \calA_{K_0}(U)$ has a unique Laurent expansion $\sum_{\nu \in \ZZ^q} a_\nu z^\nu$ with $a_\nu \in A$.

\subsection{Logarithmic connections and unipotence}

\begin{defn}[{\cite[Defns.~1.1--1.2]{ShihoLog}}]\label{def: logarithmic connection}
Let $h : Y \to S$ be a morphism of $K_0$-analytic spaces. A \emph{$\nabla$-module on $Y$ relative to $S$} is a coherent $\calO_Y$-module $E$ equipped with an integrable $h^{-1}\calO_S$-linear connection $\nabla : E \to E \otimes_{\calO_Y} \Omega^1_{Y/S}$.

Suppose that $Y$ is smooth over $K_0$ and $D = \bigcup_{i=1}^r D_i$ is a simple normal crossings divisor with $D_i = V(t_i)$. Put
\[
\Omega^1_{Y/S}(\log D) \coloneqq \left(\Omega^1_{Y/S} \oplus \bigoplus_{i=1}^r \calO_Y \, d\log t_i\right) \Big/ \langle d_{Y/S} t_i - t_i \, d\log t_i\rangle_{1 \le i \le r}.
\]
A \emph{log-$\nabla$-module on $Y$ along $D$ relative to $S$} is a finite locally free $\calO_Y$-module $E$ equipped with an integrable $h^{-1}\calO_S$-linear logarithmic connection $\nabla : E \to E \otimes_{\calO_Y} \Omega^1_{Y/S}(\log D)$. For each $1 \le i \le r$, let $\res_i : \Omega^1_{Y/S}(\log D)|_{D_i} \to \calO_{D_i}$ be the unique $\calO_{D_i}$-linear map vanishing on $\Omega^1_{Y/S}|_{D_i}$ and sending $d\log t_j \mapsto \delta_{ij}$. The composite of $\nabla$ with $\id_E \otimes \res_i$ induces an $\calO_{D_i}$-linear endomorphism $\Res_{D_i}(\nabla)$ of $E|_{D_i}$, called the \emph{residue along $D_i$}. We say that $\nabla$ has \emph{nilpotent residues} if every $\Res_{D_i}(\nabla)$ is nilpotent.
\end{defn}

For $h : Y \to S$ as in Definition~\ref{def: logarithmic connection}, let $g : Y' \to Y$ be a morphism over $S$, and in the logarithmic case a morphism of log spaces. Then $g^* E$ carries the pullback connection $\nabla_{g^* E}(b \otimes e) = (1 \otimes e) \otimes d_{Y'/S} b + b (1 \otimes dg)(g^* \nabla_E(e))$. Suppose that Frobenius lifts induce $\sigma : Y \to Y$ and $\sigma_S : S \to S$ with $h \circ \sigma = \sigma_S \circ h$, and that $\sigma$ respects the log structure in the logarithmic case. A \emph{Frobenius structure} on $(E, \nabla)$ with respect to $\sigma$ is a horizontal $\calO_Y$-linear isomorphism $\Phi : \sigma^* E \xrightarrow{\sim} E$.

In the rest of this subsection, let $S$ be a smooth $K_0$-analytic space and let $I \subset [0, \infty)$ be an interval of positive length with endpoints in $\{0\} \cup p^{\QQ}$. Put $Y = S \times \Aff_{K_0}(I)^r$ with projection $\pi : Y \to S$, and write $z_1, \ldots, z_r$ for the coordinates on $\Aff_{K_0}(I)^r$.

\begin{eg}\leavevmode
\begin{enumerate}
\item If $0 \notin I$, the coordinates $z_i$ are invertible on $\Aff_{K_0}(I)^r$, and
\[
\Omega^1_{Y/K_0} \simeq \pi^* \Omega^1_{S/K_0} \oplus \Omega^1_{Y/S}, \qquad \Omega^1_{Y/S} \simeq \bigoplus_{i=1}^r \calO_Y \, d\log z_i.
\]
For any differential module $(E, \nabla)$ on $Y$, projecting $\nabla$ onto $E \otimes_{\calO_Y} \Omega^1_{Y/S}$ gives an integrable connection on $E$ relative to $S$.
\item If $0 \in I$, put $D = V(z_1 \cdots z_r)$. Then
\[
\Omega^1_{Y/K_0}(\log D) \simeq \pi^* \Omega^1_{S/K_0} \oplus \Omega^1_{Y/S}(\log D), \qquad \Omega^1_{Y/S}(\log D) \simeq \bigoplus_{i=1}^r \calO_Y \, d\log z_i.
\]
Projection of a logarithmic connection $(E, \nabla)$ onto $E \otimes_{\calO_Y} \Omega^1_{Y/S}(\log D)$ gives an integrable logarithmic connection relative to $S$, whose residue along $V(z_i)$ is induced by $\nabla_{z_i \partial_{z_i}}$ on $E / z_i E$.
\end{enumerate}
\end{eg}

\begin{defn}[{\cite[Defn.~3.2.5]{KedI}, \cite[Defn.~1.3]{ShihoLog}}]\label{def: relative unipotence}
Keep $\pi : Y \to S$ as above, with $D = V(z_1 \cdots z_r)$ if $0 \in I$ and $D = \varnothing$ if $0 \notin I$. Let $(E, \nabla)$ be a finite locally free module on $Y$ with an integrable $K_0$-connection logarithmic along $D$. We say that $(E, \nabla)$ is \emph{constant with respect to $\pi$} if $(E, \nabla) \simeq \pi^*(H, \nabla_H)$ for some differential module $(H, \nabla_H)$ on $S$, and \emph{unipotent with respect to $\pi$} if it admits a finite filtration $0 = E_0 \subset E_1 \subset \cdots \subset E_m = E$ by $\nabla$-stable subbundles whose successive quotients are constant with respect to $\pi$.
\end{defn}

\begin{defn}\label{def: nilpotent coefficient data}
Let $(H, \nabla_H)$ be a differential module on $S$, and let $N = (N_1, \ldots, N_r)$ be commuting nilpotent horizontal endomorphisms of $(H, \nabla_H)$. Write $U_I(H, N)$ for the pullback bundle $\pi^* H$ on $Y$ equipped with the integrable connection
\[
\nabla = \nabla_{\pi^* H} + \sum_{i=1}^r \pi^* N_i \, d\log z_i.
\]
When $0 \notin I$, each $d\log z_i = dz_i / z_i$ lies in $\Omega^1_{Y/K_0}$, so $\nabla$ is an integrable connection on $Y$. When $0 \in I$, $\nabla$ is logarithmic along $V(z_1 \cdots z_r)$ with residue $\pi^* N_i|_{V(z_i)}$, cf.\ \cite[Defn.~1.5]{ShihoLog} with exponent set $\{0\}$. More generally, on $S \times \prod_{i=1}^r \Aff_{K_0}(I_i)$, we write $U(H, N)$ for $\pi^* H$ with the above (log) connection.
\end{defn}

Inductively filtering $H$ by the common kernels of $N_1, \ldots, N_r$ via \cite[Lem.~3.2.14]{KedI}, we see that $U_I(H, N)$ is unipotent with respect to $\pi$.

\begin{lem}\label{lem: Laurent full faithfulness}
Let $I_1, \ldots, I_r \subset [0, \infty)$ be intervals of positive length whose nonzero closed endpoints lie in $p^{\QQ}$, put $Y = S \times \prod_{i=1}^r \Aff_{K_0}(I_i)$, and let $(H_j, \nabla_{H_j}, N_j)$ ($j = 1, 2$) be data on $S$ as in Definition~\ref{def: nilpotent coefficient data}. Then $\pi^*$ induces a bijection between horizontal morphisms $P_0 : (H_1, \nabla_{H_1}) \to (H_2, \nabla_{H_2})$ on $S$ satisfying $N_{2, i} P_0 = P_0 N_{1, i}$ for all $1 \le i \le r$ and horizontal morphisms $U(H_1, N_1) \to U(H_2, N_2)$ on $Y$.
\end{lem}
\begin{proof}
Since $N_{1, i}$ and $N_{2, i}$ are nilpotent, we may take the exponent set $\Sigma_i = \{0\}$ in each $z_i$-direction, which satisfies conditions (NID) and (NLD) of \cite[Defn.~1.8]{ShihoLog}. By \cite[Cor.~1.16]{ShihoLog} applied successively in $z_r, z_{r-1}, \ldots, z_1$ over affinoid opens of $S$, together with gluing by uniqueness, we obtain the stated bijection.
\end{proof}

\subsection{Convergent log \texorpdfstring{$F$}{F}-isocrystals and stratifications}\label{sec: convergent crystals as stratified modules}

Let $(Z, M_Z)$ be a fine log scheme separated and of finite type over $k$. Write $(Z / W(k))_{\conv}^{\log}$ for its log convergent site over $(\Spf W(k), \calO_{\Spf W(k)}^\times)$ with strict \'etale topology \cite[\S2]{shiho-rellogconvI}. A locally free convergent log $F$-isocrystal $(\calE, \Phi)$ on $(Z, M_Z) / W(k)$ consists of a locally free crystal $\calE$ of isocoherent modules on enlargements of $(Z, M_Z)$ together with an isomorphism $\Phi : F_Z^* \calE \xrightarrow{\sim} \calE$, where $F_Z$ is the absolute Frobenius of $(Z, M_Z)$ \cite[\S2 and \S5]{shiho-rellogconvI}.

Suppose that there is a closed immersion $i : (Z, M_Z) \hookrightarrow (\mathfrak P, M_{\mathfrak P})$ into a fine log $p$-adic formal scheme separated, topologically of finite type, and formally log smooth over $(\Spf W(k), \calO_{\Spf W(k)}^\times)$. For $m \in \{0, 1, 2\}$, let $\mathfrak P^{(m), \mathrm{ex}}$ be the exactification of the diagonal immersion $i_m : (Z, M_Z) \hookrightarrow (\mathfrak P^{(m)}, M_{\mathfrak P^{(m)}})$ into the $(m+1)$-th log fiber product over $(\Spf W(k), \calO_{\Spf W(k)}^\times)$ \cite[Prop.-Defn.~2.10 and Cor.~2.11]{shiho-rellogconvI}, and put
\[
\calT_m \coloneqq \tub{Z}_{\mathfrak P^{(m)}}^{\log} = (\mathfrak P^{(m), \mathrm{ex}})_\eta,
\]
with canonical projections and diagonal $p_1, p_2 : \calT_1 \to \calT_0$, $p_{ij} : \calT_2 \to \calT_1$ ($1 \le i < j \le 3$), and $\Delta : \calT_0 \to \calT_1$ \cite[Defn.~2.19]{shiho-rellogconvI}. When $i$ is strict, we have $\calT_0 = \tub{Z}_{\mathfrak P}$.

\begin{defn}
A \emph{stratified module with respect to $i$} is a \emph{finite locally free} $\calO_{\calT_0}$-module $L$ equipped with an isomorphism $\varepsilon : p_2^* L \xrightarrow{\sim} p_1^* L$ on $\calT_1$ satisfying
\begin{equation}\label{eq: stratification identities}
\Delta^* \varepsilon = \id_L \quad \text{on } \calT_0, \qquad p_{12}^* \varepsilon \circ p_{23}^* \varepsilon = p_{13}^* \varepsilon \quad \text{on } \calT_2.
\end{equation}
Morphisms $(L, \varepsilon_L) \to (L', \varepsilon_{L'})$ are $\calO_{\calT_0}$-linear maps $h : L \to L'$ satisfying $(p_1^* h) \varepsilon_L = \varepsilon_{L'} (p_2^* h)$ on $\calT_1$.
\end{defn}

\begin{rem}\label{rem: isocrystals and stratifications}
The equivalence of \cite[Prop.~2.21]{shiho-rellogconvI} identifies locally free convergent log isocrystals on $(Z / W(k))_{\conv}^{\log}$ with stratified modules with respect to $i$ as above.
\end{rem}

\begin{eg}\label{eg: logarithmic tube products}
In a charted standard small frame $\mathfrak P = \Spf R_0$ with coordinates $t_1, \ldots, t_r, w_1, \ldots, w_s$, put $f = t_1 \cdots t_r$, $Z = V(\bar f)$, and $M_Z = \iota^* M_{\overline X}$. The strict immersion $(Z, M_Z) \hookrightarrow (\mathfrak P, M_{\mathfrak P})$ has exactification $\Spf \widehat{R_0}^{\,(p, f)}$, whose generic fiber $\calT_0 = \tub{Z}_{\mathfrak P} = \{x \in \mathfrak P_\eta : |f(x)| < 1\}^{\circ}$ is exhausted by the rational affinoids
\[
\calT_{0, \rho} = \{x \in \mathfrak P_\eta : |f(x)| \le \rho\} \qquad \bigl(\rho \in |p|^{\QQ} \cap (0, 1)\bigr).
\]
On $\mathfrak P^{(1)}$, write $t'_i, w'_j$ for the coordinates of the second factor. In the chart construction in the proof of \cite[Prop.-Defn.~2.10]{shiho-rellogconvI}, the differences of the two copies of each boundary generator become units. In multiplicative notation these units are $q_i = 1 + U_i$ satisfying $t'_i = t_i q_i$, and we set $V_j = w'_j - w_j$. By formal \'etaleness, the coordinate ring of $\mathfrak P^{(1), \mathrm{ex}}$ is $\varprojlim_{n \ge 1} R_0[U_1, \ldots, U_r, V_1, \ldots, V_s] / (p, f, U_1, \ldots, U_r, V_1, \ldots, V_s)^n$. Thus $p_1$ induces an identification
\[
\calT_1 \simeq \calT_0 \times \D_{K_0}^{r+s}(1), \qquad p_2^* t_i = (p_1^* t_i)(1 + U_i), \qquad p_2^* w_j = p_1^* w_j + V_j,
\]
and $|1 + U_i| = 1$ implies $|p_2^* f| = |p_1^* f|$ everywhere on $\calT_1$. Similarly, $\calT_2 \simeq \calT_0 \times \D_{K_0}^{2(r+s)}(1)$ in coordinates $\{U_{12, i}, U_{13, i}, V_{12, j}, V_{13, j}\}$, with $1 + U_{13, i} = (1 + U_{12, i})(1 + U_{23, i})$ and $V_{13, j} = V_{12, j} + V_{23, j}$.
\end{eg}

With notation as in Example~\ref{eg: logarithmic tube products}, $\calI = (U_1, \ldots, U_r, V_1, \ldots, V_s)$ is the ideal sheaf of $\Delta : \calT_0 \hookrightarrow \calT_1$, so $\calI / \calI^2 \xrightarrow{\sim} \Omega^1_{\mathfrak P_\eta / K_0}(\log Q_\eta)|_{\calT_0}$ via $[U_i] \mapsto d\log t_i$ and $[V_j] \mapsto dw_j$. Restriction of a stratified module $(L, \varepsilon)$ to the first infinitesimal neighborhood of $\Delta$ gives an integrable logarithmic connection $\nabla(e) = [\varepsilon(p_2^* e) - p_1^* e]$ \cite[Lem.~2.22]{shiho-rellogconvI}. Conversely, on the formal completion $\widehat{\calT}_1$ along $\Delta$, any integrable logarithmic connection $(L, \nabla)$ on $\calT_0$ determines a unique formal stratification $\varepsilon^{\mathrm{for}} : \widehat{p_2^* L} \xrightarrow{\sim} \widehat{p_1^* L}$ \cite[Rem.~1.2.4 and Prop.~1.2.7]{Shiho-II}, given explicitly by
\begin{equation}\label{eq: formal logarithmic Taylor formula}
\varepsilon^{\mathrm{for}}(p_2^* v) = \sum_{I \in \NN^r, \, J \in \NN^s} \frac{U^I V^J}{I! J!} \, p_1^*\!\left(\left[\prod_{i=1}^r \prod_{a=0}^{I_i - 1} \bigl(\nabla_{t_i \partial_{t_i}} - a \, \id_L\bigr)\right] \left[\prod_{j=1}^s \nabla_{\partial_{w_j}}^{J_j}\right](v)\right).
\end{equation}

We say that a log-$\nabla$-module $(L, \nabla)$ on $\calT_0$ along $V(t_1 \cdots t_r)$ is \emph{convergent} (or a \emph{convergent logarithmic connection}) if $\varepsilon^{\mathrm{for}}$ extends to a stratification $\varepsilon : p_2^* L \xrightarrow{\sim} p_1^* L$ on $\calT_1$. A Frobenius structure implies convergence on $\calT_1$, by Dwork's trick:

\begin{prop}\label{prop: Dwork trick}
In the setting of Example~\ref{eg: logarithmic tube products}, let $(L, \nabla)$ be a finite locally free log-$\nabla$-module on $\calT_0$ along $V(t_1 \cdots t_r)$, let $\sigma : R_0 \to R_0$ be a Frobenius lift satisfying $\sigma(t_i) = t_i^p$ for $1 \le i \le r$, and suppose that there is a horizontal isomorphism
\[
\Phi : \sigma^* L \xrightarrow{\sim} L
\]
over $\calT_0$. Then the formal stratification \eqref{eq: formal logarithmic Taylor formula} extends to a stratification $\varepsilon : p_2^* L \xrightarrow{\sim} p_1^* L$ on $\calT_1$ compatible with $\Phi$. In particular, $(L, \nabla, \Phi)$ defines a locally free convergent log $F$-isocrystal on $(Z, M_Z) / W(k)$.
\end{prop}
\begin{proof}
On $\calT_{0, |p|} = \{|f| \le |p|\}$, the connection operators $\nabla_{t_i \partial_{t_i}}$ and $\nabla_{\partial_{w_j}}$ are bounded, so \eqref{eq: formal logarithmic Taylor formula} converges on $\calT_{0, |p|} \times \{|U_i|, |V_j| \le A\}$ for small $A \in |p|^{\QQ} \cap (0, 1)$ and gives an analytic isomorphism $\varepsilon_0 : p_2^* L \xrightarrow{\sim} p_1^* L$ over this neighborhood of the diagonal.

For $0 < d < 1$, put $F(d) = \max\{d^p, |p| d\}$. Write $\sigma(w_j) = w_j^p + p h_j$ with $h_j \in R_0$. By formal \'etaleness, we have $(\sigma_\eta, \sigma_\eta)\bigl(\calT_{0, \rho} \times \{|U_i|, |V_j| \le d\}\bigr) \subset \calT_{0, \rho^p} \times \{|U_i|, |V_j| \le F(d)\}$. Given $\rho, d \in |p|^{\QQ} \cap (0, 1)$, choose $n \ge 1$ with $\rho^{p^n} < |p|$ and $F^{\circ n}(d) < A$, and put $\Phi_n = \Phi \circ \sigma^* \Phi \circ \cdots \circ (\sigma^{n-1})^* \Phi : (\sigma^n)^* L \xrightarrow{\sim} L$. Then
\[
\varepsilon_{\rho, d} = (p_1^* \Phi_n) \circ (\sigma_\eta^n, \sigma_\eta^n)^* \varepsilon_0 \circ (p_2^* \Phi_n)^{-1} : p_2^* L \xrightarrow{\sim} p_1^* L
\]
is an analytic isomorphism on $\calT_{0, \rho} \times \{|U_i|, |V_j| \le d\}$ whose formal expansion along $U = V = 0$ agrees with $\varepsilon^{\mathrm{for}}$ by horizontality of $\Phi_n$. An analytic function on each of these closed polydiscs is determined by its Taylor coefficients in $(U, V)$. Thus the isomorphisms $\varepsilon_{\rho, d}$ agree on overlaps and satisfy the cocycle identity on the triple product, where both composites have the same formal expansion. Compatibility with $\Phi$ follows in the same way, and Remark~\ref{rem: isocrystals and stratifications} gives the convergent log $F$-isocrystal.
\end{proof}

\begin{rem}\label{rem: convergent and crystalline Frobenius isocrystals}
Let $(\mathfrak P, M_{\mathfrak P})$ and $\sigma$ be as in Proposition~\ref{prop: Dwork trick}. Let $i : Y \hookrightarrow \mathfrak P_k$ be a closed immersion, with pullback log structure $M_Y$. If $i$ is defined by a regular sequence, then the functor defined as in \cite[\S3.1, pp.~138--139]{Shiho-II} from locally free convergent log $F$-isocrystals on $(Y, M_Y) / W(k)$ to $F$-isocrystals on the absolute log-crystalline site $(Y, M_Y)_{\CRIS}$ \cite[Defn.~B.19]{du-liu-moon-shimizu-purity-F-crystal} is an equivalence. To see this, choose $g_1, \ldots, g_c \in R_0$ whose reductions modulo $p$ form a regular sequence defining $Y$. Since $(Y, M_Y) \hookrightarrow (\mathfrak P, M_{\mathfrak P})$ is strict, the ring $D$ of its $p$-complete log PD envelope is the $p$-complete PD envelope of $(p, g_1, \ldots, g_c) \subset R_0$. For $q = p^a$ with $a \ge 1$, put
\[
R_q = R_0\langle v_1, \ldots, v_c\rangle / (p v_1 - g_1^q, \ldots, p v_c - g_c^q).
\]
Since the reductions of $g_1, \ldots, g_c$ form a regular sequence in $R_0 / p R_0$, the ring $R_q$ is $p$-torsion-free and $\sigma^a(g_j) \in (p, g_j^q) R_q = p R_q$ for every $j$. There is a pair of homomorphisms $R_q \xrightarrow{\mathrm{can}} D \xrightarrow{\psi_q} R_q$, where $\mathrm{can}$ sends $v_j$ to $(q! / p) \gamma_q(g_j)$ and $\psi_q$ is induced by $\sigma^a$ and the universal property of $D$ using the canonical PD structure on $p R_q$.

The resulting stratified module admits a lattice as in the proof of \cite[Lem.~3.34]{du-liu-moon-shimizu-purity-F-crystal} (see also \cite[Lem.~3.21]{Inoue}) and hence defines a crystalline isocrystal by \cite[Prop.~B.25]{du-liu-moon-shimizu-purity-F-crystal}. Write $\sigma_D$ for the endomorphism of $D$ induced by $\sigma$. For the restriction $\iota_q : R_{pq} \to R_q$, we have $\iota_q \circ \psi_{pq} = \psi_q \circ \sigma_D$. Thus Frobenius identifies the restrictions of the pullbacks along the $\psi_q$ on the affinoids $(\Spf R_q)_\eta$, which exhaust $\tub{Y}_{\mathfrak P}$, as in \cite[Prop.~B.32]{du-liu-moon-shimizu-purity-F-crystal}. Moreover $(\psi_q \circ \mathrm{can})_\eta$ is the restriction of $\sigma_\eta^a$ to $(\Spf R_q)_\eta$. These also hold on the double and triple log products and are compatible with projections. The Frobenius structures then show that both compositions are isomorphic to the identity of stratified modules.

Moreover, for morphisms between log schemes fitting into the setup above, the equivalence commutes with pullback: both categories can be described as stratified modules, using \cite[Constr.~B.6 and Prop.~B.7]{du-liu-moon-shimizu-purity-F-crystal} when the morphism is not strict.
\end{rem}

Let $\mathfrak P = \Spf R_0$ be an affine $p$-adic formal scheme, topologically of finite type and formally smooth over $W(k)$, with a formally \'etale chart $W(k)\langle T_1, \ldots, T_q\rangle \to R_0$. Let $p_1, p_2$ be the two projections from the tube of the diagonal
\[
\calT_1 = \tub{\Delta_{\mathfrak P_k}}_{\mathfrak P \times_{\Spf W(k)} \mathfrak P}
\]
to $\mathfrak P_\eta$, and put $V_i = p_2^* T_i - p_1^* T_i$. Via $p_1$ and the coordinates $V_1, \ldots, V_q$, we identify $\calT_1$ with $\mathfrak P_\eta \times \D_{K_0}^q(1)$. Let $f \in R_0$ lift an element $\bar f \in R_0 / p R_0$ cutting out an effective Cartier divisor on $\mathfrak P_k$. For $0 < \lambda < 1$, recall that $C_\lambda(f) = \{x \in \mathfrak P_\eta : \lambda < |f(x)| < 1\}^{\circ}$. The next lemma gives a domain of convergence for the formal stratification of a differential module with Frobenius structure on $C_\lambda(f)$.

First, by formal \'etaleness of the chart, $T_i \mapsto T_i + V_i$ extends uniquely to a $W(k)$-algebra homomorphism $R_0 \to R_0[[V_1, \ldots, V_q]]$ reducing to the identity modulo $(V_1, \ldots, V_q)$. After inverting $p$, the coefficient of $V^J$ in the image of $a \in R_0$ is $\partial_T^J a / J!$, giving the convergent expansion on $\calT_1$:
\begin{equation}\label{eq: scalar expansion along the diagonal}
p_2^* a = \sum_{J \in \NN^q} p_1^*\!\left(\frac{\partial_T^J a}{J!}\right) V^J.
\end{equation}
Since the constant term is $p_1^* a$, we have $|p_2^* a - p_1^* a| \le \max_i |V_i|$ on $\calT_1$. For $a = f$, it follows that $|p_2^* f(x)| = |p_1^* f(x)|$ whenever $\max_i |V_i(x)| < |p_1^* f(x)|$. In particular, if $p_1(x) \in C_\lambda(f)$ and $\max_i |V_i(x)| \le \lambda$, then $p_2(x) \in C_\lambda(f)$ as well.

Let $(M, \nabla)$ be a differential module on an analytic open $Y \subset \mathfrak P_\eta$. Put $\calT_{1, Y} = p_1^{-1}(Y) \cap p_2^{-1}(Y)$, let $\widehat{\calT}_{1, Y}$ be its formal completion along the diagonal $\Delta(Y)$ (defined by $V_1 = \cdots = V_q = 0$), and write $\widehat{p_i^* M}$ for the formal completion of $p_i^* M$ along $\Delta(Y)$. For $D_i = \nabla_{\partial / \partial T_i}$ and a local section $v$ of $M$, define the formal stratification on $\widehat{\calT}_{1, Y}$ by
\begin{equation}\label{eq: formal Taylor formula}
\varepsilon^{\mathrm{for}} : \widehat{p_2^* M} \xrightarrow{\sim} \widehat{p_1^* M},
\qquad
\varepsilon^{\mathrm{for}}(p_2^* v) = \sum_{J \in \NN^q} \frac{V^J}{J!} \, p_1^*\!\left(D_1^{J_1} \cdots D_q^{J_q} v\right).
\end{equation}
When $Y = C_{\xi_0}(f)$ and $(M, \nabla)$ carries a Frobenius structure, the next lemma shows that for each $d \in |p|^{\QQ} \cap (0, 1)$, the formal stratification \eqref{eq: formal Taylor formula} extends to $\{x \in \calT_{1, C_\xi(f)} : \max_i |V_i(x)| \le d\}$ for some $\xi \in [\xi_0, 1)$ depending on $d$.

\begin{lem}\label{lem: Taylor comparison near the outer boundary}
Fix $0 < \xi_0 < 1$, let $(M, \nabla)$ be a differential module on $C_{\xi_0}(f)$, let $\sigma : R_0 \to R_0$ be a Frobenius lift, and suppose that for some $\xi_1 \in [\xi_0, 1)$ satisfying $\xi_1^p > \max\{\xi_0, |p|\}$ there is a horizontal isomorphism
\[
\Phi : (\sigma_\eta|_{C_{\xi_1}(f)})^* M \xrightarrow{\sim} M|_{C_{\xi_1}(f)}.
\]
Then for every $d \in |p|^{\QQ} \cap (0, 1)$, there exists $\xi \in [\xi_0, 1)$ such that the formal stratification \eqref{eq: formal Taylor formula} extends to
\[
\calT_{\xi, d} = \bigl\{x \in \calT_{1, C_\xi(f)} : |V_i(x)| \le d \text{ for } 1 \le i \le q\bigr\}
\]
as a horizontal isomorphism $\varepsilon : p_2^* M \xrightarrow{\sim} p_1^* M$ satisfying $\Delta^* \varepsilon = \id_M$ and the cocycle identity.

In particular, for any $d \in (0, 1)$, there exists $\xi \in [\xi_0, 1)$ with the following property. Let $\mathfrak P'$ be a $p$-adic formal $W(k)$-scheme locally topologically of finite type, let $a, c : \mathfrak P' \to \mathfrak P$ be formal morphisms over the same endomorphism of $W(k)$ with the same reduction modulo $p$, and let $V \subset \mathfrak P'_\eta$ be an analytic open satisfying $a_\eta(V), c_\eta(V) \subset C_\xi(f)$ and $|a^* T_i - c^* T_i| \le d$ on $V$ for $1 \le i \le q$. Then pullback of $\varepsilon$ along $(a_\eta, c_\eta)$ defines a horizontal isomorphism
\[
\epsilon_{a, c} : c_\eta^* M|_V \xrightarrow{\sim} a_\eta^* M|_V.
\]
\end{lem}
\begin{proof}
Keep $F(e) = \max\{|p| e, e^p\}$, and choose $d', b \in |p|^{\QQ}$ with $\max\{d, \xi_1\} < b^p < b < 1$ and $d < d' < b^p$. On $K = \{b^p \le |f| \le b\}$, the operators $D_i$ are bounded, so \eqref{eq: formal Taylor formula} and its inverse converge for $|V_i| \le e_0$ ($0 < e_0 < b^p$) to an isomorphism $\varepsilon_0$. Choose $N \ge 1$ with $F^{\circ N}(d') < e_0$, choose $\xi \in (b^{p^{-(N-1)}}, 1)$, and set $K_n = \{(b^p)^{p^{-n}} \le |f| \le b^{p^{-n}}\}$ for any $n \ge N$, whose intersections with $C_\xi(f)$ cover $C_\xi(f)$. Since $(b^p)^p > \xi_1^p > |p|$ and $\sigma(f) \equiv f^p \pmod p$, we have $\sigma_\eta^n(K_n) \subset K$ for every $n \ge N$, while $p_1(x) \in K_n$ and $|V_i(x)| \le d' < b^p$ imply $p_2(x) \in K_n$ and $|V_i(\sigma_\eta^n(x))| \le F^{\circ n}(d') < e_0$. As in the proof of \cite[Thm.~2.5.7]{BerthelotRigid}, pulling $\varepsilon_0$ back via the $n$-th Frobenius composite $\Phi_n$ proves convergence of \eqref{eq: formal Taylor formula} on $\calT_{\xi, d}$ and the cocycle identity \eqref{eq: stratification identities}.
\end{proof}

More generally, let $a, c : V \to Y$ be two morphisms over the same endomorphism of $K_0$. Suppose $(a, c)$ factors through an analytic subdomain of $\calT_{1, Y}$ on which the formal stratification extends to $\varepsilon$. Its pullback is
\begin{equation}\label{eq: evaluated stratification}
\epsilon_{a, c} = (a, c)^* \varepsilon : c^* M \xrightarrow{\sim} a^* M.
\end{equation}
Put $\delta_i = c^* T_i - a^* T_i$. Write $\pi$ for the projection of the closed unit polydisc $V \times_{K_0} \mathbb B_{K_0}^q$ to $V$ and $\lambda_1, \ldots, \lambda_q$ for its coordinates over $V$. In the coordinates $(p_1, V_1, \ldots, V_q)$ of the diagonal tube, define
\[
\beta : V \times_{K_0} \mathbb B_{K_0}^q \to \calT_1, \qquad p_1 \circ \beta = a \circ \pi, \qquad \beta^* V_i = \lambda_i \pi^* \delta_i.
\]
Suppose $\beta$ factors through the domain of convergence of $\varepsilon$ in $\calT_{1, Y}$. Its restriction to $\lambda_1 = \cdots = \lambda_q = 1$ is $(a, c)$. For any section $v$ of $M$ on a neighborhood of the image of $p_2 \circ \beta$, pulling back \eqref{eq: formal Taylor formula} and evaluating at $\lambda_1 = \cdots = \lambda_q = 1$ gives
\[
\epsilon_{a, c}(c^* v) = \sum_{J \in \NN^q} \frac{\delta^J}{J!} \, a^*\!\left(D_1^{J_1} \cdots D_q^{J_q} v\right).
\]

Similarly, for $(L, \nabla)$ as in Proposition~\ref{prop: Dwork trick}, let $a, c : V \to \calT_0$ and fix a lift $\ell : V \to \calT_1$ with $p_1 \circ \ell = a$ and $p_2 \circ \ell = c$. Put $q_i(a, c) = \ell^*(1 + U_i)$, so that $c^* t_i = (a^* t_i) q_i(a, c)$. Pullback of $\varepsilon$ along $\ell$ gives
\begin{equation}\label{eq: evaluated logarithmic stratification}
\epsilon_{a, c} = \ell^* \varepsilon : c^* L \xrightarrow{\sim} a^* L, \qquad
U_i \longmapsto q_i(a, c) - 1, \qquad V_j \longmapsto c^* w_j - a^* w_j.
\end{equation}
On $V \times_{K_0} \mathbb B_{K_0}^{r+s}$, write $\lambda_1, \ldots, \lambda_r, \mu_1, \ldots, \mu_s$ for the coordinates over $V$ and $\pi$ for the projection to $V$. The coordinates of Example~\ref{eg: logarithmic tube products} define $\beta_\ell : V \times_{K_0} \mathbb B_{K_0}^{r+s} \to \calT_1$ by
\[
p_1 \circ \beta_\ell = a \circ \pi, \qquad
\beta_\ell^* U_i = \lambda_i \pi^*(\ell^* U_i), \qquad
\beta_\ell^* V_j = \mu_j \pi^*(\ell^* V_j).
\]
By Proposition~\ref{prop: Dwork trick}, $\varepsilon$ is defined on all of $\calT_1$, and setting $\lambda_i = \mu_j = 1$ recovers $\ell$. Thus, for any section of $L$ on a neighborhood of the image of $p_2 \circ \beta_\ell$, pulling back \eqref{eq: formal logarithmic Taylor formula} and evaluating at $\lambda_i = \mu_j = 1$ computes $\epsilon_{a, c}$.

For the diagonal lift of $(a, a)$, \eqref{eq: stratification identities} gives $\epsilon_{a, a} = \id$. Given a lift of $(a, b, c)$ to $\calT_2$, evaluating \eqref{eq: stratification identities} along its three projections to $\calT_1$ gives $\epsilon_{a, b} \circ \epsilon_{b, c} = \epsilon_{a, c}$, with $q_i(a, c) = q_i(a, b) q_i(b, c)$ in the logarithmic case. In particular, if $\psi_1$ and $\psi_2$ are two Frobenius lifts on $\mathfrak P$ and $\Phi_{\psi_1} : \psi_1^* M \xrightarrow{\sim} M$ is a Frobenius structure for $\psi_1$, then, on the common domain of $\epsilon_{\psi_1, \psi_2}$ and $\Phi_{\psi_1}$, the induced Frobenius structure for $\psi_2$ is
\begin{equation}\label{eq: change of Frobenius through stratification}
\Phi_{\psi_2} = \Phi_{\psi_1} \circ \epsilon_{\psi_1, \psi_2} : \psi_2^* M \xrightarrow{\sim} M.
\end{equation}

\begin{lem}\label{lem: horizontal naturality of stratifications}
For $i = 1, 2$, let $Y_i$ be an analytic open in the generic fiber of a chart as above, and let $(M_i, \nabla_i)$ be a differential module on $Y_i$. Let $u : Y_2 \to Y_1$ be a morphism over an endomorphism of $K_0$, and let $\kappa : u^* M_1 \to M_2$ be horizontal.

Write $T_1, \ldots, T_q$ for the chart coordinates for $Y_2$, and put $V_j = p_2^* T_j - p_1^* T_j$. Let $W = \Spa(A, A^+) \subset Y_2$ be an affinoid subdomain. For $J \subset \{1, \ldots, q\}$ and $d_j \in |p|^{\QQ} \cap (0, 1)$ ($j \in J$), suppose that the product
\[
\calU = W \times \bigl\{|V_j| \le d_j \ (j \in J), \quad V_j = 0 \ (j \notin J)\bigr\}
\]
lies in $\calT_{1, Y_2}$ in the coordinates $(p_1, V_1, \ldots, V_q)$. Assume that $\varepsilon^{M_2}$ converges on $\calU$ and that $(u \circ p_1, u \circ p_2)$ maps $\calU$ into a domain of convergence of $\varepsilon^{M_1}$. For any morphism $\ell : V \to \calU$, put $a = p_1 \circ \ell$ and $c = p_2 \circ \ell$. Then
\[
(a^* \kappa) \circ \epsilon^{M_1}_{u \circ a, u \circ c}
= \epsilon^{M_2}_{a, c} \circ (c^* \kappa)
: (u \circ c)^* M_1 \longrightarrow a^* M_2.
\]

The same assertion holds for logarithmic connections when $u$ is a log morphism. In this case we form $\calU$ in the coordinates $U_i, V_j$ of Example~\ref{eg: logarithmic tube products}.
\end{lem}

\begin{proof}
It suffices to treat the case $\ell = \id_{\calU}$. By \cite[Prop.~1.2.7 and Cor.~1.2.8]{Shiho-II}, the pullback of the formal stratification of $M_1$ along $u$ coincides with the formal stratification of the pullback connection on $u^* M_1$. For each coordinate derivation $\partial$ on $Y_2$ and every local section $v$ of $u^* M_1$, horizontality of $\kappa$ gives
\[
\kappa\bigl(\nabla^{u^* M_1}_{\partial} v\bigr)
= \nabla^{M_2}_{\partial}\bigl(\kappa(v)\bigr).
\]
By \eqref{eq: formal Taylor formula} (or \eqref{eq: formal logarithmic Taylor formula} in the logarithmic case), the two compositions have the same formal expansion along the diagonal. They agree on $\calU$ by uniqueness of power series expansions on the closed polydisc over $W$.
\end{proof}

\section{Semistable reduction}\label{sec: semistable reduction}

In this section, $k$ is an algebraically closed field of characteristic $p$, and $K_0 = W(k)[1/p]$. We introduce boundary modules and their logarithmic extensions and prove that every boundary module admits a logarithmic extension with nilpotent residues after a generically separable alteration of the base (Theorem~\ref{thm: semistable reduction}).

Suppose first that $\overline X$ is a smooth affine $k$-variety, $Z = V(\bar f) \subset \overline X$ is a principal effective Cartier divisor, and $(\overline X \setminus Z, \overline X, \mathfrak P, i, j)$ is a small frame as in Definition~\ref{def: charted standard small frame}. Write $\mathfrak P = \Spf R_0$ and lift $\bar f$ to $f \in R_0$. For $0 < \xi_0 < 1$, recall the analytic open subspace
\[
C_{\xi_0}(f) = \{x \in \mathfrak P_\eta : \xi_0 < |f(x)| < 1\}^{\circ}.
\]

\begin{defn}\label{def: boundary module}\leavevmode
\begin{enumerate}
\item Fix a Frobenius lift $\sigma : \mathfrak P \to \mathfrak P$. A \emph{$(\varphi, \nabla)$-module on $C_{\xi_0}(f)$} consists of a finite locally free $\calO_{C_{\xi_0}(f)}$-module $M$, an integrable $K_0$-connection
\[
\nabla : M \to M \otimes_{\calO_{C_{\xi_0}(f)}} \bigl(\Omega^1_{\mathfrak P_\eta / K_0}|_{C_{\xi_0}(f)}\bigr),
\]
and a horizontal isomorphism
\[
\Phi : (\sigma_\eta|_{C_{\xi_0'}(f)})^* M \xrightarrow{\sim} M|_{C_{\xi_0'}(f)}
\]
for some $\xi_0' \in (0, 1)$ satisfying $(\xi_0')^p > \max\{\xi_0, |p|\}$. Here $\sigma_\eta(C_{\xi_0'}(f)) \subset C_{\xi_0}(f)$ since $\sigma^* f \equiv f^p \pmod p$. A morphism $u : M \to M'$ of $(\varphi, \nabla)$-modules on $C_{\xi_0}(f)$ is a horizontal $\calO_{C_{\xi_0}(f)}$-linear map satisfying $u \circ \Phi_M = \Phi_{M'} \circ \sigma_\eta^* u$ on some $C_{\xi'}(f)$ where both Frobenius structures are defined and $(\xi')^p > \max\{\xi_0, |p|\}$.
\item The filtered colimit of these categories under restriction as $\xi_0 \to 1^-$ is the category of \emph{boundary modules on $(\overline X, Z)$}. Thus an object is represented by a $(\varphi, \nabla)$-module $M$ on some $C_{\xi_0}(f)$, and for representatives $M$ on $C_{\xi_1}(f)$ and $M'$ on $C_{\xi_2}(f)$, morphisms are given by $\varinjlim_{\xi \to 1^-} \Hom\bigl(M|_{C_\xi(f)}, M'|_{C_\xi(f)}\bigr)$.
\end{enumerate}
\end{defn}

\begin{rem}\label{rem: choice of boundary Frobenius lift}
Up to canonical equivalence, the category of boundary modules on $(\overline X, Z)$ does not depend on the choice of lift $f$ of $\bar f$, on replacing $f$ by $v f^n$ ($v \in R_0^\times$, $n \ge 1$), or on the choice of Frobenius lift $\sigma$ on $\mathfrak P$. This follows from Lemma~\ref{lem: Taylor comparison near the outer boundary} and \eqref{eq: change of Frobenius through stratification}. In Proposition~\ref{prop: pullback of boundary modules}, we verify that it is also independent of the choice of formal lift $\mathfrak P$ and chart, and extends by Zariski descent to any smooth $k$-variety $\overline X$ with an effective Cartier divisor $Z$.
\end{rem}

\begin{rem}
Definition~\ref{def: boundary module} formalizes what Kedlaya refers to informally in \cite[Rem.~2.4.5]{KedIV} as ``modules with Frobenius and connection concentrated on $Z$''.
\end{rem}

Suppose the small frame is charted standard as in Definition~\ref{def: charted standard small frame}, with $f = t_1 \cdots t_r$ and $Z = V(\bar f)$ (we refer to $t_1, \ldots, t_r$ and their reductions in $\overline X$ as the \emph{boundary coordinates}). For $T = \overline X$, $D = Z$, and $\iota : D \hookrightarrow T$, write $D^{\log} = (D, M_D)$ with $M_D = \iota^* M_{T, D} = \iota^* M_{\overline X}$. By \S\ref{sec: convergent crystals as stratified modules} and Proposition~\ref{prop: Dwork trick}, a locally free convergent log $F$-isocrystal $\calE$ on $(D, M_D) / W(k)$ corresponds to a finite locally free log-$\nabla$-module $L(\calE)$ on $\tub{D}_{\mathfrak P} = \{|f| < 1\}^{\circ}$ along $V(f)$ equipped with a horizontal Frobenius structure. Unless stated otherwise, we equip $\mathfrak P$ with the Frobenius lift sending $t_i \mapsto t_i^p$.

\begin{defn}\label{def: logarithmic boundary extension}
Let $(T, D)$ be as above, and let $M$ be a boundary module on $(T, D)$. A \emph{logarithmic extension} of $M$ along $D$ is a locally free convergent log $F$-isocrystal $\calE$ on $(D, M_D) / W(k)$ together with a horizontal isomorphism
\begin{equation}\label{eq: boundary extension comparison}
c : L(\calE)|_{C_\xi(f)} \xrightarrow{\sim} M|_{C_\xi(f)}
\end{equation}
on some $C_\xi(f)$ with $0 < \xi < 1$. We require $c$ to be an isomorphism of boundary modules, where $L(\calE)|_{C_\xi(f)}$ carries the Frobenius structure induced by $\calE$. It follows from Remark~\ref{rem: choice of boundary Frobenius lift} that for any other Frobenius lift $\sigma$ on $\mathfrak P$, the induced Frobenius structures $\Phi_{L(\calE), \sigma}$ and $\Phi_{M, \sigma}$ satisfy
\[
c \circ \Phi_{L(\calE), \sigma} = \Phi_{M, \sigma} \circ \sigma_\eta^* c
\]
on some $C_{\xi'}(f)$ with $(\xi')^p > \max\{\xi, |p|\}$.
\end{defn}

\begin{rem}\label{lem: whole tube Frobenius nilpotent residues}\leavevmode
\begin{enumerate}
\item Let $\overline X$ be a smooth $k$-variety and $Z \subset \overline X$ an effective Cartier divisor. Around any $x \in \overline X$, choose an affine open $U \subset \overline X$ on which $Z \cap U$ is principal and $U$ admits an \'etale map to $\Aff_k^n$, taking local equations of the components of $Z_{\red}$ through $x$ as the boundary coordinates when $Z_{\red}$ has simple normal crossings. Compatible lifts of the chart over $W(k)/p^m$ ($m \ge 1$) define a formally \'etale map $\mathfrak P \to \Spf W(k)\langle x_1, \ldots, x_n\rangle$ with $\mathfrak P_k = U$, as in the proof of \cite[Prop.~2.4.3]{Shiho-II}. This gives a small frame $(U \setminus Z, U, \mathfrak P, i, j)$, which is a charted standard small frame when $Z_{\red}$ has simple normal crossings.

Once Proposition~\ref{prop: pullback of boundary modules} is established below, applying it to $\id_{\overline X}$ identifies boundary modules on $(\overline X, Z)$ with those on $(\overline X, Z_{\red})$. When $Z_{\red}$ has simple normal crossings, a logarithmic extension of $M$ on $(\overline X, Z_{\red})$ consists of a locally free convergent log $F$-isocrystal $\calE$ on $(Z_{\red}, M_{Z_{\red}}) / W(k)$ together with local comparisons \eqref{eq: boundary extension comparison} that agree on overlaps as morphisms of boundary modules.
\item Let $L$ be a finite locally free log-$\nabla$-module on $\tub{D}_{\mathfrak P}$ in a charted standard small frame with boundary coordinates $t_1, \ldots, t_r$. If a Frobenius lift $\sigma$ with $\sigma(t_i) = t_i^p$ admits a horizontal isomorphism $\Phi : \sigma^* L \xrightarrow{\sim} L$ over $\tub{D}_{\mathfrak P}$, then every residue of $L$ is nilpotent (cf.\ \cite[Rem.~7.1.4]{KedI}).
\end{enumerate}
\end{rem}

\begin{thm}\label{thm: semistable reduction}
Let $\overline X$ be a smooth $k$-variety, let $Z \subset \overline X$ be an effective Cartier divisor, and let $M$ be a boundary module on $(\overline X, Z)$. There exists a generically separable alteration $g : T \to \overline X$ such that $T$ is smooth, $D = (g^{-1} Z)_{\red}$ is a simple normal crossings divisor, and $g^* M$ admits a logarithmic extension along $D$.
\end{thm}

\subsection{Pullback and gluing of boundary modules}

\begin{prop}\label{prop: pullback of boundary modules}
Let $g : Y \to \overline X$ be a morphism of smooth $k$-schemes, and let $Z \subset \overline X$ be an effective Cartier divisor. Assume that $g^{-1} Z = Y \times_{\overline X} Z$ is an effective Cartier divisor, and put $D = (g^{-1} Z)_{\red}$.
\begin{enumerate}
\item\label{item: pbm-1} Pullback along $g$ defines a functor from boundary modules on $(\overline X, Z)$ to boundary modules on $(Y, D)$. Explicitly, choose affine opens $V \subset Y$ and $U \subset \overline X$ with $g(V) \subset U$ and local equations $\bar h, \bar f$ for $D \cap V$ and $Z \cap U$. Choose smooth affine formal $W(k)$-schemes $\mathfrak P_Y, \mathfrak P_X$ with $(\mathfrak P_Y)_k \simeq V$ and $(\mathfrak P_X)_k \simeq U$, a formal lift $\widetilde g : \mathfrak P_Y \to \mathfrak P_X$ of $g|_V$, lifts $f, h$ of $\bar f, \bar h$, and Frobenius lifts $\sigma_X, \sigma_Y$. If $M$ is defined on $C_{\xi_0}(f)$, there exists $\xi \in (0, 1)$ such that $\widetilde g_\eta(C_\xi(h)) \subset C_{\xi_0}(f)$. Then $g^* M$ is represented on $C_\xi(h)$ by $(\widetilde g_\eta|_{C_\xi(h)})^* M$ with the pullback connection, and for some $\xi_1 \in (0, 1)$ satisfying $\xi_1^p > \max\{\xi, |p|\}$, its Frobenius structure on $C_{\xi_1}(h)$ is $\widetilde g_\eta^* \Phi_M \circ \epsilon_{\sigma_X \widetilde g, \widetilde g \sigma_Y}$, with $\epsilon_{\sigma_X \widetilde g, \widetilde g \sigma_Y}$ as in \eqref{eq: evaluated stratification}.
\item\label{item: pbm-2} For two formal lifts $u, v : \mathfrak P_Y \to \mathfrak P_X$ of $g|_V$, the isomorphism $\epsilon_{u, v} : v_\eta^* M \xrightarrow{\sim} u_\eta^* M$ of \eqref{eq: evaluated stratification} identifies the representatives in~\textup{(\ref{item: pbm-1})} on a common $C_\xi(h)$ compatibly with Frobenius. In particular, taking $g = \id$ shows that two smooth formal lifts of the same affine pair define canonically equivalent categories.
\item\label{item: pbm-3} Let $\overline X = \bigcup_a U_a$ be a finite Zariski open cover. Boundary modules $M_a$ on $(U_a, Z \cap U_a)$ with isomorphisms
\[
c_{ab} : M_b|_{U_a \cap U_b} \xrightarrow{\sim} M_a|_{U_a \cap U_b}, \qquad c_{aa} = \id, \qquad c_{ab} c_{bc} = c_{ac}
\]
glue uniquely (up to unique isomorphism) to a boundary module on $(\overline X, Z)$, and morphisms satisfy Zariski descent as well.
\end{enumerate}
\end{prop}
\begin{proof}
For~\textup{(\ref{item: pbm-1})}, write $\mathfrak P_X = \Spf R_{X, 0}$ and $\mathfrak P_Y = \Spf R_{Y, 0}$, and lift $g|_V$ to $\widetilde g : \mathfrak P_Y \to \mathfrak P_X$ by formal smoothness. Since $(g^{-1} Z)_{\red} = D$, the ideals $(g^* \bar f)$ and $(\bar h)$ in $\calO(V)$ have the same radical, so $(g^* \bar f)^{m_1} \in (\bar h)$ and $\bar h^{m_2} \in (g^* \bar f)$ for some integers $m_1, m_2 \ge 1$. At every rank-one point of $\mathfrak P_{Y, \eta}$, these relations give
\[
|\widetilde g^* f|^{m_1} \le \max\{|h|, |p|\}, \qquad
|h|^{m_2} \le \max\{|\widetilde g^* f|, |p|\}.
\]
Given $0 < \lambda < 1$, choose $0 < \xi < 1$ with $\xi^{m_2} > \max\{\lambda, |p|\}$. On $C_\xi(h)$ we then have $\lambda < |h|^{m_2} \le |\widetilde g^* f| \le |h|^{1/m_1} < 1$, so $\widetilde g_\eta(C_\xi(h)) \subset C_\lambda(f)$. 

For~\textup{(\ref{item: pbm-2})}, cover $\mathfrak P_X$ by finitely many affine open formal subschemes admitting formally \'etale charts. Choose $\lambda \in (0, 1)$ such that $\lambda^p$ exceeds $|p|$ and the lower bounds for $\Phi_M$ and for Lemma~\ref{lem: Taylor comparison near the outer boundary} at $d = |p|$ in all these charts. By the preceding estimate, $u_\eta$ and $v_\eta$ map $C_\xi(h)$ into $C_\lambda(f)$ for $\xi$ sufficiently close to $1$. Since $u \equiv v \pmod p$, the lemma gives $\epsilon_{u, v}$ locally on $C_\xi(h)$.

Choose $\xi_1 \in (0, 1)$ with $\xi_1^p > \max\{\xi, |p|\}$. Then $\sigma_{Y, \eta}$ maps $C_{\xi_1}(h)$ into $C_\xi(h)$, and $\sigma_{X, \eta}$ maps $C_\lambda(f)$ into $C_{\lambda^p}(f)$. For $\widetilde g = u, v$, the composites $\sigma_X \widetilde g$ and $\widetilde g \sigma_Y$ agree modulo $p$ and both send $C_{\xi_1}(h)$ into $C_{\lambda^p}(f)$ on generic fibers. Thus the formula in~\textup{(\ref{item: pbm-1})} defines $\Phi_u$ and $\Phi_v$ on $C_{\xi_1}(h)$. By \eqref{eq: scalar expansion along the diagonal}, $(\sigma_{X, \eta}, \sigma_{X, \eta})$ maps $\calT_{\lambda, |p|}$ into $\calT_{\lambda^p, |p|}$. Applying Lemma~\ref{lem: horizontal naturality of stratifications} to $\Phi_M$ and using \eqref{eq: stratification identities}, we obtain $\epsilon_{u, v} \Phi_v = \Phi_u (\sigma_{Y, \eta})^* \epsilon_{u, v}$. Compatibility with composition and with changes of Frobenius lift follows from the same identities and \eqref{eq: change of Frobenius through stratification}.

On the overlap of two such charts, write $T_1, \ldots, T_q$ and $T'_1, \ldots, T'_q$ for their coordinates, respectively. Applying \eqref{eq: scalar expansion along the diagonal} to the $T'_j$ and symmetrically to the $T_i$ gives $\max_j |V'_j| = \max_i |V_i|$ on $\calT_1$. Thus both charts define the same $\calT_{\lambda, |p|}$. For each affinoid subdomain $W$ of $C_\lambda(f)$ in the overlap, $p_1^{-1}(W) \cap \calT_{\lambda, |p|}$ is the product $W \times \{|V_i| \le |p| \text{ for } 1 \le i \le q\}$ in the coordinates $(p_1, V_1, \ldots, V_q)$, since $\lambda > |p|$. By Lemma~\ref{lem: horizontal naturality of stratifications} applied to the identity on the overlap with these two coordinate systems and $\kappa = \id_M$, the two stratifications agree on this product. Hence the local isomorphisms $\epsilon_{u, v}$ agree on overlaps.

For~\textup{(\ref{item: pbm-3})}, on each affine open $U \subset \overline X$ where $Z \cap U$ is principal, refine $\{U \cap U_a\}$ by a finite principal open cover. Fix a smooth affine formal lift of $U$, a lift $f$ of a local equation of $Z \cap U$, and a Frobenius lift $\sigma$. By~\textup{(\ref{item: pbm-2})}, we may represent the restrictions of the $M_a$ on the corresponding open formal subschemes, which are preserved by $\sigma$. Since the cover is finite, we may choose $\xi \in (0, 1)$ so that the $c_{ab}$ are defined on the induced overlaps in $C_\xi(f)$ and satisfy the cocycle condition on the triple overlaps. The modules with connection thus glue on $C_\xi(f)$, and their Frobenius structures glue on $C_{\xi'}(f)$ for $\xi' \in (0, 1)$ sufficiently close to $1$. The same argument applies to morphisms.
\end{proof}

In particular, let $g : Y \to \overline X$ be an alteration with $Y$ smooth over $k$. On each connected component of $Y$, the pullback of a local equation of $Z$ is nonzero and hence a non-zero-divisor, so $Y \times_{\overline X} Z$ is an effective Cartier divisor. Proposition~\ref{prop: pullback of boundary modules} thus defines the pullback boundary module $g^* M$ on $(Y, D)$, where $D = (Y \times_{\overline X} Z)_{\red}$ (and similarly along any smooth closed subscheme meeting $Z$ properly). By \cite[Thm.~4.1 and Rem.~4.2]{dJong}, one can choose such an alteration to be generically \'etale with $D$ a simple normal crossings divisor.

\begin{lem}\label{lem: Frobenius propagation of a comparison}
Let $\psi$ be a Frobenius lift on $\Spf A_0$, and suppose $\psi^* w = w^p$ for some $w \in A_0$. For $\xi \in (0, 1)$, put $E_\xi = C_\xi(w)$. Let $L$ and $M$ be differential modules on $E_\xi$ equipped with horizontal Frobenius isomorphisms $\Phi_L : \psi_\eta^* L \xrightarrow{\sim} L$ and $\Phi_M : \psi_\eta^* M \xrightarrow{\sim} M$ on $E_{\xi^{1/p}}$. For $\rho \in (\xi^{1/p}, 1)$, any horizontal isomorphism $c : L|_U \xrightarrow{\sim} M|_U$ on $U = \{\xi < |w| < \rho\}^{\circ}$ compatible with Frobenius on $U \cap \psi_\eta^{-1}(U)$ extends uniquely to a horizontal isomorphism on $E_\xi$ compatible with Frobenius on $E_{\xi^{1/p}}$.
\end{lem}
\begin{proof}
Since $\psi^* w = w^p$ and $\rho > \xi^{1/p}$, the open subspaces $U_j = \psi_\eta^{-j}(U) = \{\xi^{1/p^j} < |w| < \rho^{1/p^j}\}^{\circ}$ ($j \ge 0$) cover $E_\xi$. Define horizontal isomorphisms $c_j : L|_{U_j} \xrightarrow{\sim} M|_{U_j}$ inductively by $c_0 = c$ and $c_{j+1} = \Phi_M \circ \psi_\eta^* c_j \circ \Phi_L^{-1}$ on $U_{j+1} \subset E_{\xi^{1/p}}$. By hypothesis, $c_1$ and $c_0$ agree on $U_0 \cap U_1$, so induction gives $c_{j+1} = c_j$ on $U_j \cap U_{j+1}$ for all $j \ge 0$. For $i < j$, we have $U_i \cap U_j \subset U_m$ for all $i \le m \le j$, so the $c_j$ glue uniquely to a horizontal isomorphism on $E_\xi$ compatible with Frobenius on $E_{\xi^{1/p}}$.
\end{proof}

\begin{lem}\label{lem: logarithmic pullback}
Let $g : X' \to X$ be a morphism of smooth $k$-schemes such that $D \subset X$ and $D' = (g^{-1} D)_{\red} \subset X'$ are simple normal crossings divisors. Let $M$ be a boundary module on $(X, D)$, and let $\calE$ be a logarithmic extension of $M$ along $D$. Then the pullback of $\calE$ along $(D', M_{D'}) \to (D, M_D)$ is a logarithmic extension of $g^* M$ on $(X', D')$.
\end{lem}
\begin{proof}
Work locally around a point of $D'$ on charted standard small frames $\mathfrak P$ of $(X \setminus D, X)$ and $\mathfrak P'$ of $(X' \setminus D', X')$, chosen so that the boundary coordinates $t_i$ on $\mathfrak P$ vanish modulo $p$ at the image in $D$ and the boundary coordinates $s_j$ on $\mathfrak P'$ vanish modulo $p$ at the chosen point of $D'$. After shrinking the affine opens, write $g^* \bar t_i = \bar v_i \prod_j \bar s_j^{a_{ij}}$ with $\bar v_i \in \calO(X')^\times$ and $a_{ij} \ge 0$. Lift $\bar v_i$ to units $v_i$, set $\widetilde g^* t_i = v_i \prod_j s_j^{a_{ij}}$, and choose lifts of the pullbacks of the remaining coordinates of $\mathfrak P$. By formal \'etaleness, these choices determine a formal lift $\widetilde g : (\mathfrak P', M_{\mathfrak P'}) \to (\mathfrak P, M_{\mathfrak P})$ of $g$. Since $D' = (g^{-1} D)_{\red}$, each sum $m_j = \sum_i a_{ij}$ is positive, so $\widetilde g_\eta(\tub{D'}_{\mathfrak P'}) \subset \tub{D}_{\mathfrak P}$.

Let $c$ be the comparison in \eqref{eq: boundary extension comparison}. For two such lifts $u, v$, the ratios of the corresponding unit factors lie in $1 + p \calO(\mathfrak P')$. On a common $C_\xi(\prod_j s_j)$, the $t_i$ are invertible after pullback, and the logarithmic stratification agrees with that of the underlying connection by \eqref{eq: formal logarithmic Taylor formula}. By Lemma~\ref{lem: horizontal naturality of stratifications},
\[
u_\eta^* c \circ \epsilon^{L(\calE)}_{u, v} = \epsilon^M_{u, v} \circ v_\eta^* c.
\]
Take both $\sigma_X$ and $\sigma_{X'}$ to raise the boundary coordinates to the $p$-th power. The same identity applied to $\sigma_X \circ \widetilde g$ and $\widetilde g \circ \sigma_{X'}$ then shows compatibility with the pullback Frobenius structure of Proposition~\ref{prop: pullback of boundary modules}.
\end{proof}

For a dominant morphism $Y \to X$ of integral $k$-varieties, we say that a valuation $v$ of $k(X)$ trivial on $k$ has a \emph{prolongation centered on $Y$} if $v$ extends to a valuation of $k(Y)$ centered on $Y$ \cite[Defns.~2.4.1--2.4.2]{KedII}.

\begin{lem}\label{lem: separable replacement of a local alteration}
Let $g : Y \to X$ be a dominant generically finite morphism of smooth integral $k$-varieties, let $Z \subset X$ be an effective Cartier divisor, and suppose $D = (g^{-1} Z)_{\red}$ is a simple normal crossings divisor. Let $M$ be a boundary module on $(X, Z)$ such that $g^* M$ admits a logarithmic extension on $(Y, D)$, and fix a valuation $v$ of $k(X)$ with a prolongation centered on $Y$. Then there exists a generically separable local alteration $h : T \to X$ such that $T$ is smooth, a prolongation of $v$ has a center on $T$, $(h^{-1} Z)_{\red}$ is a simple normal crossings divisor, and $h^* M$ admits a logarithmic extension along $(h^{-1} Z)_{\red}$.
\end{lem}
\begin{proof}
As in \cite[Rem.~2.4.2]{KedIV}, we use Frobenius on $M$ to eliminate the inseparable part of $k(Y)/k(X)$. Let $L_s / k(X)$ be the maximal separable subextension of $k(Y) / k(X)$, and choose $a \ge 0$ such that $k(Y)^{p^a} \subset L_s$ \cite[Tag~030K]{StacksEtale}. Put $X^{(p^a)} = X \times_{k, F_k^a} k$ and $Y^{(p^a)} = Y \times_{k, F_k^a} k$, and form $T_0 = (Y^{(p^a)} \times_{X^{(p^a)}, F_{X/k}^a} X)_{\red}$ with projections $q : T_0 \to Y^{(p^a)}$ and $h_0 : T_0 \to X$. The $a$-th relative Frobenius induces a finite universal homeomorphism $Y \to T_0$ \cite[Tags~0CCB and~0CCD]{StacksEtale}, so $T_0$ is integral with function field $(k(Y)^{p^a} \otimes_{k(X)^{p^a}} k(X))_{\red} = k(X) k(Y)^{p^a} \subset L_s$. Hence $h_0$ is generically separable, and the center of the given prolongation of $v$ maps to $T_0$. By \cite[Thm.~4.1 and Rem.~4.2]{dJong}, there exists a generically separable alteration $T \to T_0$ with $T$ smooth and quasi-projective over $k$ such that $(h^{-1} Z)_{\red}$ has simple normal crossings for $h : T \to T_0 \xrightarrow{h_0} X$. Restrict the chosen prolongation of $v$ to $k(T_0)$ and extend it to $k(T)$. Since $T \to T_0$ is proper, this extension has a center on $T$.

Let $\calE$ be the logarithmic extension of $g^* M$ on $(Y, D)$, and write $(-)^{(p^a)}$ for base change along $\sigma_0^a : W(k) \to W(k)$ (lifting $F_k^a$ on $k$). Since $g^{(p^a)} \circ q = F_{X/k}^a \circ h_0$, Lemma~\ref{lem: logarithmic pullback} pulls $\calE^{(p^a)}$ back along $T \to T_0 \xrightarrow{q} Y^{(p^a)}$ to a logarithmic extension of $h^* (F_{X/k}^a)^* M^{(p^a)}$ along $(h^{-1} Z)_{\red}$. On local charts of $X$, lifting $F_{X/k}^a$ via $\sigma^a$ identifies $(F_{X/k}^a)^* M^{(p^a)}$ with $M$ through the $a$-th iterate $\Phi_a : (\sigma_\eta^a)^* M \xrightarrow{\sim} M$, where $\Phi_0 = \id_M$. This isomorphism respects Frobenius since $\Phi_a \circ (\sigma_\eta^a)^* \Phi = \Phi \circ \sigma_\eta^* \Phi_a$. By Proposition~\ref{prop: pullback of boundary modules}\textup{(\ref{item: pbm-2})}, these local identifications glue and compose with the pulled-back comparison to make the pullback of $\calE^{(p^a)}$ a logarithmic extension of $h^* M$.
\end{proof}

\begin{lem}\label{lem: logarithmic full faithfulness}
On a charted standard small frame with reduced boundary $D = V(\bar f)$ and $f = t_1 \cdots t_r$, let $L_1, L_2$ be finite locally free modules on $\tub{D}_{\mathfrak P}$ with convergent logarithmic connections and nilpotent residues. Restriction induces a bijection
\[
\Hom_{\nabla}(L_1, L_2) \xrightarrow{\sim}
\varinjlim_{a \to 1^-} \Hom_{\nabla}(L_1|_{C_a(f)}, L_2|_{C_a(f)}).
\]
In particular, if $M$ is a boundary module and $c : L_1|_{C_a(f)} \xrightarrow{\sim} M|_{C_a(f)}$ is horizontal, then for each Frobenius lift $\sigma$ satisfying $\sigma(t_i) = t_i^p$ there is a unique horizontal isomorphism $\sigma^* L_1 \xrightarrow{\sim} L_1$ making $c$ an isomorphism of boundary modules.
\end{lem}
\begin{proof}
Let $h$ represent a morphism on the right-hand side over $C_a(f)$. Following the proof of \cite[Thm.~3.16]{ShihoLog}, choose $\lambda \in |p|^{\QQ} \cap (0, 1)$ with $\lambda^r > a$, and for each nonempty $I \subset \{1, \ldots, r\}$ put
\[
X_I = \{|t_i| < 1 \ (i \in I), \ |t_j| \ge \lambda \ (j \notin I)\}^{\circ}, \qquad Y_I = X_I \cap \{|t_i| \ge \lambda \ (i \in I)\} \subset C_a(f).
\]
When $Z_I = (Q_I)_k$ is nonempty, completing along $Z_I$ as in Example~\ref{eg: tube of Z_I} identifies $X_I$ and $Y_I$ with the products of $Q_{I, \eta}(\lambda) = \{x \in Q_{I, \eta} : |t_j(x)| \ge \lambda \ (j \notin I)\}$ with $\D_{K_0}^{|I|}(1)$ and $\Aff_{K_0}([\lambda, 1))^{|I|}$ (while $X_I = \varnothing$ if $Z_I = \varnothing$). Over connected affinoid components of $Q_{I, \eta}(\lambda)$, \cite[Props.~2.4(1), 2.12 and Cor.~1.15]{ShihoLog} represent $L_1|_{X_I}$ and $L_2|_{X_I}$ as $U_{[0, 1)}(F_1, N_1)$ and $U_{[0, 1)}(F_2, N_2)$ (cf.\ Definition~\ref{def: nilpotent coefficient data}), and \cite[Cor.~1.16]{ShihoLog} extends $h|_{Y_I}$ uniquely to $X_I$.

On any nonempty overlap $X_I \cap X_J \simeq Q_{I \cup J, \eta}(\lambda) \times \Aff_{K_0}([\lambda, 1))^{|(I \cup J) \setminus (I \cap J)|} \times \D_{K_0}^{|I \cap J|}(1)$, exhaust the middle factor by closed polyannuli and apply \cite[Cor.~1.16]{ShihoLog} in the $I \cap J$ variables. Then the extensions from $Y_I$ and $Y_J$ agree on $X_I \cap X_J$, so they glue to a horizontal morphism $\widetilde h$ on $\tub{D}_{\mathfrak P}$ agreeing with $h$ on $C_\lambda(f)$. The same uniqueness after increasing $a$ gives injectivity on the colimit. For the last assertion, $\sigma_\eta^* L_1$ is convergent with nilpotent residues equal to $p$ times the pullbacks of those of $L_1$, so the bijection just proved extends $c^{-1} \circ \Phi_{M, \sigma} \circ \sigma_\eta^* c$ and its inverse to mutually inverse horizontal isomorphisms between $\sigma_\eta^* L_1$ and $L_1$. By \eqref{eq: formal logarithmic Taylor formula}, these isomorphisms commute with the formal logarithmic stratifications, and hence also with the convergent ones by uniqueness of the expansions.
\end{proof}

The existence of logarithmic extension of $M$ along $D$ can be checked Zariski locally near $D$. Indeed, let $U_i\subset T$ be an open covering of $D$, and let $(\calE_i,c_i)$ be logarithmic extensions of $M|_{U_i}$ along $D\cap U_i$. Locally on $U_i\cap U_j$, choose a common charted standard small frame. The map $c_i^{-1}\circ c_j$ is defined on $C_{\xi}(f)$ for some $\xi$ and extends uniquely to a horizontal isomorphism $L(\calE_j)\xrightarrow{\sim}L(\calE_i)$ on the tube by Lemma~\ref{lem: logarithmic full faithfulness}. Frobenius compatibility and the cocycle condition also hold on $C_{\xi}(f)$ after increasing $\xi$ if necessary, hence on the whole tube by uniqueness. Thus $(\calE_i,c_i)$ glue.

\subsection{A criterion for logarithmic extension}\label{subsec: logarithmic extension criterion}

Let $U \subset \RR^n$ be nonempty, open, and convex. The space $\calA_{K_0}(U)$ of \S\ref{sec: frames and analytic domains} is $A_{K_0}(e^{-U})$ in \cite[Notation~4.1.3]{KedIII}. Let $M$ be a differential module on $\calA_{K_0}(U)$. For $s \in U$, put $\rho = e^{-s}$ and let $M_\rho$ be the fiber at the Gauss point of polyradius $\rho$, with completed residue field $K_\rho$. Write $\partial_i = \partial / \partial x_i$ in the coordinates $x_1, \ldots, x_n$ and $|D|_{\mathrm{sp}} = \lim_{j \to \infty} \|D^j\|^{1/j}$ for the spectral norm. Set $T(0, \rho) = 1$. For $M_\rho \neq 0$, define the minimum intrinsic generic radius as in \cite[Defn.~4.2.1]{KedIII} by
\[
T(M, \rho) = \min_{1 \le i \le n} \left\{1, \frac{|\partial_i|_{K_\rho, \mathrm{sp}}}{|\nabla_{\partial_i}|_{M_\rho, \mathrm{sp}}}\right\} \in (0, 1], \qquad
|\partial_i|_{K_\rho, \mathrm{sp}} = \frac{|p|^{1/(p-1)}}{\rho_i}.
\]
We say that $M$ satisfies the \emph{Robba condition} if $T(M, e^{-s}) = 1$ for all $s \in U$ \cite[Defn.~2.2]{Wang}. By \cite[Prop.~4.2.6]{KedIII} applied on closed boxes, $F_M(s) = -\log T(M, e^{-s})$ is nonnegative and convex on $U$. For $B \in \Mat_n(\ZZ)$, define $\pi_B$ by $\pi_B^* x_i = \prod_j z_j^{B_{ij}}$. Applying \cite[Prop.~4.2.5]{KedIII} with $A = B^{\mathrm t}$ gives $T(\pi_B^* M, e^{-s}) \ge T(M, e^{-B s})$ whenever $B s \in U$. Thus $\pi_B^*$ preserves the Robba condition.

\begin{lem}\label{lem: tame logarithmic normal form}
Let $U \subset \RR^n$ be as above with $p^{-1} U \subset U$, and let $P$ be a differential module on $\calA_{K_0}(U)$ of rank $d$ satisfying the Robba condition. Suppose the Frobenius lift $\sigma$ given by $\sigma(x_i) = x_i^p$ admits a horizontal isomorphism $\Phi : \sigma^* P \xrightarrow{\sim} P$ on $\calA_{K_0}(p^{-1} U)$. Then there exist an integer $m \ge 1$ prime to $p$, commuting nilpotent matrices $N_1, \ldots, N_n \in \Mat_d(K_0)$, and a horizontal isomorphism
\[
c : \Bigl(\calO^d, \ \dd + \sum_{i=1}^n N_i \, d\log z_i\Bigr) \xrightarrow{\sim} \pi_m^* P
\quad \text{on } \calA_{K_0}(m^{-1} U), \qquad \pi_m^* x_i = z_i^m.
\]
\end{lem}
\begin{proof}
We may assume $d > 0$. By \cite[Thm.~1.18]{Wang}, we may cover $U$ by the interiors of sufficiently small closed boxes $J \subset U$ with endpoints in $\QQ \log p$ such that $P$ is free on $\Aff_{K_0}^n(e^{-J})$. On each $\Aff_{K_0}^n(e^{-J})$, choose an exponent of $P$, written as a multiset $A = \{A_1, \ldots, A_d\}$ in $\Zp^n$. By \cite[Prop.~1.19]{WangRelativeFuchs}, such an exponent exists, and if the interiors of two such boxes meet, restriction to a smaller closed box in their intersection shows that the two exponents are weakly equivalent. Since $U$ is connected, the weak equivalence class of $A$ is independent of $J$, as in the proof of \cite[Lem.~3.12]{Wang}.

For $h \ge 1$, let $\pi_h$ be given by $\pi_h^* x_i = z_i^h$. Substituting $z^h$ in the matrices of \cite[Defn.~1.18]{WangRelativeFuchs} preserves the norm bounds. For $(\zeta_i)_i \in \mu_{p^\infty}^n$, the substitution $z_i \mapsto \zeta_i z_i$ induces $x_i \mapsto \zeta_i^h x_i$. Thus $h A$ is an exponent of $\pi_h^* P$ on $\Aff_{K_0}^n(e^{-J/h})$. For $\sigma^* P$, we also apply $\sigma_0$ to the coefficients, extending $\sigma_0$ to $K_0(\mu_{p^\infty})$ by the identity on $\mu_{p^\infty}$. Since $p^{-1} J \subset U$, restricting $\Phi$ to $\Aff_{K_0}^n(e^{-J/p})$ shows that $p A$ is weakly equivalent to $A$.

Put $m = p^{d!} - 1$. By \cite[Defn.~1.22]{Wang}, for each $\nu \ge 1$ there exists $\tau_\nu \in \mathfrak S_d$ such that each $p A_{\tau_\nu(j)} - A_j$ admits an integral representative modulo $p^\nu \Zp^n$ with real supremum norm bounded linearly in $\nu$. Iterating $d!$ times with the same permutation gives a linear bound in $\nu$ for an integral representative of $m A_j$ modulo $p^\nu \Zp^n$, since $\tau_\nu^{d!} = \id$. Thus each singleton $\{m A_j\}$ is weakly equivalent to $\{0\}$, so $m A_j \in \ZZ^n$ by \cite[Lem.~1.23]{Wang}. Hence the multiset of $d$ zeros is an exponent of $\pi_m^* P$ on $\Aff_{K_0}^n(e^{-J/m})$ by the observation preceding \cite[Prop.~1.19]{WangRelativeFuchs}.

Put $D_i = \nabla_{z_i \partial / \partial z_i}$. For $J' = \operatorname{int}(m^{-1} J)$, the proof of \cite[Prop.~3.19]{Wang} identifies $\pi_m^* P$ with $\calO \otimes_{K_0} V_{J'}$, where $V_{J'} = \bigcap_{i=1}^n \ker\bigl(D_i^d \,\big|\, \Gamma(\calA_{K_0}(J'), \pi_m^* P)\bigr)$ has dimension $d$ over $K_0$. Since restriction to smaller box interiors is an isomorphism on $V_{J'}$ and $m^{-1} U$ is convex, these spaces form a constant local system on $m^{-1} U$ with global sections $V$ of dimension $d$. A $K_0$-basis of $V$ represents $D_1|_V, \ldots, D_n|_V$ by commuting nilpotent matrices $N_1, \ldots, N_n \in \Mat_d(K_0)$ and gives the horizontal isomorphism $c$.
\end{proof}

\begin{thm}\label{thm: logarithmic model on a cone}
Let $\mathfrak P = \Spf R_0$ be a smooth affine formal $W(k)$-scheme with integral special fiber $\overline X$, and let $Z = V(\bar f) \subset \overline X$ be an effective Cartier divisor. Fix $q \in Z(k)$ and chart coordinates $x_1, \ldots, x_n$ vanishing at $q$ modulo $p$. Suppose $\bar f = \bar u \prod_{i=1}^n \bar x_i^{a_i}$ for some $\bar u \in \calO(\overline X)^\times$ and $a \in \ZZ_{\ge 0}^n \setminus \{0\}$. Lift $\bar u$ to $u \in R_0^\times$ and put $f = u \prod_i x_i^{a_i}$. Let $M$ be a boundary module on $(\overline X, Z)$ defined on $C_{\xi_0}(f)$, set $U = \{s \in \RR_{>0}^n : a \cdot s < -\log \xi_0\}$, and identify
\[
\tub{q}_{\mathfrak P} \cap C_{\xi_0}(f) \cap \{x_1 \cdots x_n \neq 0\} \simeq \calA_{K_0}(U)
\]
via Example~\ref{eg: tube of Z_I}. Fix $\alpha \in \RR_{>0}^n$, and suppose there is an open convex cone $\calC \subset \RR_{>0}^n$ containing $\alpha$ such that for each $b \in \calC \cap \QQ^n$, there exists $\epsilon_b \in (0, (-\log \xi_0) / (a \cdot b))$ satisfying $T(M, e^{-r b}) = 1$ for all $0 < r < \epsilon_b$.
Then there exists a dominant, generically finite, and generically separable morphism $g : Y \to \overline X$, with $Y$ a smooth integral affine $k$-variety, such that $(g^{-1} Z)_{\red}$ is a simple normal crossings divisor and $g^* M$ admits a logarithmic extension along $(g^{-1} Z)_{\red}$. Moreover, for every rank-one valuation $v$ of $k(\overline X)$ centered at $q$ with $v(\bar x_i) = \alpha_i$ ($1 \le i \le n$), every prolongation of $v$ to $k(Y)$ has a center on $Y$.
\end{thm}
\begin{proof}
By Remark~\ref{rem: choice of boundary Frobenius lift}, we may equip $\mathfrak P$ with the Frobenius lift $\sigma(x_i) = x_i^p$. Put $\ell(s) = \sum_{i=1}^n s_i$ and choose an $(n-1)$-simplex in $\calC \cap \{\ell = 1\}$ with rational vertices $c_1, \ldots, c_n$ containing $\alpha / \ell(\alpha)$ in its relative interior. Let $\calC_0$ be the open cone over this relative interior. Since $F_M$ is nonnegative and convex and vanishes on each segment $r c_j$ for $0 < r < e$ when $e > 0$ is sufficiently small, $M$ satisfies the Robba condition on $\calA_{K_0}(U')$, where
\[
U' = \{s \in \calC_0 : \ell(s) < e\}.
\]
Decrease $e$ so that the Frobenius structure of $M$ is defined on $\calA_{K_0}(p^{-1} U')$. Lemma~\ref{lem: tame logarithmic normal form} then gives an integer $m \ge 1$ prime to $p$, commuting nilpotent matrices $N_1, \ldots, N_n$, and a basis of $\pi_m^* M$ on $\calA_{K_0}(m^{-1} U')$ in which the connection is $\dd + \sum_{i=1}^n N_i \, d\log y_i$, where $\pi_m^* x_i = y_i^m$.

Replace each $c_j$ by $(1 - \delta) c_j + (\delta / n) \sum_{i=1}^n c_i$ for a sufficiently small rational $\delta \in (0, 1)$ so that the resulting simplex still contains $\alpha / \ell(\alpha)$ in its relative interior. Choose $W \in p \Mat_n(\ZZ)$ whose columns are positive multiples of the new vertices, and put $B_0 = I_n + L W$ for a sufficiently large integer $L \ge 1$. Then $B_0$ has positive integral entries, $B_0 \equiv I_n \pmod p$, all columns of $B_0$ lie in $\calC_0$, and $B_0^{-1} \alpha > 0$ coordinatewise. Set $B = m B_0$.

Write $\bar x = (\bar x_1, \ldots, \bar x_n)$. Shrink $\overline X$ to an affine open neighborhood $X^0$ of $q$ satisfying $\bar x^{-1}(0) = \{q\}$, and put $\mathfrak P^0 = \mathfrak P|_{X^0}$. Let $\pi_B : \Aff_{k, z}^n \to \Aff_{k, x}^n$ be the monomial map $\pi_B^* \bar x_i = \prod_j \bar z_j^{B_{ij}}$, and let $Y$ be the connected component of $X^0 \times_{\Aff_{k, x}^n} \Aff_{k, z}^n$ passing through $(q, 0)$. Since the projection $Y \to \Aff_{k, z}^n$ is \'etale and $\pi_B$ is finite \'etale over the torus, $Y$ is a smooth integral affine $k$-variety and $g : Y \to \overline X$ is dominant, generically finite, and generically separable. Each coordinate hyperplane $V(\bar z_j)$ maps to $0 \in \Aff_{k, x}^n$ and their union over $q$ is connected, so $(g^{-1} Z)_{\red} = V(\prod_j \bar z_j)$ is a simple normal crossings divisor. Every prolongation of $v$ to $k(Y)$ takes the positive values $B^{-1} \alpha$ on $(\bar z_1, \ldots, \bar z_n)$, and hence is centered at $(q, 0)$ since $\bar z_1, \ldots, \bar z_n$ generate $\calO(Y)$ over the image of $\calO(X^0)$.

Let $\mathfrak P_Y$ be the open and closed formal subscheme of $\mathfrak P^0 \times_{\Spf W(k)\langle x\rangle} \Spf W(k)\langle z\rangle$ lifting $Y$, with projection $\widetilde g : \mathfrak P_Y \to \mathfrak P$ lifting $g$. At any maximal rank-one generalization in $C_\xi(\prod_j z_j)$, put $\lambda_j = -\log |z_j| \ge 0$. Since $\lambda \neq 0$ and every column $B e_j$ lies in the open convex cone $\calC_0$, we have for $\xi < 1$ sufficiently close to $1$,
\[
B \lambda \in \calC_0, \qquad
\ell(B \lambda) \le \ell(\lambda) \max_j \ell(B e_j) < e,
\]
even when some $\lambda_j = 0$. Hence $B \lambda \in U'$ and $B_0 \lambda = m^{-1} B \lambda \in m^{-1} U'$. Thus $\widetilde g_\eta$ maps $C_\xi(\prod_j z_j)$ into $\tub{q}_{\mathfrak P^0}$, and the comparison on $\calA_{K_0}(m^{-1} U')$ pulls back along $y_i = \prod_j z_j^{(B_0)_{ij}}$ to all of $C_\xi(\prod_j z_j)$. Put $N'_j = \sum_{i=1}^n (B_0)_{ij} N_i$. Since $N'_1, \ldots, N'_n$ commute and are nilpotent, the connection $\dd + \sum_j N'_j \, d\log z_j$ on $\tub{V(\prod_j \bar z_j)}_{\mathfrak P_Y}$ admits the logarithmic stratification $\prod_j \exp(N'_j \log(1 + U_j))$ in the coordinates of \eqref{eq: evaluated logarithmic stratification}. Lemma~\ref{lem: logarithmic full faithfulness} then extends the Frobenius structure uniquely across the tube.
\end{proof}

\subsection{Relative curve reductions}\label{sec: relative curve domains}

We recall the relative curve construction in the proof of \cite[Lem.~5.1.2]{KedIV} and the base changes of \cite[Defn.~5.1.6 and Rem.~5.1.7]{KedIV}.

Let $\pi : X \to X^0$ be a smooth dominant morphism of relative dimension $1$ between smooth integral $k$-varieties with $\dim X^0 > 0$. Fix $z \in X(k)$, put $z^0 = \pi(z)$, and choose $x \in \calO_{X, z}$ such that $x - x(z)$ restricts to a local parameter of the smooth fiber $X_{z^0}$ at $z$. After shrinking $X$ and $X^0$ to affine open neighborhoods of $z$ and $z^0$, we may assume that $x$ is regular on $X$ and that $(\pi, x) : X \to X^0 \times_k \Aff_k^1$ is \'etale with fiber $\{z\}$ over $(z^0, x(z))$. Given $h, g \in \calO(X^0)$ with $g \neq 0$, $g(z^0) = 0$, and $h(z^0) = x(z)$, put
\[
X' = \bigl\{(y, x') \in X \times_k \Aff^1_{x'} : x(y) = h(\pi(y)) + g(\pi(y)) x'\bigr\}.
\]
By base change from $(\pi, x)$, the projection $(y, x') \mapsto (\pi(y), x')$ is \'etale. Since $X'$ is flat over $X^0$, the open locus $\{g \neq 0\}$ is schematically dense in $X'$. On this locus we have $x' = (x - h) / g$, so $X'$ is the schematic closure of the graph of $(x - h) / g$. Its fiber over $z^0$ is the affine line $\{z\} \times_k \Aff^1_{x'}$, mapping isomorphically onto $\{z^0\} \times_k \Aff^1_{x'}$. Choose a smooth affine formal lift $\mathfrak P^0$ of $X^0$ and lift $X' \to X^0 \times_k \Aff^1_{x'}$ formally \'etale to $\mathfrak P \to \mathfrak P^0 \times_{\Spf W(k)} \Spf W(k)\langle x'\rangle$. This identifies the formal completions along $\{z\} \times_k \Aff^1_{x'}$ and $\{z^0\} \times_k \Aff^1_{x'}$, and on generic fibers we obtain
\[
\tub{\{z\} \times_k \Aff^1_{x'}}_{\mathfrak P} \simeq \tub{z^0}_{\mathfrak P^0} \times \{|x'| \le 1\}.
\]

If $v$ is a valuation of $k(X)$ centered at $z$, its center lifts to $X'$ whenever $v(x - h) \ge v(g)$. After a local alteration $\widetilde X^0 \to X^0$ around $v^0 = v|_{k(X^0)}$, we pass to the connected component of $X \times_{X^0} \widetilde X^0$ containing the center of a chosen prolongation of $v$. Under the hypotheses of \cite[Defn.~5.1.6]{KedIV}, we call this a \emph{simple base change} if we leave $x$ unchanged. We may then form the graph closure as above.

Suppose that near $z$ the boundary has equation $\bar f = \bar H \prod_i \pi^*(\bar T_i)^{m_i}$ with $\bar H(z) \neq 0$, where $\bar T_i$ form a regular system of parameters at $z^0$, $m_i \ge 0$, and $\sum_i m_i > 0$. Lift $\bar T_i$ to formal coordinates $T_i$ on $\mathfrak P^0$. For the modification with $g(z^0) = 0$, the fiber $X'_{z^0}$ maps to $z$. Hence the pullback of $\bar H$ is invertible on a principal open subscheme of $X'$ containing $X'_{z^0}$. On this open subscheme, $\bar b = \prod_{m_i > 0} \bar T_i$ defines the reduced inverse image of $V(\bar f)$, with formal lift $b = \prod_{m_i > 0} T_i$. Inside $\tub{X'_{z^0}}_{\mathfrak P} \simeq \tub{z^0}_{\mathfrak P^0} \times \{|x'| \le 1\}$, Proposition~\ref{prop: pullback of boundary modules} therefore defines the pullback of a boundary module $M$ on $(X, V(\bar f))$ along $X' \to X$, for some $\xi_2 \in |p|^{\QQ} \cap (0, 1)$, on
\[
\bigl\{\xi_2 \le |b| < 1, \ |T_i| < 1 \text{ for all } i, \ |x'| \le 1\bigr\}^{\circ},
\]
and its Frobenius structure for $T_i \mapsto T_i^p$, $x' \mapsto (x')^p$ on the subspace $\{|b| \ge \xi_2^{1/p}\}$.

When $v^0$ has rank one, let $\ell$ be a complete valued extension of $k(X^0)$ for $v^0$ with valuation ring $\mathfrak o_\ell$, and let $\mathfrak m \subset \calO(X^0)$ be the maximal ideal of $z^0$. Assume $X'$ contains the entire line $\{z\} \times_k \Aff^1_{x'}$. We claim that the inclusion $\calO(X^0)[x'] \hookrightarrow \mathfrak o_\ell\langle x'\rangle$ extends to an embedding $\calO(X') \hookrightarrow \mathfrak o_\ell\langle x'\rangle$, and hence an embedding $k(X') \hookrightarrow \Frac(\ell\langle x'\rangle)$. For each $j \ge 1$, formal \'etaleness gives an isomorphism
\[
(\calO(X^0) / \mathfrak m^j)[x'] \xrightarrow{\sim} \calO(X') / \mathfrak m^j \calO(X').
\]
For $a \in \calO(X')$, choose $P_j \in \calO(X^0)[x']$ representing $a$ modulo $\mathfrak m^j$ under this isomorphism. Since $P_{j+1} - P_j \in \mathfrak m^j \calO(X^0)[x']$ and $\mathfrak m$ has a finite set of generators of positive $v^0$-valuation, the sequence $(P_j)$ converges in $\mathfrak o_\ell\langle x'\rangle$ to a limit independent of the choice of the representatives $P_j$. The assignment $a \mapsto \lim_j P_j$ defines an $\calO(X^0)[x']$-algebra map $\calO(X') \to \mathfrak o_\ell\langle x'\rangle$. Since $X'$ is integral and the projection $X' \to X^0 \times_k \Aff^1_{x'}$ is dominant and \'etale, localizing $\calO(X')$ at all nonzero elements of $\calO(X^0)[x']$ gives $k(X')$. The algebra map therefore extends to an embedding $k(X') \hookrightarrow \Frac(\ell\langle x'\rangle)$.

Let $E_{\mathrm c} / \Qp$ be a finite totally ramified extension with uniformizer $\pi_{\mathrm c}$, and put $K_{\mathrm c} = K_0 E_{\mathrm c}$ with Frobenius $\sigma_0 \otimes \id_{E_{\mathrm c}}$. After scalar extension to $K_{\mathrm c}$, Lemma~\ref{lem: Taylor comparison near the outer boundary} and Proposition~\ref{prop: pullback of boundary modules} apply with $|\pi_{\mathrm c}|$ in place of $|p|$.

Let $\ell \supset k$ be a complete perfect field with a nontrivial real valuation $v$ trivial on $k$, valuation ring $\mathfrak o_\ell$, and absolute value $|a|_\ell = e^{-v(a)}$. For $0 < \rho < 1$, let $F_\rho$ be the completion of $\Frac(W(\mathfrak o_\ell) \otimes_{W(k)} \calO_{K_{\mathrm c}})$ for the multiplicative norm determined by
\[
\left|\sum_{m \ge 0} \pi_{\mathrm c}^m [a_m]\right|_{\rho^v}
= \sup_{m \ge 0} |\pi_{\mathrm c}|^m \rho^{v(a_m)}
\]
for $a_m \in \mathfrak o_\ell$. This agrees with \cite[Defns.~4.1.1 and~4.2.4]{KedIV}, since the finite sums of $\pi_{\mathrm c}^m [a_m]$ with $m \in \ZZ$ and $a_m \in \ell$ belong to this fraction field and are dense in Kedlaya's $L_{v, [\rho, \rho]}$. Over $F_\rho$, we also use closed discs and annuli with radii of the form $\rho^{v(c)} = |[c]|_{\rho^v}$ for $c \in \ell^\times$.

\subsection{Minimal valuations}\label{sec: minimal valuations}

Let $X$ be a smooth integral $k$-variety, let $Z \subset X$ be an effective Cartier divisor, and let $M$ be a boundary module on $(X, Z)$. For a valuation $v$ of $k(X)$ trivial on $k$, write $\Gamma_v$ and $\kappa_v$ for its value group and residue field, and $\ratrank(v) = \dim_{\QQ}(\Gamma_v \otimes_{\ZZ} \QQ)$ for its rational rank. For $\rank(v) = 1$, fix an order-preserving embedding $\Gamma_v \hookrightarrow \RR$ and view $v$ and its finite prolongations as real valuations. Following \cite[Defn.~4.3.2]{KedII}, we call $v$ \emph{minimal} if $\rank(v) = 1$ and $\kappa_v = k$. By \cite[Prop.~2.1.4 and Defn.~2.1.6]{KedIV}, the transcendence defect of $v$ satisfies
\[
\trdft(v) = \dim X - \ratrank(v) - \trdeg_k \kappa_v \ge 0.
\]
We say that $M$ has \emph{local semistable reduction at $v$} if there exist a local alteration $g : U \to X$ and a prolongation $w$ of $v$ to $k(U)$ centered on $U$ such that $U$ is smooth, $(g^{-1} Z)_{\red}$ is a simple normal crossings divisor, and $g^* M$ admits a logarithmic extension along $(g^{-1} Z)_{\red}$.

We prove Theorem~\ref{thm: reduction at minimal valuations} by induction on $\trdft(v)$, following \cite[\S5]{KedIV} with the correction in \cite[Rem.~4.6.7]{KedCurves2015}. Step~1 treats the case $\trdft(v) = 0$. Suppose $\trdft(v) > 0$. In Step~2 we choose a smooth relative curve with coordinate $x$ and fix a direct sum $\calW$ of symmetric powers of exterior powers of $M_{K_{\mathrm c}}$. For $\rho_j = \exp(-p^{-j})$ and $j$ sufficiently large, let $h_{\rho_j}$ denote the dimension of the space of $\partial_x$-horizontal sections of the pullback of $\calW$ to the closed unit disc over $F_{\rho_j}$. We vary the relative curve, the prolongation of $v$, and the relative coordinate $x$ to maximize $\lim_{j \to \infty} h_{\rho_j}$.

Using this maximality, we descend unipotence in Steps~3--5. In Step~3 we apply induction at a Gauss valuation $v_1$ of transcendence defect $\trdft(v) - 1$. After simple base changes, we obtain an open subspace $U_1$ of the relative closed unit disc in $x$ and a finite \'etale $H$-torsor $\widetilde U_1 \to U_1$ on which the pullback of $M_{K_{\mathrm c}}$ is unipotent (Lemmas~\ref{lem: separable replacement of a local alteration} and~\ref{lem: descent of valuation constants}).

We claim that $M_{K_{\mathrm c}}$ is already unipotent on $U_1$. Otherwise, Lemma~\ref{lem: finite tame detection} gives a horizontal line subbundle $N \subset \calW|_{U_1}$ corresponding to a nontrivial character $\chi$ of $H$ of order $p$ or of order prime to $p$.

In Step~4 we pull $N$ back to an annulus over $F_{\rho_j}$ ($j \gg 0$) and use Lemma~\ref{lem: type IV Robba condition}\textup{(\ref{item: typeIV-2})} to rule out the prime-to-$p$ case. Suppose that $\chi$ has order $p$. In Step~5 we use part~\textup{(\ref{item: typeIV-3})} of the same lemma to extend the pullback of $N$ to a horizontal line subbundle on the open unit disc. On a suitable closed subdisc this line bundle has no nonzero horizontal section. After a change of base and of the relative coordinate, we construct a single relative Artin--Schreier cover. For all sufficiently large $j$, the induced map sends the new closed unit disc into this subdisc and the pullback of the line is trivial. The pullbacks of a basis of horizontal sections on the original closed unit disc, together with a horizontal generator of the pulled-back line, are then linearly independent. This contradicts our choice in Step~2. Thus $M_{K_{\mathrm c}}$ is unipotent on $U_1$. In Step~6 we decrease the $x$-radius while keeping the base polyradius fixed and apply Lemma~\ref{lem: radii on a relative disc} to verify the criterion of Theorem~\ref{thm: logarithmic model on a cone}.

\begin{lem}\label{lem: descent of valuation constants}
Let $X$ be a smooth integral affine $k$-variety with smooth formal lift $\mathfrak P = \Spf R_0$, and let $w$ be a minimal valuation of $F = k(X)$ centered at $z \in X(k)$. Let $F' / F$ be a finite Galois extension with Galois group $G$, fix a prolongation $w'$ of $w$ to $F'$, and put $H = \Stab_G(w')$. Choose a primitive element $\beta \in F'$ integral over $\calO(X)$ and a monic lift $P \in R_0[Y]$ of its minimal polynomial over $F$. Given finitely many elements $u_i \in F'$ with $w'(u_i) > 0$, write $u_i = \bar A_i(\beta) / \bar d_i$ with $\bar A_i \in \calO(X)[Y]$ and $0 \neq \bar d_i \in \calO(X)$, and choose lifts $\widetilde u_i = A_i(Y) / d_i$ over $R_0$.
\begin{enumerate}
\item Over $K_{\mathrm c}$, there exists $b_* \in R_0$ with $\bar b_* \neq 0$ such that for every multiple $b \in R_0$ of $b_*$ with $\bar b \neq 0$, the equation $P(Y) = 0$ defines a finite \'etale $G$-torsor over $V_\delta = \{|b| \ge \delta\} \subset (\mathfrak P_\eta)_{K_{\mathrm c}}$ for $\delta \in |p|^{\QQ} \cap (0, 1)$ sufficiently close to $1$. Its formal model over $V_1$ lifts the normalization of $D(\bar b)$ in $F'$.

\item There exists an open subspace $U_0 \subset (\tub{z}_{\mathfrak P})_{K_{\mathrm c}} \cap V_\delta$ over which this $G$-torsor contains an open and closed $H$-torsor $\widetilde U_0$ satisfying $|\widetilde u_i| < 1$ for all $i$. We may take $U_0$ to be the interior in $(\tub{z}_{\mathfrak P})_{K_{\mathrm c}}$ of a subset cut out by finitely many inequalities of the form
\[
\epsilon \le |a| < |c|,
\]
where $a, c \in R_0$, $\bar a \bar c \neq 0$, $w(\bar a) > w(\bar c)$, and $\epsilon \in \{0\} \cup (|p|^{\QQ} \cap (0, 1))$. The translates of $\widetilde U_0$ indexed by $G / H$ form a disjoint open covering of the $G$-torsor over $U_0$, and we may impose finitely many additional inequalities of the same form in defining $U_0$.

\item Let $X' \to X$ be a dominant generically finite morphism with $X'$ a smooth integral affine $k$-variety, and let $\mathfrak P'$ be a smooth affine formal lift of $X'$ equipped with a formally \'etale chart over $W(k)$. Let $U_1 \subset (\mathfrak P'_\eta)_{K_{\mathrm c}}$ be a connected open subspace mapping into $U_0$ under a formal lift of $X' \to X$. Fix an extension of $w'$ to $F' k(X')$. Suppose that its restriction to $k(X')$ is centered at a closed point of $X'$ and that the stabilizer of the extension in $\Gal(F' k(X') / k(X'))$ maps onto $H$ by restriction to $F'$. Write $w'$ also for this extension and let $E$ be the completion of the perfection of $F' k(X')$ with respect to $w'$. By formal \'etaleness, the inclusion $\calO(X') \hookrightarrow \mathfrak o_E$ lifts uniquely to a $W(k)$-algebra homomorphism $\iota_E : \Gamma(\mathfrak P', \calO) \to W(\mathfrak o_E)$ sending each chart coordinate $t$ to $[\bar t]$. For $s > 0$, let $L_s = F_{e^{-s}}$ be the field attached to $(E, w')$ in \S\ref{sec: relative curve domains}. Composing $\iota_E$ with $W(\mathfrak o_E) \to L_s$ gives an $L_s$-valued point $a_s$ of $(\mathfrak P'_\eta)_{K_{\mathrm c}}$. Assume that $a_s \in U_1$ for all sufficiently small $s > 0$. Then
\[
\widetilde U_1 = \widetilde U_0 \times_{U_0} U_1 \quad \text{is connected}, \qquad
H^0_{\dR}(\widetilde U_1, \calO_{\widetilde U_1}) = K_{\mathrm c}.
\]
\end{enumerate}
\end{lem}

\begin{proof}
By the Chinese remainder theorem in the integral closure of $\mathfrak o_w$ in $F'$, choose $\bar e \in F'$ with residue $0$ at $w'$ and residue $1$ at every other prolongation of $w$, and adjoin $\bar e$ to the list of elements $u_i$. Choose $b_* \in R_0$ divisible by all $d_i$, by the discriminant of $P$, and by an element whose reduction in $\calO(X)$ is nonzero of positive $w$-value. Fix a multiple $b \in R_0$ of $b_*$ with $\bar b \neq 0$. The normalization of $D(\bar b)$ in $F'$ is $\Spec(\calO(D(\bar b))[\beta])$, a finite \'etale $G$-torsor over $D(\bar b)$.

By \cite[Thm.~1.2.8]{KLFoundations}, the $G$-action lifts uniquely to the formal model over $V_1$. The discriminant of $P$ is invertible on $V_\delta$ for $\delta < 1$ close to $1$, and $\calO(V_1)$ is the completion of $\varinjlim_{\delta \to 1^-} \calO(V_\delta)$ for the limiting supremum norm by density of $R_0[1/b] \otimes_{W(k)} K_{\mathrm c}$ and compactness of the nested Berkovich spectra. By \cite[Lem.~2.2.4(a)]{KLFoundations} and finite presentation, both the $G$-action and the torsor isomorphism extend to $V_\delta$. Write $\bar C$ for the normalization of $D(\bar b)$ in $F'$. Let $Y_\delta \to V_\delta$ be a finite \'etale cover whose restriction to $V_1$ has a finite \'etale formal model with special fiber $\bar Y$. Suppose $H$ acts on $\bar Y$ over $D(\bar b)$. By \cite[Thm.~1.2.8]{KLFoundations}, this action and any $H$-equivariant $D(\bar b)$-morphism $\bar C \to \bar Y$ lift uniquely to the formal models over $V_1$. By \cite[Lem.~2.2.4(a)]{KLFoundations} and finite presentation, the action and the equivariant morphism extend over $V_\delta$ after increasing $\delta < 1$ if necessary.

Let $\widetilde e$ be the lift of $\bar e$ among the $\widetilde u_i$. Write $g \cdot u = (g^{-1})^* u$ and put $y = \prod_{h \in H} (h \cdot \widetilde e)$. Since the $G$-action lifts that on $F'$, the reduction $\bar y$ has residue $0$ at $w'$ and $1$ at all other prolongations of $w$. Choose an integer $N \ge 1$ such that $(1 - \bar y)^N u_i$ has strictly positive valuation at every prolongation of $w$. By $G$-invariance, the coefficients of the polynomials
\[
\prod_{g H \in G / H} (T - g \cdot y) - T (T - 1)^{[G : H] - 1}, \qquad
\prod_{g \in G} \bigl(T - g \cdot ((1 - y)^N \widetilde u_i)\bigr) - T^{|G|}
\]
descend to $\calO(V_\delta)$. On $V_1$, these coefficients are integral. Since $\calO_{K_{\mathrm c}} / (\pi_{\mathrm c}) = k$, each reduction belongs to $(R_0 / p R_0)[1/\bar b]$ and is either $0$ or of strictly positive $w$-value. Lift each reduction to $a / b^j$ with $a \in R_0$. The difference between the corresponding coefficient and $a / b^j$ has supremum norm at most $|\pi_{\mathrm c}|$ on $V_1$ and hence strictly less than $1$ on $V_\delta$ after increasing $\delta < 1$. To define $U_0$, impose $\delta \le |b| < 1$ together with $|a| < |b^j|$ for each nonzero reduction $\bar a / \bar b^j$. At every rank-one point of the $G$-torsor over $U_0$, these coefficients have absolute value less than $1$, so the two products reduce to $T (T - 1)^{[G : H] - 1}$ and $T^{|G|}$, respectively. Thus exactly one $G / H$-conjugate of $y$ has absolute value less than $1$, and the others reduce to $1$. Hence $\widetilde U_0 = \{|y| < 1\}^{\circ}$ is an open and closed $H$-torsor over $U_0$ whose $G / H$-translates partition the $G$-torsor. The second reduction gives $|(1 - y)^N\widetilde u_i| < 1$ for all $i$. On $\widetilde U_0$ we have $|1 - y| = 1$, so $|\widetilde u_i| < 1$.

Write $|\cdot|_s$ for the norm on $L_s$. For $f \in \Gamma(\mathfrak P', \calO)$ with $\bar f \neq 0$, we have $\iota_E(f) - [\bar f] \in p W(\mathfrak o_E)$. Thus $|f(a_s)|_s = e^{-s w'(\bar f)}$ for all sufficiently small $s > 0$.

Since $w'$ has finite rational rank on $E^\times$, we may choose $s > 0$ sufficiently small with $s w'(E^\times) \cap \QQ \log |\pi_{\mathrm c}| = \{0\}$ such that $a_s \in U_1$. As $\bar P(\beta) = 0$ and $\bar P'(\beta) \neq 0$, pulling $P$ back along the given formal lift $\mathfrak P' \to \mathfrak P$ gives $|P([\beta])|_s \le |p|$ at $a_s$, while $|P'([\beta])|_s \to 1$ as $s \to 0^+$. By Hensel's lemma, $P$ has a root in $L_s$ at distance at most $|p| / |P'([\beta])|_s$ from $[\beta]$. By uniqueness of $\iota_E$, the stabilizer of $w'$ over $k(X')$ acts isometrically on $L_s$ over $\calH(a_s)$. Since this stabilizer surjects onto $H$ and the pairwise distances among $\{[h(\beta)] : h \in H\}$ tend to $1$ as $s \to 0^+$, the root has at least $|H|$ distinct conjugates over $\calH(a_s)$.

This root defines an $L_s$-valued point over $a_s$ in some translate of $\widetilde U_1$. Translating back gives an $L_s$-valued point $\widetilde a_s$ of $\widetilde U_1$. Its image has residue degree at least $|H|$ over $\calH(a_s)$. Since $\widetilde U_1$ has degree $|H|$ over $U_1$, this is the unique point over $a_s$. Every nonempty open and closed subspace of $\widetilde U_1$ is finite \'etale over the connected space $U_1$, hence surjects onto $U_1$ and must contain this point, so $\widetilde U_1$ is connected.

Finally, every nonzero horizontal function on $\widetilde U_1$ is invertible by \cite[Lem.~3.2.14]{KedI}, so $H^0_{\dR}(\widetilde U_1, \calO_{\widetilde U_1})$ is a field. Evaluation at a classical point embeds it into a finite extension of $K_{\mathrm c}$, while evaluation at $\widetilde a_s$ embeds it into $L_s$. Since $|L_s^\times| \cap |\pi_{\mathrm c}|^{\QQ} = |\pi_{\mathrm c}|^{\ZZ}$ by our choice of $s$ and every finite extension of $K_{\mathrm c}$ is totally ramified, we obtain $H^0_{\dR}(\widetilde U_1, \calO_{\widetilde U_1}) = K_{\mathrm c}$.
\end{proof}

\begin{lem}\label{lem: radii on a relative disc}
Let $M$ be a finite locally free module of rank $d$ with integrable $K_{\mathrm c}$-connection on $S \times \{|x| \le 1\}$, where $S = \calA_{K_{\mathrm c}}(U)$ for a nonempty open convex subset $U \subset \RR^a$. For $s \in U$ and $\rho = e^{-s}$, we have
\[
T(M, (\rho, r')) \ge T(M, (\rho, r)) \qquad\text{for } 0 < r' \le r \le 1.
\]
\end{lem}

\begin{proof}
We may assume $d > 0$. Write $t_1, \ldots, t_a$ for the coordinates on $S$, and let $F$ be the completion of $K_{\mathrm c}(t_1, \ldots, t_a)$ for the Gauss norm of polyradius $\rho$. By \cite[Rem.~1.5.4]{KedlayaXiao}, the derivations $\partial_{t_1}, \ldots, \partial_{t_a}$ on $F$ are of rational type. Apply \cite[Notation~2.4.3 and Thm.~2.4.4(c)]{KedlayaXiao} to the pullback of $M$ to the closed unit disc over $F$, with these derivations and $\partial_x$. Then $u \mapsto -\log T(M, (\rho, e^{-u}))$ is nonincreasing for $u \ge 0$, as desired.
\end{proof}

The bound on the degrees of the symmetric powers in the following lemma is independent of $H$, so we can fix $\calW$ in Step~2 of the proof of Theorem~\ref{thm: reduction at minimal valuations} before $H$ is determined in Step~3.

\begin{lem}\label{lem: finite tame detection}
Let $F$ be a complete discretely valued field of mixed characteristic $(0, p)$ with algebraically closed residue field and $\mu_p \subset F$. For each integer $n \ge 0$, there exists an integer $d \ge 1$, depending only on $F$ and $n$, with the following property. Let $\pi : \widetilde U_1 \to U_1$ be a finite \'etale $H$-torsor of connected smooth rigid analytic spaces over $F$ satisfying $H^0_{\dR}(\widetilde U_1, \calO_{\widetilde U_1}) = F$, where $H$ admits a normal $p$-subgroup with abelian prime-to-$p$ quotient. Let $M$ be a differential module of rank $n$ on $U_1$ such that $\pi^* M$ is unipotent. If $M$ is not unipotent on $U_1$, then one of the summands in
\[
\calW = \bigoplus_{r=1}^n \bigoplus_{j=1}^d \Sym^j\!\left(\bigwedge^r M\right)
\]
contains a horizontal line subbundle $N$ of the form
\[
N \simeq \bigl(\pi_*(\calO_{\widetilde U_1} \otimes_F F_\chi)\bigr)^H
\]
for a nontrivial character $\chi : H \to F^\times$ of order $p$ or of order prime to $p$. Here $F_\chi = F e_\chi$ with $h(e_\chi) = \chi(h) e_\chi$, and $H$ acts diagonally on $\calO_{\widetilde U_1} \otimes_F F_\chi$ by $h(b \otimes e_\chi) = (h^{-1})^* b \otimes \chi(h) e_\chi$.
\end{lem}

\begin{proof}
For $n = 0$, take $d = 1$. Suppose $n \ge 1$ and $M$ is not unipotent. Choose a unipotent horizontal subbundle $M_0 \subset M$ of maximal rank, allowing $M_0 = 0$. Put $a = \rank M_0$, $Q = M / M_0$, and
\[
V = H^0_{\dR}(\widetilde U_1, \pi^* Q).
\]
The first term of a unipotent filtration of $\pi^* M$ with nonzero image in $\pi^* Q$ induces a nonzero map from its trivial graded piece to $\pi^* Q$, so $V \neq 0$. Any nonzero element of $V^H$ would descend to a nonzero horizontal section of $Q$. By \cite[Lem.~3.2.14]{KedI}, this section would generate a trivial line subbundle of $Q$. Its inverse image in $M$ would be unipotent of rank $a+1$, contradicting the maximality of $a$. Hence $V^H = 0$.

Since $H^0_{\dR}(\widetilde U_1, \calO_{\widetilde U_1}) = F$, any $F$-linearly independent horizontal sections of $\pi^* Q$ generate a trivial subbundle. Indeed, modulo the subbundle generated by the preceding sections, each successive section is nonzero and we apply \cite[Lem.~3.2.14]{KedI} again. Thus the evaluation map identifies $\calO_{\widetilde U_1} \otimes_F V$ with a subbundle of $\pi^* Q$. A horizontal trivialization of $\det M_0$ gives
\[
Q \simeq \det M_0 \otimes Q \hookrightarrow \bigwedge^{a + 1} M.
\]

Let $G \subset \GL_F(V)$ be the image of $H$, and let $P \triangleleft G$ be the image of the given normal $p$-subgroup of $H$. Normalize the discrete valuation $v_F$ by $v_F(F^\times) = \ZZ$, and put $e = v_F(p)$. Any element of $P$ of order $p^s > 1$ has a primitive $p^s$-th root of unity $\zeta$ as an eigenvalue. Since $[F(\zeta) : F] \le \dim_F V \le n$ and $v_F(\zeta - 1) = e / (p^{s-1}(p - 1))$, the integrality of $e(F(\zeta) / F) v_F(\zeta - 1)$ gives $p^{s-1}(p - 1) \le e n$. Thus $\exp(P) \le 2 e n$,\footnote{Here $\exp(P) = \min\{N \ge 1 : g^N = 1 \text{ for all } g \in P\}$.} and \cite[Thm.~1]{HerzogPraeger} gives
\[
|P| \le \exp(P)^{\dim_F V} \le d \coloneqq (2 e n)^n.
\]

Take $G' = P$ if $G \neq P$, and choose a normal subgroup $G' \triangleleft G$ of index $p$ if $G = P$. Since $G \subset \GL_F(V)$ acts faithfully and $F$ is infinite, we can choose $v \in V$ with trivial $G$-stabilizer outside the finite union of subspaces $\ker(g - \id_V)$ for $1 \neq g \in G$. Consider the polynomial
\[
\prod_{h \in G'} (T - h v) \in (\Sym_F V)[T].
\]
Its coefficients lie in $(\Sym_F V)^{G'}$. Any $g \in G$ fixing all the coefficients permutes the roots $\{h v : h \in G'\}$ and therefore sends $v$ to $h v$ for some $h \in G'$, so $g = h \in G'$ since $\Stab_G(v) = \{1\}$. Since $G' \neq G$, there is an index $1 \le j \le |G'| \le d$ for which the coefficient of $T^{|G'| - j}$ in $(\Sym^j V)^{G'}$ is not fixed by $G$.

By construction, the quotient $G / G'$ is either finite abelian of order prime to $p$ or cyclic of order $p$. Since $\mu_p \subset F$ and $F$ is complete with algebraically closed residue field, $F$ contains all roots of unity of order dividing $|G / G'|$. Hence $(\Sym^j V)^{G'}$ is the direct sum of its character spaces for $G / G'$. Since the action is nontrivial, it contains an $F$-line $F_\chi$ on which $G / G'$ acts through a nontrivial character $\chi$. Regard $\chi$ as a character of $H$. The inclusion $\calO_{\widetilde U_1} \otimes_F V \hookrightarrow \pi^* Q$ induces a horizontal line subbundle $\calO_{\widetilde U_1} \otimes_F F_\chi \subset \pi^*(\Sym^j Q)$. By $H$-descent we obtain the desired $N \subset \Sym^j Q \subset \Sym^j(\bigwedge^{a + 1} M)$.
\end{proof}

Assume that $\ell$ in \S\ref{sec: relative curve domains} is algebraically closed and put $v = -\log |\cdot|_\ell$. For a point $\alpha$ of the Berkovich closed unit disc over $\ell$, denote its seminorm on $\ell[x]$ by $|\cdot|_\alpha$. For $h \in \mathfrak o_\ell$ and $0 \le t \le 1$, let $\alpha_{h, t}$ be the Gauss point given as in \cite[Defn.~2.2.4]{KedIV} by
\[
\left|\sum_j c_j (x - h)^j\right|_{h, t} = \max_j |c_j|_\ell t^j.
\]
Write $\beta \ge \alpha$ if $|P|_\beta \ge |P|_\alpha$ for all $P \in \ell[x]$. Thus $\alpha_{h, t} \ge \alpha$ if and only if $|x - h|_\alpha \le t$. Put $r(\alpha) = \inf_{h \in \mathfrak o_\ell} |x - h|_\alpha$ and $s_0 = -\log r(\alpha)$, allowing $s_0 = +\infty$. A point of type~(i) is evaluation at some $h \in \mathfrak o_\ell$ and has radius $0$. A point of type~(iv) is the infimum of the Gauss points of nested closed discs with empty intersection and radii decreasing to $r(\alpha) > 0$ \cite[Prop.~2.2.7 and Defn.~2.2.11]{KedIV}.

Put $\omega = |p|^{1/(p-1)}$. As in \cite[Defn.~3.1.3]{KedIV}, write the subsidiary radii of a differential module $E$ at the Gauss point of radius $e^{-s}$ as $e^{-f_i(E, s)}$, in nondecreasing order. The corresponding intrinsic radii are $e^{s - f_i(E, s)}$.

For $j \ge 0$, put $\rho_j = \exp(-p^{-j})$. The Frobenius endomorphism of $W(\mathfrak o_\ell)$, extended $\calO_{E_{\mathrm c}}$-linearly, induces an isometric isomorphism $\varphi : F_{\rho_j} \to F_{\rho_{j+1}}$ (cf.\ the end of \S\ref{sec: relative curve domains} for $F_\rho$) since $\ell$ is perfect and $\rho_{j+1}^p = \rho_j$. Extend $\varphi$ to
\[
\varphi : F_{\rho_j}\langle x\rangle \to F_{\rho_{j+1}}\langle x\rangle,
\qquad x \mapsto (1 + x)^p - 1.
\]
As in \cite[Lem.~5.5.2]{KedIV}, the next lemma gives a single change of coordinate valid for all sufficiently large $j$.

\begin{lem}\label{lem: type IV Robba condition}
Let $\alpha$ be a point of type~(i) or~(iv) with $|x|_\alpha < 1$, and let $L \subset \ell$ be a dense subfield. For all sufficiently large $j$, let $E_j$ be a differential module on the closed unit disc over $F_{\rho_j}$ with a horizontal isomorphism $\varphi^* E_j \simeq E_{j+1}$. Suppose that for some $\omega < d < 1$ each $E_j$ admits a horizontal basis on every open subdisc of radius $d$ after any complete extension of the coefficient field.

There exist $h, g \in L$ with $a = v(g) > 0$ and $0 < |x - h|_\alpha < e^{-a}$ such that the following assertions hold for all sufficiently large $j$. Put $s_* = -\log |x - h|_\alpha - a$ and write $E'_j$ for the pullback by $x = [h] + [g] x'$.
\begin{enumerate}
\item\label{item: typeIV-1} At $|x'| = \rho_j^s$ for $0 \le s \le s_*$, each subsidiary radius of $E'_j$ is either $\rho_j^s$ throughout or $\rho_j^c$ throughout for some $c \ge s_*$ independent of $j$. In type~(i) all radii are $\rho_j^s$.
\item\label{item: typeIV-2} There is a decomposition $E'_j = E'_{0, j} \oplus E'_{1, j}$ on the closed unit disc. The first summand admits a horizontal basis on $|x'| < 1$ and the second has all subsidiary intrinsic radii strictly less than $1$ at $|x'| = \rho_j^s$ for $0 < s < s_*$.
\item\label{item: typeIV-3} For $s_-, s_+ \in v(\ell^\times)$ with $0 < s_- < s_+ < s_*$, any horizontal line subbundle of $E'_j$ on $\rho_j^{s_+} \le |x'| \le \rho_j^{s_-}$ with trivial $p$-th tensor power extends uniquely to a horizontal line subbundle on $|x'| < 1$.
\end{enumerate}
\end{lem}

\begin{proof}
We may assume $E_j$ has positive rank. We prove \textup{(\ref{item: typeIV-1})} and \textup{(\ref{item: typeIV-2})} together for $E_j$ and $\Sym^p E_j$. For $h \in \ell$ with $|h|_\ell < 1$, let $R_{i, j}(h, s)$ be the $i$-th smallest subsidiary radius of either module at the Gauss point of center $[h]$ and radius $\rho_j^s$. For $B > 0$ with $\rho_j^B > \omega$, we claim that
\[
R_{i, j+1}(h, s)^p = R_{i, j}(h, s)
\qquad (0 \le s \le B).
\]
Increasing $B$ slightly if necessary, we may assume $B \in v(\ell^\times)$ and $\rho_j^B > \omega$. Put $\eta = [1 + h]$. In both $F_{\rho_j}$ and $F_{\rho_{j+1}}$ we have $|(\eta - 1) - [h]| \le |p| < \rho_j^B$, so we may replace the center $[h]$ by $\eta - 1$ for $0 \le s \le B$. Since $\varphi(\eta - 1) = \eta^p - 1$, the substitution in the coordinate $X = x - (\eta - 1)$ is $X \mapsto (X + \eta)^p - \eta^p$. On $[\rho_j^B, 1]$ the smallest subsidiary radius is at least $\min\{d, \rho_j^B\} > \omega^p$ by \cite[Prop.~4.3.7]{KedCurves2015}. The claim follows from \cite[Defn.~3.3.3 and Thm.~3.3.4(c)]{KedIV} with $I = [\rho_{j+1}^B, 1]$, as in the proof of \cite[Cor.~4.7.3]{KedIV}.

Suppose first that $\alpha$ has type~(i). Fix a sufficiently large $j_0$ and choose $g, h \in L$ with $a = v(g)$ satisfying $\omega < \rho_{j_0}^a < d$ and $0 < |x - h|_\alpha < e^{-a}$. This is possible since $L$ is dense and $v(\ell^\times)$ is divisible. At $s = a$ all radii equal $\rho_{j_0}^a$ for $j = j_0$, hence equal $\rho_j^a$ for $j \ge j_0$ by the claim with $B = a$. After rescaling, \cite[Thm.~9.6.1]{KedPDE2010} gives a horizontal basis on the open unit disc. This proves the first two assertions in this case.

Suppose next that $\alpha$ has type~(iv). Fix a sufficiently large $j_0$ with $\rho_{j_0}^{s_0} > \omega$ and put $\rho = \rho_{j_0}$. For $0 < s < s_0$, choose $h_s \in \mathfrak o_\ell$ with $|x - h_s|_\alpha \le e^{-s}$. The closed discs $D_s = \{|x - [h_s]| \le \rho^s\}$ are nested since for $t > s$ we have
\[
|[h_t] - [h_s]|_{\rho^v} \le \max\{|p|, \rho^{v(h_t - h_s)}\} \le \rho^s.
\]
Their intersection in $\widehat{\overline{F_\rho}}$ is empty. Otherwise, an algebraic point within distance $\rho^{s_0}$ of a point in the intersection belongs to every disc. If $P \in F_\rho[x]$ is its minimal polynomial, the supremum norm of $P$ on $D_s$ decreases strictly with $s$, since the norm of the corresponding linear factor is $\rho^s$ while the norms of the other factors are nonincreasing. In the coordinate $X = 1 + x$, we have $\varphi(X) = X^p$ and may take $[1 + h_s]$ as the center of $D_s$ since $|1 + h_s|_\ell = 1$ and $|[1 + h_s] - 1 - [h_s]|_{\rho^v} \le |p| < \rho^{s_0}$. Applying \cite[Lem.~4.7.4(b)]{KedIV} to $P(X - 1)$ at the translate of $\alpha$ in the coordinate $X$ shows that the supremum norm of $P$ on $D_s$ is constant for $s$ sufficiently close to $s_0$, a contradiction.

The Gauss points thus tend to a point of type~(iv). By \cite[Lem.~4.5.14]{KedCurves2015}, with the correction to the proof of \cite[Thm.~3.8.16]{KedCurves2015} in \cite[p.~2664]{KedShihoCorr2017}, the optimal radii of convergence are constant near this point. Write them as $\rho^{c_i}$. By \cite[Prop.~4.3.7]{KedCurves2015},
\[
R_{i, j_0}(h_s, s) = \min\{\rho^s, \rho^{c_i}\}
\]
for $s$ sufficiently close to $s_0$. Choose $g \in L$ with $0 < a = v(g) < s_0$ such that this formula holds for both modules on $[a, s_0)$ and $a$ exceeds all the $c_i$ less than $s_0$. Choose $h \in L$ with $|x - h|_\alpha < e^{-a}$. Since $\alpha$ has type~(iv), we have $a + s_* < s_0$. For $a \le s \le a + s_*$ we may take $h_s = h$. The claim with $B = s_0$ gives the same formula with $\rho_j$ in place of $\rho$. After rescaling, the radii at $|x'| = \rho_j^s$ are $\min\{\rho_j^s, \rho_j^{c_i - a}\}$ for $0 \le s \le s_*$. By our choice of $a$, either $c_i - a < 0$ or $c_i - a \ge s_0 - a > s_*$. This proves \textup{(\ref{item: typeIV-1})}.

Apply \cite[Cor.~3.6.8]{KedCurves2015} at the outer radius $1$, taking the index to be the number of radii strictly less than $1$ there. In the notation of that corollary, put $E'_{0, j} = M_0$ and $E'_{1, j} = \bigoplus_{k > 0} M_k$. By continuity, all subsidiary radii of $E'_{0, j}$ at $|x'| = 1$ equal $1$, so it admits a horizontal basis on $|x'| < 1$ by \cite[Thm.~9.6.1]{KedPDE2010}. This proves \textup{(\ref{item: typeIV-2})}.

On the annulus in~\textup{(\ref{item: typeIV-3})}, every horizontal section of $E'_j$ projects to zero in $E'_{1, j}$, since a nonzero projection would generate a trivial differential submodule at a Gauss point and hence give a subsidiary intrinsic radius of $1$, contrary to~\textup{(\ref{item: typeIV-2})}. Its coordinates in a horizontal basis of $E'_{0, j}$ are constant, so it extends uniquely to the open disc. Let $N$ be the given line subbundle on the annulus. The same argument for $\Sym^p E'_j$ extends a horizontal generator $w$ of $N^{\otimes p}$ to the open disc. By symmetrization we may view the extension of $w$ as a section of $(E'_j)^{\otimes p}$. Contraction with this section in $p - 1$ factors gives a horizontal map
\[
((E'_j)^\vee)^{\otimes(p - 1)} \to E'_j.
\]
By \cite[Lem.~3.2.14]{KedI}, the image is a horizontal subbundle. It restricts to $N$ on the annulus and hence has rank one. For any two such extensions, the projection of either to the quotient by the other vanishes on the annulus and hence on $|x'| < 1$. This proves uniqueness.
\end{proof}

The \hyperlink{diagram-minimal}{first diagram} of Appendix~\ref{app: valuation proof diagrams} summarizes the proof of the following theorem.

\begin{thm}\label{thm: reduction at minimal valuations}
Let $X$ be a smooth integral $k$-variety, let $Z \subset X$ be an effective Cartier divisor, and let $M$ be a boundary module on $(X, Z)$. Then $M$ has local semistable reduction at every minimal valuation of $k(X)$ centered on $Z$.
\end{thm}
\begin{proof}
Fix a minimal valuation $v$ of $k(X)$ centered on $Z$. We induct on $\trdft(v)$ for boundary modules over $K_0$. After passing to a local alteration around $v$, we keep the notation $v$ for the chosen prolongation, since finite extensions of valued function fields preserve rational rank, residue transcendence degree, and hence $\trdft(v)$. Fix the auxiliary coefficient extension $E_{\mathrm c} = \Qp(\zeta_p)$ with $\pi_{\mathrm c} = \zeta_p - 1$, put $K_{\mathrm c} = K_0 E_{\mathrm c}$ with $\sigma_0$ fixing $E_{\mathrm c}$, and choose $\pi_0 \in E_{\mathrm c}$ satisfying $\pi_0^{p-1} = -p$ and $\pi_0 \equiv \pi_{\mathrm c} \pmod{\pi_{\mathrm c}^2}$.

\smallskip\noindent\emph{Step 1. The base case $\trdft(v) = 0$.}
Suppose $\trdft(v) = 0$ and put $n = \dim X = \ratrank(v)$. Apply \cite[Prop.~6.1.3]{KedIII} to generators of the coordinate ring of an affine neighborhood of the center of $v$, a local equation of $Z$, and elements of $\mathfrak o_v$ whose values form a $\ZZ$-basis of $\Gamma_v$. As in the proof of \cite[Prop.~6.1.5]{KedIII}, we obtain a birational model over $X$ with \'etale coordinates $\bar z_1, \ldots, \bar z_n$ at the center such that $\alpha_i = v(\bar z_i) > 0$ form a $\ZZ$-basis of $\Gamma_v$. We keep the notation $X$, $Z$, and $M$ for an affine neighborhood of this center and the pullbacks of $Z$ and $M$. A local equation of $Z$ is $\bar u \prod_i \bar z_i^{m_i}$, where $\bar u$ is a unit, $m_i \ge 0$, and $\sum_i m_i > 0$. Lift the coordinates to $z_i$ and use the Frobenius lift $\sigma(z_i) = z_i^p$.

At the Gauss point of polyradius $s^\alpha = (s^{\alpha_1}, \ldots, s^{\alpha_n})$, any lift of the boundary equation has norm $s^{\sum_i m_i \alpha_i}$ for $s < 1$ sufficiently close to $1$. Thus, for $\epsilon < 1$ sufficiently close to $1$ and each closed interval $I \subset [\epsilon, 1)$, we can choose a closed polyannulus $P$ in the domain of $\Phi_M$ containing the Gauss points of polyradii $s^\alpha$ for $s \in I$. Extending scalars from $\calO(P)$ to $\calR_I^\alpha$ of \cite[Defn.~5.1.1]{KedIII} gives a module $M_I$. Restricting to intersections shows that $M_I$ is independent of $P$ and that the $M_I$ are compatible as $I$ varies. For $I \subset [\epsilon^{1/p}, 1)$, $\Phi_M$ induces $\sigma^* M_{I^p} \simeq M_I$, where $I^p = \{s^p : s \in I\}$. By \cite[Lem.~5.1.4(a), (c)]{KedIII}, the $M_I$ are finite free and define a $(\varphi, \nabla)$-module over $\calR^\alpha$.

By \cite[Defns.~2.2.6 and~2.3.6]{KedFake} and \cite[Rem.~5.1.3 and Prop.~6.1.2]{KedIII}, the integral generalized Robba ring $\calR^{\alpha, \mathrm{int}}$ is a henselian discrete valuation ring with residue field $\widehat{k(X)}_v$. By \cite[Defn.~5.1.5 and Thm.~5.1.8(b)]{KedIII} and \cite[Defn.~2.4.1 and Rem.~3.2.6]{KedFake}, the underlying differential module becomes unipotent over $\calR^\alpha \otimes_{\calR^{\alpha, \mathrm{int}}} S$ for some finite \'etale $\calR^{\alpha, \mathrm{int}}$-algebra $S$. We may take $S$ to be local.

By Krasner's lemma, the residue field of $S$ is the completion $\widehat E_w$ of a finite separable extension $E / k(X)$ at a prolongation $w$ of $v$. Apply \cite[Prop.~6.1.3]{KedIII} in $E$ as above, now including the $\bar z_i$ among the functions to be made monomial. We obtain a local alteration $g : Y \to X$ with \'etale coordinates $\bar y_1, \ldots, \bar y_n$ at the center of $w$ such that $\beta_j = w(\bar y_j) > 0$ form a $\ZZ$-basis of $\Gamma_w$ and $g^* \bar z_i = \bar u_i \prod_j \bar y_j^{a_{ij}}$ with $\bar u_i$ a unit.

Lift the units to $u_i$ and lift $g$ by formal \'etaleness with $z_i \mapsto u_i \prod_j y_j^{a_{ij}}$. Put $\beta = (\beta_1, \ldots, \beta_n)$. In the completion at the center of $w$, each $u_i$ is a unit of $W(k)[[y_1, \ldots, y_n]] \subset \calR^{\beta, \mathrm{int}}$. Thus $u_i$ and $u_i^{-1}$ have Gauss norm $1$ at $s^\beta = (s^{\beta_1}, \ldots, s^{\beta_n})$ for $0 < s < 1$. Hence $\|u_i \prod_j y_j^{a_{ij}}\|_{s^\beta} = s^{\sum_j a_{ij} \beta_j} = s^{\alpha_i}$, so the substitution does not increase the Gauss norm from $s^\alpha$ to $s^\beta$ on Laurent polynomials. By completion with respect to these norms for $s \in [\epsilon, 1)$ and passage to the union over $\epsilon$ sufficiently close to $1$, we obtain $\calR^\alpha \to \calR^\beta$. Since $u_i^{\pm 1}$ have integral coefficients, the substitution restricts to $\calR^{\alpha, \mathrm{int}} \to \calR^{\beta, \mathrm{int}}$. On residue fields it induces $\widehat{k(X)}_v \hookrightarrow \widehat E_w$. By Hensel's lemma, the map on integral subrings extends to $S \to \calR^{\beta, \mathrm{int}}$. Thus $\calR^\alpha \to \calR^\beta$ factors through $\calR^\alpha \otimes_{\calR^{\alpha, \mathrm{int}}} S$, so $g^* M$ is unipotent over $\calR^\beta$. A basis adapted to its unipotent filtration is defined for $s$ sufficiently close to $1$, and hence $T(g^* M, (s^{\beta_1}, \ldots, s^{\beta_n})) = 1$ there (cf.\ \S\ref{subsec: logarithmic extension criterion} for the notation $T$).

Use the Frobenius lift $y_j \mapsto y_j^p$ for $g^* M$ by Remark~\ref{rem: choice of boundary Frobenius lift}. Take a closed rational box in $\RR_{>0}^{n-1}$ containing $(\beta_1/\beta_n, \ldots, \beta_{n-1}/\beta_n)$ in its interior. For $(x_1, \ldots, x_{n-1})$ in this box, the weight of the pulled-back boundary monomial in the direction $(x_1, \ldots, x_{n-1}, 1)$ is positive and bounded. Thus $g^* M$ and its Frobenius structure are defined on the polyannuli required in \cite[Prop.~6.2.1]{KedIII} for $\rho$ sufficiently close to $1$. Since the $\beta_j$ form a $\ZZ$-basis of $\Gamma_w$, the numbers $1, \beta_1/\beta_n, \ldots, \beta_{n-1}/\beta_n$ are linearly independent over $\QQ$. Apply that proposition with $\rho = s^{\beta_n}$ and choose a convex open neighborhood $V$ of $(\beta_1/\beta_n, \ldots, \beta_{n-1}/\beta_n)$ on which its conclusion holds. For each rational vector $b$ in the open cone over $V \times \{1\}$, taking $\rho = e^{-r b_n}$ gives $T(g^* M, e^{-r b}) = 1$ for all sufficiently small $r > 0$. Theorem~\ref{thm: logarithmic model on a cone} at the center of $w$ then gives the required local alteration.

\smallskip\noindent\emph{Step 2. Choosing the relative curve.}
Suppose $\trdft(v) > 0$, and assume the theorem holds over $K_0$ for all minimal valuations of smaller defect. By the proof of \cite[Lem.~5.1.2]{KedIV}, after passing to a local alteration we obtain a smooth relative curve $\pi : X \to X^0$ with geometrically integral generic fiber as in \S\ref{sec: relative curve domains}, such that the restriction $v^0 = v|_{F_0}$ to $F_0 = k(X^0)$ is nontrivial with $\trdft(v^0) = \trdft(v) - 1$. Write $z$ for the center of $v$ and put $z^0 = \pi(z)$. After a further base change if necessary, we may choose $x, h, g$ as in \S\ref{sec: relative curve domains} with $0 < v^0(g) \le v(x - h)$ by \cite[Rem.~5.1.7]{KedIV}.

Let $\bar T_i$ be local equations for the components through $z^0$ of the simple normal crossings divisor on $X^0$ chosen when constructing the relative curve. The values $v^0(\bar T_i)$ form a $\QQ$-basis of $\Gamma_{v^0} \otimes_{\ZZ} \QQ$ \cite[Defn.~2.3.4]{KedIV}, and near $z$ the preimage of $Z$ is supported on $V(\prod_i \pi^* \bar T_i)$. Complete the $\bar T_i$ to a system $(\bar T_\nu)_{\nu=1}^{\dim X^0}$ of \'etale coordinates centered at $z^0$, and denote their formal lifts on $\mathfrak P^0$ by $T_\nu$. Shrink $X^0$ so that $z^0$ is the only point above the origin. The center of $v$ lifts to the closure of the graph of $(x - h) / g$, whose fiber over $z^0$ is an affine line mapping to $z$. Retain the notation $X, \pi, z$ and translate the new coordinate, again denoted by $x$, so that $x(z) = 0$. On an open neighborhood of $X_{z^0}$, the boundary equation is a unit times $\prod_i \bar T_i^{m_i}$ with $m_i \ge 0$ and $\sum_i m_i > 0$.

Choose $\xi_2 \in (|p|, 1)$ sufficiently close to $1$ so that $M$ is defined on the product of $\{|x| \le 1\}$ with the open subspace $\{\prod_i |T_i|^{m_i} > \xi_2\}^{\circ}$ of $\tub{z^0}_{\mathfrak P^0}$. This domain is connected, so $M$ has constant rank $n$ there. If $n = 0$, every positive rational direction in the chart at $z$ satisfies $T = 1$ sufficiently close to the outer boundary, and Theorem~\ref{thm: logarithmic model on a cone} applies directly. Assume $n \ge 1$, fix the integer $d_{\max} = d(n, K_{\mathrm c})$ of Lemma~\ref{lem: finite tame detection}, and put
\[
\calW = \bigoplus_{j=1}^n \bigoplus_{m=1}^{d_{\max}} \Sym^m\!\left(\bigwedge^j M_{K_{\mathrm c}}\right).
\]

Fix a prolongation of $v^0$ to $\overline{F_0}$ and let $\ell = \widehat{\overline{F_0}}$ be its completion. Choose a point $\alpha$ of the Berkovich closed unit disc over $\ell$ extending the seminorm $e^{-v}$ on $F_0[x]$. By \cite[Lem.~2.2.3, Defn.~5.2.1, and Lem.~5.2.2]{KedIV}, $\alpha$ has type~(i) or~(iv), and under the embedding of \S\ref{sec: relative curve domains}, evaluation at $\alpha$ recovers $v$ on $F = k(X)$ by approximation modulo powers of the maximal ideal at $z^0$. In all subsequent changes of relative curve, we keep $\ell$ fixed, choose compatible prolongations as in \cite[Rem.~5.2.4]{KedIV}, and retain the notation $F_0, F, x, \alpha$ for the corresponding data on the current curve.

By formal \'etaleness, the inclusion $\calO(X^0) \hookrightarrow \mathfrak o_\ell$ lifts uniquely to a $W(k)$-algebra homomorphism $e_0 : \Gamma(\mathfrak P^0, \calO) \to W(\mathfrak o_\ell)$ sending each $T_\nu$ to $[\bar T_\nu]$. For $\rho = \rho_j$, write $e$ for the map from the closed unit disc over $F_\rho$ given by $e_0$ on the base and $x \mapsto x$ on the disc. Its image lies in the above product for $j$ sufficiently large, since $|e_0(T_\nu)|_{\rho^{v^0}} < 1$ for all $\nu$ and
\[
\prod_i |e_0(T_i)|_{\rho^{v^0}}^{m_i} = \rho^{\sum_i m_i v^0(\bar T_i)} \to 1.
\]
Write $(e^* \calW)_\rho$ for the pullback with its $\partial_x$-connection.

By Remark~\ref{rem: choice of boundary Frobenius lift}, we may take the Frobenius lift $\sigma$ sending each $T_\nu$ to $T_\nu^p$ and $x$ to $(1 + x)^p - 1$. Since $e_0 \circ \sigma = \varphi \circ e_0$ on the base by formal \'etaleness, we obtain horizontal isomorphisms
\[
\varphi^* (e^* \calW)_{\rho_j} \simeq (e^* \calW)_{\rho_{j+1}}
\qquad (j \gg 0).
\]
Fix $d \in |p|^{\QQ}$ with $\omega < d < 1$. On the chart with coordinates $(T_\nu, x)$ around $X_{z^0}$, choose $\xi \in (\xi_2, 1)$ as in Lemma~\ref{lem: Taylor comparison near the outer boundary} for $\calW$ and $d$. Write $x_1, x_2$ for the coordinates on the product of two copies of the closed unit disc over $F_\rho$. Since $x$ identifies $X_{z^0}$ with $\Aff_k^1$, the pair $(e \circ \operatorname{pr}_1, e \circ \operatorname{pr}_2)$ maps $\{|x_2 - x_1| \le d\}$ into the tube of the diagonal. The base coordinates agree, so for $j$ sufficiently large the pair factors through $\calT_{\xi, d}$. After any complete extension of $F_\rho$, fixing $x_1$ in \eqref{eq: evaluated stratification} gives a horizontal basis on the open disc of radius $d$ centered at $x_1$.

Consider the initial relative curve and all those obtained from it by finite sequences of simple base changes, graph modifications, and relative Artin--Schreier covers of the form \eqref{eq: relative Artin Schreier chart} in Step~5. On each curve we take a prolongation of $v$ and a relative coordinate $x$ vanishing at its center. We require that the generic fiber be geometrically integral, the fiber over the center on the base be an affine line with coordinate $x$, and, near this fiber, the pullback of $Z$ be supported on the inverse image of the chosen divisor on the base.

On each such curve we use the pullback of the same $\calW$ and put
\[
h_\rho = \dim_{F_\rho} H^0_{\partial_x}\bigl(\{|x| \le 1\}, (e^* \calW)_\rho\bigr),
\qquad \rho = \rho_j.
\]
A horizontal section is determined by its value at $0$. Since $\varphi$ fixes $0$ and identifies the coefficient fields, pullback preserves linear independence at $0$. Thus
\[
h_{\rho_j} \le h_{\rho_{j+1}} \le \rank \calW
\]
for all sufficiently large $j$. Hence $h_{\rho_j}$ stabilizes as $j$ increases. Choose the curve, the prolongation of $v$, and the coordinate $x$ to maximize $\lim_{j \to \infty} h_{\rho_j}$.

For a simple base change, choose a formal lift $\widetilde\tau_0$ of the base morphism and extend it to the relative discs by $x \mapsto x$. If $e'_0$ denotes the evaluation on the new base, then $e'_0 \circ \widetilde\tau_0^* \equiv e_0 \pmod p$ as maps from $\Gamma(\mathfrak P^0, \calO)$ to $W(\mathfrak o_\ell)$. For $j$ sufficiently large, Lemma~\ref{lem: Taylor comparison near the outer boundary} at $d = |p|$ identifies the two pullbacks on the closed unit disc via \eqref{eq: evaluated stratification}. Thus $h_{\rho_j}$ is unchanged.

Apply Lemma~\ref{lem: type IV Robba condition} to $(e^* \calW)_{\rho_j}$ with $L = F_0^{\sep}$, which is dense in $\ell$. Let $h, g, a, s_*$ be as in that lemma. Here and below, to make finitely many elements of $F_0^{\sep}$ of positive $v^0$-valuation regular at the center, we replace $X^0$ by the spectrum of the subalgebra of $F_0^{\sep}$ generated by $\calO(X^0)$ and these elements. We then apply \cite[Thm.~4.1 and Rem.~4.2]{dJong} and \cite[Lem.~2.3.5]{KedIV} to the union of the inverse image of $V(\prod_i \bar T_i)$ and the zero loci of the nonzero adjoined elements. At most $\ratrank(v^0)$ components of the reduced inverse image of this union pass through the new center. Near this center, the pullbacks of the $\bar T_i$ are units times monomials in local equations for these components. Since the values $v^0(\bar T_i)$ form a $\QQ$-basis of $\Gamma_{v^0} \otimes_{\ZZ} \QQ$, there are $\ratrank(v^0)$ such components, and each occurs in the pullback of some $\bar T_i$. The values of these local equations again form a $\QQ$-basis. Complete these local equations to \'etale coordinates at the new center. Since $|h|_\ell \le \max\{|x|_\alpha, |x - h|_\alpha\} < 1$, we can apply this construction to the nonzero elements among $g$ and $h$. Both functions vanish at the new center. We now put $x' = (x - h) / g$. Write $\widehat h, \widehat g$ for the images under $e_0$ of lifts of $h, g$ on the formal base. For $j$ sufficiently large,
\[
|\widehat h - [h]|_{\rho^{v^0}}, \ |\widehat g - [g]|_{\rho^{v^0}} \le |p| < \rho^a.
\]
Thus $x = \widehat h + \widehat g x'$ and $x = [h] + [g] x'$ have the same image disc. The substitution $x' \mapsto (\widehat h - [h]) / [g] + (\widehat g / [g]) x'$ has linear coefficient of norm $1$ and constant term of norm at most $|p| / \rho^a < \rho^{s_*}$ for $j$ sufficiently large. Hence this change of coordinate fixes the Gauss point of radius $\rho^s$ for $0 \le s \le s_*$ and preserves the annuli in Lemma~\ref{lem: type IV Robba condition}\textup{(\ref{item: typeIV-3})}. All three assertions of the lemma therefore hold in the new coordinate. Restriction of horizontal sections to this subdisc is injective, so $h_{\rho_j}$ does not decrease. Hence $\lim_{j \to \infty} h_{\rho_j}$ remains maximal. Rename $x'$ as $x$ and retain the notation $\alpha$ for the new point, so $v(x) = -\log |x|_\alpha = s_*$.

Since $v^0(\ell^\times) = \Gamma_{v^0} \otimes_{\ZZ} \QQ$ has finite rational rank, we may choose $s_1 \in (0, v(x))$ outside $v^0(\ell^\times)$. The Gauss valuation
\[
v_1\!\left(\sum_i a_i x^i\right) = \min_i \{v^0(a_i) + i s_1\}
\]
on $\ell\langle x\rangle$ restricts to a minimal valuation on $F$ centered at $z$ with $\trdft(v_1) = \trdft(v^0) = \trdft(v) - 1$, since on $F_0(x)$ it adjoins one rationally independent value without changing the residue field and $F / F_0(x)$ is finite.

\smallskip\noindent\emph{Step 3. Applying induction at $v_1$.}
Write $X_{\mathrm{orig}}$ for the relative curve prepared in Step~2, with formal lift $\mathfrak P_X$ and boundary module $M_{\mathrm{orig}}$. Let $f$ be a lift of a local equation of the boundary. By the induction hypothesis over $K_0$ at $v_1$ and Lemma~\ref{lem: separable replacement of a local alteration}, there exists a generically separable local alteration $g_1 : X_1 \to X_{\mathrm{orig}}$ such that $g_1^* M_{\mathrm{orig}}$ admits a logarithmic extension. Fix a prolongation of $v_1$ centered at $z_1 \in X_1$. On a formal chart $\mathfrak Q_1$ around $z_1$, choose boundary coordinates $t'_i$ and remaining coordinates $w'_j$ vanishing modulo $p$ at $z_1$, so that $g_1^* \bar f = \bar u_0 \prod_i (\bar t'_i)^{m'_i}$ for a unit $\bar u_0$ and integers $m'_i \ge 1$. Write $L$ for the realization of this logarithmic extension on $\tub{V(\prod_i \bar t'_i)}_{\mathfrak Q_1}$. For a formal lift $\widetilde g_1 : \mathfrak Q_1 \to \mathfrak P_X$, we have a horizontal isomorphism $L \xrightarrow{\sim} \widetilde g_{1, \eta}^* M_{\mathrm{orig}}$ on $C_{\xi_L}(\prod_i t'_i)$ for some $\xi_L \in (0, 1)$. On $\tub{z_1}_{\mathfrak Q_1}$, taking $U_i = 0$ and $V_j = -w'_j$ in Example~\ref{eg: logarithmic tube products} identifies $L$ via its logarithmic stratification with the pullback of its restriction to $\{w' = 0\}$, so $L$ is unipotent on $\tub{z_1}_{\mathfrak Q_1}$ by \cite[Prop.~2.12]{ShihoLog}.

Put $L_1 = \widehat{\ell(x)}_{v_1}$, and embed a Galois closure $F'_{\mathrm{orig}}$ of $k(X_1) / F$ into $L_1^{\sep}$ compatibly with the chosen prolongation of $v_1$. Let $\rho_H : \Gal(L_1^{\sep} / L_1) \twoheadrightarrow H$ be the restriction map to $F'_{\mathrm{orig}}$, where $H \subset \Gal(F'_{\mathrm{orig}} / F)$ denotes its image. Since $\widehat F_{v_1} \subset L_1$, the group $H$ lies in the image of $\Gal(\widehat F_{v_1}^{\sep} / \widehat F_{v_1})$ in $\Gal(F'_{\mathrm{orig}} / F)$, so its intersection with the image of wild inertia is a normal $p$-subgroup of $H$ with abelian prime-to-$p$ quotient by \cite[Defn.~2.5.6]{KedIV}.

For each nontrivial character $\chi : H \to K_{\mathrm c}^\times$ of order $p$ or of order prime to $p$, choose auxiliary generators in $L_1^{\sep}$ as follows:
\begin{itemize}
\item If $\ord \chi = p$, write $\chi^{-1} = \zeta_p^{\psi_\chi}$ with $\psi_\chi : H \to \FF_p$. Since $v^0(\ell^\times)$ is divisible and $s_1 \notin v^0(\ell^\times)$, each nonzero Laurent polynomial over $\ell$ has a unique dominant term at $v_1$. Expanding its inverse as a geometric series shows that $\ell[x, x^{-1}]$ is dense in $L_1$. By Artin--Schreier theory and the proof of \cite[Lem.~5.3.3]{KedIV}, we may choose $\bar Z_\chi \in L_1^{\sep}$ satisfying
\[
\bar Z_\chi^p - \bar Z_\chi = u_\chi = \sum_{p \nmid i} u_{\chi, i} x^i, \qquad
\gamma \bar Z_\chi - \bar Z_\chi = \psi_\chi(\rho_H(\gamma)) \quad (\gamma \in \Gal(L_1^{\sep} / L_1)),
\]
where the sum is finite with coefficients in $\ell$ and may include negative powers of $x$. Approximate the coefficients of $u_\chi$ by elements of $F_0^{\sep}$ to obtain $u'_\chi$ with $v_1(u_\chi - u'_\chi) > 0$. By Hensel's lemma, $u_\chi - u'_\chi = a^p - a$ for some $a \in L_1$. Replacing $\bar Z_\chi$ by $\bar Z_\chi - a$ preserves the translation formula, so we may take $u_{\chi, i} \in F_0^{\sep}$.
\item If $\ord \chi = m > 1$ is prime to $p$, choose $\bar T_\chi \in L_1^{\sep}$ with $\bar T_\chi^m = x$. Since both $\mathfrak o_{L_1}^\times$ and $v^0(\ell^\times)$ are $m$-divisible and $v_1(L_1^\times) = v^0(\ell^\times) \oplus \ZZ s_1$, the class of $x$ generates $L_1^\times / (L_1^\times)^m \simeq \ZZ / m \ZZ$. By Kummer theory, $\gamma \bar T_\chi / \bar T_\chi$ factors through a character $\vartheta_\chi$ of $H$ satisfying $\chi = \vartheta_\chi^{a_\chi}$ for some $0 < a_\chi < m$, where roots of unity are identified via Teichm\"uller lifts.
\end{itemize}

After a simple base change we may assume that all $u_{\chi, i}$ belong to the function field of the base. Let $F_* \subset L_1$ be the function field of the resulting relative curve. Let $D$ be the compositum of $F_*$, $F'_{\mathrm{orig}}$, and the cyclic extensions of $F_*$ generated by the $\bar Z_\chi$ and $\bar T_\chi$. Then $D / F_*$ is Galois. Since $\ker \rho_H$ fixes all the adjoined generators, restriction to $F'_{\mathrm{orig}}$ identifies the image of $\Gal(L_1^{\sep} / L_1)$ on $D$ with $H$.

As in the first part of \cite[Rem.~5.4.3]{KedIV}, we show that one further simple base change makes $H$ the stabilizer of the chosen prolongation of $v_1$. Since $H$ is the image of $\Gal(L_1^{\sep} / L_1)$ on $D \widehat{F_*}_{v_1}$, we have
\[
(D \widehat{F_*}_{v_1})^H = D \widehat{F_*}_{v_1} \cap L_1.
\]
Choose a primitive element of $(D \widehat{F_*}_{v_1})^H$ over $\widehat{F_*}_{v_1}$ and approximate it sufficiently closely by an element of $F_0^{\sep}(x)$. Make a further simple base change by adjoining the coefficients of this approximation to $F_0$. Write $X$ for the resulting relative curve and put $F = k(X)$ and $F' = DF$. By Krasner's lemma, the completion $\widehat F_{v_1}$ in $L_1$ contains $(D \widehat{F_*}_{v_1})^H$. The stabilizer of the chosen prolongation of $v_1$ in $\Gal(F' / F)$ acts trivially on $(D \widehat{F_*}_{v_1})^H$ after completion. Its image on $D$ is therefore contained in $H$. Conversely, $\Gal(L_1^{\sep} / L_1)$ acts on $F'$ through the stabilizer and has image $H$ on $D$. Thus restriction to $D$ identifies the stabilizer with $H$. Let $\widetilde p_X : \mathfrak P \to \mathfrak P_X$ be a formal lift of the projection induced by a lift on the base and $x \mapsto x$.

Choose a common denominator $\bar d_0 \in \calO(X^0)$ for the coefficients $u_{\chi, i}$, lift $\bar d_0$ and $\bar d_0 u_{\chi, i}$ to $d_0$ and $r_{\chi, i}$ on the formal base (taking $r_{\chi, i} = 0$ whenever $u_{\chi, i} = 0$), and put $\widehat u_\chi = \sum_i (r_{\chi, i} / d_0) x^i$. In applying Lemma~\ref{lem: descent of valuation constants}, include $x d_0$ among the factors of $b$ and choose $b$ so that all $\bar Z_\chi$ and $\bar T_\chi$ are regular over $D(\bar b)$. The cyclic covers lift to the equations
\[
T^m = x, \qquad
\pi_0^{-p} \bigl((1 + \pi_0 Y)^p - 1 + p \pi_0 \widehat u_\chi\bigr) = 0,
\]
which define finite \'etale covers of $V_\delta$ for $\delta < 1$ close to $1$ since $x$ and $1 - p \pi_0 \widehat u_\chi$ are units there. By the proof of Lemma~\ref{lem: descent of valuation constants}, the $H$-equivariant morphisms from the Galois cover lift over $V_\delta$ as well. Denote the pullbacks of $T$ and $Y$ by $T_\chi$ and $Z_\chi$, respectively. Since replacing $1 + \pi_0 Z_\chi$ by $\zeta_p^j (1 + \pi_0 Z_\chi)$ for $j \in \ZZ$ induces $\bar Z_\chi \mapsto \bar Z_\chi + j$ modulo $\pi_{\mathrm c}$, the functions $T_\chi$ and $W_\chi = 1 + \pi_0 Z_\chi$ satisfy
\[
(h^{-1})^* T_\chi = \vartheta_\chi(h) T_\chi, \qquad
(h^{-1})^* W_\chi = \chi(h)^{-1} W_\chi \qquad (h \in H).
\]

Until Step~6 we write $M_{\mathrm{orig}}$, $L$, and $M$ also for their scalar extensions to $K_{\mathrm c}$. We compare the pullbacks of $M_{\mathrm{orig}}$ and $L$ to $\widetilde U_0$. Fix $d_1, d_* \in |p|^{\QQ}$ with $|\pi_{\mathrm c}| < d_1 < d_* < 1$, and choose $\xi_* \in (\max\{d_*, \xi_L\}, 1)$ as in Lemma~\ref{lem: Taylor comparison near the outer boundary} for $M_{\mathrm{orig}}$ at $d = d_*$. Shrink $X_1$ to an affine open neighborhood of $z_1$, take as the elements $u_i$ in Lemma~\ref{lem: descent of valuation constants} the pullbacks of $(\bar t'_i, \bar w'_j)$ together with additional generators of $\calO(X_1)$ vanishing at $z_1$, and include all required denominators in $b$.

Choose a finite set of topological generators $s$ of $\Gamma(\mathfrak P_X, \calO)$ over $W(k)$ containing the chart coordinates and $f$. Choose polynomials $R_a$ over $W(k)$ lifting a finite set of defining relations among the chosen generators of $\calO(X_1)$. For each $s$, choose a polynomial $G_s$ over $W(k)$ whose reduction represents $g_1^* \bar s$ in these generators. Let $\operatorname{pr}$ be the projection from the Galois cover to $V_\delta$. On $\operatorname{pr}^{-1}(V_1)$, the functions
\[
R_a((\widetilde u_i)_i), \qquad G_s((\widetilde u_i)_i) - (\widetilde p_{X, \eta} \circ \operatorname{pr})^* s
\]
have supremum norm at most $|p|$ since the corresponding identities hold in $\calO(X)[1 / \bar b][\beta]$ and the lifts are defined over $W(k)$. Increase $\delta < 1$ so that these norms on the cover over $V_\delta$ are at most $d_1$.

Choose $\epsilon \in |p|^{\QQ} \cap (\xi_*, 1)$ and impose $\epsilon \le |\widetilde p_X^* f| < 1$ in the definition of $U_0$. Since $|\widetilde u_i| < 1$ on $\widetilde U_0$, the chosen lifts of $(\bar t'_i, \bar w'_j)$ among the $\widetilde u_i$ define a morphism $q_1 : \widetilde U_0 \to (\tub{z_1}_{\mathfrak Q_1})_{K_{\mathrm c}}$ via the open polydisc coordinates on $\tub{z_1}_{\mathfrak Q_1}$. Let $q_{\mathrm{orig}} : \widetilde U_0 \to (\mathfrak P_{X, \eta})_{K_{\mathrm c}}$ be the composite of $\widetilde U_0 \to U_0$ with $\widetilde p_{X, \eta}$. We compare $\widetilde g_{1, \eta} \circ q_1$ and $q_{\mathrm{orig}}$ on $\widetilde U_0$.

At a rank-one point $b' \in \widetilde U_0$, put $I_{b'} = \{a \in \calO_{\calH(b')} : |a| \le d_1\}$. Since $p \in I_{b'}$ and the lifted relations vanish modulo $I_{b'}$, the assignments $u_i \mapsto \widetilde u_i(b') \bmod I_{b'}$ define a $k$-algebra map $\calO(X_1) \to \calO_{\calH(b')} / I_{b'}$. The $u_i$ generate the maximal ideal of $z_1$ and have nilpotent images since $|\widetilde u_i(b')| < 1$. Thus the map vanishes on a power of this ideal and extends uniquely to $\widehat{\calO}_{X_1, z_1} = k[[\bar t', \bar w']]$. It agrees there with the map induced by $q_1$ modulo $I_{b'}$ since they agree on $(\bar t', \bar w')$. Applying this to $g_1^* \bar s$ and using the bound on the differences gives $|q_1^* \widetilde g_{1, \eta}^* s - q_{\mathrm{orig}}^* s| \le d_1 < d_*$ for every generator $s$.

In particular, on $\widetilde U_0$ we have
\[
\xi_L < \epsilon \le |q_{\mathrm{orig}}^* f|
= \prod_i |q_1^* t'_i|^{m'_i} \le \prod_i |q_1^* t'_i| < 1.
\]
Thus $(q_{\mathrm{orig}}, \widetilde g_{1, \eta} \circ q_1)$ factors through $\calT_{\xi_*, d_*}$. Pulling the comparison for $L$ back along $q_1$ and composing with \eqref{eq: evaluated stratification} gives $q_1^* L \xrightarrow{\sim} q_{\mathrm{orig}}^* M_{\mathrm{orig}}$ on $\widetilde U_0$, so $q_{\mathrm{orig}}^* M_{\mathrm{orig}}$ is unipotent on $\widetilde U_0$.

To construct $U_1$ after a simple base change, we follow the proof of \cite[Lem.~5.4.4]{KedIV}. Let $f_0 \in \Gamma(\mathfrak P, \calO)$ run through the elements $a, c$ appearing in the inequalities defining $U_0$, together with $b$ and $1$. Choose nonzero generators $\bar r_1, \ldots, \bar r_l$ of the maximal ideal $\mathfrak m$ of $z^0$ in $\calO(X^0)$, and choose an integer $N_0 \ge 1$ satisfying
\[
N_0 \min_{1 \le \nu \le l} v^0(\bar r_\nu) > \max_{f_0} v_1(\bar f_0).
\]
By \S\ref{sec: relative curve domains}, each $\bar f_0$ admits a polynomial representative $P_{f_0} \in \calO(X^0)[x]$ modulo $\mathfrak m^{N_0} \calO(X)$. Then $v_1(P_{f_0}) = v_1(\bar f_0)$, and since $s_1 \notin \Gamma_{v^0} \otimes_{\ZZ} \QQ$, a unique monomial term of $P_{f_0}$ in $x$ attains this minimum valuation.

Apply \cite[Lem.~2.3.5]{KedIV} on the base to a divisor containing the zero loci of the $\bar T_i$, the $\bar r_\nu$, and all nonzero coefficients of the polynomials $P_{f_0}$. After the resulting simple base change $\tau$, shrink the new base to an affine open neighborhood of the prolonged center, still denoted by $z^0$, on which each of these functions is a unit times a monomial in $\bar t_1, \ldots, \bar t_q$, where $q = \ratrank(v^0)$. Complete $\bar t_1, \ldots, \bar t_q$ to \'etale coordinates $(\bar t, \bar w)$ vanishing at $z^0$, lift them to formal coordinates $(t, w)$, and extend a formal lift of the base morphism to a lift $\widetilde\tau$ of $\tau$ by $x \mapsto x$.

Choose rational numbers $\lambda_i^-, \lambda_i^+ \in \ZZ_{(p)}$ satisfying $0 < \lambda_i^- < v^0(\bar t_i) / s_1 < \lambda_i^+$ for $1 \le i \le q$. For $\xi_3 \in (0, 1)$, define the open subspace
\[
U_1 = \bigl\{\xi_3 < |x| < 1, \ |x|^{\lambda_i^+} < |t_i| < |x|^{\lambda_i^-} \ (1 \le i \le q)\bigr\}^{\circ} \subset (\tub{z^0}_{\mathfrak P^0})_{K_{\mathrm c}} \times \{|x| \le 1\},
\]
which is connected by convexity in the logarithmic radii of $(t, x)$. We claim that $\widetilde\tau_\eta(U_1) \subset U_0$ once $\lambda_i^+ - \lambda_i^-$ is sufficiently small for each $i$ and $\xi_3$ is sufficiently close to $1$.

To see this, lift the unit factors in the monomial expressions for the coefficients of $P_{f_0}$ and for the $\bar r_\nu$ to units on the formal base, obtaining lifts $\widetilde P_{f_0}$ and $r_\nu$ satisfying
\[
\widetilde\tau^* f_0 - \widetilde P_{f_0} \in (p) + (r_1, \ldots, r_l)^{N_0}.
\]
At a rank-one point of $U_1$, put $\lambda_i = \log |t_i| / \log |x|$, so that $|t^\mu x^h| = |x|^{\mu \cdot \lambda + h}$. At $\lambda = v^0(\bar t) / s_1$, the exponent $\mu \cdot \lambda + h$ equals $v_1(\bar t^\mu x^h) / s_1$. Thus, by the choice of $N_0$ and the inequalities $v_1(\bar a) > v_1(\bar c)$ for the pairs $(a, c)$ defining $U_0$, each $\widetilde P_{f_0}$ has a unique dominant term and
\[
|\widetilde P_{f_0}| > \max_\nu |r_\nu|^{N_0}, \qquad
|\widetilde P_a| < |\widetilde P_c|.
\]
Since the exponents are affine in $\lambda$, these inequalities hold with the same dominant terms once each $\lambda_i^+ - \lambda_i^-$ is sufficiently small.

Take $\xi_3 < 1$ so close to $1$ that each dominant term has absolute value greater than $|p|$ and all lower bounds $\epsilon$. The above congruence gives
\[
|\widetilde\tau^* f_0| = |\widetilde P_{f_0}|, \qquad
\epsilon < |\widetilde\tau^* a| < |\widetilde\tau^* c|.
\]
Applying this at the maximal rank-one generalization of each point of $U_1$, we obtain $\widetilde\tau_\eta(U_1) \subset U_0$.

Near the fiber of the new curve over $z^0$, the pullback of $\bar f$ is a unit times $\prod_{j=1}^q \bar t_j^{d_j}$ with $d_j \ge 0$ and $\sum_j d_j > 0$. As in Step~2, choose $\xi_2 \in (|p|, 1)$ sufficiently close to $1$ so that $M$ is defined on $\{|x| \le 1\}$ over the open subspace $\{\prod_j |t_j|^{d_j} > \xi_2\}^{\circ}$ of $\tub{z^0}_{\mathfrak P^0}$, and increase $\xi_3 < 1$ so that
\[
\prod_{j=1}^q |t_j|^{d_j} > |x|^{\sum_j d_j \lambda_j^+} > \xi_3^{\sum_j d_j \lambda_j^+} > \xi_2
\qquad \text{on } U_1.
\]
Since $\xi_2 > |p|$, we have $|\widetilde\tau^* \widetilde p_X^* f| = \prod_j |t_j|^{d_j}$ on $U_1$, and Proposition~\ref{prop: pullback of boundary modules} identifies $(\widetilde p_{X, \eta} \circ \widetilde\tau_\eta)^* M_{\mathrm{orig}}$ with $M|_{U_1}$.

Let $F_\tau$ be the function field of the curve obtained by the simple base change $\tau$. By \S\ref{sec: relative curve domains}, the chosen embedding of the function field of the new base into $\ell$ extends to an embedding $F_\tau \hookrightarrow L_1$ over $F$. Since $\Gal(L_1^{\sep} / L_1)$ fixes $F_\tau$ and has image $H$ on $F'$, the stabilizer of the chosen prolongation of $v_1$ in $\Gal(F' F_\tau / F_\tau)$ maps onto $H$ by restriction to $F'$. For all sufficiently small $s > 0$, the points $a_s$ of Lemma~\ref{lem: descent of valuation constants} satisfy $|x(a_s)| = e^{-s s_1}$ and $|t_i(a_s)| = e^{-s v^0(\bar t_i)}$ and therefore lie in $U_1$. Part~\textup{(3)} of the same lemma implies that $\widetilde U_1 = \widetilde U_0 \times_{U_0} U_1$ is connected with $H^0_{\dR}(\widetilde U_1, \calO_{\widetilde U_1}) = K_{\mathrm c}$, and the pullback of $M|_{U_1}$ to $\widetilde U_1$ is unipotent by the comparison over $\widetilde U_0$. If $M|_{U_1}$ is already unipotent, we proceed directly to Step~6. Otherwise, Lemma~\ref{lem: finite tame detection} gives a horizontal line subbundle $N \subset \calW|_{U_1}$, corresponding to a nontrivial character $\chi : H \to K_{\mathrm c}^\times$ of order $p$ or of order prime to $p$.

\smallskip\noindent\emph{Step 4. Pulling back $N$ to an annulus.}
Choose a closed interval $J = [s_-, s_+] \subset (0, v(x))$ with endpoints in $v^0(\ell^\times)$ containing $s_1$ in its interior such that $\lambda_i^- s < v^0(\bar t_i) < \lambda_i^+ s$ for all $s \in J$ and $1 \le i \le q$. In Steps~4 and~5 we take $\rho = \rho_j$ with $j$ sufficiently large and put $r = -\log \rho$. Then $e$ maps the annulus $\{\rho^{s_+} \le |x| \le \rho^{s_-}\}_{F_\rho}$ into $U_1$. Write $N_{J, \rho} \subset (e^* \calW)_\rho$ for the pullback of $N$ to this annulus. In the description of $N$ from Lemma~\ref{lem: finite tame detection}, an $H$-invariant generator over $\widetilde U_1$ is $T_\chi^{-a_\chi} \otimes e_\chi$ when $\ord \chi = m$ is prime to $p$, and $W_\chi \otimes e_\chi$ when $\ord \chi = p$.

If $\ord \chi = m$ is prime to $p$, then $T_\chi^m = x$ gives
\[
\nabla(T_\chi^{-a_\chi} \otimes e_\chi) = -\frac{a_\chi}{m} (T_\chi^{-a_\chi} \otimes e_\chi) \otimes \frac{dx}{x}.
\]
Since $a_\chi / m \in \Zp$, $N_{J, \rho}$ has intrinsic radius $1$ at each Gauss point of the annulus. By Lemma~\ref{lem: type IV Robba condition}\textup{(\ref{item: typeIV-2})}, the projection of $N_{J, \rho}$ to the summand with all subsidiary intrinsic radii strictly less than $1$ vanishes. Thus $N_{J, \rho}$ embeds horizontally into a trivial differential module on the annulus. In a horizontal basis, write each coordinate of the image of the generator as $\sum_{k \in \ZZ} f_k x^k$. Then $(k + a_\chi / m) f_k = 0$ for every $k \in \ZZ$. Since $0 < a_\chi < m$, all the coefficients vanish, contradicting injectivity.

Thus $\ord \chi = p$. We retain the notation $d_0$, $r_{\chi, i}$, and $\widehat u_\chi$ after pullback along $\widetilde\tau$. Put $u_i = u_{\chi, i}$, $u = u_\chi = \sum_i u_i x^i$, $U_\chi = e^* \widehat u_\chi$, and $\widetilde u = \sum_i [u_i] x^i$. For the supremum norm on the annulus, we have $\|U_\chi - \widetilde u\| < 1$ for $j$ sufficiently large and $\|U_\chi\| \to 1$ as $j \to \infty$. Indeed, for each nonzero coefficient,
\[
[\bar d_0] \bigl(e_0(r_{\chi, i}) - [u_i] e_0(d_0)\bigr) \in p W(\mathfrak o_\ell)
\]
and the norms of $[\bar d_0]$, $e_0(d_0)$, and each fixed $x^i$ tend to $1$.

On $\widetilde U_1$ we have $W_\chi^p = 1 - p \pi_0 \widehat u_\chi$. The $H$-invariant section $W_\chi \otimes e_\chi$ descends to a generator of $N$ whose pullback along $e$ has connection form
\[
p^{-1} \, d\log(1 - p \pi_0 U_\chi).
\]
As in the proof of \cite[Lem.~5.3.5]{KedIV}, multiply the pulled-back generator by
\[
\exp\bigl(-\pi_0 \widetilde u - p^{-1} \log(1 - p \pi_0 U_\chi)\bigr).
\]
The exponent is the sum of $\pi_0 (U_\chi - \widetilde u)$ and terms of degree $m \ge 2$ in $U_\chi$ of norm at most $(|\pi_0| \|U_\chi\|)^m$, since $|p|^{m-1} \le |m|$. Its norm is therefore less than $|\pi_0|$ for $j$ sufficiently large. Put $(M_u)_\rho = (\calO, \dd - \pi_0 \, d\widetilde u)$ on this annulus. The new basis gives a horizontal isomorphism $N_{J, \rho} \simeq (M_u)_\rho$.

Since $p \nmid i$ whenever $u_i \neq 0$, \cite[Lem.~3.5.1]{KedIV} applied to $-d\widetilde u / dx$ gives, for all $s \in J$,
\[
r^{-1} f_1(N_{J, \rho}, r s)
= \max\bigl(\{s\} \cup \{-v^0(u_i) + (1 - i) s : u_i \neq 0\}\bigr).
\]
We have $v_1(u) < 0$, since otherwise the Artin--Schreier equation $\bar Z_\chi^p - \bar Z_\chi = u$ would split over $L_1$ by Hensel's lemma. Together with $s_1 \notin v^0(\ell^\times)$, this implies that the maximum is strictly greater than $s$ and is attained by a unique index $i$ for $s$ sufficiently close to $s_1$. For fixed $j$ the radius of $N_{J, \rho}$ occurs among those of $(e^* \calW)_\rho$. Lemma~\ref{lem: type IV Robba condition}\textup{(\ref{item: typeIV-1})} therefore rules out type~(i) and shows that the maximum takes values in a finite set of constants near $s_1$. Its slope $1 - i$ is zero, so $i = 1$.

\smallskip\noindent\emph{Step 5. Increasing the number of horizontal sections.}
Since $\chi^p = 1$, the $p$-th tensor power of $N_{J, \rho}$ is trivial. Hence Lemma~\ref{lem: type IV Robba condition}\textup{(\ref{item: typeIV-3})} extends $N_{J, \rho}$ uniquely to a horizontal line subbundle $N_\rho \subset (e^* \calW)_\rho|_{\D_{F_\rho}^1(1)}$. As in the proof of \cite[Prop.~5.3.7(b)]{KedIV}, write $u = u_+ + u_-$ with $u_+ = \sum_{i > 0} u_i x^i$ and $u_- = \sum_{i < 0} u_i x^i$, and define $\widetilde u_+$ and $\widetilde u_-$ in the same way from $\widetilde u$. On $\D_{F_\rho}^1(1)$, put $(M_{u_+})_\rho = (\calO, \dd - \pi_0 \, d\widetilde u_+)$ and $P_\rho = N_\rho \otimes (M_{u_+})_\rho^\vee$. By Step~4, on $\rho^{s_+} \le |x| \le \rho^{s_-}$ we have
\[
P_\rho \simeq (\calO, \dd - \pi_0 \, d\widetilde u + \pi_0 \, d\widetilde u_+) = (\calO, \dd - \pi_0 \, d\widetilde u_-).
\]

For $s \in J$ the same calculation gives
\[
r^{-1} f_1(P_\rho, r s) - s
= \max\bigl(\{0\} \cup \{-v^0(u_i) - i s : i < 0, \, u_i \neq 0\}\bigr).
\]
The left-hand side is $-1 / r$ times the logarithm of the intrinsic radius of $P_\rho$ at the Gauss point of radius $\rho^s$. It is nonincreasing in $s$ by \cite[Thm.~2.4.4(c)]{KedlayaXiao} applied to $P_\rho$ on $|x| \le \rho^{s_-}$. The right-hand side is nondecreasing and cannot be a positive constant. Thus both sides vanish on $J$. By \cite[Thm.~9.6.1]{KedPDE2010}, $P_\rho$ admits a horizontal basis on $|x| < \rho^{s_-}$.

Choose $s'' \in v^0(\ell^\times)$ with $s_- < s'' < s_1$ sufficiently close to $s_1$ that the term with $i = 1$ still gives the strict maximum in Step~4. Restricting to $\{|x| \le \rho^{s''}\}_{F_\rho}$ gives a horizontal isomorphism
\[
N_\rho \simeq (M_{u_+})_\rho \qquad \text{on } \{|x| \le \rho^{s''}\}_{F_\rho}.
\]
Although this isomorphism may depend on $j$, we now construct a single relative Artin--Schreier cover trivializing $(M_{u_+})_\rho$ for all sufficiently large $j$.

Since $F_0^{\sep}$ is dense in $\ell$ and $v^0(\ell^\times)$ is divisible, choose $g \in F_0^{\sep}$ with
\[
v^0(g) = -\frac{v^0(u_1) + s''}{p} > 0.
\]
Put $g_0 = (g^p u_1)^{-1}$ and $c_i = g^p u_i g_0^i$ for $i > 1$. Then $v^0(g_0) = s''$ and
\[
v^0(c_i) = v^0(u_i) + i s'' - v^0(u_1) - s'' > 0
\qquad\text{if } i > 1 \text{ and } u_i \neq 0.
\]
As in Step~2, make $g_0, g$, and the $c_i$ regular after a single simple base change. Lemma~\ref{lem: Taylor comparison near the outer boundary} at $d = |p|$ identifies the two pullbacks of $\calW$ to the closed unit disc for all sufficiently large $j$. Retain the notation $N_\rho$ for the corresponding line on the open unit disc. We then pass to the graph modification $y = x / g_0$ and take the cover
\begin{equation}\label{eq: relative Artin Schreier chart}
(y')^p - g^{p - 1} y' = y + \sum_{i > 1} c_i y^i,
\end{equation}
as in \cite[Defn.~5.1.9]{KedIV} and the proof of \cite[Lem.~5.6.3]{KedIV}. Over $z^0$ the right-hand side of \eqref{eq: relative Artin Schreier chart} reduces to $y$, so the fiber is the affine line $y = (y')^p$. Thus $y'$ is an \'etale relative coordinate on an open neighborhood of the entire fiber over $z^0$, and the boundary equation still comes from the base up to a unit. Since $v(y) = v(x) - s'' > 0$ and $v^0(g) > 0$, every prolongation of $v$ satisfies $v(y') > 0$.

By \S\ref{sec: relative curve domains}, the function field of the curve with coordinate $y$ embeds into $\Frac(\ell\langle y\rangle)$. Since its generic fiber is geometrically integral, this embedding extends to the function field after base change to $\overline{F_0}$. Write $\kappa_\ell$ for the residue field of $\ell$. At the Gauss valuation of radius $1$, the monic polynomial in $y'$ reduces to $T^p - \bar y$, which is irreducible over $\kappa_\ell(\bar y)$. By finite flatness, the generic fiber of the cover is geometrically integral even before shrinking to the \'etale chart.

Lift $x = g_0 y$ and \eqref{eq: relative Artin Schreier chart} using lifts of $g_0, g, c_i$ on the formal base, and denote their images under $e_0$ by $\widehat g_0, \widehat g, \widehat c_i$. Since $y'$ is an \'etale coordinate along the entire fiber, completion along this fiber as in \S\ref{sec: relative curve domains} gives, after evaluation on the base, a bounded homomorphism $F_\rho\langle y\rangle \to F_\rho\langle y'\rangle$. Since $|\widehat g_0|_{\rho^{v^0}} = \rho^{s''}$, the induced morphism of discs is the composition
\[
\{|y'| \le 1\}_{F_\rho} \longrightarrow \{|y| \le 1\}_{F_\rho}
\xrightarrow{y \mapsto \widehat g_0 y} \{|x| \le \rho^{s''}\}_{F_\rho}.
\]
With these lifts, the pullback of $(e^* \calW)_\rho$ along this morphism is the differential module of Step~2 for the new curve with relative coordinate $y'$.

Since $g^p u_1 g_0 = 1$ and $g^p u_i g_0^i = c_i$ for $i > 1$, the polynomial
\[
P(y) = \widehat g^{-p} \Bigl(y + \sum_{i > 1} \widehat c_i y^i\Bigr)
\]
reduces to $u_+(g_0 y)$ modulo $p$ in $W(\ell)[y]$. Its difference from $\widetilde u_+(\widehat g_0 y)$ has Gauss norm at most $|p| / (|[\bar d_0]| |\widehat g|^p)$, since after multiplication by $[\bar d_0] \widehat g^p$ the coefficients belong to $p W(\mathfrak o_\ell)$. This bound tends to $|p| < 1$. Thus, as in the proof of \cite[Lem.~5.3.5(a)]{KedIV}, multiplying the pulled-back generator of $(M_{u_+})_\rho$ on $\{|y| \le 1\}_{F_\rho}$ by $\exp\bigl(\pi_0 (\widetilde u_+(\widehat g_0 y) - P(y))\bigr)$ gives a generator $\mathbf e$ satisfying $\nabla \mathbf e = -\pi_0 \mathbf e \otimes dP(y)$.

On $\{|y'| \le 1\}_{F_\rho}$, we have $P(y) = \widetilde y^p - \widetilde y$ for $\widetilde y = y' / \widehat g$, so the pullback of $\mathbf e$, still denoted by $\mathbf e$, satisfies $\nabla \mathbf e = -\pi_0 \mathbf e \otimes d(\widetilde y^p - \widetilde y)$. The power series $\Theta(T) = \exp(\pi_0 (T - T^p))$ has radius of convergence greater than $1$ \cite[p.~500, after Prop.~4.8.2]{KedIV}. Since $|\widehat g|_{\rho^{v^0}} = \rho^{v^0(g)} \to 1$ as $j \to \infty$, for all sufficiently large $j$ we have $|p| \, |\widehat g|_{\rho^{v^0}}^{-p} < 1$ and $\Theta(\widetilde y)$ converges on $\{|y'| \le 1\}_{F_\rho}$. The function $\Theta(\widetilde y)$ is a unit there since its $p$-th power is the exponential of a function of norm less than $|\pi_0|$. Thus $\Theta(\widetilde y)^{-1} \mathbf e$ is a horizontal generator of the pullback of $(M_{u_+})_\rho$. The pullback of $N_\rho$ to $\{|y'| \le 1\}_{F_\rho}$ is also trivial.

Let $x_0$ be the image of $y' = 0$ in $\{|x| \le \rho^{s''}\}_{F_\rho}$. Evaluation modulo the fiber of $N_\rho$ at $x_0$ gives an injection
\[
H^0_{\partial_x}\bigl(\{|x| \le 1\}, (e^* \calW)_\rho\bigr)
\to \frac{\bigl((e^* \calW)_\rho\bigr)_{x_0}}{(N_\rho)_{x_0}},
\qquad s \mapsto s(x_0) \bmod (N_\rho)_{x_0}.
\]
Indeed, if $s$ lies in the kernel, its image in the locally free quotient by $N_\rho$ on $|x| \le \rho^{s''}$ vanishes at $x_0$ and hence identically by horizontality. By Step~4, the intrinsic radius of $N_\rho$ at the Gauss point of radius $\rho^{s_1} < \rho^{s''}$ is less than $1$. Thus $N_\rho$ has no nonzero horizontal section on $|x| \le \rho^{s''}$, so $s$ vanishes there and hence on the closed unit disc.

At $y' = 0$, a horizontal generator of the pullback of $N_\rho$ has nonzero value in $(N_\rho)_{x_0}$. Hence the pullbacks of an $F_\rho$-basis of $H^0_{\partial_x}(\{|x| \le 1\}, (e^* \calW)_\rho)$, together with this generator, are linearly independent over $F_\rho$. Write $h'_\rho$ for the dimension defined in Step~2 for the new curve with coordinate $y'$. Then $h'_{\rho_j} \ge h_{\rho_j} + 1$ for all sufficiently large $j$, contradicting the maximality of $\lim_{j \to \infty} h_{\rho_j}$.

\smallskip\noindent\emph{Step 6. Applying the criterion on a cone.}

We have proved that $M_{K_{\mathrm c}}|_{U_1}$ is unipotent. Put $\theta = s_1 / v(x) \in (0, 1)$ and let $\calC \subset \RR_{>0}^{\dim X}$ be the open convex cone of weights $\lambda = (\lambda_t, \lambda_w, \lambda_x)$ satisfying
\[
\lambda_i^- \theta \lambda_x < \lambda_{t_i} < \lambda_i^+ \theta \lambda_x \qquad (1 \le i \le q).
\]
By the choice of $\lambda_i^-, \lambda_i^+$ in Step~3, the tuple $(v^0(\bar t), v^0(\bar w), v(x))$ lies in $\calC$. Fix $c = (c_t, c_w, c_x) \in \calC \cap \QQ^{\dim X}$. For $r > 0$ sufficiently small, the Gauss point of polyradius $(e^{-r c_t}, e^{-r c_w}, e^{-r \theta c_x})$ lies in $U_1$, so
\[
T(M_{K_{\mathrm c}}, (e^{-r c_t}, e^{-r c_w}, e^{-r \theta c_x})) = 1
\]
by unipotence of $M_{K_{\mathrm c}}|_{U_1}$.

By Step~3, we have $\prod_j |t_j|^{d_j} > \xi_2$ on $U_1$. Thus $M_{K_{\mathrm c}}$ is defined on $\calA_{K_{\mathrm c}}(U_r) \times \{|x| \le 1\}$ for some open convex neighborhood $U_r$ of $(r c_t, r c_w)$ in $\RR_{>0}^{\dim X^0}$. Since $e^{-r c_x} < e^{-r \theta c_x}$, Lemma~\ref{lem: radii on a relative disc} gives
\[
T(M_{K_{\mathrm c}}, e^{-r c}) = 1.
\]
Hence $T(M, e^{-r c}) = 1$ by \cite[Rem.~3.3.3]{KedIII}. Theorem~\ref{thm: logarithmic model on a cone} applied in the coordinates $(t, w, x)$ then gives local semistable reduction at $v$.
\end{proof}

\subsection{General valuations}

\subsubsection{Rank-one valuations}

\begin{prop}\label{prop: reduction at height one valuations}
Let $X$ be a smooth integral $k$-variety, let $Z \subset X$ be an effective Cartier divisor, let $M$ be a boundary module on $(X, Z)$, and let $v$ be a rank-one valuation of $k(X)$ trivial on $k$ and centered on $Z$. There exist a local alteration $g : X' \to X$ with $X'$ smooth and a prolongation of $v$ centered on $X'$ such that, on a Zariski open neighborhood of that center, $(g^{-1} Z)_{\red}$ is a simple normal crossings divisor and $g^* M$ admits a logarithmic extension.
\end{prop}

\begin{proof}
Put $d = \trdeg_k \kappa_v$. If $d = 0$, the result follows from Theorem~\ref{thm: reduction at minimal valuations}. Assume $d > 0$. Applying \cite[Prop.~2.4.3]{KedII} to a projective closure of an affine open neighborhood of the center of $v$, we pass to a modification on which the closure of the center of $v$ has dimension $d$, and then take a further alteration with smooth source and simple normal crossings reduced boundary as in the proof of \cite[Thm.~4.3.4]{KedII}. Since the residue field of the new center contains that of the previous center and lies in a finite extension of $\kappa_v$, the closure of the new center still has dimension $d$. Keep the notation $X, Z, M, v$.

Shrink $X$ around the center of $v$ so that its closure $S$ is smooth, and put $r = \dim X - d$. Choose \'etale coordinates $(\bar w, \bar y)$ on $X$ such that $\bar w = (\bar w_1, \ldots, \bar w_d)$ restricts to \'etale coordinates on $S$ and $\bar y_1, \ldots, \bar y_r$ generate the ideal of $S$ while containing local equations for all components of $Z_{\red}$ passing through the center. In the fiber product $X \times_{\Aff_k^d} S$ formed via $\bar w$, retain only the diagonal section over $\{\bar y = 0\}$. After shrinking further, we obtain an integral affine $k$-variety $U$ that is \'etale over both $X$ and $S \times_k \Aff_k^r$. Since $U \to X$ is \'etale, the generic point of the diagonal section lifts to a morphism $\Spec \mathfrak o_v^{\mathrm h} \to U$ over $X$, prolonging $v$ to $k(U)$ and embedding $F = k(S)$ into $\mathfrak o_v^{\mathrm h}$ with $\kappa_v$ algebraic over $F$. Denote the pullback of $M$ to $U$ again by $M$.

Choose formally \'etale lifts $W(k)\langle w\rangle \to A_0$ and $A_0\langle y\rangle \to R_0$ of these charts with $R_0 / (y) = A_0$. The Frobenius lifts raising $(w, y)$ to their $p$-th powers are compatible with the homomorphism $A_0 \to W(\overline F)$ sending $w_j$ to $[\bar w_j]$. Put $U_{\overline F} = U \times_S \Spec \overline F$. Base change along $A_0 \to W(\overline F)$ and restriction to the relative connection therefore define a boundary module on $U_{\overline F}$ over $K_* = W(\overline F)[1/p]$. Prolong $v$ to the function field $k(U) \overline F$ of a connected component of $U_{\overline F}$. This prolongation is trivial on $\overline F$, centered at the point of the section since $v(\bar y_i) > 0$, and has residue field algebraic over $\overline F$, hence equal to $\overline F$. Thus Theorem~\ref{thm: reduction at minimal valuations} applies over $K_*$.

At the prolonged center on the resulting local alteration over $\overline F$, choose \'etale coordinates $\bar t_1, \ldots, \bar t_r$ vanishing there and including the boundary coordinates. The chart, the center, and the morphism to $U_{\overline F}$ descend to a finite extension $F' / F$, and spread out over a smooth affine open subscheme $S'$ of the normalization of $S$ in $F'$. After shrinking $S'$ and removing any other components of the fiber over $\{\bar t = 0\}$, we obtain an integral affine scheme $V'$ with an \'etale chart $V' \to S' \times_k \Aff_k^r$ and a dominant generically finite morphism $V' \to U$. The locus $\{\bar t = 0\}$ in $V'$ is the image of a section of $V' \to S'$. The prolonged valuation $v_*$ of $k(V')$ is centered at the generic point of this section. After shrinking $S'$ further, we may assume that the pullback of a local equation of $Z$ is a unit times a monomial in the $\bar t_i$ on a neighborhood of the section in $V'$.

Choose a smooth formal lift $\Spf A'_0$ of $S'$ equipped with a Frobenius lift $\psi$. Any lift $A'_0 \to W(\overline F)$ of the inclusion $\calO(S') \hookrightarrow \overline F$ induces an isometric embedding $A' = A'_0[1/p] \hookrightarrow K_*$ since its reduction modulo $p$ is injective. Lift $V'$ formally \'etale over $A'_0\langle t\rangle$ with the Frobenius lift $(\psi, t_i \mapsto t_i^p)$, and let $a : \Spf B'_0 \to \Spf R_0$ be a formal lift of $V' \to U$. By formal \'etaleness, the completion of $\Spf B'_0$ along the section $\{\bar t = 0\}$ in the special fiber is isomorphic to $\Spf A'_0[[t_1, \ldots, t_r]]$. Taking generic fibers identifies $\tub{\{\bar t = 0\}}_{\Spf B'_0}$ with $\Spa(A', A'_0) \times \D_{K_0}^r(1)$. Let $f \in R_0$ lift a boundary equation on $U$. Then on a neighborhood of the section we have
\[
a^* f \equiv u \prod_{i=1}^r t_i^{m_i} \pmod p,
\]
where $u$ is a unit, $m_i \ge 0$, and $\sum_i m_i > 0$.

Choose a lift $A'_0 \to W(\overline F)$ as above and take the base change of $\Spf B'_0$ along it. For the logarithmic extension over $K_*$, choose a charted standard small frame lifting the same \'etale coordinates $\bar t_1, \ldots, \bar t_r$ at the prolonged center, with boundary coordinates $t_i$ for $m_i > 0$. By formal \'etaleness, the completions of both charts at this center are identified with $\Spf W(\overline F)[[t_1, \ldots, t_r]]$. On the latter chart, choose a formal lift over $W(\overline F)$ of the morphism to $U_{\overline F}$ and compose it with the projection
\[
\Spf(R_0 \widehat\otimes_{A_0} W(\overline F)) \to \Spf R_0.
\]
On the common completion, this composite and the map induced by $a$ agree modulo $p$, since both lift the same morphism to $U$.

Choose $\xi_* \in (|p|, 1)$ sufficiently close to $1$ so that the comparison $c$ in \eqref{eq: boundary extension comparison} for the logarithmic extension over $K_*$ is defined on $C_{\xi_*}(\prod_{m_i > 0} t_i)$ and $\xi_*$ exceeds the lower bounds for $\Phi_M$ and for Lemma~\ref{lem: Taylor comparison near the outer boundary} at $d = |p|$. Choose $\epsilon \in \QQ_{>0} \log p$ with $\epsilon \sum_i m_i < -\log \xi_*$ and put $I = (e^{-\epsilon}, 1)$. At each rank-one point of $\Aff_{K_*}(I)^r$, both pullbacks of $f$ have absolute value $\prod_i |t_i|^{m_i} > \xi_*$, and $\prod_{m_i > 0} |t_i| > \xi_*$.

Extend scalars in $a_\eta^* M$ along $A' \hookrightarrow K_*$ and retain the connection in the $t_i$-directions. On $\Aff_{K_*}(I)^r$, we first apply \eqref{eq: evaluated stratification} and then $c^{-1}$ to identify this pullback with the restriction of the logarithmic extension. We regard the realization of this extension on $\D_{K_*}^r(1)$ as logarithmic along all $V(t_i)$, with zero residue whenever $m_i = 0$. This log-$\nabla$-module is unipotent by \cite[Prop.~2.12]{ShihoLog}.

Returning to the $K_0$-connection on $a_\eta^* M$, we apply \cite[Prop.~2.4(2) and Cor.~1.15]{ShihoLog} to the isometric embedding $A' \hookrightarrow K_*$ with exponent set $\{0\}^r$ to obtain a horizontal isomorphism (cf.\ Definition~\ref{def: nilpotent coefficient data} for the notation $U_I$)
\[
a_\eta^* M \simeq U_I\bigl(H, (N_i)_{i=1}^r\bigr)
\qquad \text{on } \Spa(A', A'_0) \times \Aff_{K_0}(I)^r.
\]
On the subdomain given by $e^{-\epsilon/p} < |t_i| < 1$ for $1 \le i \le r$, we have $|a^* f|^p > \xi_*$, so Proposition~\ref{prop: pullback of boundary modules} gives the pullback Frobenius structure on $a_\eta^* M$, and Lemma~\ref{lem: Laurent full faithfulness} descends it to a horizontal isomorphism $\Phi_H : \psi_\eta^* H \xrightarrow{\sim} H$ satisfying $N_i \Phi_H = p \Phi_H \psi_\eta^* N_i$.

Put $\alpha = (v_*(\bar t_i))_{i=1}^r \in \RR_{>0}^r$ and set $B_{ij} = m \delta_{ij} + p$ with an integer $m \ge 1$ prime to $p$ sufficiently large so that $B^{-1} \alpha > 0$ coordinatewise and $p \nmid \det B$. Pull $\Spf B'_0$ back along $t_i = \prod_j z_j^{B_{ij}}$ and put $q = \prod_{j=1}^r z_j$. Since all $B_{ij} > 0$, the projection of the special fiber to $V'$ maps $V(\bar q)$ into the section $\{\bar t = 0\}$. Restrict the pullback to the inverse image of an affine open neighborhood of this section on which the congruence for $a^* f$ holds. The projection to $\Spf A'_0\langle z_1, \ldots, z_r\rangle$ is formally \'etale and an isomorphism over $V(\bar q)$, so it identifies the completions along this divisor. Since $S'$ is integral and the coordinate hyperplanes meet along the zero section, $V(\bar q)$ is connected. Let $X'$ be the connected component of the smooth special fiber containing $V(\bar q)$. The monomial map is finite \'etale on the torus, so $g : X' \to V' \to U \to X$ is dominant and generically finite. Every prolongation of $v_*$ to $k(X')$ takes the positive values $B^{-1} \alpha$ on $(\bar z_1, \ldots, \bar z_r)$ and is centered over $\{\bar z = 0\}$. We have $(g^{-1} Z)_{\red} = V(\bar q)$ since $\sum_i m_i B_{ij} > 0$ for every $j$. On the tube of $V(\bar q)$, take the restriction of $U_{[0, 1]}\bigl(H, (\sum_{i=1}^r B_{ij} N_i)_{j=1}^r\bigr)$ with the Frobenius structure induced by $\Phi_H$. Since
\[
0 < -\log |t_i| \le (m + p)(-\log |q|) \qquad \text{on } C_\xi(q),
\]
the comparison on $\Spa(A', A'_0) \times \Aff_{K_0}(I)^r$ pulls back to all of $C_\xi(q)$ once $-(m + p) \log \xi < \epsilon$, and respects Frobenius on $C_{\xi^{1/p}}(q)$ since the monomial substitution commutes with the Frobenius lifts. Proposition~\ref{prop: Dwork trick} then gives the desired logarithmic extension.
\end{proof}

\subsubsection{Higher-rank valuations}

We use the following construction in both cases of Theorem~\ref{thm: local semistable reduction}.

\begin{const}\label{const: coordinates along the center}
Let $X$ be a smooth integral $k$-variety, let $Z \subset X$ be an effective Cartier divisor, and let $v$ be a valuation of $k(X)$ of rank greater than $1$ trivial on $k$ and centered on $Z$. Let $v'$ be the rank-one coarsening of $v$, let $Y \subset X$ be the reduced closure of the center of $v'$, and let $\bar v$ be the induced residual valuation on $\kappa_{v'}$. On an affine open neighborhood of the center of $v$, assume that we have \'etale coordinates $\bar x_1, \ldots, \bar x_d$ in which $Z_{\red}$ has equation $\bar f = \bar x_1 \cdots \bar x_c$. Order the boundary coordinates $\bar x_1, \ldots, \bar x_c$ so that $\bar x_j|_Y = 0$ if and only if $1 \le j \le a$, for some $0 \le a \le c$. Choose a subset $\calI \subset \{a + 1, \ldots, d\}$ such that the differentials $d \bar x_j|_{Y}$ ($j \in \calI$) form a $k(Y)$-basis of $\Omega^1_{k(Y) / k}$, so that $k(Y)$ is finite separable over $k(\bar x_j|_Y : j \in \calI)$. List the complement $\{1, \ldots, d\} \setminus \calI$ as $j_1, \ldots, j_r$ with $j_i = i$ for $1 \le i \le a$, where $r = \operatorname{codim}_X Y$.

Fix a prolongation of $\bar v$ to $\kappa_{v'}^{\sep}$. Let $\overline S \to Y$ be a dominant, generically finite, and generically separable morphism with $\overline S$ a smooth integral affine $k$-variety, equipped with a $k(Y)$-embedding $k(\overline S) \hookrightarrow \kappa_{v'}^{\sep}$ under which the prolonged valuation is centered at $y \in \overline S$. Let $\bar h = \prod_\nu \bar u_\nu$ define a simple normal crossings divisor on $\overline S$ containing the zero loci of the pullbacks of $\bar x_{a+1}, \ldots, \bar x_c$. Near $y$ and the center of $v$, choose charted standard small frames $\mathfrak Q = \Spf A_0$ for $(\overline S \setminus V(\bar h), \overline S)$ with boundary coordinates $u_\nu$ and $\mathfrak P_X$ for $(X \setminus Z_{\red}, X)$ with boundary coordinates $x_1, \ldots, x_c$, and put $h = \prod_\nu u_\nu$ and $f = x_1 \cdots x_c$. Lift the pullbacks of $\bar x_j$ on $\overline S$ to elements $a_j \in A_0$, taking $a_j$ to be zero for $j \le a$ and a unit in $A_0$ times a monomial in the $u_\nu$ for $a < j \le c$.

Since $\bar x_{j_i}$ is nonzero at the generic point of $Y$ for $a < j_i \le c$, we vary those boundary coordinates multiplicatively and define a morphism $\Spf A_0\langle t_1, \ldots, t_r\rangle \to \Spf W(k)\langle x_1, \ldots, x_d\rangle$ given on functions by $x_j \mapsto a_j$ for $j \in \calI$ and
\begin{equation}\label{eq: vary normal coordinates}
x_{j_i} \longmapsto
\begin{cases}
t_i & \text{if } 1 \le i \le a,\\
a_{j_i} (1 + t_i) & \text{if } a < j_i \le c,\\
a_{j_i} + t_i & \text{if } j_i > c.
\end{cases}
\end{equation}
Form the fiber product with $\mathfrak P_X$ over $\Spf W(k)\langle x_1, \ldots, x_d\rangle$ along this morphism. Its projection to $\Spf A_0\langle t_1, \ldots, t_r\rangle$ is formally \'etale. On the special fiber, setting $\bar t = 0$ recovers the coordinates of $\overline S \to X$, so this morphism defines a section over $\{\bar t = 0\}$. This projection identifies the completion of the fiber product along the section with $\Spf A_0[[t_1, \ldots, t_r]]$. On generic fibers the projection to $\mathfrak P_X$ induces a morphism
\[
G : \mathfrak Q_\eta \times \D_{K_0}^r(1) \longrightarrow (\mathfrak P_X)_\eta, \qquad
G^* f = \Bigl(\prod_{a < j \le c} a_j\Bigr) \Bigl(\prod_{i \le a} t_i\Bigr) \prod_{a < j_i \le c} (1 + t_i).
\]

To locate the valuation in these coordinates, use the coordinate functions $\bar x_j \in k(X)$ ($j \in \calI$) on $X$ to lift $k(\overline S) \hookrightarrow \kappa_{v'}^{\sep}$ by Hensel's lemma to a $k(\bar x_j : j \in \calI)$-embedding into the strict henselization $\mathfrak o_{v'}^{\mathrm{sh}}$ \cite[Tags~04GG and~0ASK]{StacksEtale}. Following \eqref{eq: vary normal coordinates}, define
\[
\bar t_i =
\begin{cases}
\bar x_{j_i} & \text{if } 1 \le i \le a,\\
\bar x_{j_i} / \bar a_{j_i} - 1 & \text{if } a < j_i \le c,\\
\bar x_{j_i} - \bar a_{j_i} & \text{if } j_i > c
\end{cases}
\]
in $\mathfrak o_{v'}^{\mathrm{sh}}$. The elements $\bar t_i$ lie in the maximal ideal since $\bar x_{j_i}$ and $\bar a_{j_i}$ have the same residue and $\bar a_{j_i}$ is a unit in $\mathfrak o_{v'}^{\mathrm{sh}}$ for $a < j_i \le c$. Each $\bar a_{j_i}$ is algebraic over $k(\bar x_j : j \in \calI)$ and each $\bar x_{j_i}$ is transcendental over this field, so none of the $\bar t_i$ vanishes. Thus $0 < \alpha_i = v'(\bar t_i) < \infty$ for the extended valuation on $\Frac(\mathfrak o_{v'}^{\mathrm{sh}})$. Put $\alpha = (\alpha_1, \ldots, \alpha_r)$. For a further generically separable local alteration $\overline S' \to \overline S$, extend the given embedding to $k(\overline S') \hookrightarrow \kappa_{v'}^{\sep}$. By uniqueness, its lift to $\mathfrak o_{v'}^{\mathrm{sh}}$ agrees with the original lift on $k(\overline S)$. Thus the $\bar t_i$ and $\alpha$ are unchanged.

For an integer $N \ge 1$, make the coordinate substitution
\[
\begin{array}{lll}
a = 0 : & t_i = h^N z_i, & q = h,\\[2pt]
a > 0 : & t_i = h^N \prod_{j=1}^r z_j^{B_{ij}}, & q = h \prod_{j=1}^r z_j,
\end{array}
\]
where for $a = 0$ we require $V(\bar h) = V(\prod_{j \le c} \bar a_j)_{\red}$, and for $a > 0$ we set $B_{ij} = m \delta_{ij} + p$ with an integer $m \ge 1$ prime to $p$ sufficiently large so that $B^{-1} \alpha > 0$ coordinatewise. Form the corresponding fiber product with $\mathfrak P_X$ after this substitution. Since every $\bar t_i$ vanishes on $V(\bar q)$, the section pulls back to an open and closed subscheme of the inverse image of $V(\bar q)$ in the special fiber. Remove the rest of that inverse image and restrict further to the open subset where all $1 + \bar t_i$ with $a < j_i \le c$ are invertible. The reduced inverse image of $Z$ is then $V(\bar q)$. On the corresponding open formal subscheme, the projection identifies the completions along $V(\bar q)$, and by formal \'etaleness the map from the tube of $V(\bar q)$ to $(\mathfrak P_X)_\eta$ is given by $G$ composed with the substitution above.

Let $U$ be the connected component of this open subset of the special fiber containing the point of the section over $(y, 0)$. Its projection to $X$ is generically \'etale since the map $\overline S \times_k \Aff_k^r \to \Aff_k^d$ is generically \'etale by our choice of $\calI$ and, when $a > 0$, by $p \nmid \det B$. Solve for $\bar z_1, \ldots, \bar z_r$ in a finite separable extension of $\Frac(\mathfrak o_{v'}^{\mathrm{sh}})$ and prolong $v'$. Since $v'(\bar h) = 0$, the resulting $v'$-values are positive and equal to the entries of $\alpha$ when $a = 0$ and of $B^{-1} \alpha$ when $a > 0$. The residue field of this prolongation is finite over $\kappa_{v'}^{\sep}$, hence purely inseparable, so the fixed valuation on $\kappa_{v'}^{\sep}$ extends uniquely to it. The resulting composite valuation has center $(y, 0)$ on $\overline S \times_k \Aff_k^r$. By our choice of the lift of $k(\overline S) \hookrightarrow \kappa_{v'}^{\sep}$, the two morphisms
\[
\Spec \mathfrak o_{v'}^{\mathrm{sh}} \to \Spec \mathfrak o_{v'} \to X, \qquad
\Spec \mathfrak o_{v'}^{\mathrm{sh}} \to \Spec k(\overline S) \to \overline S \to Y \hookrightarrow X
\]
have the same reduction. Since $v'(\bar z_i) > 0$ for all $i$, the center of the prolonged $v'$ on the fiber product lies on the section over $\overline S \times_k \{0\}$. This section is closed, so the center of the composite valuation is its point over $(y, 0)$. Restriction to $k(U)$ thus gives a prolongation of $v$ centered on $U$.
\end{const}

\begin{thm}\label{thm: local semistable reduction}
Let $X$ be a smooth integral separated scheme of finite type over $k$, let $Z \subset X$ be an effective Cartier divisor, and let $M$ be a boundary module on $(X, Z)$. For every valuation $v$ of $k(X)$ trivial on $k$ and centered on $Z$, there exist a generically separable local alteration $g : U \to X$ with $U$ smooth and a prolongation of $v$ centered on $U$ such that $(g^{-1} Z)_{\red}$ is a simple normal crossings divisor and $g^* M$ admits a logarithmic extension.
\end{thm}

The \hyperlink{diagram-higher-rank}{second diagram} in Appendix~\ref{app: valuation proof diagrams} summarizes the two cases in the proof.
\begin{proof}
We induct on $\dim X$. When $\rank(v) = 1$, the theorem follows from Proposition~\ref{prop: reduction at height one valuations} and Lemma~\ref{lem: separable replacement of a local alteration}. Assume $\rank(v) > 1$, and define $v', \bar v$, and $Y$ as in Construction~\ref{const: coordinates along the center}, so that $\dim Y < \dim X$.

If $Y \subset Z$ (that is, the center of $v'$ lies in $Z$), apply the rank-one case at $v'$ to obtain a generically separable local alteration $X_1 \to X$ and a prolongation $v'_1$ centered on $X_1$. After shrinking $X_1$ around this center, the pullback of $M$ admits a logarithmic extension on $X_1$. Extend $\bar v$ to $\kappa_{v'_1}$ and choose a compactification $\overline X_1$ of $X_1$ over $X$. By \cite[Thm.~4.1 and Rem.~4.2]{dJong}, we may choose a generically separable alteration $p_1 : X_2 \to \overline X_1$ with $X_2$ smooth and the reduced inverse image of $Z$ a simple normal crossings divisor. Since $X_2$ is proper over $X$, the composite valuation admits a prolongation centered on $X_2$. As $\overline X_1$ is separated over $X$, the center of the rank-one coarsening maps to the center of $v'_1$ on $X_1$. Thus $p_1^{-1}(X_1)$ is an open neighborhood of the center of the coarsening, and the logarithmic extension pulls back to it by Lemma~\ref{lem: logarithmic pullback}.

If $Y \not\subset Z$, choose a generically separable alteration of $(X, Z)$ as in \cite[Thm.~4.1 and Rem.~4.2]{dJong}. In both cases, replace $X, Z, M$, and $v$ by the resulting variety, reduced boundary, pullback module, and prolongation, and replace $Y$ by the reduced closure of the center of the new coarsening. We may then assume that $(X, Z)$ has simple normal crossings coordinates around the center of $v$ as in Construction~\ref{const: coordinates along the center}.

\smallskip\noindent\emph{Case 1. $a = 0$.}
Here $Y \not\subset Z$ while the center of $v$ lies in $Z$, so $\bar v|_{k(Y)}$ is centered on the effective Cartier divisor $Z \cap Y$ on $Y$. Pull $M$ back to a generically separable alteration of $Y$ with smooth source via Proposition~\ref{prop: pullback of boundary modules}, and apply the induction hypothesis at a prolonged center to obtain an affine chart $\overline S$ as in Construction~\ref{const: coordinates along the center} carrying a logarithmic extension of the pullback $M_0$ along $V(\bar h) = (Z \times_X \overline S)_{\red}$. Write $L_0$ for its realization on $\tub{V(\bar h)}_{\mathfrak Q}$. By conjugacy of prolongations, we may choose the $k(Y)$-embedding $k(\overline S) \hookrightarrow \kappa_{v'}^{\sep}$ so that the prolonged valuation is centered at $y \in \overline S$.

Apply Construction~\ref{const: coordinates along the center} with $t_i = h^N z_i$, equip the formal chart with the Frobenius lift sending $u_\nu \mapsto u_\nu^p$ and $z_i \mapsto z_i^p$, and write $\operatorname{pr}$ for the projection to $\mathfrak Q_\eta$. Compare $G$ at $t = h^N z$ and at $t = 0$. Since $|G^* f| = \prod_{j \le c} |a_j|$ is the absolute value of a monomial in the $u_\nu$ with support $V(\bar h)$, we may choose $b \in (0, 1)$ close enough to $1$ so that both morphisms map $C_b(h) \times \{|z_i| \le 1\}$ into $C_\xi(f)$ for $\xi$ exceeding the lower bounds for $\Phi_M$ and for Lemma~\ref{lem: Taylor comparison near the outer boundary} at $d = |p|$. Increase $b < 1$ so that the boundary comparison for $L_0$ is defined on $C_b(h)$ and compatible with Frobenius on $C_{b^{1/p}}(h)$.

Choose an integer $N \ge 1$ satisfying $b^{N / p^2} < |p|$. On $\{b < |h| < b^{1/p^2}\}^{\circ} \times \{|z_i| \le 1\}$, the expansion $G^* f' \in A_0[[t_1, \ldots, t_r]]$ gives $|(G^* f')(h^N z) - (G^* f')(0)| \le |h|^N < |p|$ for every $f' \in \Gamma(\mathfrak P_X, \calO)$. Thus the pair of morphisms factors through $\calT_{\xi, |p|}$, and \eqref{eq: evaluated stratification} identifies the pullback of $M$ with $\operatorname{pr}^* M_0 \simeq \operatorname{pr}^* L_0$. Over $\{b^{1/p} < |h| < b^{1/p^2}\}^{\circ} \times \{|z_i| \le 1\}$, the two horizontal composites with Frobenius agree along $\{z = 0\}$ since the pullback of the stratification to this section is the identity and the comparison with $L_0$ respects Frobenius. By horizontality, the two maps have the same Taylor expansion in $z$ along this section. They therefore agree on the whole product by uniqueness of power series expansions on the closed polydisc over each affinoid subdomain of the base. Since the chosen Frobenius lift sends $h = \prod_\nu u_\nu$ to $h^p$, Lemma~\ref{lem: Frobenius propagation of a comparison} applied on $\Spf A_0\langle z_1, \ldots, z_r\rangle$ with $w = h$ extends the comparison to $C_b(h) \times \{|z_i| \le 1\}$, giving the desired logarithmic extension on $U$.

\smallskip\noindent\emph{Case 2. $a > 0$.}
Choose an affine open neighborhood $X_0 \subset X$ of the generic point of $Y$ carrying the logarithmic extension at $v'$. If $X_0$ contains the center of $v$, no further alteration is needed. Otherwise, choose a dense open subscheme $S_0 \subset Y \cap X_0$ on which $\bar x_j \neq 0$ for all $a < j \le c$. As in the proof of \cite[Prop.~4.2.4]{KedII}, apply \cite[Thm.~4.1 and Rem.~4.2]{dJong} to $(Y, Y \setminus S_0)$ and shrink around the prolonged center to obtain $\overline S$ as in Construction~\ref{const: coordinates along the center}, with $S = \overline S \times_Y S_0 = D(\bar h)$ and $V_\delta = \{|h| \ge \delta\} \subset \mathfrak Q_\eta$. Take $B$ as in Construction~\ref{const: coordinates along the center}, put $C = m + p$, and for $l \in \QQ_{>0} \log p$ set
\[
b = p^2 l, \qquad I = (e^{-4 C b}, e^{-l / 4}), \qquad J = (e^{-2 C b}, e^{-l / 2}).
\]
Fix Frobenius lifts $\sigma_X$ on $\mathfrak P_X$ sending $x_j \mapsto x_j^p$ ($1 \le j \le c$) and $\psi_0$ on $\mathfrak Q$ sending $u_\nu \mapsto u_\nu^p$, put $\sigma = (\psi_0, t_i \mapsto t_i^p)$, and use the same symbols for the induced morphisms on generic fibers. On $V_{\delta_0} \times \Aff_{K_0}(I)^r$, we have
\[
|G^* f|^p \ge \Bigl|\prod_{a < j \le c} a_j\Bigr|^p e^{-4 p r C b}.
\]
Choose $l > 0$ sufficiently small and then $\delta_0 \in |p|^{\QQ} \cap (0, 1)$ sufficiently close to $1$ so that the right-hand side exceeds $|p|$ and the lower bounds for $\Phi_M$, for Lemma~\ref{lem: Taylor comparison near the outer boundary} at $d = |p|$, and for the comparison at $v'$. Since $\sigma_X \circ G$ and $G \circ \sigma$ agree modulo $p$ on the completed chart, we have $|(\sigma_X \circ G)^* f| = |(G \circ \sigma)^* f| = |G^* f|^p$ on $V_{\delta_0} \times \Aff_{K_0}(I)^r$. Hence the formula in Proposition~\ref{prop: pullback of boundary modules} gives the pullback Frobenius isomorphism
\[
G^* \Phi_M \circ \epsilon^M_{\sigma_X G, G \sigma} : (G \circ \sigma)^* M \xrightarrow{\sim} G^* M.
\]

Over $S$, the section of Construction~\ref{const: coordinates along the center} maps into $X_0$. The $\bar a_j$ for $a < j \le c$ are units on $S$, and the factors $1 + \bar t_i$ are units near the section. Thus on an open neighborhood of the section over $S$ in the inverse image of $X_0$, the reduced inverse image of $Z$ is $V(\prod_{i \le a} \bar t_i)$. By Lemma~\ref{lem: logarithmic pullback}, the logarithmic extension on $X_0$ pulls back to this neighborhood. On the tube $V_1 \times \D_{K_0}^r(1)$ of the section over $S$, we regard its realization as having logarithmic poles along all $t_i = 0$, with zero residue along $V(t_i)$ for $i > a$. It is unipotent relative to $V_1$ by \cite[Props.~2.4(1) and~2.12]{ShihoLog}. By our choice of $l$, the boundary comparison identifies its restriction to $V_1 \times \Aff_{K_0}(I)^r$ with $G^* M$. By \cite[Lem.~2.2.8]{KedI}, the $V_\delta$ form a cofinal system of strict neighborhoods of $V_1 = (\mathfrak Q|_S)_\eta$ in $\mathfrak Q_\eta$. Apply \cite[Prop.~2.7]{ShihoLog} to $G^* M$ with exponent set $\{0\}^r$ on the closed interval $\overline J \subset I$, and restrict to $J$ using \cite[Cor.~1.15]{ShihoLog}. For some $\delta \in |p|^{\QQ} \cap (\delta_0, 1)$, we obtain a horizontal isomorphism
\[
\kappa : U_J\bigl(H_\delta, (N_i)_{i=1}^r\bigr) \xrightarrow{\sim} G^* M
\qquad \text{on } V_\delta \times \Aff_{K_0}(J)^r.
\]
Here $H_\delta$ is a differential module on $V_\delta$ and the $N_i$ are commuting nilpotent horizontal endomorphisms of $H_\delta$ (cf.\ Definition~\ref{def: nilpotent coefficient data} for $U_J$).
Put $J_0 = \{s \in J : s^p \in J\} = (e^{-2 C b / p}, e^{-l / 2})$ and choose $\delta_1 \in |p|^{\QQ} \cap (0, 1)$ with $\delta_1^p > \max\{\delta, |p|\}$. On $V_{\delta_1} \times \Aff_{K_0}(J_0)^r$, we transport the pullback Frobenius by $\kappa$. Since $\sigma^*(d\log t_i) = p \, d\log t_i$, Lemma~\ref{lem: Laurent full faithfulness} gives a horizontal isomorphism $\Phi_H : \psi_{0, \eta}^* H_\delta \xrightarrow{\sim} H_\delta$ on $V_{\delta_1}$ satisfying $N_i \Phi_H = p \Phi_H \psi_{0, \eta}^* N_i$.

Restricting $H_\delta$ to $C_\delta(h)$ and $\Phi_H$ to $C_{\delta_1}(h)$ gives a boundary module on $(\overline S, V(\bar h))$. The center $y$ of the chosen prolongation of $\bar v$ on $\overline S$ lies in $V(\bar h)$, since its image in $Y$ is the center of $v$ and lies outside $S_0$. As $\dim \overline S = \dim Y < \dim X$, we may apply the induction hypothesis to this boundary module at the induced valuation of $k(\overline S)$. We obtain a generically separable local alteration $\overline S' \to \overline S$ with $\overline S'$ smooth and a prolongation to $k(\overline S')$ centered at $y'$. Near $y'$ the pullback admits a logarithmic extension. By conjugacy of prolongations as in Case~1, we may extend the embedding $k(\overline S) \hookrightarrow \kappa_{v'}^{\sep}$ to $k(\overline S')$ so that the fixed valuation induces this prolongation.

Near $y'$, choose a charted standard small frame $\mathfrak Q'$ with boundary coordinates $u'_\mu$ for the reduced inverse image of $V(\bar h)$. Put $h' = \prod_\mu u'_\mu$ and $V'_\lambda = \{|h'| \ge \lambda\} \subset \mathfrak Q'_\eta$. Choose a formal log lift $b_0 : \mathfrak Q' \to \mathfrak Q$ as in the proof of Lemma~\ref{lem: logarithmic pullback}, and a Frobenius lift $\psi$ sending $u'_\mu$ to $(u'_\mu)^p$. Put $\beta = (b_{0, \eta}, \id)$ and $\sigma' = (\psi, t_i \mapsto t_i^p)$, also writing $\sigma'$ for the induced map on the generic fiber. Let $H_{\log}$ be the realization on $\tub{V(\bar h')}_{\mathfrak Q'}$ of the logarithmic extension given by induction. Since $b_0^* h$ is a unit times a monomial in the $u'_\mu$, for $\lambda \in |p|^{\QQ} \cap (|p|, 1)$ sufficiently close to $1$ we have $b_{0, \eta}(V'_\lambda) \subset V_\delta$ and a horizontal comparison
\[
\theta : H_{\log} \xrightarrow{\sim} b_{0, \eta}^* H_\delta
\qquad\text{on } C_\lambda(h').
\]

Since $b_0 \circ \psi$ and $\psi_0 \circ b_0$ need not agree, we use $\beta^* \kappa$ to construct a Frobenius structure on $b_{0, \eta}^* H_\delta$ for $\psi$. We then transport it via $\theta$ and extend it to $H_{\log}$. Since $b_{0, \eta}(V'_\lambda) \subset V_\delta \subset V_{\delta_0}$, the lower bound for $|G^* f|^p$ pulls back along $\beta$ to $V'_\lambda \times \Aff_{K_0}(I)^r$. In particular, $|(G \beta)^* f|^p > |p|$. The maps $\sigma_X G \beta$ and $G \beta \sigma'$ agree modulo $p$ on the completed chart. From $\sigma_X^* f = f^p$, we obtain
\[
|(G \beta \sigma')^* f| = |(\sigma_X G \beta)^* f| = |(G \beta)^* f|^p.
\]
Since $\psi^* h' = (h')^p$, both $\beta^* \kappa$ and its pullback by $\sigma'$ are defined on $V'_{\lambda^{1/p}} \times \Aff_{K_0}(J_0)^r$. By Lemma~\ref{lem: Laurent full faithfulness} again, there is a unique horizontal isomorphism $\Phi' : \psi_\eta^* b_{0, \eta}^* H_\delta \xrightarrow{\sim} b_{0, \eta}^* H_\delta$ on $V'_{\lambda^{1/p}}$ satisfying
\[
\beta^* \kappa \circ \operatorname{pr}^* \Phi'
= (G \beta)^* \Phi_M \circ \epsilon^M_{\sigma_X G \beta, G \beta \sigma'} \circ (\sigma')^*(\beta^* \kappa),
\]
where $\operatorname{pr}$ denotes the projection to the base. Moreover, $(b_{0, \eta}^* N_i) \Phi' = p \Phi' \psi_\eta^*(b_{0, \eta}^* N_i)$.

By Lemma~\ref{lem: logarithmic full faithfulness}, there are unique horizontal endomorphisms $N_{i, \log}$ of $H_{\log}$ and a unique horizontal isomorphism $\Phi_{\log} : \psi_\eta^* H_{\log} \xrightarrow{\sim} H_{\log}$ on $\tub{V(\bar h')}_{\mathfrak Q'}$ such that, after increasing $\lambda < 1$ if necessary,
\[
\theta \circ N_{i, \log} = b_{0, \eta}^* N_i \circ \theta, \qquad
\theta \circ \Phi_{\log} = \Phi' \circ \psi_\eta^* \theta
\]
on $C_{\lambda^{1/p}}(h')$. By uniqueness, the $N_{i, \log}$ commute, are nilpotent, and satisfy $N_{i, \log} \Phi_{\log} = p \Phi_{\log} \psi_\eta^* N_{i, \log}$. Fix $\delta' \in |p|^{\QQ} \cap (\lambda^{1/p}, 1)$, and glue $H_{\log}$ and $N_{i, \log}$ on $\tub{V(\bar h')}_{\mathfrak Q'}$ to $b_{0, \eta}^* H_\delta$ and $b_{0, \eta}^* N_i$ on $V'_{\delta'}$ via $\theta$.

Since $\psi_\eta(V'_{(\delta')^{1/p}}) \subset V'_{\delta'}$ and $\Phi_{\log}$ agrees with $\Phi'$ via $\theta$ on $\tub{V(\bar h')}_{\mathfrak Q'} \cap V'_{(\delta')^{1/p}} \subset C_{\lambda^{1/p}}(h')$, the Frobenius structures also glue across $\mathfrak Q'_\eta = \tub{V(\bar h')}_{\mathfrak Q'} \cup V'_{(\delta')^{1/p}}$. Keep the notation $H_{\log}$, $N_{i, \log}$, and $\Phi_{\log}$ on $\mathfrak Q'_\eta$. On $\mathfrak Q'_\eta \times \{|t_i| \le 1\}$, put
\[
L = \Bigl(\operatorname{pr}^* H_{\log}, \ \operatorname{pr}^* \nabla_{H_{\log}} + \sum_{i = 1}^r \operatorname{pr}^* N_{i, \log} \, d\log t_i\Bigr),
\]
equipped with the horizontal Frobenius structure $\operatorname{pr}^* \Phi_{\log}$ for $\sigma'$. The horizontal isomorphism
\[
\beta^* \kappa : L \xrightarrow{\sim} (G \beta)^* M
\qquad\text{on } V'_{\delta'} \times \Aff_{K_0}(J)^r
\]
respects Frobenius on $V'_{(\delta')^{1/p}} \times \Aff_{K_0}(J_0)^r$ by our choice of $\Phi'$.

Finally, choose an integer $N \ge 1$ with $e^{-b / N} > \delta'$. Apply Construction~\ref{const: coordinates along the center} over $\overline S'$ using the lifts $b_0^* a_j$ and the substitution $t_i = (h')^N \prod_{j=1}^r z_j^{B_{ij}}$, and put $q = h' \prod_{j=1}^r z_j$. Identify $\tub{V(\bar q)}$ with $\{|q| < 1\}^{\circ}$ in $\mathfrak Q'_\eta \times \{|z_j| \le 1\}$. Let $\tau$ be the morphism from this tube to $\mathfrak Q'_\eta \times \D_{K_0}^r(1)$ over $\mathfrak Q'_\eta$ given by the substitution above. Since $\psi^* h' = (h')^p$, we have $\sigma' \circ \tau = \tau \circ (\psi, z_j \mapsto z_j^p)$. Thus $\tau^* L$ carries a logarithmic connection and a horizontal Frobenius structure for $(\psi, z_j \mapsto z_j^p)$. Put $w = (h')^N \prod_{j=1}^r z_j$. At a maximal rank-one generalization with $w \neq 0$, put $s = -\log |w|$. Then
\[
s \le -\log |t_i| \le C s \quad (1 \le i \le r), \qquad -\log |h'| \le s / N.
\]
For $0 < s < b$, we have $|h'| > \delta'$ and $e^{-C b} < |t_i| < 1$ for all $i$. Since $|1 + t_i| = 1$, the formula for $G^* f$ gives the same lower bound for $|(G \circ \beta \circ \tau)^* f|^p$. Thus $(G \circ \beta \circ \tau)^* M$ is defined for $0 < s < b$, with its Frobenius structure defined for $0 < s < b / p$. The comparison $\tau^* \beta^* \kappa$ is defined on $\{l < s < b\}$. On $\{l < s < b / p\}$ we have $|t_i| \in J_0$ for every $i$ and $|h'| > e^{-b/(pN)} > (\delta')^{1/p}$, so $\tau^* \beta^* \kappa$ respects Frobenius there. As $(\psi, z_j \mapsto z_j^p)^*(w) = w^p$, Lemma~\ref{lem: Frobenius propagation of a comparison} extends the Frobenius-compatible comparison across $C_{e^{-b}}(w)$, which contains $C_\xi(q)$ whenever $\xi^N > e^{-b}$ since $|q|^N \le |w| \le |q|$. Proposition~\ref{prop: Dwork trick} and Remark~\ref{lem: whole tube Frobenius nilpotent residues} then give the required logarithmic extension.
\end{proof}

\subsection{Proof of Theorem~\ref{thm: semistable reduction}}

We may work on each connected component of $\overline X$ meeting $Z$, since the identity suffices on the others. Thus we may assume that $\overline X$ is integral and $Z \neq \varnothing$. Put $F = k(\overline X)$ and fix a separable closure $F^{\sep}$. We follow the proof of \cite[Prop.~3.3.4]{KedII}, working directly over $F^{\sep}$. In the Riemann--Zariski space $S_{F^{\sep}/k}$ with the patch topology, the valuations $w$ whose restrictions to $F$ are centered on $Z$ form a compact subset by \cite[Defn.~2.3.1 and Thm.~2.3.3]{KedII}. Indeed, on an affine open $\Spec k[a_1, \ldots, a_s]$ where $Z$ has equation $b = 0$, the conditions $w(a_j) \ge 0$ for all $j$ and $w(b) > 0$ define an open and closed subset, and finitely many such affine opens cover $\overline X$.

For each such $w$, apply Theorem~\ref{thm: local semistable reduction} to $w|_F$ and shrink the resulting generically separable local alteration $U \to \overline X$ to an affine neighborhood of the chosen center. By conjugacy of prolongations we may embed $k(U)$ into $F^{\sep}$ over $F$ so that $w|_{k(U)}$ is centered on $U$. With this embedding fixed, the valuations whose restrictions to $k(U)$ are centered on $U$ form an open neighborhood of $w$. Choose a finite subcover and write $U_i \to \overline X$ for the corresponding local alterations. Let $E$ be the compositum of the chosen images of the $k(U_i)$.

Choose projective compactifications $\overline U_i$ of the $U_i$ over $\overline X$. Let $W$ be the reduced closure of the image of $\Spec E$ in their fiber product over $\overline X$. Then $W$ is projective over $\overline X$ and $k(W) = E$ since the chosen subfields generate $E$. By \cite[Thm.~4.1 and Rem.~4.2]{dJong}, choose a generically separable alteration $T \to W$ with $T$ smooth such that $D = (g^{-1} Z)_{\red}$ is a simple normal crossings divisor for $g : T \to W \to \overline X$. Write $p_i : T \to \overline U_i$ for the projections.

Fix an $E$-embedding $k(T) \hookrightarrow F^{\sep}$. For $y \in D$, choose a valuation of $k(T)$ dominating $\calO_{T, y}$ and extend it to $F^{\sep}$. Its restriction to some $k(U_i)$ is centered on $U_i$, so separatedness of $\overline U_i \to \overline X$ gives $p_i(y) \in U_i$. Thus the $p_i^{-1}(U_i)$ cover $D$. By Lemma~\ref{lem: logarithmic pullback}, the pullback of the logarithmic extension on $U_i$ along $p_i^{-1}(U_i) \to U_i$ is a logarithmic extension of $g^* M$. On the overlaps, Lemma~\ref{lem: logarithmic full faithfulness} gives unique isomorphisms respecting the boundary comparisons. Thus the local extensions glue to a locally free convergent log $F$-isocrystal on $(D, M_D) / W(k)$.

\section{From alteration to \'etale covering with semistable formal model}
\label{sec: alteration gives a covering}

In this section, we construct the quasi-compact \'etale covering and the convergent log $F$-isocrystals in Theorem~\ref{thm: torus association}.

\subsection{Formal charts around the boundary}

Keep the notation of \S\ref{sec: de Rham differential module}, so $\mathbb L = \mathbb T[1/p]$ is a de Rham $\Qp$-local system on $X = \mathbb T^d_{K_0}$. Put
\[
A^0 = W(k)[u, H_1^{\pm 1}, \ldots, H_d^{\pm 1}], \qquad \bar A = A^0 / p A^0, \qquad \overline X = \Spec \bar A, \qquad \mathfrak P = \Spf \widehat{A^0}^{\,(p)}.
\]
Apply Theorem~\ref{thm: semistable reduction} to the boundary module $M(\mathbb L)$ on $(\overline X, V(u))$ defined by $\mathscr N(\mathbb L) = \calN_{\dR}(V)$ with its Frobenius structure. This gives a generically separable alteration $g : T \to \overline X$ with $T$ smooth and connected. The divisor $D_T = (g^{-1} V(u))_{\red}$ has simple normal crossings, and $g^* M(\mathbb L)$ admits a logarithmic extension $\calE_T$ along $D_T$.

Since $g$ is generically separable, we may choose $0 \neq \bar w \in u \bar A$ so that $g$ is finite \'etale and surjective over $\overline X_{\bar w} = \Spec \bar A[1/\bar w]$. Lift $\bar w$ to $w \in u A^0$.

\begin{const}\label{prop: fixed alteration and finite cover}
Near each $z \in D_T$, choose a charted standard small frame by Remark~\ref{lem: whole tube Frobenius nilpotent residues}(1). For each chart coordinate $y$ not among those cutting out $D_T$, replace $y$ by $y - 1$ if $\bar y(z) = 0$, and shrink the affine open around $z$ so that all such coordinates become units. Choose finitely many such opens $U_\alpha \subset T$ whose union covers $D_T$, and write $z_{\alpha, i}, w_{\alpha, j}$ for the boundary and unit coordinates on $\mathfrak U_\alpha = \Spf R_{\alpha, 0}$ as in Definition~\ref{def: charted standard small frame}. The ring $R_{\alpha, 0}$ admits a Frobenius lift $\sigma_\alpha$ sending $z_{\alpha, i} \mapsto z_{\alpha, i}^p$ and $w_{\alpha, j} \mapsto w_{\alpha, j}^p$.

For each $\alpha$, write $g^* u = \bar v_\alpha \prod_i \bar z_{\alpha, i}^{m_{\alpha, i}}$ on $U_\alpha$, with $\bar v_\alpha \in \Gamma(U_\alpha, \calO)^\times$ and $m_{\alpha, i} \ge 1$, and lift $\bar v_\alpha$ to a unit $v_\alpha \in R_{\alpha, 0}^\times$. Choose units in $R_{\alpha, 0}^\times$ lifting $g^* H_i \in \Gamma(U_\alpha, \calO)^\times$ for $1 \le i \le d$. The assignment sending $u$ to $v_\alpha \prod_i z_{\alpha, i}^{m_{\alpha, i}}$ and each $H_i$ to its chosen unit lift defines a formal lift $g_\alpha : \mathfrak U_\alpha \to \mathfrak P$ of $g|_{U_\alpha}$.
\end{const}

Put $f_\alpha = \prod_i z_{\alpha, i}$. On $\tub{D_T \cap U_\alpha}_{\mathfrak U_\alpha} = \{|f_\alpha| < 1\}^{\circ}$, let $(L_\alpha, \nabla)$ be the log-$\nabla$-module corresponding to $\calE_T$, and let $\Phi_{L_\alpha} : (\sigma_\alpha)_\eta^* L_\alpha \xrightarrow{\sim} L_\alpha$ be its Frobenius structure for the lift $\sigma_\alpha$. By Definition~\ref{def: logarithmic boundary extension}, for some $\xi_\alpha \in (0, 1)$ close enough to $1$, there is an isomorphism of $(\varphi, \nabla)$-modules
\[
\kappa_\alpha : L_\alpha|_{C_{\xi_\alpha}(f_\alpha)} \xrightarrow{\sim}
\bigl((g_\alpha)_\eta^* \mathscr N(\mathbb L)\bigr)\big|_{C_{\xi_\alpha}(f_\alpha)}
\]
whose Frobenius compatibility, with respect to the pullback Frobenius structure of Proposition~\ref{prop: pullback of boundary modules}, holds on $C_{\xi_\alpha^{1/p}}(f_\alpha)$.

\subsection{Lifting of points}

For $n \ge 1$, put $K_n = K_0(\zeta_{p^n})$, $\varpi_n = \zeta_{p^n} - 1$, and $\tau = \sigma_0^{-n}$. Write $\mathfrak V^{(\tau)} = \mathfrak V \times_{\Spf W(k), \tau} \Spf W(k)$ for any formal scheme $\mathfrak V$ over $W(k)$, and write $\bar\tau = \tau \bmod p$ on special fibers. The level-$n$ cover $X_n = \Spa(R_n[1/p], R_n) \to X$ of the cyclotomic--Kummer tower is finite \'etale, defined by $T_i \mapsto T_{i, n}^{p^n}$. Consider
\[
e_n : A^0 \to R_n = \calO_{K_n}\langle T_{1, n}^{\pm 1}, \ldots, T_{d, n}^{\pm 1}\rangle, \qquad (u, H_i) \mapsto (\varpi_n, T_{i, n}), \qquad e_n|_{W(k)} = \tau,
\]
and the morphism $\Spf R_n \to \mathfrak P^{(\tau)}$ defined by $a \otimes b \mapsto e_n(a) b$. They fit into the commutative diagram
\[
\begin{tikzcd}[column sep=2.9em, row sep=2.6em]
\lvert X\rvert \arrow[d, "\operatorname{sp}_{\max}"'] &
\lvert X_n\rvert \arrow[l, "{T_i = T_{i, n}^{p^n}}"'] \arrow[r, "{u = \varpi_n,\ H_i = T_{i, n}}"] \arrow[d, "\operatorname{sp}_{\max}"] &
\bigl|\tub{V(u)^{(\bar\tau)}}_{\mathfrak P^{(\tau)}}\bigr| \arrow[d, "\operatorname{sp}_{\max}"] \\
\lvert \Spec(R / p)\rvert & \lvert \Spec(R_n / \varpi_n)\rvert \arrow[l] \arrow[r, "\sim"] & \lvert V(u)^{(\bar\tau)}\rvert.
\end{tikzcd}
\]

We use the following proposition to check surjectivity on classical points of $X$ in the proof of Proposition~\ref{prop: etale covering}.

\begin{prop}\label{prop: specialization into charts}
There exist integers $M, n_0 \ge 1$ with the following property. For $n \ge 1$, put
\[
W_n = \{y \in X_n : |e_n(w)(y)| \ge |\varpi_n|^M\}.
\]
Let $x \in X$ be a classical point, put $C = \widehat{\overline{K(x)}}$, and fix a $K_0$-embedding $K_\infty \hookrightarrow C$. There exist an index $\alpha$, a compatible sequence of points $x_n \in X_n(C)$ above $x$, and, for every $n \ge n_0$, a morphism $y_n : \Spf \calO_C \to \mathfrak U_\alpha^{(\tau)}$ such that $x_n \in W_n(C)$ and the diagram
\[
\begin{tikzcd}[column sep=7em, row sep=1.8em]
\Spf \calO_C \arrow[r, "y_n"] \arrow[d, "{\Spf(\operatorname{ev}_{x_n})}"'] &
\mathfrak U_\alpha^{(\tau)} \arrow[d, "{g_\alpha^{(\tau)}}"] \\
\Spf R_n \arrow[r, "a \otimes c \mapsto e_n(a) c"] & \mathfrak P^{(\tau)}
\end{tikzcd}
\]
commutes.
\end{prop}

\begin{lem}\label{lem: Vandermonde estimate}
Let $0 \neq \bar w \in u \bar A$ be as above. There exist a finite subset $A \subset \NN^d$, power series $c_a(u) \in k[[u]]$ for $a \in A$, an integer $M \ge 1$, and $\mu \in \ZZ^d$ such that
\[
\sum_{a \in A} c_a(u)\,\bar w\bigl(u, (1 + u)^{a_1} H_1, \ldots, (1 + u)^{a_d} H_d\bigr) = u^M H^\mu
\]
in $k[[u]][H_1^{\pm 1}, \ldots, H_d^{\pm 1}]$, where $H^\mu = \prod_{i=1}^d H_i^{\mu_i}$.
\end{lem}

\begin{proof}
Among all nonzero finite $k[[u]]$-linear combinations of the polynomials $\bar w(u, (1 + u)^{a_1} H_1, \ldots, (1 + u)^{a_d} H_d)$ with $a \in \NN^d$, choose one, say $Q$, involving the fewest distinct monomials in $H_1, \ldots, H_d$. Such a combination exists since $a = 0$ gives $\bar w \neq 0$. We claim that $Q$ is a single monomial in $H_1, \ldots, H_d$. Suppose $Q$ contains two distinct monomials $H^\mu$ and $H^\nu$, and choose $i$ with $\mu_i \neq \nu_i$. Under the substitution $H_i \mapsto (1 + u) H_i$, each index $a_i$ increases by $1$, so the difference
\[
Q(u, H_1, \ldots, (1 + u) H_i, \ldots, H_d) - (1 + u)^{\mu_i} Q(u, H_1, \ldots, H_d)
\]
is again a $k[[u]]$-linear combination of polynomials of the same form. In this difference, the $H^\mu$ term vanishes, and the coefficient of $H^\nu$ is nonzero. In particular, the above difference is nonzero and has strictly fewer monomials than $Q$, contradicting our choice of $Q$.

It follows that $Q = c(u) H^\mu$ for some nonzero $c(u) \in k[[u]]$. Since $u \mid \bar w$, we may write $c(u) = u^M v(u)$ with $M \ge 1$ and $v(u) \in k[[u]]^\times$. Multiplication by $v(u)^{-1}$ gives the desired identity.
\end{proof}

\begin{proof}[Proof of Proposition~\ref{prop: specialization into charts}]
Put $h_{i, 0} = T_i(x)$ and choose $h_{i, n+1} \in \calO_C^\times$ recursively with $h_{i, n+1}^p = h_{i, n}$. Write $h_i = (h_{i, n})_{n \ge 0}$ and $\epsilon = (1, \zeta_p, \zeta_{p^2}, \ldots)$ in $\calO_{C^\flat}^\times$. Embed $k$ into $\calO_{C^\flat} = \varprojlim_{c \mapsto c^p} \calO_C / p$ via $c \mapsto ([c^{p^{-j}}] \bmod p)_{j \ge 0}$. Let $M$ be as in Lemma~\ref{lem: Vandermonde estimate}. Since $|\epsilon - 1| < 1$ and $|h_i| = 1$ for every $i$, evaluating the identity of Lemma~\ref{lem: Vandermonde estimate} at $u = \epsilon - 1$ and $H_i = h_i$ gives an $a \in \NN^d$ for which the $k$-algebra homomorphism
\[
e : \bar A \to \calO_{C^\flat}, \qquad u \mapsto \epsilon - 1, \quad H_i \mapsto \epsilon^{a_i} h_i,
\]
satisfies $|e(\bar w)| \ge |\epsilon - 1|^M$. In particular, $e(\bar w) \neq 0$, so the induced $C^\flat$-point of $\overline X$ lies in $\overline X_{\bar w}$. Since $C^\flat$ is algebraically closed and $g$ is finite \'etale and surjective over $\overline X_{\bar w}$, this $C^\flat$-point lifts to $T$. By the valuative criterion for properness \cite[Tag~0BX5]{StacksEtale}, the lift extends uniquely to a morphism $q$ making the diagram
\[
\begin{tikzcd}[column sep=2.5em, row sep=1.5em]
\Spec C^\flat \arrow[r] \arrow[d] & T \arrow[d, "g"] \\
\Spec \calO_{C^\flat} \arrow[r, "{\Spec(e)}"'] \arrow[ur, dashed, "q"] & \overline X
\end{tikzcd}
\]
commute.

Let $s$ be the closed point of $\Spec \calO_{C^\flat}$. Since $e(u) \in \mathfrak m_{C^\flat}$, we have $g(q(s)) \in V(u)$ and hence $q(s) \in D_T$. Choose $U_\alpha$ containing $q(s)$. Since $\calO_{C^\flat}$ is local, $q$ factors through $U_\alpha$ and induces $\tilde q : \Gamma(U_\alpha, \calO) \to \calO_{C^\flat}$.

Define the compatible sequence $\{x_n\}$ above $x$ by $T_{i, n}(x_n) = \zeta_{p^n}^{a_i} h_{i, n}$. Under the $n$-th projection $\pi_n : \calO_{C^\flat} \to \calO_C / p$, we have $\pi_n(e(u)) = \varpi_n \bmod p$, $\pi_n(e(H_i)) = T_{i, n}(x_n) \bmod p$, and $\pi_n|_k = \bar\tau$. This gives the commutative diagram
\[
\begin{tikzcd}[column sep=3em, row sep=1.9em]
A^0 \arrow[r, "\bmod p"] \arrow[d, "{\operatorname{ev}_{x_n} \circ e_n}"'] &
\bar A \arrow[r, "{(g|_{U_\alpha})^*}"] \arrow[d, "e"'] &
\Gamma(U_\alpha, \calO) \arrow[dl, "\tilde q"] \\
\calO_C \arrow[dr, "\bmod p"'] & \calO_{C^\flat} \arrow[d, "\pi_n"] \\
& \calO_C / p .
\end{tikzcd}
\]
Let $b$ be as in Lemma~\ref{lem: chart Jacobian denominators} below. Since $|\varpi_n| = p^{-1 / (p^{n-1}(p - 1))}$ increases to $1$ as $n \to \infty$, we may choose $n_0 \ge 1$ such that $|\varpi_n|^{2 M b} > |p|$ for all $n \ge n_0$. For any $n \ge n_0$, put $\tau = \sigma_0^{-n}$. From $e_n(w)(x_n) \equiv \bigl(e(\bar w)^{p^{-n}}\bigr)^\sharp \pmod p$ and $|e(\bar w)|^{1/p^n} \ge |\varpi_n|^M > |p|$, we obtain $|e_n(w)(x_n)| = |e(\bar w)|^{1/p^n} \ge |\varpi_n|^M$. In particular, $x_n \in W_n(C)$ and $|e_n(w)(x_n)|^{2b} > |p|$.

The reduction of $\operatorname{ev}_{x_n} \circ e_n$ modulo $p$ factors through $(g|_{U_\alpha})^*$ via $\pi_n \circ \tilde q$. Lemma~\ref{lem: chart Jacobian denominators} therefore gives a ring homomorphism $y : R_{\alpha, 0} \to \calO_C$ satisfying $y \circ g_\alpha^* = \operatorname{ev}_{x_n} \circ e_n$ on $A^0$. Since $y|_{W(k)} = \tau$, the $p$-adically continuous $W(k)$-algebra homomorphism
\[
R_{\alpha, 0} \widehat\otimes_{W(k), \tau} W(k) \to \calO_C, \qquad r \otimes c \mapsto y(r) c,
\]
defines a morphism $y_n : \Spf \calO_C \to \mathfrak U_\alpha^{(\tau)}$ making the diagram in the statement commute.
\end{proof}

\begin{lem}\label{lem: chart Jacobian denominators}
For each $\alpha$, let $\Delta_\alpha \in R_{\alpha, 0}$ be the determinant of the Jacobian matrix of $(g_\alpha^* u, g_\alpha^* H_1, \ldots, g_\alpha^* H_d)$ with respect to $(z_{\alpha, i}, w_{\alpha, j})$. There exists an integer $b \ge 1$ such that for every $\alpha$ there are $a_\alpha, B_\alpha \in R_{\alpha, 0}$ satisfying
\begin{equation}\label{eq: chart Jacobian identity}
\Delta_\alpha a_\alpha = (g_\alpha^* w)^b + p B_\alpha.
\end{equation}
Fix $\alpha$ and a complete extension $C / \Qp$. Let $x : A^0 \to \calO_C$ be a ring homomorphism satisfying $|x(w)|^{2b} > |p|$, with reduction $\bar x : \bar A \to \calO_C / p$. If there exists a homomorphism $\bar y : \Gamma(U_\alpha, \calO) \to \calO_C / p$ such that $\bar y \circ (g|_{U_\alpha})^* = \bar x$, then there exists a homomorphism $y : R_{\alpha, 0} \to \calO_C$ such that $y \circ g_\alpha^* = x$.
\end{lem}

\begin{proof}
Since $g$ is \'etale over $\overline X_{\bar w}$, the image of $\bar\Delta_\alpha = \Delta_\alpha \bmod p$ in $\Gamma(U_\alpha, \calO)[1 / g^* \bar w]$ is a unit, cf.\ \cite[Tag~04BX]{StacksEtale}. Since there are finitely many indices $\alpha$, some positive power $b \ge 1$ of $g^* \bar w$ lies in $\bar\Delta_\alpha \Gamma(U_\alpha, \calO)$ for every $\alpha$, and a lift of this relation to $R_{\alpha, 0}$ gives \eqref{eq: chart Jacobian identity}.

View $\calO_C$ as a $W(k)$-algebra via $x|_{W(k)}$. Write $t_1, \ldots, t_{d+1}$ for the coordinates $(z_{\alpha, i}, w_{\alpha, j})$ of $R_{\alpha, 0}$, let $\bar t_i$ be their reductions in $\Gamma(U_\alpha, \calO)$, and choose arbitrary lifts $c_i \in \calO_C$ of $\bar y(\bar t_i)$. By formal \'etaleness of the chart, there is a unique $W(k)$-algebra homomorphism
\[
P_V : R_{\alpha, 0} \to \calO_C[[V_1, \ldots, V_{d+1}]]
\]
sending $t_i \mapsto c_i + V_i$ and reducing to $\bar y$ modulo $(p, V_1, \ldots, V_{d+1})$. For $a \in \{u, H_1, \ldots, H_d\}$, put $F_a(V) = P_V(g_\alpha^* a) - x(a)$ and write $F = (F_u, F_{H_1}, \ldots, F_{H_d})$. To construct $y$, it suffices to find $V_* = (v_1, \ldots, v_{d+1}) \in C^{d+1}$ with $\|V_*\| \coloneqq \max_i |v_i| < 1$ such that $F_a(V_*) = 0$ for each $a \in \{u, H_1, \ldots, H_d\}$. Indeed, when $\|V_*\| < 1$, evaluation at $V_i = v_i$ defines a continuous $W(k)$-algebra homomorphism $\calO_C[[V_1, \ldots, V_{d+1}]] \to \calO_C$ whose composition with $P_V$ is a $W(k)$-algebra homomorphism $y : R_{\alpha, 0} \to \calO_C$. Since $A^0 = W(k)[u, H_1^{\pm 1}, \ldots, H_d^{\pm 1}]$ and $y|_{W(k)} = x|_{W(k)}$, the vanishing $F_a(V_*) = 0$ for $a \in \{u, H_1, \ldots, H_d\}$ implies $y \circ g_\alpha^* = x$ on $A^0$.

Put $P = P_V|_{V = 0}$. Since $P$ lifts $\bar y$ and $\bar y \circ (g|_{U_\alpha})^* = \bar x$, we have $\|F(0)\| \le |p|$. Let $J$ be the matrix of linear terms of $F$. By \eqref{eq: scalar expansion along the diagonal}, its entries and determinant are
\[
J_{a, i} = P\!\left(\frac{\partial(g_\alpha^* a)}{\partial t_i}\right),
\qquad \det J = P(\Delta_\alpha).
\]
Evaluation of \eqref{eq: chart Jacobian identity} under $P$ gives
\[
P(\Delta_\alpha) P(a_\alpha) \equiv x(w)^b \pmod p.
\]
Since $|x(w)|^b > |p|^{1/2} > |p|$ and $|P(a_\alpha)| \le 1$, this congruence implies $|P(\Delta_\alpha) P(a_\alpha)| = |x(w)|^b$ and hence $|\det J| \ge |x(w)|^b > |p|^{1/2}$. In particular, $J \in \GL_{d+1}(C)$.

Put $r = |p| / |\det J| < 1$ and $G(v) = v - J^{-1} F(v)$ for $\|v\| \le r$. From $\|J^{-1}\| \le |\det J|^{-1}$ and $\|F(0)\| \le |p|$, we get $\|G(0)\| \le r$. Since the linear part of $F(v) - F(0)$ is $J v$ and its higher-order terms have coefficients in $\calO_C$, any $v, v'$ in the closed ball $\|v\| \le r$ satisfy
\[
\|G(v) - G(v')\| \le \frac{r}{|\det J|} \|v - v'\|, \qquad \frac{r}{|\det J|} = \frac{|p|}{|\det J|^2} < 1.
\]
Thus $G$ maps the closed ball $\|v\| \le r$ into itself and is a contraction. Since $C$ is complete, $G$ admits a fixed point $V_*$ with $\|V_*\| < 1$, which satisfies $F(V_*) = 0$.
\end{proof}

\subsection{Construction of the \'etale covering}

\begin{const}\label{constr: covering of the torus}
Let $M, n_0$ be as in Proposition~\ref{prop: specialization into charts}. For $n \ge n_0$, recall that $\tau = \sigma_0^{-n}$ and $W_n = \{y \in X_n : |e_n(w)(y)| \ge |\varpi_n|^M\}$. For each $\alpha$, recall from Construction~\ref{prop: fixed alteration and finite cover} that $g^* u = \bar v_\alpha \prod_i \bar z_{\alpha, i}^{m_{\alpha, i}}$ on $U_\alpha$ and $f_\alpha = \prod_i z_{\alpha, i} \in R_{\alpha, 0}$. Put $m_\alpha = \max_i m_{\alpha, i}$, and define $D_{\alpha, n}$ as the fiber product
\begin{equation}\label{eq: direct specialized chart domains}
\begin{tikzcd}[column sep=4em, row sep=2em]
D_{\alpha, n} \arrow[r, "q_{\alpha, n}"] \arrow[d, "\operatorname{pr}_2"'] &
(\mathfrak U_\alpha^{(\tau)})_\eta \arrow[d, "(g_\alpha^{(\tau)})_\eta"] \\
W_n \arrow[r] & (\mathfrak P^{(\tau)})_\eta .
\end{tikzcd}
\end{equation}
Here the bottom arrow is the restriction to $W_n$ of the generic fiber of $\Spf R_n \to \mathfrak P^{(\tau)}$ given by $a \otimes b \mapsto e_n(a) b$, sending $u \otimes 1 \mapsto \varpi_n$ and $H_i \otimes 1 \mapsto T_{i, n}$. For $r \in R_{\alpha, 0}$, we abbreviate $q_{\alpha, n}^*(r \otimes 1)$ to $q_{\alpha, n}^* r$.

Increase $n_0$ if necessary so that for every $n \ge n_0$,
\begin{equation}\label{eq: level n bounds}
|\varpi_n|^{p^2} > \max\bigl\{|p|, \max_\alpha \xi_\alpha\bigr\}.
\end{equation}
For any $n \ge n_0$, consider the composition
\[
Y_0 \coloneqq \coprod_\alpha D_{\alpha, n}
\longrightarrow W_n \lhook\joinrel\longrightarrow X_n \longrightarrow X,
\]
where the first arrow is induced by $\operatorname{pr}_2$ on each component.
\end{const}

\begin{prop}\label{prop: etale covering}
With notation as in Construction~\ref{constr: covering of the torus}, each projection $\operatorname{pr}_2 : D_{\alpha, n} \to W_n$ is \'etale, and the composite $Y_0 \to X$ is a quasi-compact \'etale surjection. Moreover, on $D_{\alpha, n}$ we have
\begin{equation}\label{eq: compact boundary domain}
|\varpi_n| \le |q_{\alpha, n}^* z_{\alpha, i}| \le 1, \qquad
|\varpi_n| \le |q_{\alpha, n}^* f_\alpha| \le |\varpi_n|^{1/m_\alpha} < 1.
\end{equation}
In particular, $q_{\alpha, n}$ factors through $C_{\xi_\alpha}(f_\alpha)^{(\tau)}$.
\end{prop}

\begin{proof}
Fix $n \ge n_0$. Each $D_{\alpha, n}$ is an affinoid adic space as a fiber product of affinoid spaces over $(\mathfrak P^{(\tau)})_\eta$, so $Y_0$ is quasi-compact. On $D_{\alpha, n}$, the definition of $W_n$ and the choice of $n_0$ give $|\operatorname{pr}_2^* e_n(w)|^b \ge |\varpi_n|^{M b} > |p|^{1/2} > |p|$, so pullback of \eqref{eq: chart Jacobian identity} along $q_{\alpha, n}$ gives $|q_{\alpha, n}^* \Delta_\alpha| \ge |\operatorname{pr}_2^* e_n(w)|^b > 0$. Thus $q_{\alpha, n}$ factors through the open locus $V \subset (\mathfrak U_\alpha^{(\tau)})_\eta$ where $\Delta_\alpha \otimes 1$ is invertible. By \cite[Prop.~1.6.9(iii)]{HuberAdicbook}, $(g_\alpha^{(\tau)})_\eta|_V$ is \'etale. Since $D_{\alpha, n} = V \times_{(\mathfrak P^{(\tau)})_\eta} W_n$, the projection $\operatorname{pr}_2 : D_{\alpha, n} \to W_n$ is \'etale by base change, and hence $Y_0 \to X$ is quasi-compact and \'etale.

Consequently, the image of $Y_0 \to X$ is a quasi-compact open subset of $X$. By \cite[Lem.~2.5.12]{KLFoundations}, to show surjectivity it suffices to check that this image contains every classical point of $X$. Let $x \in X$ be a classical point, put $C = \widehat{\overline{K(x)}}$, and fix a $K_0$-embedding $K_\infty \hookrightarrow C$. Proposition~\ref{prop: specialization into charts} gives an index $\alpha$, a point $x_n \in W_n(C)$ above $x$, and a formal morphism $y_n : \Spf \calO_C \to \mathfrak U_\alpha^{(\tau)}$ such that $(g_\alpha^{(\tau)})_\eta\circ(y_n)_\eta$ equals the composite of $x_n$ with $W_n\to(\mathfrak P^{(\tau)})_\eta$. By \eqref{eq: direct specialized chart domains}, the pair $((y_n)_\eta, x_n)$ defines a $C$-point of $D_{\alpha, n}$ mapping to $x \in X$.

Finally, $g_\alpha^* u = v_\alpha \prod_i z_{\alpha, i}^{m_{\alpha, i}}$ with $v_\alpha \in R_{\alpha, 0}^\times$, while $u \otimes 1$ pulls back to $\varpi_n$ on $W_n$. On $D_{\alpha, n}$, this gives $|\varpi_n| = \prod_i |q_{\alpha, n}^* z_{\alpha, i}|^{m_{\alpha, i}}$. Since $|q_{\alpha, n}^* z_{\alpha, i}| \le 1$ for every $i$ and $m_{\alpha, i} \ge 1$, each factor satisfies $|\varpi_n| \le |q_{\alpha, n}^* z_{\alpha, i}| \le 1$. From $f_\alpha = \prod_i z_{\alpha, i}$ and $1 \le m_{\alpha, i} \le m_\alpha$, we obtain $|q_{\alpha, n}^* f_\alpha|^{m_\alpha} \le |\varpi_n| \le |q_{\alpha, n}^* f_\alpha|$, proving \eqref{eq: compact boundary domain}. Since $|\varpi_n| > |\varpi_n|^{p^2} > \xi_\alpha$ by \eqref{eq: level n bounds}, $q_{\alpha, n}$ factors through $C_{\xi_\alpha}(f_\alpha)^{(\tau)}$.
\end{proof}

We next adjust the level $n$ for the comparison in \S\ref{sec: crystalline comparison}. Fix $d_0 \in p^{\QQ}$ with $|p| < d_0 < 1$. Choose $\xi(d_0) > \max\{d_0, \xi_0\}$ as in Lemma~\ref{lem: Taylor comparison near the outer boundary} for $\mathscr N(\mathbb L)$, and increase each $\xi_\alpha \in (0, 1)$ so that $\xi_\alpha^{m_\alpha} > \xi(d_0)$. Increase $n_0$ so that \eqref{eq: level n bounds} continues to hold.

For each integer $\ell \ge 0$, define the open normal subgroup
\[
\Gamma(\ell) \coloneqq \ker\bigl(\Gamma_R \twoheadrightarrow \Gal(X_\ell / X)\bigr),
\]
which forms a neighborhood basis of the identity in $\Gamma_R$. By Remark~\ref{rem: analytic tower action}, for each closed interval $I$ on which $N_I$ is defined, there is an open subgroup $G_I \subset \Gamma_R$ such that $\epsilon_{\id, \gamma}(1 \otimes v) = \gamma(v)$ for all $\gamma \in G_I$ and $v \in N_I$. At level $n$, we need this identity for all $\gamma \in \Gamma(n)$ on an annulus whose radii also depend on $n$.

\begin{prop}\label{prop: Gamma-m action}
For $n \ge 1$, put $I_n = [|\varpi_n|^{p^2}, |\varpi_n|]$ and $Y_{I_n} = \mathbb T_{K_0}^d \times \{|u| \in I_n\}$. There exists $n_1 \ge n_0$ such that for every $n \ge n_1$ and every $\gamma \in \Gamma(n)$, the morphism $(\id, \gamma)$ maps $Y_{I_n}$ into the domain $\calT_{\xi(d_0), d_0}$ of Lemma~\ref{lem: Taylor comparison near the outer boundary}, and the induced isomorphism $\epsilon_{\id, \gamma} : \gamma^* N_{I_n} \xrightarrow{\sim} N_{I_n}$ of \eqref{eq: evaluated stratification} sends $1 \otimes v$ to $\gamma(v)$ for all $v \in N_{I_n}$.
\end{prop}

\begin{proof}
Fix $a \in p^{\QQ}$ with $\xi(d_0) < a < 1$, and choose $m \ge n_0$ with $|\varpi_m| > a$. For $n \ge m$, put $I'_n = [a, |\varpi_n|]$ and $Y_{I'_n} = \mathbb T_{K_0}^d \times \{a \le |u| \le |\varpi_n|\}$. For $\gamma \in \Gamma(n)$, we have
\[
\frac{\gamma(1 + u)}{1 + u} = (1 + u)^{\chi(\gamma) - 1},
\qquad
\frac{\gamma(H_i)}{H_i} = (1 + u)^{c_i(\gamma)} \quad (1 \le i \le d),
\]
with $\chi(\gamma) - 1$ and each $c_i(\gamma)$ lying in $p^n \Zp$. Since $|(1 + v)^e - 1| \le |v|$ for $e \in \Zp$ and $|v| < 1$, on $Y_{I'_n}$ we obtain
\[
\max_{h \in \{u, H_1, \ldots, H_d\}} |\gamma(h) - h|
\le |(1 + u)^{p^n} - 1|
= \prod_{\zeta \in \mu_{p^n}} |u - (\zeta - 1)|
\le |\varpi_n|^{p^n}
= p^{-p/(p-1)} < d_0.
\]
As $d_0 < \xi(d_0) < a \le |u|$ on $Y_{I'_n}$, this bound gives $|\gamma(u)| = |u| > \xi(d_0)$. Hence $(\id, \gamma)$ maps $Y_{I'_n}$ into $\calT_{\xi(d_0), d_0}$, and \eqref{eq: evaluated stratification} defines $\epsilon_{\id, \gamma} = (\id, \gamma)^* \varepsilon : \gamma^* N_{I'_n} \xrightarrow{\sim} N_{I'_n}$.

Choose $n_1 \ge m$ so that $\Gamma(n_1) \subset G_{I'_m}$ and $|\varpi_{n_1}|^{p^2} \ge a$, where $G_{I'_m} \subset \Gamma_R$ is the open subgroup of Remark~\ref{rem: analytic tower action} for $I'_m = [a, |\varpi_m|]$. For $n \ge n_1$ and $\gamma \in \Gamma(n) \subset G_{I'_m}$, Remark~\ref{rem: analytic tower action} shows that $\epsilon_{\id, \gamma}(1 \otimes v) = \gamma(v)$ holds after restriction along $I'_m \subset I'_n$. Since Laurent expansion gives an injection $B^{I'_n} \hookrightarrow B^{I'_m}$ and $N_{I'_n}$ is projective over $B^{I'_n}$, the restriction map $N_{I'_n} \to N_{I'_m}$ is injective. Thus $\epsilon_{\id, \gamma}(1 \otimes v) = \gamma(v)$ holds on $N_{I'_n}$, and restriction to $I_n \subset I'_n$ gives the assertion on $Y_{I_n}$.
\end{proof}

\begin{rem}\label{rem: further increase n}
Fix $n \ge n_1$ large enough that $p^{2 - n} < s_0$, with $s_0$ as in Remark~\ref{rem: perfect period comparison}. Put $J_n = p^{-n}[1, p^2]$ and $H = \Gamma(n)$. Then $X_H = X_n$, and the corresponding interval is
\[
[\rho(p^{2 - n}), \rho(p^{-n})] = [|\varpi_n|^{p^2}, |\varpi_n|] = I_n.
\]
By Proposition~\ref{prop: Gamma-m action}, the action of $H$ on $N_{I_n}$ agrees with $\epsilon_{\id, \gamma}$ for every $\gamma \in H$, compatibly with $\Phi_{\mathscr N(\mathbb L)}$ over $[|\varpi_n|^p, |\varpi_n|]$. Restricting \eqref{eq: perfect period comparison} to $(X_n)_{\proet}$ therefore associates $\mathscr N(\mathbb L)$ with $\mathbb L|_{X_n}$ over $\widetilde{\mathbb B}^{J_n}[1/t]$ on $X_n$ in the sense of Definition~\ref{def: association over the extended Robba sheaf}. In particular, for any lift $\beta : U \to X_\infty$ of an affinoid perfectoid object over $X_n$ and any $\gamma \in \Gamma(n)$, we have $f_{\gamma \circ \beta} = f_\beta \circ \beta^* \epsilon_{\id, \gamma}$.
\end{rem}

\subsection{Strictly semistable formal models}\label{sec: semistable formal models}

Recall that $D_T^{\log} = (D_T, i^* M_{T, D_T})$, and let $(D_T^{\log})^{(\bar\tau)}$ be its base change along $\bar\tau = \sigma_0^{-n} \bmod p$. Write $\calE_T^{(\tau)}$ for the pullback of $\calE_T$ to $(D_T^{\log})^{(\bar\tau)}$. Since $\tau$ commutes with $\sigma_0$, $\calE_T^{(\tau)}$ carries a Frobenius structure.

Let $L / K_n$ be a finite extension with uniformizer $\pi_L$. A formal $\calO_L$-scheme $\mathfrak Z$ is \emph{strictly semistable} if Zariski locally it is $\Spf S_0$ with a $p$-adically completed \'etale map
\[
\calO_L\langle x_1, \ldots, x_a, y_1^{\pm 1}, \ldots, y_b^{\pm 1}\rangle / (x_1 \cdots x_a - \pi_L) \longrightarrow S_0
\]
for some $a \ge 1$ and $b \ge 0$.\footnote{This agrees with \cite[Defn.~B.12]{ZavyalovUniformization} after shifting the remaining coordinates into units as in Construction~\ref{prop: fixed alteration and finite cover}. Such an affine formal scheme $\Spf S_0$ is called small semistable in \cite[\S2.2]{du-liu-moon-shimizu-purity-F-crystal}.} Give $\mathfrak Z$ the canonical log structure $M_{\mathfrak Z} = \calO_{\mathfrak Z} \cap (\calO_{\mathfrak Z}[1/p])^\times$, and set
\[
Z_s = \mathfrak Z \times_{\Spf \calO_L} \Spec k, \qquad \mathfrak Z_1 = \mathfrak Z \times_{\Spf \Zp} \Spec \FF_p
\]
(so $Z_s = \Spec(S_0 / \pi_L S_0)$ and $\mathfrak Z_1 = \Spec(S_0 / p S_0)$ when $\mathfrak Z = \Spf S_0$). Equip $Z_s$ and $\mathfrak Z_1$ with the pullback of $M_{\mathfrak Z}$, and denote the resulting log schemes by $Z_s^{\log}$ and $\mathfrak Z_1^{\log}$. Here $Z_s$ is reduced with local equation $\bar x_1 \cdots \bar x_a = 0$. Put $e = e(L / K_0)$. Since $(p) = (\pi_L^e)$ in $\calO_L$, we have $Z_s = (\mathfrak Z_1)_{\red}$, and $Z_s^{\log} \hookrightarrow \mathfrak Z_1^{\log}$ is a strict closed immersion defined by a nilpotent ideal.

\begin{const}\label{const: semistable models and log isocrystals}
At the level $n$ fixed in Remark~\ref{rem: further increase n}, consider the covering $Y_0 = \coprod_\alpha D_{\alpha, n} \to X$ of Proposition~\ref{prop: etale covering}. Write $D_{\alpha, n} = \Spa(A_\alpha, A_\alpha^\circ)$ and put $\mathfrak C_\alpha = \Spf A_\alpha^\circ$. Since $D_{\alpha, n}$ is smooth over the discretely valued field $K_n$, $A_\alpha$ is reduced and $A_\alpha^\circ$ is bounded and topologically of finite presentation over $\calO_{K_n}$ \cite[Cor.~2.5.6]{KLFoundations}. The morphism $q_{\alpha, n}$ in \eqref{eq: direct specialized chart domains} sends $R_{\alpha, 0}^{(\tau)}$ into $A_\alpha^\circ$ and therefore induces $\mathfrak C_\alpha \to \mathfrak U_\alpha^{(\tau)}$.

Apply \cite[Thm.~7.1]{ZavyalovUniformization} to $Y_0$ with formal model $\mathfrak C = \coprod_\alpha \mathfrak C_\alpha$. After passing to a finite extension $L / K_n$, we obtain finitely many quasi-compact separated strictly semistable formal $\calO_L$-schemes $\mathfrak Z_j$ over $\mathfrak C_{\calO_L}$ such that each $(\mathfrak Z_j)_\eta$ is finite \'etale and surjective over a quasi-compact open subset of some $(D_{\alpha, n})_L$, and these opens cover $(Y_0)_L$. Thus the composite
\[
\coprod_j (\mathfrak Z_j)_\eta \longrightarrow (Y_0)_L \longrightarrow Y_0 \longrightarrow X_n \longrightarrow X
\]
is a quasi-compact \'etale surjection. After refining each $\mathfrak Z_j$ by a finite Zariski open cover, we may assume that every $\mathfrak Z_j = \Spf S_0$ is connected and small semistable as in \cite[\S2.2]{du-liu-moon-shimizu-purity-F-crystal}, and moreover on each $\mathfrak Z_j$ mapping to $(\mathfrak C_\alpha)_{\calO_L}$ the pullbacks of $z_{\alpha, i} \otimes 1$ factor as units times monomials in the semistable coordinates $x_1, \ldots, x_a$ (which holds Zariski locally since $\mathfrak Z_j$ is regular and each pullback lies in $\calO_{\mathfrak Z_j} \cap (\calO_{\mathfrak Z_j}[1/p])^\times$ by \eqref{eq: compact boundary domain}).

From now on, fix $\alpha$ and one such $\mathfrak Z = \mathfrak Z_j$ over $(\mathfrak C_\alpha)_{\calO_L}$, and write $q$ for the composite $\mathfrak Z \to (\mathfrak C_\alpha)_{\calO_L} \to \mathfrak C_\alpha \to \mathfrak U_\alpha^{(\tau)}$ (abbreviating $q^*(r \otimes 1)$ to $q^* r$ for $r \in R_{\alpha, 0}$). By \eqref{eq: compact boundary domain}, each $q^* z_{\alpha, i}$ is invertible on $\mathfrak Z_\eta$, so $q$ is a morphism of log formal schemes.

By \eqref{eq: direct specialized chart domains}, $q^*(g_\alpha^* u) = \varpi_n$ vanishes modulo $\pi_L$. Since $Z_s$ is reduced, $q|_{Z_s}$ factors through $(D_T \cap U_\alpha)^{(\bar\tau)}$. Composing with the open immersion into $(D_T^{\log})^{(\bar\tau)}$ defines a log morphism $h : Z_s^{\log} \to (D_T^{\log})^{(\bar\tau)}$, and we put $\calF = h^* \calE_T^{(\tau)}$ on $Z_s^{\log} / W(k)$.

Put $f = f_\alpha \otimes 1 \in R_{\alpha, 0}^{(\tau)}$ and equip $Z_e = V(p, f^e) \subset \mathfrak U_\alpha^{(\tau)}$ with the pullback log structure $M_{Z_e}$. Since $f \bmod p$ cuts out $(D_T \cap U_\alpha)^{(\bar\tau)}$, we have $q^* f \in \pi_L S_0$ and hence $(q^* f)^e \in p S_0$. Reduction of $q$ modulo $p$ therefore defines a log morphism $q_1 : \mathfrak Z_1^{\log} \to (Z_e, M_{Z_e})$ whose restriction to reduced fibers is the map $Z_s \to (Z_e)_{\red} = (D_T \cap U_\alpha)^{(\bar\tau)}$ inducing $h$.

Since $\mathfrak Z$ is flat over $W(k)$ and $Z_s = (\mathfrak Z_1)_{\red}$, the strict closed immersion $Z_s^{\log} \hookrightarrow (\mathfrak Z, M_{\mathfrak Z})$ is an enlargement \cite[Defn.~2.2(4)]{shiho-rellogconvI}. Sending $v \mapsto (q^* f)^e / p$ factors $q$ through
\[
\Spf\bigl(R_{\alpha, 0}^{(\tau)}\langle v\rangle / (p v - f^e)\bigr).
\]
Equipped with the induced log structure, this formal scheme has reduced special fiber $(D_T \cap U_\alpha)^{(\bar\tau)} \times_k \Aff_k^1$, and projection to the first factor makes it an enlargement of $(D_T \cap U_\alpha)^{(\bar\tau)}$ through which $q$ lifts $h$. The log-$\nabla$-module corresponding to $\calE_T^{(\tau)}$ on this enlargement is the restriction of $L_\alpha^{(\tau)}$ to its generic fiber $\{|f|^e \le |p|\}$ \cite[Defn.~2.12 and Prop.~2.21]{shiho-rellogconvI}, so the crystal property gives $(\calF(Z_s, \mathfrak Z))_\eta \simeq q_\eta^* L_\alpha^{(\tau)}$. By \eqref{eq: compact boundary domain}, $q_\eta$ factors through $C_{\xi_\alpha}(f_\alpha)^{(\tau)}$, and pulling back $\kappa_\alpha^{(\tau)}$ gives a horizontal isomorphism on $\mathfrak Z_\eta$,
\[
q_\eta^* L_\alpha^{(\tau)}
\xrightarrow[\sim]{q_\eta^* \kappa_\alpha^{(\tau)}}
\bigl((g_\alpha^{(\tau)})_\eta \circ q_\eta\bigr)^* \mathscr N(\mathbb L)^{(\tau)}.
\]
\end{const}

\section{Crystalline comparison and the proof of the main theorems}\label{sec: crystalline comparison}

Fix one of the small semistable formal $\calO_L$-schemes $\mathfrak Z = \Spf S_0$ in Construction~\ref{const: semistable models and log isocrystals}, and put $Y = \mathfrak Z_\eta$. Recall that $\calF = h^* \calE_T^{(\tau)}$ is a locally free convergent log $F$-isocrystal on $Z_s^{\log} / W(k)$. On $U_\alpha^{(\bar\tau)} = (\mathfrak U_\alpha^{(\tau)})_k$, the boundary $(D_T \cap U_\alpha)^{(\bar\tau)}$ is cut out by $\bar f_\alpha \otimes 1$. Let $\calE_{T, \alpha}^{\cris}$ be the crystalline $F$-isocrystal corresponding to $\calE_T^{(\tau)}|_{(D_T \cap U_\alpha)^{(\bar\tau)}}$ under the equivalence of Remark~\ref{rem: convergent and crystalline Frobenius isocrystals}. Since this equivalence commutes with pullback, pulling $\calE_{T, \alpha}^{\cris}$ back along $h$ gives the crystalline $F$-isocrystal corresponding to $\calF$ on $Z_s^{\log}$. Restriction along $Z_s^{\log} \hookrightarrow \mathfrak Z_1^{\log}$ is an equivalence on crystalline $F$-isocrystals \cite[Rems.~3.40(1) and~B.20]{du-liu-moon-shimizu-purity-F-crystal}. Write $\calF^{\cris}$ for the resulting $F$-isocrystal on the absolute log-crystalline site of $\mathfrak Z_1^{\log}$ and $\calF(\BBcris)$ for the associated sheaf of $\BBcris$-modules on $Y_{\proet}$ \cite[Constrs.~3.37--3.38]{du-liu-moon-shimizu-purity-F-crystal}.

\begin{thm}\label{thm: crystalline comparison}
For every $\mathfrak Z = \mathfrak Z_j$ as in Construction~\ref{const: semistable models and log isocrystals}, there is a Frobenius-equivariant isomorphism of $\BBcris$-modules on $\mathfrak Z_{\eta, \proet}$,
\begin{equation}\label{eq: crystalline period sheaf comparison}
\calF(\BBcris) \xrightarrow{\sim} \mathbb T|_{\mathfrak Z_\eta} \otimes_{\Zp} \BBcris.
\end{equation}
\end{thm}

By \cite[Defn.~3.39]{du-liu-moon-shimizu-purity-F-crystal}, Theorem~\ref{thm: crystalline comparison} shows that $\calF^{\cris}$ is associated with $\mathbb T|_{\mathfrak Z_\eta}$ on each $\mathfrak Z = \mathfrak Z_j$, proving Theorem~\ref{thm: torus association}. Semistability of $\mathbb L$ at every classical point of $\mathfrak Z_\eta$ then follows from \cite[Prop.~4.2]{du-liu-moon-shimizu-purity-F-crystal}, and Theorem~\ref{thm: reduction to the torus} gives Theorem~\ref{thm: local potential semistability}.

The rest of this section proves Theorem~\ref{thm: crystalline comparison}.

By Construction~\ref{const: semistable models and log isocrystals}, $Y \to X$ factors through an \'etale morphism $\pi : Y \to X_n$. Put $M = \mathscr N(\mathbb L)$ and $I_0 = [1, p^2]$. For each closed interval $I \subset I_0$ with rational endpoints, pulling back the association of Remark~\ref{rem: further increase n} along $\pi : Y \to X_n$ and extending scalars via $\varphi^{-n} : \widetilde{\mathbb B}_Y^{p^{-n} I} \xrightarrow{\sim} \widetilde{\mathbb B}_Y^I$ gives an isomorphism on $Y_{\proet}$,
\begin{equation}\label{eq: tower comparison on Y}
\calM_Y^I \coloneqq (\varphi^{-n})^*\bigl(\mathbb M_{X_n}^{p^{-n} I}|_{Y_{\proet}}\bigr)
\xrightarrow{\sim} \mathbb L|_Y \otimes_{\Qp} \widetilde{\mathbb B}_Y^I[1/t],
\end{equation}
compatible with restriction in $I$ and with Frobenius from $p I$ to $I$ whenever $p I \subset I_0$.

Inside a fixed algebraic closure of $\Frac(S_0)$, let $\overline{S_0}$ be the union of all finite normal $S_0$-subalgebras $S'$ such that $S'[1/p]$ is \'etale over $S_0[1/p]$, following \cite[Notation~3.23]{du-liu-moon-shimizu-purity-F-crystal}. Write $\calG_{S_0} = \Gal(\overline{S_0}[1/p] / S_0[1/p])$ and $\widehat U = \Spa(A, A^+)$, where $A^+ = \widehat{\overline{S_0}}_p$ and $A = A^+[1/p]$, and view $\widehat U$ as an object of $Y_{\proet}$ via $\varprojlim_{S'} \Spa(S'[1/p], S')$. Put $S = \widehat U^\flat$ and choose $p^\flat \in (A^+)^\flat$ with $(p^\flat)^\sharp = p$. For $I = [s_1, s_2] \subset I_0$ as above, write $Y_I(S)$ for the rational open subspace $|p|^{s_2} \le |[p^\flat]| \le |p|^{s_1}$ in $Y_{(0, \infty)}(S) = \Spa W((A^+)^\flat) \setminus V(p[p^\flat])$ and $B_S^I = \Gamma(Y_I(S), \calO) = \widetilde B_{A^\flat}^I$ (cf.\ \cite[Defn.~5.1.1]{KLFoundations}, \cite[\S2.1.1]{Pappas-Rapoport-padicsht}).

Put $B = \Bcris^+(A^+)$ and $D = \calF^{\cris}(\Acris(A^+))$, which is a finite projective $B$-module by \cite[Constrs.~3.37--3.38]{du-liu-moon-shimizu-purity-F-crystal}. Since $s_1 \ge 1$, the natural map $W((A^+)^\flat) \to (B_S^I)^\circ$ sends $(p, [p^\flat])$ into $p(B_S^I)^\circ$, and hence induces a homomorphism $\Acris(A^+) \to (B_S^I)^\circ$ sending $J = \ker(\Acris(A^+) \twoheadrightarrow A^+ / p)$ into $p(B_S^I)^\circ$. Using the induced map $B \to B_S^I$, we first construct an isomorphism of $B_S^I[1/t]$-modules
\begin{equation}\label{eq: relative annular comparison}
D \otimes_B B_S^I[1/t] \xrightarrow{\sim} \calM_Y^I(\widehat U).
\end{equation}

By Construction~\ref{const: semistable models and log isocrystals}, the differential module on $\mathfrak Z_\eta$ corresponding to $\calF(Z_s, \mathfrak Z)$ is $q_\eta^* L_\alpha^{(\tau)}$, which is isomorphic to $\bigl((g_\alpha^{(\tau)})_\eta \circ q_\eta\bigr)^* M^{(\tau)}$ via $q_\eta^* \kappa_\alpha^{(\tau)}$. To construct \eqref{eq: relative annular comparison}, equip $\Spec(A^+ / p)$ and $\Spf \Acris(A^+)$ with the log structures of \cite[Constr.~3.37]{du-liu-moon-shimizu-purity-F-crystal}, and choose a log lift $\lambda : R_{\alpha, 0}^{(\tau)} \to \Acris(A^+)$ of $R_{\alpha, 0}^{(\tau)} \xrightarrow{q^*} S_0 \to A^+ / p$ for the composite $\Spec(A^+ / p)^{\log} \to \mathfrak Z_1^{\log} \xrightarrow{q_1} (Z_e, M_{Z_e})$ \cite[Constr.~B.6 and Lem.~B.21]{du-liu-moon-shimizu-purity-F-crystal}. Put $\nu = \lambda \circ (g_\alpha^{(\tau)})^*$. Choose a lift $\beta : \widehat U \to X_\infty$ over $X_n$, and define a second $W(k)$-algebra homomorphism $\mu : \Gamma(\mathfrak P^{(\tau)}, \calO) \to \Acris(A^+)$ by
\[
\mu(u \otimes 1) = \varphi^{-n}([\epsilon] - 1), \qquad
\mu(H_i \otimes 1) = \varphi^{-n}[T_i^\flat].
\]
Compose $\lambda$, $\mu$, and $\nu$ with $\Acris(A^+) \to (B_S^I)^\circ$. We construct a chain of isomorphisms
\begin{equation}\label{eq: comparison at the two period lifts}
D \otimes_B B_S^I \simeq \lambda^* L_\alpha^{(\tau)}
\xrightarrow[\sim]{\lambda^* \kappa_\alpha^{(\tau)}} \nu^* M^{(\tau)}
\xrightarrow[\sim]{\epsilon^{M^{(\tau)}}_{\mu, \nu}} \mu^* M^{(\tau)}.
\end{equation}

For the first isomorphism in \eqref{eq: comparison at the two period lifts}, recall that $Z_e = V(p, f^e)$ with $f = f_\alpha \otimes 1$. By the proof of \cite[Prop.~3.1(1)]{shiho-rellogconvI}, the strict nilpotent closed immersion $V(p, f) \hookrightarrow Z_e$ has the same logarithmic tubes in all products of the frame $\mathfrak U_\alpha^{(\tau)}$. Thus $L_\alpha^{(\tau)}$ with its stratification and Frobenius structure also corresponds to the unique convergent log $F$-isocrystal on $(Z_e, M_{Z_e}) / W(k)$ extending $\calE_T^{(\tau)}|_{V(p, f)}$. Let $\calE_e^{\cris}$ be the corresponding crystalline $F$-isocrystal under Remark~\ref{rem: convergent and crystalline Frobenius isocrystals}. Since that equivalence commutes with pullback, the restriction of $q_1^* \calE_e^{\cris}$ along $Z_s^{\log} \hookrightarrow \mathfrak Z_1^{\log}$ coincides with the crystalline $F$-isocrystal of $h^* \calE_T^{(\tau)} = \calF$, and hence $q_1^* \calE_e^{\cris} \simeq \calF^{\cris}$ on $\mathfrak Z_1^{\log}$ by \cite[Rem.~B.20]{du-liu-moon-shimizu-purity-F-crystal}.

In Remark~\ref{rem: convergent and crystalline Frobenius isocrystals} applied to $Z_e$ with $c = 1$, $g_1 = f^e$, and $q = p$, we have $R_p = R_{\alpha, 0}^{(\tau)}\langle v_1\rangle / (p v_1 - f^{ep})$. Since $\lambda(f)^e \in J$, the map $\lambda$ extends to $R_p \to \Acris(A^+)$ via $v_1 \mapsto (p - 1)! \, \gamma_p(\lambda(f)^e)$, and Remark~\ref{rem: convergent and crystalline Frobenius isocrystals} together with \cite[Prop.~B.7]{du-liu-moon-shimizu-purity-F-crystal} gives
\[
D \simeq \Gamma\bigl((\Spf R_p)_\eta, L_\alpha^{(\tau)}\bigr) \otimes_{R_p[1/p], \, \lambda} B.
\]
The composite $R_p[1/p] \to B \to B_S^I$ extends $\lambda$ and sends $v_1$ to $\lambda(f)^{ep} / p \in (B_S^I)^\circ$. This gives $D \otimes_B B_S^I \simeq \lambda^* L_\alpha^{(\tau)}$.

To see that $\lambda^* \kappa_\alpha^{(\tau)}$ and $\epsilon^{M^{(\tau)}}_{\mu, \nu}$ in \eqref{eq: comparison at the two period lifts} are defined, we verify that $\xi_\alpha < |\lambda(f)| < 1$ on $Y_I(S)$ and that $(\mu, \nu)$ maps $Y_I(S)$ into the domain $\calT_{\xi(d_0), d_0}^{(\tau)}$ of Lemma~\ref{lem: Taylor comparison near the outer boundary}.

By the definitions of $\mu$ and $\nu$ and \eqref{eq: direct specialized chart domains}, both maps send $u \otimes 1 \mapsto \varpi_n$ and $H_i \otimes 1 \mapsto \pi^* T_{i, n}$ modulo $J$. Since $J$ maps into $p(B_S^I)^\circ$, at every rank-one point of $Y_I(S)$ we have
\[
\max_{x \in \{u, H_1, \ldots, H_d\}} |\mu(x \otimes 1) - \nu(x \otimes 1)| \le |p| < d_0.
\]
At the same point, Remark~\ref{rem: perfect period comparison} applied on $p^{-n} I$ and \eqref{eq: level n bounds} give
\[
|\mu(u \otimes 1)| \ge |\varpi_n|^{s_2} \ge |\varpi_n|^{p^2} > \max\{\xi_\alpha, |p|\}.
\]
Thus $|\mu(u \otimes 1) - \nu(u \otimes 1)| < |\mu(u \otimes 1)|$, and hence $|\nu(u \otimes 1)| = |\mu(u \otimes 1)|$. Since $g_\alpha^* u = v_\alpha \prod_i z_{\alpha, i}^{m_{\alpha, i}}$ with $v_\alpha \in R_{\alpha, 0}^\times$ and $m_{\alpha, i} \ge 1$, and since $|\lambda(z_{\alpha, i} \otimes 1)| \le 1$ on $Y_I(S)$, we obtain
\[
|\nu(u \otimes 1)|
= \prod_i |\lambda(z_{\alpha, i} \otimes 1)|^{m_{\alpha, i}}
\le \prod_i |\lambda(z_{\alpha, i} \otimes 1)| = |\lambda(f)|.
\]
Moreover, $\lambda(f)^e \in J$ implies $|\lambda(f)| \le |p|^{1/e} < 1$, so $\lambda$ factors through $C_{\xi_\alpha}(f_\alpha)^{(\tau)}$ and $\lambda^* \kappa_\alpha^{(\tau)}$ is defined. Since $\xi_\alpha \ge \xi_\alpha^{m_\alpha} > \xi(d_0)$ by the choice of $\xi_\alpha$ before Proposition~\ref{prop: Gamma-m action}, both $\mu(u \otimes 1)$ and $\nu(u \otimes 1)$ lie in $\{\xi(d_0) < |u| < 1\}$. This shows that $(\mu, \nu)$ takes values in $\calT_{\xi(d_0), d_0}^{(\tau)}$ and defines $\epsilon^{M^{(\tau)}}_{\mu, \nu}$.

Any choice of $\beta$ as in Remark~\ref{rem: further increase n} induces an isomorphism of $\mu^* M^{(\tau)}[1/t]$ and $\calM_Y^I(\widehat U)$. This gives \eqref{eq: relative annular comparison}, which is compatible with restriction in $I$.

Next, we check that \eqref{eq: relative annular comparison} is $\calG_{S_0}$-equivariant, abbreviating $\epsilon^{L_\alpha^{(\tau)}}$ and $\epsilon^{M^{(\tau)}}$ to $\epsilon^L$ and $\epsilon^M$. Fix $g \in \calG_{S_0}$. The action of $g$ on $D = \calF^{\cris}(\Acris(A^+))$ is induced by the crystal property of $\calF^{\cris}$. Since $g$ fixes $S_0$, the maps $\lambda$ and $g \circ \lambda$ lift the same log morphism modulo $J$. Under the first isomorphism in \eqref{eq: comparison at the two period lifts}, the linearization of the semilinear action of $g$ is given by $\epsilon^L_{\lambda, g\lambda} : (g\lambda)^* L_\alpha^{(\tau)} \xrightarrow{\sim} \lambda^* L_\alpha^{(\tau)}$.

On $\calM_Y^I(\widehat U)$, the $\calG_{S_0}$-action corresponds under \eqref{eq: tower comparison on Y} to the diagonal action on $\mathbb L(\widehat U) \otimes_{\Qp} B_S^I[1/t]$. Let $\gamma_g$ be the image of $g$ under the homomorphism $\calG_{S_0} \to \Gamma(n)$ determined by $\beta$, so that $\beta \circ g = \gamma_g \circ \beta$. By Proposition~\ref{prop: Gamma-m action} and Remark~\ref{rem: further increase n}, the transition from $\beta \circ g$ to $\beta$ is given by $\epsilon_{\id,\gamma_g}$, whose pullback after extension of scalars by $\varphi^{-n}$ is $\epsilon^M_{\mu,g\mu} : (g\mu)^*M^{(\tau)}[1/t] \xrightarrow{\sim} \mu^*M^{(\tau)}[1/t]$. By Lemma~\ref{lem: horizontal naturality of stratifications}, $\kappa_\alpha^{(\tau)}$ intertwines $\epsilon^L_{\lambda, g\lambda}$ with $\epsilon^M_{\nu, g\nu}$.\footnote{Since $\lambda$ and $g \circ \lambda$ agree modulo $J$, and $J$ maps into $p(B_S^I)^\circ$, Lemma~\ref{lem: horizontal naturality of stratifications} applies by \eqref{eq: scalar expansion along the diagonal}.} By the cocycle identity \eqref{eq: stratification identities}, composing with $\epsilon^M_{\mu, \nu}$ intertwines $\epsilon^M_{\nu, g\nu}$ with $\epsilon^M_{\mu, g\mu}$, proving $\calG_{S_0}$-equivariance.

To check Frobenius compatibility, recall that the isomorphism $\kappa_\alpha$ defined after Construction~\ref{prop: fixed alteration and finite cover} respects Frobenius on $C_{\xi_\alpha^{1/p}}(f_\alpha)$. Its base change $\kappa_\alpha^{(\tau)}$ therefore respects the pullback Frobenius structure induced by $\Phi_{M^{(\tau)}}$.\footnote{By Remark~\ref{rem: choice of boundary Frobenius lift} (see \eqref{eq: change of Frobenius through stratification}), one may change the Frobenius lift of a boundary module via its evaluated stratification. Here we use $\sigma(1 + u) = (1 + u)^p$ and $\sigma(H_i) = H_i^p$ on $\mathfrak P^{(\tau)}$ from the theory of $(\varphi, \Gamma)$-modules.} The first isomorphism in \eqref{eq: comparison at the two period lifts} also respects Frobenius by the crystal property. The last arrow in \eqref{eq: comparison at the two period lifts} is Frobenius-equivariant since $\Phi_{M^{(\tau)}}$ is horizontal. Thus \eqref{eq: comparison at the two period lifts} and \eqref{eq: relative annular comparison} are Frobenius-equivariant from $[p, p^2]$ to $[1, p]$.

Finally, we claim Theorem~\ref{thm: crystalline comparison} can be deduced from \eqref{eq: relative annular comparison} for $I_0 = [1, p^2]$. Put $T = (\mathbb T|_Y)(\widehat U)$ and $E = T \otimes_{\Zp} B$. Since $D[1/t] = \calF(\BBcris)(\widehat U)$ over $B[1/t] = \Bcris(A^+)$ by \cite[Constrs.~3.37--3.38]{du-liu-moon-shimizu-purity-F-crystal}, it suffices by \cite[Rem.~3.41(1)]{du-liu-moon-shimizu-purity-F-crystal} to construct a $(\varphi, \calG_{S_0})$-equivariant isomorphism $D[1/t] \xrightarrow{\sim} E[1/t]$ over $\Bcris(A^+)$. Write $\Phi_D$ and $\Phi_E$ for the linearized Frobenius maps on $D$ and $E$, respectively, where Frobenius acts on $E$ by $1 \otimes \varphi$. Composing \eqref{eq: relative annular comparison} for $I_0$ with \eqref{eq: tower comparison on Y} evaluated on $\widehat U$ gives a $\calG_{S_0}$-equivariant isomorphism satisfying
\begin{equation}\label{eq: Frobenius for the composite comparison}
\begin{gathered}
\psi : D \otimes_B B_S^{I_0}[1/t] \xrightarrow{\sim} E \otimes_B B_S^{I_0}[1/t],\\
\psi|_{[1, p]} \circ \Phi_D = \Phi_E \circ \varphi^*(\psi|_{[p, p^2]}).
\end{gathered}
\end{equation}

Since $D$ is finite projective over $B$, we may choose an integer $m \ge 0$ clearing the $t$-denominators of $\psi$ over $B_S^{I_0}$. After increasing $m$ if necessary, we obtain from \eqref{eq: Frobenius for the composite comparison} and $\varphi(t) = p t$
\[
(t^m \psi)|_{[1, p]} \circ \Phi_D = p^{-m} \Phi_E \circ \varphi^*\bigl((t^m \psi)|_{[p, p^2]}\bigr).
\]
The Frobenius translates of $t^m \psi$ on $Y_{p^j I_0}(S)$ ($j \in \ZZ$) agree on overlaps and descend to a morphism on $X_{\mathrm{FF}, S} = Y_{(0, \infty)}(S) / \varphi^{\ZZ}$ from the vector bundle attached to $(D, \Phi_D)$ to that attached to $(E, p^{-m} \Phi_E)$. Here $A^+ = A^\circ$ by normality of the finite $S_0$-algebras defining $\overline{S_0}$ and passage to the completion, so $(A^\flat)^\circ / (p^\flat) \simeq A^+ / p$ identifies the ring $\Bcris^+((A^\flat)^\circ / (p^\flat))$ of \cite[\S6.2]{zbMATH08102771} with $B$. By \cite[Prop.~6.1 and Cor.~6.3]{zbMATH08102771} and \cite[Prop.~2.1.3]{Pappas-Rapoport-padicsht}, this morphism of vector bundles comes from a unique Frobenius-equivariant $B$-linear homomorphism $(D, \Phi_D) \to (E, p^{-m} \Phi_E)$. Dividing by $t^m$ gives a Frobenius-equivariant lift $\alpha_{\cris} : D[1/t] \to E[1/t]$ of $\psi$.

Full faithfulness shows such an $\alpha_{\cris}$ is unique. Applying the same construction to $\psi^{-1}$ shows that $\alpha_{\cris}$ is an isomorphism. Moreover, for each $g \in \calG_{S_0}$, the actions of $g$ commute with Frobenius, so $g \circ \alpha_{\cris} \circ g^{-1}$ is a Frobenius-equivariant lift of $g \circ \psi \circ g^{-1} = \psi$, and uniqueness gives $g \circ \alpha_{\cris} = \alpha_{\cris} \circ g$. This completes the proof of Theorem~\ref{thm: crystalline comparison}.

\clearpage

\appendix

\definecolor{proofblue}{RGB}{39,68,91}
\definecolor{proofgray}{RGB}{75,82,88}
\tikzset{
  proof flow/.style={node distance=6mm, font=\fontsize{10}{11.8}\selectfont},
  flow box/.style={draw=proofblue!65, fill=proofblue!3, line width=.5pt, rounded corners=1mm, align=left, inner xsep=5pt, inner ysep=5pt},
  flow goal/.style={flow box, draw=proofblue, fill=proofblue!9, line width=.7pt},
  flow case/.style={flow box, align=flush center, fill=proofblue!9, font=\bfseries\fontsize{10}{12}\selectfont},
  flow arrow/.style={-{Stealth[length=2mm,width=1.3mm]}, draw=proofblue, line width=.65pt},
  flow label/.style={font=\fontsize{9}{10.3}\selectfont, text=proofgray, inner sep=1.5pt, fill=white},
  flow note/.style={align=left, font=\fontsize{9}{10.5}\selectfont, text=proofgray, inner sep=1pt},
  flow accent/.style={draw=proofblue, line width=.9pt}
}
\newcommand{\flowrefs}[1]{{\color{proofgray}\fontsize{9}{10.6}\selectfont #1}}

\newsavebox{\valuationdiagrambox}
\newlength{\valuationdiagramheight}
\newenvironment{valuationproofdiagram}[1]{%
  \par\medskip
  \noindent\makebox[\linewidth]{\bfseries Proof outline for #1}\par\nobreak\smallskip
  \setlength{\valuationdiagramheight}{\dimexpr\pagegoal-\pagetotal-2\baselineskip\relax}%
  \begin{lrbox}{\valuationdiagrambox}\ignorespaces
}{%
  \end{lrbox}%
  \noindent\makebox[\linewidth]{%
    \ifdim\dimexpr\ht\valuationdiagrambox+\dp\valuationdiagrambox\relax>\valuationdiagramheight
      \resizebox*{!}{\valuationdiagramheight}{\usebox{\valuationdiagrambox}}%
    \else
      \usebox{\valuationdiagrambox}%
    \fi}\par
}

\section{Proof diagrams for \texorpdfstring{\S\ref{sec: semistable reduction}}{Section~\ref{sec: semistable reduction}}}\label{app: valuation proof diagrams}

We summarize the proofs of Theorems~\ref{thm: reduction at minimal valuations} and~\ref{thm: local semistable reduction} in the following two diagrams.

\begin{valuationproofdiagram}{\hypertarget{diagram-minimal}{}Theorem~\ref{thm: reduction at minimal valuations}}
\begin{tikzpicture}[proof flow]
\node[flow box, text width=157mm, align=flush center] (start) {\textbf{Fix a minimal valuation $v$ centered on $Z$.} Induct on $\trdft(v)$ (see \S\ref{sec: minimal valuations}).};

\node[flow goal, text width=50mm, below=5mm of start.south, xshift=-53.5mm] (base) {\textbf{Step 1. $\trdft(v) = 0$}\\
After a local alteration $g$ with prolongation $w$, $g^* M$ is unipotent over $\calR^\beta$, where $\beta = (w(\bar y_j))_j$. Thus\\
$T(g^* M, e^{-r b}) = 1$\\
for each rational $b$ in an open cone about $\beta$ and all sufficiently small \mbox{$r > 0$}.\\Apply Theorem~\ref{thm: logarithmic model on a cone} at $w$.\\
\flowrefs{\S\ref{subsec: logarithmic extension criterion}, \cite[Thm.~5.1.8 and Prop.~6.2.1]{KedIII}.}};
\node[flow box, text width=98mm, below=5mm of start.south, xshift=29.5mm] (prepare) {\textbf{Step 2. $\trdft(v) > 0$}\\
Form $\calW$ from $M_{K_{\mathrm c}}$ as in Lemma~\ref{lem: finite tame detection}. For $\rho = \rho_j$ put\\
$h_\rho = \dim_{F_\rho} H^0_{\partial_x}\bigl(\{|x| \le 1\}, (e^* \calW)_\rho\bigr)$.\\
By Frobenius, $h_{\rho_j} \le h_{\rho_{j+1}} \le \rank \calW$ for $j \gg 0$. Choose the curve $\pi : X \to X^0$, a prolongation of $v$, and the coordinate $x$ to maximize $\lim_{j \to \infty} h_{\rho_j}$.\\
\flowrefs{\S\ref{sec: relative curve domains}, the proof of \cite[Lem.~5.1.2]{KedIV}, \cite[Lem.~5.2.2]{KedIV} for the type of the point $\alpha$ representing $v$.}};
\draw[flow arrow] (start.south) -- ++(0,-2.5mm) -| (base.north);
\draw[flow arrow] (start.south) -- ++(0,-2.5mm) -| (prepare.north);
\node[flow box, text width=98mm, below=4mm of prepare] (disc) {Simple base changes preserve $h_{\rho_j}$ for $j \gg 0$. Restriction to a smaller disc is injective on horizontal sections, so the limit remains maximal. In the new coordinate $x$, take the Gauss valuation $v_1$ with $v_1(x) = s_1 \in (0, v(x)) \setminus v^0(\ell^\times)$. Then $\trdft(v_1) = \trdft(v) - 1$.\\
\flowrefs{Lemmas~\ref{lem: Taylor comparison near the outer boundary} and~\ref{lem: type IV Robba condition}.}};
\draw[flow arrow] (prepare) -- (disc);

\node[flow box, text width=157mm, below=4mm of disc.south, xshift=-29.5mm] (detect) {\textbf{Step 3. Apply induction at $v_1$ over $K_0$.}\\
After simple base changes, $M_{K_{\mathrm c}}$ becomes unipotent on a connected finite \'etale $H$-torsor $\widetilde U_1 \to U_1$ with $H^0_{\dR}(\widetilde U_1, \calO_{\widetilde U_1}) = K_{\mathrm c}$. If $M_{K_{\mathrm c}}|_{U_1}$ is not unipotent, Lemma~\ref{lem: finite tame detection} gives a horizontal line subbundle $N \subset \calW|_{U_1}$ attached to a nontrivial character $\chi : H \to K_{\mathrm c}^\times$ of order $p$ or of order prime to $p$.\\
\flowrefs{Lemmas~\ref{lem: separable replacement of a local alteration} and~\ref{lem: descent of valuation constants}, \cite[Lems.~5.3.3 and~5.4.4, Rem.~5.4.3]{KedIV}, \cite[Prop.~2.12]{ShihoLog}, \cite[Thm.~1.2.8 and Lem.~2.2.4(a)]{KLFoundations}.}};
\draw[flow arrow] (disc.south) -- (disc.south |- detect.north);

\node[flow case, text width=87mm, below=5mm of detect.south, xshift=-35mm] (nonuni) {$M_{K_{\mathrm c}}|_{U_1}$ is not unipotent};
\node[flow case, text width=61mm, below=5mm of detect.south, xshift=48mm] (uni) {$M_{K_{\mathrm c}}|_{U_1}$ is unipotent};
\draw[flow arrow] (detect.south) -- ++(0,-2.5mm) -| node[pos=.25, fill=white, inner sep=.5pt, text=proofblue] {$\boldsymbol{\times}$} (nonuni.north);
\draw[flow arrow] (detect.south) -- ++(0,-2.5mm) -| (uni.north);
\node[flow box, text width=87mm, below=4mm of nonuni] (identify) {\textbf{Step 4. Show that $\ord \chi = p$.}\\
Choose $J = [s_-, s_+]$ as in Step~4 of the proof. Then $s_- < s_1 < s_+$ and $e$ maps $\{\rho^{s_+} \le |x| \le \rho^{s_-}\}$ into $U_1$ for $\rho = \rho_j$, $j \gg 0$. Lemma~\ref{lem: type IV Robba condition}\textup{(\ref{item: typeIV-2})} and Laurent expansions rule out the prime-to-$p$ case. Then $N_{J, \rho} \simeq (M_u)_\rho$ and $v_1(u) < 0$. By Lemma~\ref{lem: type IV Robba condition}\textup{(\ref{item: typeIV-1})} and the radius formula, $u_1 x$ is the unique term of least $v_1$-value in $u$.\\
\flowrefs{\cite[Lem.~3.5.1]{KedIV}, the proof of \cite[Lem.~5.3.5]{KedIV}.}};
\draw[flow arrow] (nonuni) -- (identify);
\node[flow box, text width=87mm, below=4mm of identify] (eliminate) {\textbf{Step 5. Increase $h_{\rho_j}$.}\\
Extend $N_{J, \rho}$ to $N_\rho$ on $|x| < 1$. For some $s_- < s'' < s_1$, we have $N_\rho \simeq (M_{u_+})_\rho$ on $|x| \le \rho^{s''}$. On this closed subdisc $N_\rho$ has no nonzero horizontal section. After a simple base change, lift $x = g_0 y$ and the Artin--Schreier cover \eqref{eq: relative Artin Schreier chart}. For all large $j$, the pullback of $N_\rho$ to $|y'| \le 1$ is trivial. At the image $x_0$ of $y' = 0$, evaluation modulo $(N_\rho)_{x_0}$ is injective on the space defining $h_\rho$. Hence $h'_{\rho_j} \ge h_{\rho_j} + 1$, contradicting maximality in Step~2.\\
\flowrefs{Lemma~\ref{lem: type IV Robba condition}\textup{(\ref{item: typeIV-3})}, \cite[Thm.~2.4.4(c)]{KedlayaXiao}, \cite[Thm.~9.6.1]{KedPDE2010},\\\cite[Defn.~5.1.9]{KedIV}, the proof of \cite[Lem.~5.6.3]{KedIV}.}};
\draw[flow arrow] (identify) -- (eliminate);
\node[flow box, text width=61mm, below=4mm of uni] (radii) {\textbf{Step 6. Show that $T(M, e^{-r c}) = 1$.}\\
Put $\theta = s_1 / v(x)$. For each rational $c \in \calC$ and all sufficiently small \mbox{$r > 0$}, the Gauss point of weights $(r c_t, r c_w, r \theta c_x)$ lies in $U_1$. By unipotence, $T = 1$ there.\\
\flowrefs{\S\ref{sec: relative curve domains}, cf.\ the proof of \cite[Prop.~5.7.1]{KedIV}.}};
\draw[flow arrow] (uni) -- (radii);
\node[flow goal, text width=61mm, below=14mm of radii] (finish) {Fix the base polyradius and decrease the $x$-radius from $e^{-r \theta c_x}$ to $e^{-r c_x}$. Lemma~\ref{lem: radii on a relative disc} gives $T(M_{K_{\mathrm c}}, e^{-r c}) = 1$. Hence $T(M, e^{-r c}) = 1$.\\Apply Theorem~\ref{thm: logarithmic model on a cone} at $v$.\\
\flowrefs{\cite[Rem.~3.3.3]{KedIII}.}};
\draw[flow arrow] (radii) -- (finish);
\end{tikzpicture}
\end{valuationproofdiagram}

\clearpage
\begin{valuationproofdiagram}{\hypertarget{diagram-higher-rank}{}Theorem~\ref{thm: local semistable reduction}}
\begin{tikzpicture}[proof flow]
\node[flow box, text width=155mm] (start) {\textbf{Induct on $\dim X$.} Rank one follows from Proposition~\ref{prop: reduction at height one valuations} and Lemma~\ref{lem: separable replacement of a local alteration}.\\
For $\rank(v) > 1$, let $v'$ be the rank-one coarsening, $\bar v$ the induced valuation on $\kappa_{v'}$, and $Y$ the reduced closure of the center of $v'$. Then $\dim Y < \dim X$. Retain this notation after alteration.};
\node[flow case, text width=70mm, below=6mm of start.south, xshift=-42.5mm] (casezero) {Case 1. $Y \not\subset Z$};
\node[flow case, text width=76mm, below=6mm of start.south, xshift=39.5mm] (casepos) {Case 2. $Y \subset Z$};
\draw[flow arrow] (start.south) -- ++(0,-3mm) -| (casezero.north);
\draw[flow arrow] (start.south) -- ++(0,-3mm) -| (casepos.north);

\node[flow box, text width=70mm, below=5mm of casezero] (zero1) {\textbf{1. Apply induction over $Y$.}\\
Apply de Jong's theorem to $(X, Z)$ and pass to a generically separable alteration of $Y$ with smooth source. Induction at a prolongation of $\bar v|_{k(Y)}$ gives a chart $\overline S$ and a logarithmic extension of the pullback of $M$ with realization $L_0$.\\
\flowrefs{Proposition~\ref{prop: pullback of boundary modules}, \cite[Thm.~4.1 and Rem.~4.2]{dJong}.}};
\node[flow box, text width=70mm, below=13mm of zero1] (zero2) {\textbf{2. Set $t_i = h^N z_i$.}\\
Let $y$ be the center of this prolongation on $\overline S$. Choose a $k(Y)$-embedding $k(\overline S) \hookrightarrow \kappa_{v'}^{\sep}$ inducing it. Since $v'(\bar h) = 0$, we have $v'(\bar z_i) = v'(\bar t_i) > 0$. The composite valuation is centered over $(y, 0)$.\\
\flowrefs{Construction~\ref{const: coordinates along the center}.}};
\node[flow box, text width=70mm, below=13mm of zero2] (zero3) {\textbf{3. Compare with the zero section.}\\
For $b < 1$ close to $1$ and $b^{N / p^2} < |p|$, the stratification identifies the pullbacks of $M$ by $G$ at $t = h^N z$ and $t = 0$ on\\$\{b < |h| < b^{1/p^2}\}^{\circ} \times \{|z_i| \le 1\}$.\\
\flowrefs{Lemma~\ref{lem: Taylor comparison near the outer boundary}.}};
\node[flow box, text width=70mm, below=13mm of zero3] (zero4) {\textbf{4. Extend the comparison.}\\
Check Frobenius compatibility along $z = 0$ over $\{b^{1/p} < |h| < b^{1/p^2}\}^{\circ}$ and use horizontality in $z$. Frobenius extends the comparison with $\operatorname{pr}^* L_0$ to $C_b(h) \times \{|z_i| \le 1\}$.\\
\flowrefs{Lemma~\ref{lem: Frobenius propagation of a comparison}.}};
\draw[flow arrow] (casezero) -- (zero1);
\draw[flow arrow] (zero1) -- (zero2);
\draw[flow arrow] (zero2) -- (zero3);
\draw[flow arrow] (zero3) -- (zero4);

\node[flow box, text width=76mm, below=5mm of casepos] (pos1) {\textbf{1. Apply the rank-one case at $v'$.}\\
Compactify the local alteration over $X$ and apply de Jong's theorem. If the extension is defined near the center of $v$, we are done. Otherwise take $\overline S \to Y$ as in Construction~\ref{const: coordinates along the center}. In the coordinates of \eqref{eq: vary normal coordinates}, $G^* M$ is unipotent relative to $V_1$ on $V_1 \times \Aff_{K_0}(I)^r$.\\
\flowrefs{\cite[Thm.~4.1 and Rem.~4.2]{dJong},\\\cite[Props.~2.4(1) and~2.12]{ShihoLog}.}};
\node[flow box, text width=76mm, below=4mm of pos1] (pos2) {\textbf{2. Obtain a boundary module on $\overline S$.}\\
On $V_\delta \times \Aff_{K_0}(J)^r$ we obtain\\
$\kappa : U_J(H_\delta, (N_i)_i) \xrightarrow{\sim} G^* M$.\\
On $V_{\delta_1} \times \Aff_{K_0}(J_0)^r$, where $J_0 = \{s \in J : s^p \in J\}$, descend Frobenius via $\kappa$ to $\Phi_H$ on $V_{\delta_1}$. Restrict $H_\delta$ to $C_\delta(h)$ and $\Phi_H$ to $C_{\delta_1}(h)$.\\
\flowrefs{Definition~\ref{def: nilpotent coefficient data}, \cite[Prop.~2.7 and Cor.~1.15]{ShihoLog}, Lemma~\ref{lem: Laurent full faithfulness}.}};
\node[flow box, text width=76mm, below=4mm of pos2] (pos3) {\textbf{3. Apply induction on $\overline S$.}\\
Induction at the induced valuation centered at $y \in V(\bar h)$ gives a local alteration $\overline S' \to \overline S$ and a logarithmic extension with realization $H_{\log}$ near $y'$. Extend the given embedding $k(\overline S) \hookrightarrow \kappa_{v'}^{\sep}$ to $k(\overline S')$ so that the fixed prolongation of $\bar v$ is centered at $y'$.};
\node[flow box, text width=76mm, below=4mm of pos3] (pos4) {\textbf{4. Extend Frobenius and the $N_i$.}\\
Since $b_0 \circ \psi$ and $\psi_0 \circ b_0$ may differ, use $\beta^* \kappa$ to construct $\Phi'$ for $\psi$. Via $\theta$, extend $\Phi'$ and $b_{0, \eta}^* N_i$ to $H_{\log}$. Glue $H_{\log}$ to $b_{0, \eta}^* H_\delta$ and form $L$ with logarithmic terms $\operatorname{pr}^* N_{i, \log} \, d\log t_i$.\\
\flowrefs{Lemmas~\ref{lem: Laurent full faithfulness} and~\ref{lem: logarithmic full faithfulness}.}};
\node[flow box, text width=76mm, below=4mm of pos4] (pos5) {\textbf{5. Set $t_i = (h')^N \prod_j z_j^{B_{ij}}$.}\\
Choose $N$ with $e^{-b / N} > \delta'$. Since $(v'(\bar z_j))_j = B^{-1} \alpha > 0$, the center lies over $(y', 0)$. Put $w = (h')^N \prod_j z_j$ and $q = h' \prod_j z_j$. Extend the pullback of $\beta^* \kappa$ by Frobenius to $C_{e^{-b}}(w)$ and restrict to $C_\xi(q)$ for $\xi^N > e^{-b}$.\\
\flowrefs{Construction~\ref{const: coordinates along the center}, Lemma~\ref{lem: Frobenius propagation of a comparison},\\Proposition~\ref{prop: Dwork trick}.}};
\draw[flow arrow] (casepos) -- (pos1);
\draw[flow arrow] (pos1) -- (pos2);
\draw[flow arrow] (pos2) -- (pos3);
\draw[flow arrow] (pos3) -- (pos4);
\draw[flow arrow] (pos4) -- (pos5);

\node[flow goal, text width=155mm, align=flush center, below=5.5mm of pos5.south, xshift=-39.5mm] (finish) {\textbf{Local semistable reduction at $v$ by a generically separable local alteration.}};
\draw[flow arrow] (pos5.south) -- (pos5.south |- finish.north);
\draw[flow arrow] (zero4.south) -- (zero4.south |- finish.north);
\end{tikzpicture}
\end{valuationproofdiagram}

\clearpage

\end{document}